\documentclass[a4paper,leqno,11pt]{amsart}
\usepackage{lmodern}
\usepackage{amsmath, amsfonts, amssymb, amsthm}
\usepackage{esint}
\usepackage{mathtools}
\usepackage{bbm}
\usepackage{standalone}
\usepackage{bm}
\usepackage{xparse}
\usepackage[inline]{enumitem}
\usepackage{verbatim}
\usepackage{mathrsfs}
\usepackage{tikz-cd}
\usepackage{mathrsfs}
\usepackage[margin=2.54cm]{geometry}
\usepackage[normalem]{ulem}
\usepackage{graphicx} 
\usepackage{float}
\usepackage{stmaryrd}

\newtheorem{thm}{Theorem}[section]
\newtheorem{lem}[thm]{Lemma}
\newtheorem{cor}[thm]{Corollary}
\newtheorem{prop}[thm]{Proposition}
\theoremstyle{definition}
\newtheorem{definition}[thm]{Definition}
\newtheorem{rem}[thm]{Remark}

\def\Xint#1{\mathchoice
{\XXint\displaystyle\textstyle{#1}}
{\XXint\textstyle\scriptstyle{#1}}
{\XXint\scriptstyle\scriptscriptstyle{#1}}
{\XXint\scriptscriptstyle\scriptscriptstyle{#1}}
\!\int}
\def\XXint#1#2#3{{\setbox0=\hbox{$#1{#2#3}{\int}$ }
\vcenter{\hbox{$#2#3$ }}\kern-.57\wd0}}

\def\dashint{\Xint-}

\def\YYint#1#2#3{{\setbox0=\hbox{$#1{#2#3}{\iint}$}
    \vcenter{\hbox{$#2#3$}}\kern-.51\wd0}}
 
\newcommand{\circled}[1]{
  \tikz[baseline=(char.base)]
    \node[draw,shape=circle,inner sep=0.4ex] (char) {#1};
}
\newcommand*\dd{\mathop{}\!\mathrm{d}}
\newcommand{\Rn}{\mathbb{R}^{n}}
\newcommand{\R}{\mathbb{R}}
\newcommand{\Z}{\mathbb{Z}}

\newcommand{\N}{\mathbb{N}}
\newcommand{\abs}[1]{\left| #1\right|}
\newcommand{\smallabs}[1]{| #1 |}
\newcommand{\norm}[1]{\left\lVert #1\right\rVert}
\newcommand{\smallnorm}[1]{\lVert #1 \rVert}
\newcommand{\meas}[1]{\left\lvert #1\right\rvert}
\newcommand{\ind}[1]{\mathbbm{1}_{#1}}
\newcommand{\RNum}[1]{\textup{\uppercase\expandafter{\romannumeral#1}}}
\newcommand{\Hn}{\mathbb{R}^{1+n}_{+}}
\newcommand{\diam}[1]{\textup{diam}(#1)}
\newcommand{\dist}{\textup{dist}}
\newcommand{\clos}[1]{\overline{#1}}
\newcommand{\supp}[1]{\textup{supp}\left(#1\right)}
\newcommand{\eps}{\varepsilon}

\newcommand{\Ell}[1]{\mathrm{L}^{#1}(\Rn)}
\newcommand{\El}[1]{\mathrm{L}^{#1}}

\newcommand{\set}[1]{\left\{#1\right\}}
\newcommand{\loc}{\textup{loc}}
\newcommand{\dvg}{\textup{div}}

\DeclareMathOperator*{\essinf}{ess\,inf}

\numberwithin{equation}{section}
\usepackage[colorlinks,citecolor=red,linkcolor=blue]{hyperref} 
\usepackage{graphicx}
\title[Tangential convergence and capacitary strong-type estimates]{Tangential convergence in the Dirichlet problem and capacitary strong-type estimates in Haj{\l}asz--Sobolev spaces}
\date{\today}
\author{Arnaud Dumont}
\address{Department of Mathematics, Uppsala University, Box 524, 751 20 Uppsala, Sweden}
\email{arnaud.dumont@math.uu.se}
\thanks{No data were created or analysed in this study.}

\begin{document}
\begin{abstract}
It is well-known that for a uniformly elliptic divergence-form elliptic operator $L$ defined in an open set with Ahlfors--David regular boundary, the solvability of the $\mathrm{L}^{p}$ Dirichlet problem with non-tangential convergence is equivalent to a scale-invariant quantitative absolute continuity (the weak-$A_{\infty}$ property) of $L$-elliptic measure with respect to surface measure. We show that this weak-$A_{\infty}$ property implies \emph{tangential} convergence of the solution towards the boundary datum when the latter belongs to a certain Haj\l asz--Sobolev space defined on the boundary. Moreover, we obtain sharp estimates on the size of the exceptional set for such tangential convergence in terms of Haj\l asz--Sobolev capacity and Hausdorff dimension. 
We also prove $\mathrm{L}^{p}$ bounds for tangential maximal functions of solutions by developing novel capacitary strong-type estimates for Haj\l asz--Sobolev functions in Ahlfors--David regular metric spaces. Our results extend those obtained for classical harmonic functions in the upper half-space by Dorronsoro, Nagel, Rudin, Shapiro and Stein.
\end{abstract}
\maketitle
\setcounter{tocdepth}{1}
\tableofcontents

\section{Introduction}
\renewcommand{\thethm}{\arabic{thm}}
\subsection{Background on Laplace's equation in the upper half-space}
A classical result of Fatou~\cite{Fatou_1906} in harmonic analysis states that for any $p\in [1,\infty]$, the Poisson extension \[u_{f}(t,x)=(P_{t}\ast f)(x)\] of a function $f\in \El{p}(\Rn)$ to the upper half-space $\Hn=\set{(t,x)\in\R\times\Rn : t>0}$ admits non-tangential limits almost everywhere on its boundary $\partial(\Hn)\equiv \Rn$. To be precise,
\begin{equation}\label{intro_fatou_theorem_lim}
    \lim_{\Lambda_{\theta}(x_0)\ni(t,x)\to (0,x_0)}u_{f}(t,x)=f(x_0) 
\end{equation}
for almost every $x_0\in\mathbb{R}^n$, where $\Lambda_{\theta}(x_0):=\{(t,x)\in\Hn : \abs{x-x_0}<\theta t\}$.
In this context the set $\Lambda_{\theta}(x_0)$ is referred to as a \textit{non-tangential} approach region, being a cone with vertex $x_0$ and aperture parameter $\theta>0$. It is well-known that taking a \textit{tangential} approach to the boundary leads to the failure of such convergence for boundary data in Lebesgue spaces~\cite{Littlewood_JLMS_Fatou_Thm, Lohwater_Piranian_boundary_behavior_1957, Lohwater_Collingwood_Cluster_sets_1966, Aikawa_PAMS_Harmonic_Functions, Aikawa_JLMS_Harmonic_Functions_Green}. 
It was first observed by Nagel--Rudin--Shapiro~\cite{Nagel_Rudin_Shapiro_1982} that the Poisson extension of \emph{potentials} of $\El{p}$ functions could exhibit better convergence properties at the boundary. In the special case of the Bessel potential spaces $\mathscr{L}^{p}_{\alpha}(\Rn)$, their results show that for any $p\in [1,\infty)$ and $\alpha>0$ such that $\alpha p\leq n$, if $u_{f}(t,x)=(P_{t}\ast f)(x)$ is the Poisson extension of some $f\in \mathscr{L}^{p}_{\alpha}(\Rn)$, then
\begin{equation}\label{equ_intro_tangential_limit_existence}
         \lim_{\Omega_{\theta}(x_0)\ni(t,x)\to (0,x_0)} u_{f}(t,x)=f(x_0)
\end{equation}
for almost every $x_{0}\in\Rn$, where $\Omega_{\theta}(x_0)$ are so-called \emph{tangential} approach regions given by
\begin{equation}\label{intro_finite_approach_regions_upper_halfspace}
    \Omega_{\theta}(x_0)=\Lambda^{\beta}_{\theta}(x_0)=\set{(t,x)\in\Hn : \abs{x-x_{0}}<\theta\max\{t^{\beta} ,t\}}
\end{equation}
if $\alpha <\frac{n}{p}$, with $\beta=1-\frac{\alpha p}{n}\in (0,1)$, or 
\begin{equation}\label{intro_exp_approach_regions_upper_halfspace}
    \Omega_{\theta}(x_0)=\Lambda_{\theta}^{\exp,\gamma}(x_0)=\Bigl\{(t,x)\in\Hn : \abs{x-x_0} < \theta\Bigl(\log\frac{1}{t}\Bigr)^{-\gamma}\textup{ and }t<1/e\Bigr\},
\end{equation}
if $\alpha =\frac{n}{p}$, with $\gamma=\frac{p-1}{n}$ if $p>1$, or $\gamma=\frac{1}{n}$ if $p=1$. Some of these regions are sketched below.
\begin{figure}[htbp]
    \centering
    \includegraphics[width=\textwidth]
    {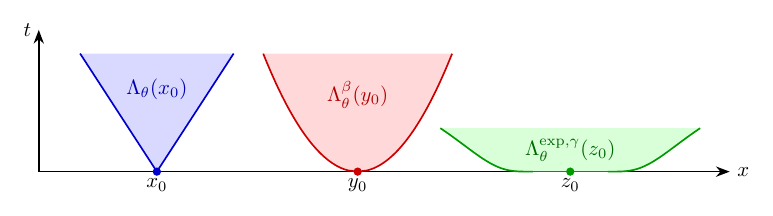}
\end{figure}

Moreover, if $p\in (1,\infty)$ then the corresponding tangential maximal functions
\begin{equation}\label{intro_tangential_maximal_functions_upper_half_space}
    N_{*,\theta}^{\beta}u_{f}(x_0):=\sup_{(t,x)\in \Lambda^{\beta}_{\theta}(x_0)}\abs{u_{f}(t,x)}\quad\textup{and}\quad N_{*,\theta}^{\exp, \gamma}u_{f}(x_0)=\sup_{(t,x)\in \Lambda^{\exp,\gamma}_{\theta}(x_0)}\abs{u_{f}(t,x)}
\end{equation}
satisfy the strong-type estimates
\begin{equation}\label{intro_strong_finite_contact_Lp_bound}
    \smallnorm{N_{*,\theta}^{\beta}u_{f}}_{\Ell{p}}\lesssim \norm{f}_{\mathscr{L}^{p}_{\alpha}(\Rn)}
\end{equation}
if $\alpha <\frac{n}{p}$, with $\beta=1-\frac{\alpha p}{n}$, and 
\begin{equation}\label{intro_strong_exp_contact_Lp_bound}
    \smallnorm{N_{*,\theta}^{\exp,\gamma}u_{f}}_{\Ell{p}}\lesssim \norm{f}_{\mathscr{L}^{p}_{\alpha}(\Rn)},
\end{equation}
if $\alpha=\frac{n}{p}$, with $\gamma=\frac{p-1}{n}$ (see~\cite[Theorem~5.5]{Nagel_Rudin_Shapiro_1982}). Of course when $\alpha >\frac{n}{p}$ any $f\in\mathscr{L}^{p}_{\alpha}(\Rn)$ has a bounded and continuous representative (see, e.g., \cite[Theorem~1.2.4]{Adams_Hedberg_Potential_Theory}), hence $u_{f}$ extends continuously to the boundary (see, e.g., \cite[Chapter~\RNum{3}, Section~2]{Stein_Singular_Integrals}). 

Furthermore, while Fatou's theorem~\eqref{intro_fatou_theorem_lim} asserts that the ``divergence set"
\begin{equation*}
\Bigl\{x_0\in\Rn : \lim_{\Lambda_{\theta}(x_0)\ni(t,x)\to (0,x_0)}u_{f}(t,x)\neq f(x_0)\Bigr\}
 \end{equation*}
has Lebesgue measure zero for $f\in\Ell{p}$, the results of Nagel--Rudin--Shapiro~\cite[Theorem~3.13]{Nagel_Rudin_Shapiro_1982} show that for $1<p\leq \frac{n}{\alpha}$ and $f\in\mathscr{L}^{p}_{\alpha}(\Rn)$, if $0\leq\alpha'<\alpha$ and $\beta':=1-\frac{\alpha'p}{n}> 1-\frac{\alpha p}{n}=:\beta$, then the set
\begin{equation}\label{intro_tangential_divergence_set}
\Bigl\{x_0\in\Rn : \lim_{\Lambda_{\theta}^{\beta'}(x_0)\ni(t,x)\to (0,x_0)}u_{f}(t,x)\neq f(x_0)\Bigr\}
 \end{equation}
has Bessel capacity $B_{\alpha -\alpha' ,p}$ zero (see, e.g., \cite[Section~2.6]{Adams_Hedberg_Potential_Theory} for the definition). Using the well-known relation between Bessel capacity and Hausdorff measure (see, e.g., \cite[Theorem~2.6.16]{Ziemer_book_1989}), this also implies that the set in~\eqref{intro_tangential_divergence_set} has Hausdorff dimension bounded above by $n-p(\alpha - \alpha')=n-n(\beta' - \beta)$. Of course, since $f\in\mathscr{L}^{p}_{\alpha}(\Rn)$ is \textit{a priori} only defined Lebesgue almost everywhere, one has to choose a specific representative for the divergence set~\eqref{intro_tangential_divergence_set} to be well-defined, and a natural choice is the function $\tilde{f}:\Rn\to \clos{\R}$ given by
\begin{equation}\label{intro_definition_pointwise_representative_in_euclidean_space}
    \tilde{f}(x)=\limsup_{r\to 0}\dashint_{B(x,r)}f(y)\dd y\quad \textup{ for all }x\in\Rn.
\end{equation}

In~\cite{Nagel_Rudin_Shapiro_1982}, the authors establish the almost everywhere existence of the tangential limit~\eqref{equ_intro_tangential_limit_existence} by proving a weak-type estimate for the corresponding tangential maximal functions in~\eqref{intro_tangential_maximal_functions_upper_half_space}. The size of the approach regions in~\eqref{intro_finite_approach_regions_upper_halfspace} and~\eqref{intro_exp_approach_regions_upper_halfspace} is shown to be optimal~\cite[Proposition~2.13]{Nagel_Rudin_Shapiro_1982}, and is in this case dictated by the $\El{q}$ norm of the convolution between the Poisson kernel and the Bessel kernel, where $q$ is the conjugate exponent of $p$ (see~\cite[Proposition~5.3]{Nagel_Rudin_Shapiro_1982}). The proof of the strong-type estimates~\eqref{intro_strong_finite_contact_Lp_bound} and~\eqref{intro_strong_exp_contact_Lp_bound} in~\cite{Nagel_Rudin_Shapiro_1982} cleverly exploits the aforementioned weak-type estimates and properties of the Poisson kernel to relate the tangential maximal functions $N_{*,\theta}^{\beta}u_{f}$ to the classical non-tangential maximal function $N_{*}u_{f}$, by way of introducing certain Bessel capacities. The conclusion then follows by a capacitary strong-type estimate of Hansson~\cite[Theorem~2.4.1]{Hansson_imbedding_theorems_potential_theory}. An alternative proof of~\eqref{intro_strong_finite_contact_Lp_bound} was later given by Nagel--Stein~\cite[Theorem~5]{Nagel_Stein_1984}, who explicitly connected the Bessel kernel to the Poisson kernel using Bessel functions. Their result applies to general $p\in (0,\infty)$ by considering Hardy spaces, but is restricted to the case when $\alpha <n/p$. 

It was Dorronsoro~\cite{Dorronsoro_1986} who first related the results of Nagel--Rudin--Shapiro to the \emph{regularity} of the functions belonging to $\mathscr{L}^{p}_{\alpha}(\Rn)$ (rather than the potential space structure). He did so by replacing the Bessel potential spaces $\mathscr{L}^{p}_{\alpha}(\Rn)$ by the so-called DeVore--Sharpley spaces $\mathrm{C}_{\alpha}^{p}(\Rn)\subset \Ell{p}$ in~\eqref{equ_intro_tangential_limit_existence}, \eqref{intro_strong_finite_contact_Lp_bound}, \eqref{intro_strong_exp_contact_Lp_bound} and~\eqref{intro_tangential_divergence_set}. The spaces $\mathrm{C}^{p}_{\alpha}(\Rn)$ were originally introduced by Calder\'{o}n and Scott~\cite{Calderon_Scott_1978}, and were thoroughly studied by DeVore and Sharpley~\cite{Devore-Sharpley_Maximal_functions_smoothness_1984}. The spaces $\mathrm{C}_{\alpha}^{p}(\Rn)$ measure the smoothness of functions in $\Ell{p}$ by quantifying their local approximability by polynomials, which is arguably more suitable than $\mathscr{L}^{p}_{\alpha}(\Rn)$ for extension to more general geometric contexts.

\subsection{Divergence-form elliptic equations in open domains}\label{subsection_intro_domain_and_elliptic_pde}
In~\cite{BDM_tangential_Dirichlet}, we have extended the results of Nagel--Rudin--Shapiro and Dorronsoro to solutions to the $\El{p}$ Dirichlet problem for second order divergence-form elliptic equations with bounded and measurable coefficients, in the upper half-space $\Hn$ and in bounded Lipschitz domains. In the present paper, we considerably weaken the underlying geometric assumptions on the domain. More precisely, we consider an integer $n\geq 1$ and a connected open subset $\Omega\subsetneq \R^{1+n}$ with the following assumptions:
\begin{enumerate}[wide, labelwidth=0pt, labelindent=0pt, label={\textbf{{Assumption} \arabic*.}}]
    \item (Interior corkscrew condition). There exists $c>0$ such that for every $x\in\partial\Omega$ and $0<r<\diam{\partial\Omega}$, there is a point $X_{(x,r)}\in\Omega$ such that $B(X_{(x,r)} , cr)\subseteq B(x,r)\cap \Omega$.
    \item $\Omega$ is either bounded, or unbounded with unbounded boundary. In other words, $\diam{\Omega}=\diam{\partial\Omega}\in (0,\infty]$.
\end{enumerate}
The boundary $\partial\Omega$ is equipped with the metric structure inherited from $\R^{1+n}$. In particular, for $x\in\partial\Omega$, we denote the surface ball of radius $r>0$ by $\Delta(x,r):=\partial\Omega\cap B(x,r)$, where $B(x,r)$ is the usual Euclidean ball of radius $r$ in $\R^{1+n}$.
We also equip $\partial\Omega$ with the surface measure $\sigma:=\mathcal{H}^{n}|_{\partial\Omega}$, the restriction of the $n$-dimensional Hausdorff measure in $\R^{1+n}$ to $\partial\Omega$.
\begin{enumerate}[wide, labelwidth=0pt, labelindent=0pt, label={\textbf{{Assumption} \arabic*.}}]
    \setcounter{enumi}{2}
    \item ($n$-Ahlfors--David regularity of $\partial\Omega$). There exists $C\geq 1$ such that
\begin{equation*}
C^{-1}r^{n}\leq \sigma(\Delta(x,r))\leq Cr^{n}\quad\textup{ for all }x\in\partial\Omega \textup{ and } r\in (0,\diam{\partial\Omega}),
\end{equation*}
where $\diam{\partial\Omega}$ may be infinite. 
\end{enumerate}
Some of our results also require the boundary $\partial\Omega$ to be $n$-uniformly rectifiable. We refer the reader to Section~\ref{subsection_bounded_riesz_potential_unif_rectifiable_set} for the definition.

We consider coefficients $A:\Omega\to \R^{(1+n)\times (1+n)}$, given by a (not necessarily symmetric) matrix of measurable, real-valued functions on $\Omega$, and assume that there is a constant $\Lambda\geq 1$ such that the bound and uniform ellipticity 
\begin{equation}\label{intro_boundedness aanndd ellipticity conditions}
    \abs{\langle A(X)\xi , \eta\rangle}\leq \Lambda \abs{\xi}\abs{\eta} \quad\textup{and}\quad \langle A(X)\xi , \xi\rangle \geq \Lambda^{-1} \abs{\xi}^{2}
\end{equation}
hold for all $\xi,\eta\in\R^{1+n}$ and all $X\in\Omega$.
We consider the second order divergence-form elliptic equation 
\begin{equation}\label{intro formal elliptic equation in divergence form}
Lu=-\dvg(A\nabla u)= -\sum_{i=1}^{n+1}\sum_{j=1}^{n+1}\partial_{i}\left(A_{ij}\partial_{j}u\right)=0
\end{equation}
where, as usual, a measurable function $u:\Omega\to\R$ is said to be a (weak) \emph{solution} to this equation in $\Omega$ if $u\in\mathrm{W}^{1,2}_{\loc}(\Omega)$ and 
\begin{equation}\label{intro_weak_solutions_defintion}
\int_{\Omega}\langle A\nabla u , \nabla \varphi\rangle \dd X =0
\end{equation}
for all smooth compactly supported functions $\varphi\in C^{\infty}_{c}(\Omega)$. 

Under Assumptions 2 and 3 above, there exists a family of probability measures $\{\omega^{X}_{L}\}_{X\in\Omega}$ on $\partial\Omega$, typically called the $L$-elliptic measures, such that for any continuous and compactly supported function $f\in \mathrm{C}_{c}(\partial\Omega)$, the function $u_{f}:\clos{\Omega}\to\R$ defined by
\begin{equation}\label{intro_harmonic measure construction of solution to dirichlet}
    u_{f}(X)=\int_{\partial\Omega}f(y)\dd\omega_{L}^{X}(y)\quad \textup{ for all }X\in\Omega, \quad \textup{ and }u_{f}(x)=f(x) \textup{ for } x\in\partial\Omega, 
\end{equation}
is the unique bounded solution (or vanishing at infinity, if $\diam{\Omega}=\infty$) to the classical Dirichlet problem for $L$ in $\Omega$, i.e., it satisfies $u_{f}\in\mathrm{W}^{1,2}_{\loc}(\Omega)\cap \mathrm{C}(\clos{\Omega})$ and $Lu_{f}=0$ (see~\cite{CHMPCZ_Elliptic_operators_rough_sets_2025} and references therein, or~\cite{TolsaPratsHarmonic} for the case when $L$ is the Laplacian).

Throughout we use the notation $\delta(X)=\delta_{\Omega}(X)=\dist(X,\partial\Omega)$. For every $x_{0}\in\partial\Omega$ we define the non-tangential approach region $\Gamma_{\theta}(x_{0})$ with aperture $\theta>0$ in $\Omega$ as 
\begin{equation}\label{intro_definition_nontangential_approach_region}
    \Gamma_{\theta}(x_{0})=\set{X\in\Omega : \abs{X-x_{0}}<(1+\theta)\delta(X)}.
\end{equation}
Accordingly, the non-tangential maximal function of a measurable function $u:\Omega\to\clos{\R}$ is given by
\begin{equation}\label{intro_definition_nontangential_maximal_functoin}
    N_{*,\theta}u(x_{0})=\sup_{X\in\Gamma_{\theta}(x_{0})}\abs{u(X)}\quad\textup{ for all }x_{0}\in\partial\Omega.
\end{equation}
Note that $\Gamma_{\theta}(x_{0})\neq \emptyset$ for all $x_{0}\in\partial\Omega$, as long as $\theta$ is chosen large enough so that $\frac{1}{1+\theta}\leq c$, where $c>0$ is the constant in the interior corkscrew condition (Assumption 1). We fix such a $\theta$ from this point forward.

Given $p\in(1,\infty)$ and $f\in\El{p}(\partial\Omega,\sigma)$, the $\El{p}$ Dirichlet problem $\left(\mathcal{D}\right)^{L}_{p}$ is to find a function ${u\in\mathrm{W}^{1,2}_{\loc}(\Omega)}$ such that
\begin{equation}\label{intro_classical_Lp_Dirichlet_problem_statement}
\left\{\begin{array}{l}
        Lu=0  \text{ in } \Omega;\\
        N_{*,\theta}u\in\El{p}(\partial\Omega,\sigma);\\
        \lim_{\Gamma_{\theta}(x_{0})\ni X\to x_{0}} u(X)=f(x_{0}) \text{ for } \sigma\text{-a.e. } x_{0}\in\partial\Omega.
    \end{array}\right.
\end{equation}
This is the desired analogue of Fatou's theorem in~\eqref{intro_fatou_theorem_lim} for the general elliptic equations considered here.
We say that the $\El{p}$ Dirichlet problem $(\mathcal{D})_{p}^{L}$ is \emph{solvable} if there exists $C>0$ such that for all $f\in \mathrm{C}_{c}(\partial\Omega)$, the corresponding solution $u_{f}$ given by~\eqref{intro_harmonic measure construction of solution to dirichlet} satisfies the non-tangential maximal function estimate 
\begin{equation}\label{intro_equation_solvablity_dirichlet_problem_definition}
    \norm{N_{*,\theta}u_{f}}_{\El{p}(\partial\Omega)}\leq C\norm{f}_{\El{p}(\partial\Omega)}.
\end{equation} 
If the $\El{p}$ Dirichlet problem $(\mathcal{D})_{p}^{L}$ is solvable, then $L$-elliptic measure $\omega_{L}$ is absolutely continuous with respect to $\sigma$, and the Poisson kernel $k_{L}^{X}:=\dd \omega_{L}^{X}/\dd\sigma$ belongs to $\El{q}(\partial\Omega,\sigma)$ for every $X\in\Omega$, where $\frac{1}{p}+\frac{1}{q}=1$ (see Lemma~\ref{lemma_Lp_dirichlet_solvable_implies_poisson_kernel_globally_Lq} below). 
Moreover, for each $f\in\El{p}(\partial\Omega, \sigma)$ there exists a solution to~\eqref{intro_classical_Lp_Dirichlet_problem_statement} with boundary data $f$, given by
\begin{equation}\label{intro_specific_solution_Lp_dirichlet_problem}
    u_{f}(X)=\int_{\partial\Omega}f(y)\dd\omega_{L}^{X}(y)=\int_{\partial\Omega}f(y)k_{L}^{X}(y)\dd\sigma(y),\quad \textup{ for all }X\in\Omega.
\end{equation}
While we use the same notation as in~\eqref{intro_harmonic measure construction of solution to dirichlet}, the meaning of $u_{f}$ will always be clear from context. 
We note that if $\Omega$ is bounded, then $u_{f}$ is actually the unique solution to the Dirichlet problem~\eqref{intro_classical_Lp_Dirichlet_problem_statement}, as can be seen by adapting the classical argument in~\cite[Theorem~1.7.7]{Kenig_cbms_1994}. The question of uniqueness in the case when $\diam{\partial\Omega}=\diam{\Omega}=\infty$ seems to remain open (or is at least absent from the literature), except for the special case when $\Omega=\Hn$, which is treated in~\cite[Section~6]{HLMP_Dirichlet_BMO_antisym_2022}.

A landmark result of Azzam--Hofmann--Martell--Mourgoglou--Tolsa~\cite{AHMMT_Harmonic_measure_geometric_characterisation_solvability} establishes that, under Assumptions 1 and 3 above, the solvability of $(\mathcal{D})^{-\Delta}_{p}$ holds for sufficiently large $p>1$ if and only if $\Omega$ satisfies the so-called weak local John condition and has $n$-uniformly rectifiable boundary. Moreover, Hofmann--Martell--Mayboroda--Toro--Zhao have obtained a similar result for elliptic operators with non-trivial coefficients satisfying the so-called DKP condition, see~\cite[Theorem~1.6]{HMMMTZ_uniform_rectifiability_carleson_measure} 

In order to extend the results of Nagel--Rudin--Shapiro and Dorronsoro in~\eqref{equ_intro_tangential_limit_existence}, \eqref{intro_strong_finite_contact_Lp_bound}, \eqref{intro_strong_exp_contact_Lp_bound} and~\eqref{intro_tangential_divergence_set} to solutions to the Dirichlet problem in $\Omega$, we need to introduce two definitions. We first require a notion of tangential approach regions in the open set $\Omega$, and then a suitable notion of Sobolev spaces on the boundary $\partial\Omega$. We start with the former.
\subsection{Tangential approach regions in $\Omega$}\label{subsection_introduction_tangential_approach_regions}
In analogy with~\eqref{intro_finite_approach_regions_upper_halfspace}, for $\beta\in (0,1]$ we define the tangential approach region $\Gamma_{\theta}^{\beta}(x_{0})$ of aperture $\theta >0$ by 
\begin{equation}\label{intro_equ_definition_tangential_approach_finite}
    \Gamma_{\theta}^{\beta}(x_{0})=\set{X\in\Omega : \abs{X-x_{0}}<(1+\theta)\max\{\delta(X)^{\beta} , \delta(X)\}},
\end{equation}
and the corresponding tangential maximal function, for $u:\Omega\to \clos{\R}$,
\begin{equation*}
    N_{*,\theta}^{\beta}u(x_{0})=\sup_{X\in\Gamma_{\theta}^{\beta}(x_{0})}\abs{u(X)}\quad\textup{ for all }x_{0}\in\partial\Omega.
\end{equation*}
In analogy with~\eqref{intro_exp_approach_regions_upper_halfspace}, we also consider approach regions making exponential order of contact with the boundary. For any $\gamma>0$, we introduce the continuous function $\Theta_{\gamma}:(0,\infty)\to (0,\infty)$ defined for all $s>0$ by
\begin{equation}\label{intro_definition_theta_function_exp_approach}
    \Theta_{\gamma}(s)=\left\{
    \begin{array}{ll}
        \left(\log \frac{1}{s}\right)^{-\gamma}, & \textup{ if }0<s<e^{-\gamma}; \\
         e^{\gamma}\gamma^{-\gamma} s,& \textup{ if }s\geq e^{-\gamma}. 
    \end{array}
    \right.
\end{equation}
Then, for $x_{0}\in\partial\Omega$, $\theta>0$, and $\gamma>0$, the tangential approach regions with exponential order of contact are defined as
\begin{equation}\label{intro_equ_definition_tangential_approach_exp}
    \Gamma_{\theta}^{\exp , \gamma}(x_{0})=\set{X\in\Omega : \abs{X-x_{0}}<\theta\cdot\Theta_{\gamma}(\delta(X))},
\end{equation}
and the corresponding maximal function, for $u:\Omega\to \clos{\R}$, is
\begin{equation*}
    N_{*,\theta}^{\exp ,\gamma}u(x_{0})=\sup_{X\in\Gamma_{\theta}^{\exp,\gamma}(x_{0})}\abs{u(X)}\quad\textup{ for all }x_{0}\in\partial\Omega.
\end{equation*}

Of course, only the region close to the boundary is relevant for our tangential approach problems, so one could in fact ignore the part of the definition~\eqref{intro_definition_theta_function_exp_approach} for $s\geq e^{-\gamma}$. The reason for considering this linear ``extension" $s\mapsto e^{\gamma}\gamma^{-\gamma} s$ of the inverse logarithm $s\mapsto \left(\log \frac{1}{s}\right)^{-\gamma}$ starting at $s=e^{-\gamma}$ is purely technical, and has the effect of making both $\Theta_{\gamma}$ and $s\mapsto \frac{s}{\Theta_{\gamma}(s)}$ non-decreasing on $(0,\infty)$. 

Note that $\Gamma_{\theta}(x_{0})\subseteq \Gamma_{\theta}^{\beta}(x_{0})$ for every $\beta\in (0,1]$, $\theta>0$ and $x_{0}\in\partial\Omega$. Moreover, for any fixed $\gamma>0$ and $\beta\in (0,1]$, there exists a constant $c_{\gamma,\beta}>0$ such that $\Gamma^{\beta}_{\theta}(x_{0})\subseteq \Gamma_{c_{\gamma,\beta}(1+\theta)}^{\exp ,\gamma}(x_{0})$ for every $x_{0}\in\partial\Omega$.
\subsection{Sobolev spaces and associated capacities on metric spaces}
While in~\cite{BDM_tangential_Dirichlet} we considered Sobolev spaces on the boundary of Lipschitz domains which were defined through a pullback to the classical Euclidean Sobolev spaces using local coordinate charts, in the present paper the assumptions on the boundary $\partial\Omega$ are too general to permit such considerations. We instead consider an intrinsic definition of Sobolev spaces which was introduced by Haj\l asz~\cite{Hajlasz_Sobolev_metric_space_1996}. These spaces can be defined on an arbitrary metric measure space $(X,d,\mu)$, and in the interest of generality we will often work in this broader context (with a doubling or Ahlfors--David regularity condition on $\mu$) rather than merely on the boundary $\partial\Omega\subset \R^{1+n}$ equipped with the surface measure $\sigma$. 

For $\alpha \in (0,1]$ and $p\in [1,\infty]$, the Haj\l asz--Sobolev space $\mathrm{M}^{\alpha ,p}(X)$ is the subspace of functions $f\in\El{p}(X,\mu)$ for which there exists $g\in\El{p}(X,\mu)$ such that 
\begin{equation}\label{intro_definition_hajlasz_sobolev_spaces}
    \abs{f(x) - f(y)}\leq d(x,y)^{\alpha}(g(x) + g(y))\quad \textup{ for }\mu\textup{-almost every } x,y\in X,
\end{equation}
and is equipped with the natural norm, that we denote by $\norm{\cdot}_{\mathrm{M}^{\alpha ,p}(X)}$ (see Section~\ref{subsection_Hajlasz_Sobolev_spaces} for the definition). Such a function $g$ is called an $\alpha$-Haj\l asz upper gradient of $f$, and is of course not unique in general. The Haj\l asz--Sobolev spaces provide a natural way to measure the regularity of $\El{p}$ functions on geometric spaces with no smooth structure. The only drawback of working in such a broad setting is that we are restricted to smoothness of order no greater than $1$. While by restricting our focus to the special case $(X,\mu)=(\partial\Omega,\sigma)$ it might be possible to come up with a reasonable definition of Sobolev spaces with smoothness greater than 1 (for example, taking inspiration from the works~\cite{Bojarski_pointwise_characterisation_sobolev_2006, Bojarski_whitney_jets_2007} or~\cite{Jonsson_Wallin_Function_spaces}), we do not pursue this here.

The definition~\eqref{intro_definition_hajlasz_sobolev_spaces} is motivated by the following observation (see~\cite{Hajlasz_Sobolev_metric_space_1996} and references therein). For any $p\in[1,\infty]$ and $f\in\mathrm{W}^{1,p}(\Rn)$ it holds that 
\begin{equation}\label{hajlasz_gradient_characterisation_classical_sobolev}
    \abs{f(x) - f(y)}\lesssim \abs{x-y}(M(\abs{\nabla f})(x) + M(\abs{\nabla f})(y))
\end{equation}
for almost every $x,y\in \Rn$, where $M$ denotes the classical Hardy--Littlewood operator on $\Rn$. Since $M(\abs{\nabla f})\in\El{p}(\Rn)$ for $p\in(1,\infty]$ by the maximal theorem, this proves that $f\in \mathrm{M}^{1,p}(\Rn)$, and establishes the continuous inclusion $\mathrm{W}^{1,p}(\Rn)\subseteq \dot{\mathrm{M}}^{1,p}(\Rn)$ for $p\in (1,\infty]$. The converse inclusion also holds (see~\cite[Theorem~1]{Hajlasz_Sobolev_metric_space_1996}) and therefore $\mathrm{W}^{1,p}(\Rn)= \mathrm{M}^{1,p}(\Rn)$ with equivalent norms when $p\in (1,\infty]$.
We however note that $\mathrm{W}^{1,1}(\Rn)\not\subseteq \mathrm{M}^{1,1}(\Rn)$ (see the example following Proposition~1 in~\cite{Hajlasz_geometric_sobolev_1996}). An inequality analogous to~\eqref{hajlasz_gradient_characterisation_classical_sobolev} also holds for Bessel potential spaces $\mathscr{L}^{p}_{\alpha}(\Rn)$ for $\alpha\in (0,1)$ (see, e.g., \cite[Lemma~3.7]{BDM_tangential_Dirichlet}).
Moreover, as we shall see in Lemma~\ref{lemma_ equivalent norms on homogeneous Hajlasz Sobolev spaces}, the Haj\l asz--Sobolev space $\mathrm{M}^{\alpha ,p}(X)$ corresponds to the natural analogue of the DeVore--Sharpley spaces $\mathrm{C}_{\alpha}^{p}(\Rn)$ mentioned in the first part of this introduction, at least when $\alpha\in (0,1)$. When $\alpha=1$, $\mathrm{M}^{\alpha ,p}(X)$ is the analogue of the space denoted\footnote{Despite the use of the overdot notation these spaces are not homogeneous.} by $\dot{\mathrm{C}}_{\alpha}^{p}(\Rn)$ in the monograph of DeVore--Sharpley~\cite{Devore-Sharpley_Maximal_functions_smoothness_1984}.

There is a natural notion of capacity associated with the Haj\l asz--Sobolev spaces $\mathrm{M}^{\alpha ,p}(X)$. For $\alpha \in(0,1]$ and $p\in(1,\infty)$, following \cite{Kinnunen_Martio_Sobolev_capacity_1996}, we define the Haj\l asz--Sobolev $(\alpha,p)$-capacity of an arbitrary subset $E\subseteq X$ by
\begin{equation*}
    C_{\alpha,p}(E)=\inf_{f\in \mathcal{A}(E)} \norm{f}_{\mathrm{M}^{\alpha ,p}(X)}^{p},
\end{equation*}
where
\begin{equation*}
\mathcal{A}(E)=\set{f\in\mathrm{M}^{\alpha ,p}(X) : f\geq 1 \:\: \mu\textup{-a.e. in a neighbourhood of }E}. 
\end{equation*}
If $\mathcal{A}(E)=\emptyset$, then we set $C_{\alpha , p}(E)=\infty$. The capacity $C_{\alpha ,p}$ is a monotone and countable subadditive set function. It follows immediately from the fact that $\norm{f}_{\mathrm{M}^{\alpha ,p}}\geq \norm{f}_{\El{p}}$ that $C_{\alpha ,p}(E)\geq \mu(E)$ for any (measurable) subset $E\subseteq X$. This shows that the null sets of $C_{\alpha ,p}$ are ``finer" than those of $\mu$. 
Just like for Bessel capacities in Euclidean space, the Haj\l asz--Sobolev capacities $C_{\alpha ,p}$ are closely related to Hausdorff measure in Ahlfors--David regular metric measure spaces (see Lemmata~\ref{lemma_comparability_capacity_and_hausdorff_measure} and~\ref{lemma_zero_capacity_implies_zero_hausdorff_measure_epsilon_larger}).
The capacity $C_{\alpha ,p}$ is a central object to study the singular points of functions in the Haj\l asz--Sobolev space $\mathrm{M}^{\alpha ,p}(X)$ (see, e.g., \cite{Kinnunen_Latvala_lebesgue_sobolev_2002} and~\eqref{intro_lebesgue_diff_thm_for_sobolev} below). 

Let us now briefly return to the special case $(X,\mu)=(\partial\Omega,\sigma)$ before stating the main results of the paper. A function $f\in\mathrm{M}^{\alpha ,p}(\partial\Omega)$ is, technically speaking, only an equivalence class of functions for $\sigma$-almost everywhere equality. For our purposes it will be necessary to consider a representative of $f$ which is defined pointwise \emph{everywhere} on $\partial\Omega$. Similarly to~\eqref{intro_definition_pointwise_representative_in_euclidean_space}, a natural choice is the function $\tilde{f}: \partial\Omega\to \clos{\R}$ defined for all $x\in \partial\Omega$ by 
\begin{equation}\label{intro_pointwise_representative_of_sobolev_function}
\tilde{f}(x)=\limsup_{r\to 0}\dashint_{\Delta(x,r)}f(y)\dd\sigma(y).
\end{equation}
Of course, since $f\in\El{1}_{\loc}(\partial\Omega)$, the Lebesgue differentiation theorem implies that the limit $\lim_{r\to 0}\dashint_{\Delta(x,r)}f(y)\dd y$ exists for $\sigma$-almost every $x\in \partial\Omega$, and that $\tilde{f}$ is a representative of $f$. This can be refined as follows. If $\alpha p \leq n$, then for any $f\in\mathrm{M}^{\alpha ,p}(\partial\Omega)$ there exists a set $E\subseteq \partial\Omega$ such that $C_{\alpha ,p}(E)=0$ and 
\begin{equation}\label{intro_lebesgue_diff_thm_for_sobolev}
\lim_{r\to 0}\dashint_{\Delta(x,r)}f(y)\dd y \textup{ exists for all }x\in\partial\Omega\setminus E. 
\end{equation}
This is proved for $\alpha=1$ in~\cite[Theorem~4.5]{Kinnunen_Latvala_lebesgue_sobolev_2002}, but the same argument works for general $\alpha\in (0,1]$.
The result~\eqref{intro_lebesgue_diff_thm_for_sobolev} essentially means that functions in $\mathrm{M}^{\alpha ,p}(\partial\Omega)$ are defined up to sets of $C_{\alpha ,p}$ capacity zero. Analogously to the case of Bessel potential spaces on $\Rn$, if $\alpha p >n$ then the limit in~\eqref{intro_lebesgue_diff_thm_for_sobolev} exists for every $x\in\partial\Omega$, and $\mathrm{M}^{\alpha ,p}(\partial\Omega)$ embeds continuously into the space of continuous functions vanishing at infinity (see Lemma~\ref{lemma_embedding_into_holder_continuous_functions_HS_alpha>n/p} below). Consequently, we focus on the range $0<\alpha\leq \frac{n}{p}$.

\subsection{Main results of the paper}
We can now state the main results of this paper. Our first result concerns tangential convergence in the range $\alpha < \frac{n}{p}$. In~\eqref{intro_main_thm_finite_Hausdorff_dim_bound_div_set} below we let $\dim_{H}$ denote the Hausdorff dimension (see Section~\ref{subsection_relation_with_hausdorff_content} for the definition).
\begin{thm}\label{intro_main_thm_weak_tangential_contact}
    Let $p>1$ be such that the $\El{p}$ Dirichlet problem $(\mathcal{D})^{L}_{p}$ is solvable. Let $\alpha\in (0,1]$ such that $\alpha <\frac{n}{p}$ and $\beta=1-\frac{\alpha p}{n}$. Let $f\in\mathrm{M}^{\alpha ,p}(\partial\Omega)$ and $u_{f}$ be the solution with boundary data $f$ given by~\eqref{intro_specific_solution_Lp_dirichlet_problem}. Then,
    \begin{equation}\label{intro_main_thm_ae_tangential_limit}
        \lim_{\Gamma_{\theta}^{\beta}(x_0)\ni X\to x_0} u_{f}(X)=f(x_0)\quad\textup{ for }\sigma\textup{-almost every }x_{0}\in\partial\Omega.
    \end{equation}
Let $\beta'\in(\beta,1]$, and $\alpha'\in [0,\alpha)$ such that $\beta'=1-\frac{\alpha' p}{n}$. 
If $\tilde{f}$ is the representative from~\eqref{intro_pointwise_representative_of_sobolev_function}, it holds that
\begin{equation}\label{intro_main_thm_finite_Hausdorff_dim_bound_div_set}
        \dim_{H}\Bigl(\Bigl\{x_0\in\partial\Omega : \lim_{\Gamma_{\theta}^{\beta'}(x_0)\ni X\to x_0} u_{f}(X)\neq \tilde{f}(x_0)\Bigl\}\Bigl)\leq n-(\alpha-\alpha')p=n-n(\beta'-\beta).
\end{equation}
If $\alpha=\beta'=1$, suppose in addition that $\partial\Omega$ is $n$-uniformly rectifiable. Then,
\begin{equation}\label{intro_main_thm_finite_capacity_zero_div_set}
        C_{\alpha-\alpha',p}\Bigl(\Bigl\{x_0\in\partial\Omega : \lim_{\Gamma_{\theta}^{\beta'}(x_0)\ni X\to x_0} u_{f}(X)\neq \tilde{f}(x_0)\Bigl\}\Bigl)=0.
\end{equation}
\end{thm}
We now turn to the critical case $\alpha =\frac{n}{p}$. For $0<s\leq n$, we let $\mathcal{H}^{s}$ denote the $s$-dimensional Hausdorff measure on the metric space $\partial\Omega$ (see Section~\ref{subsection_relation_with_hausdorff_content} for the definition).
\begin{thm}\label{intro_main_thm_weak_exp_contact}
    Let $p>1$ be such that the $\El{p}$ Dirichlet problem $(\mathcal{D})^{L}_{p}$ is solvable. Let $\alpha\in (0,1]$ and suppose that $\alpha =\frac{n}{p}$. Let $f\in\mathrm{M}^{\alpha ,p}(\partial\Omega)$ and $u_{f}$ be the solution with boundary data $f$ given by~\eqref{intro_specific_solution_Lp_dirichlet_problem}. Then, 
    \begin{equation}\label{intro_main_thm_ae_exponential_limit}
        \lim_{\Gamma_{\theta}^{\exp,\gamma}(x_0)\ni X\to x_0} u_{f}(X)=f(x_0)\quad\textup{ for }\sigma\textup{-almost every }x_{0}\in\partial\Omega,
    \end{equation}
    where $\gamma=\frac{p-1}{n}$. Moreover, for any $\delta>\frac{p-1}{n}$ it holds that
    \begin{equation}\label{intro_main_exp_hausdorff_meas_estimate_subexp_region}
        \mathcal{H}^{\frac{p-1}{\delta}}\Bigl(\Bigl\{x_0\in\partial\Omega : \lim_{\Gamma_{\theta}^{\exp,\delta}(x_0)\ni X\to x_0} u_{f}(X)\neq \tilde{f}(x_0)\Bigl\}\Bigl)=0.
    \end{equation}
Suppose also, if $\alpha=1$, that $\partial\Omega$ is $n$-uniformly rectifiable. Then, for any $\beta'\in (0,1]$ it holds that
\begin{equation}\label{intro_main_thm_exp_capacitary_vanish}
        C_{\alpha ,p}\Bigl(\Bigl\{x_0\in\partial\Omega : \lim_{\Gamma_{\theta}^{\beta'}(x_0)\ni X\to x_0} u_{f}(X)\neq \tilde{f}(x_0)\Bigl\}\Bigl)=0,
    \end{equation}
and consequently 
\begin{equation}\label{intro_main_thm_exp_hausdorff_dim_zero}
     \dim_{H}\Bigl(\Bigl\{x_0\in\partial\Omega : \lim_{\Gamma_{\theta}^{\beta'}(x_0)\ni X\to x_0} u_{f}(X)\neq \tilde{f}(x_0)\Bigl\}\Bigl)=0.
     \end{equation}
In all of the above, $\tilde{f}$ is the representative of $f$ given by~\eqref{intro_pointwise_representative_of_sobolev_function}.
\end{thm}

Let us give some ideas about the proofs of Theorems~\ref{intro_main_thm_weak_tangential_contact} and~\ref{intro_main_thm_weak_exp_contact}. The hypothesis of solvability of the $\El{p}$ Dirichlet problem is used in Lemma~\ref{lemma_classical_estimate_touching_points} to derive, for any $X\in\Omega$, the following estimate for the solution $u_{f}$ with boundary data $f\in \El{p}(\partial\Omega)$:
    \begin{equation}\label{intro_pointwise_estimate_solution_around_touching_point}
        \abs{u_{f}(X)}\lesssim \sum_{k\geq 0}2^{-k\alpha_{L}}\left(\dashint_{\Delta(\hat{x} , 2^{k+2}\delta(X))}\abs{f(y)}^{p_{0}}\dd\sigma(y)\right)^{1/p_{0}},
    \end{equation}
for some $p_{0}\in (1,p)$, where $\hat{x}\in\partial\Omega$ is any point such that $\abs{X-\hat{x}}=\delta_{\Omega}(X)$, and where $\alpha_{L}>0$ is a constant which only depends on dimension, ellipticity, and $n$-Ahlfors--David regularity of $\partial\Omega$. This estimate relies on the fact that $\El{p}$ solvability implies that the Poisson kernel $k_{L}^{X}=\dd\omega_{L}^{X}/\dd\sigma$ satisfies a weak reverse Hölder inequality (see Theorem~\ref{thm_equivalence_Lp_solvability_dirichlet_harmonic_measure}). The proofs of Theorems~\ref{intro_main_thm_weak_tangential_contact} and~\ref{intro_main_thm_weak_exp_contact} proceed by dominating, for a given point $x_0\in\partial\Omega$, the corresponding tangential maximal function by a series of simpler maximal functions for which weak-type bounds are available, in terms of surface measure $\sigma$, Hausdorff measures, or Haj\l asz--Sobolev capacities. This is achieved by adding and subtracting, for each fixed $k\geq 0$, the average $(f)_{\Delta(\hat{x} , 2^{k+2}\delta(X))}$ in the $k$th integral in the right-hand side of~\eqref{intro_pointwise_estimate_solution_around_touching_point}. This allows us to apply a simple Poincaré inequality (Lemma~\ref{lemma_Poincaré_ineq_Hajlasz_space}), which Haj\l asz--Sobolev spaces automatically support. The remaining average $(f)_{\Delta(\hat{x} , 2^{k+2}\delta(X))}$ has a simple structure (there is no exponent $p_0$ anymore) which allows essentially the same treatment as in the argument of Dorronsoro for Poisson integrals in Euclidean space (see the proofs of Theorems 1 and 2 in~\cite{Dorronsoro_1986}). In particular, the argument shows that the size of the best possible approach region is governed by the optimal Sobolev--Poincaré inequality (Lemma~\ref{lemma_Sobolev--Poincaré_ineq_Hajlasz_space}) in $\mathrm{M}^{\alpha ,p}(\partial\Omega)$. To treat the remaining term coming from the Poincaré inequality, we use a boundedness result for ``mitigated" tangential maximal functions (Theorem~\ref{thm_domination_mitigated_tagential_max_by_nontangential_max}), a Euclidean version of which we had used previously in~\cite[Lemma~3.10]{BDM_tangential_Dirichlet}. This type of result originates from the work of Nagel--Stein~\cite[Theorem~4', Lemma~11]{Nagel_Stein_1984} in Euclidean space, and follows rather directly from the atomic decomposition for the tent spaces of Coifman--Meyer--Stein~\cite{CMS_tent_space_85}. For our purposes, we have to work in the setting of the generalised half-space $(0,\infty)\times X$ associated with a Ahlfors--David regular metric measure space $X$, and we rely on the theory of tent spaces developed by Amenta~\cite{Amenta_interpolation_tent_spaces_2018} in this context. 

Following the approach in~\cite[Section~\RNum{3}]{Nagel_Rudin_Shapiro_1982}, we combine the weak-type bounds underlying~\eqref{intro_main_thm_ae_tangential_limit} and~\eqref{intro_main_thm_ae_exponential_limit} with novel capacitary strong-type estimates for Haj\l asz--Sobolev spaces (stated as our final main result in Theorem~\ref{intro_thm_main_strong_cap_estimate} below) to obtain strong-type estimates for the corresponding tangential maximal functions. Contrary to the approach taken in~\cite{BDM_tangential_Dirichlet}, in this paper we do not rely on the corresponding strong $\El{p}$ bounds of Nagel--Rudin--Shapiro~\cite[Theorem~5.5]{Nagel_Rudin_Shapiro_1982} or Nagel--Stein~\cite[Theorem~5]{Nagel_Stein_1984} for tangential maximal functions in the upper half-space. Our approach is therefore entirely self-contained and independent of these earlier results. 
\begin{thm}\label{intro_main_thm_strong_Lp_bounds}
    Let $p>1$ be such that the $\El{p}$ Dirichlet problem $(\mathcal{D})^{L}_{p}$ is solvable. Let $\alpha\in (0,1]$ such that $\alpha \leq \frac{n}{p}$. If $\alpha =1$, suppose in addition that the boundary $\partial\Omega$ is $n$-uniformly rectifiable. Let $f\in\mathrm{M}^{\alpha ,p}(\partial\Omega)$ and $u_{f}$ be the solution with boundary data $f$ given by~\eqref{intro_specific_solution_Lp_dirichlet_problem}. Then,
    \begin{equation*}
        \smallnorm{N_{*,\theta}^{\beta}u_{f}}_{\El{p}(\partial\Omega)}\lesssim \norm{f}_{\mathrm{M}^{\alpha ,p}(\partial\Omega)},\quad \textup{ if }0<\alpha <\frac{n}{p}\textup{ and }\beta=1-\frac{\alpha p}{n}\in (0,1];
    \end{equation*}
    and
    \begin{equation*}
        \smallnorm{N_{*,\theta}^{\exp,\gamma}u_{f}}_{\El{p}(\partial\Omega)}\lesssim \norm{f}_{\mathrm{M}^{\alpha ,p}(\partial\Omega)},\quad \textup{ if }\alpha =\frac{n}{p}\textup{ and }\gamma=\frac{p-1}{n}.
    \end{equation*}
\end{thm}
We remark that the assumption of $n$-uniform rectifiability of the boundary $\partial\Omega$, which we require in Theorems~\ref{intro_main_thm_weak_tangential_contact}, \ref{intro_main_thm_weak_exp_contact} and~\ref{intro_main_thm_strong_Lp_bounds} whenever we work with the capacity $C_{1 ,p}$, or obtain strong-type estimates for boundary data in $\mathrm{M}^{1 ,p}(\partial\Omega)$, already follows from the assumption that the $\El{p}$ Dirichlet problem $(\mathcal{D})^{L}_{p}$ is solvable, in certain cases at least. For example, when $L$ is the Laplacian $-\Delta$, this was shown by Hofmann--Le--Martell--Nyström~\cite{HLMN_weak_A_infty_implies_rectifiability_2017}. The case of uniform domains $\Omega$ and elliptic operators $L=-\dvg(A\nabla)$ with coefficients $A$ satisfying the so-called DKP condition was established by Hofmann--Martell--Mayboroda--Toro--Zhao~\cite{HMMMTZ_uniform_rectifiability_carleson_measure}.

\subsection{Capacitary strong-type estimates}\label{subsection_intro_capacitary_strong_estimates}
A substantial contribution of this paper is the development of capacitary strong-type estimates for Haj\l asz--Sobolev spaces on Ahlfors--David regular metric measure spaces. These estimates are instrumental in our proof of Theorem~\ref{intro_main_thm_strong_Lp_bounds} above.
More precisely, we consider a metric measure space $(X,d,\mu)$ and suppose that there exists $n>0$ such that $X$ is $n$-Ahlfors--David regular. This means that there exists $C\geq 1$ such that
\begin{equation}\label{intro_ADR_definition_equation}
    C^{-1}r^{n}\leq \mu(\Delta(x,r))\leq Cr^{n}\quad \textup{ for all }x\in X \textup{ and all }0<r<\diam{X},
\end{equation}
where $\diam{X}$ may of course be infinite, and where $\Delta(x,r)=\set{y\in X : d(x,y)<r}$ is a standard metric ball centred at $x\in X$ of radius $r>0$. We keep using the letter $n$ although it does not have to be an integer in this context.
Let us introduce some objects which are needed to state our result.
For any $q\geq 1$, we introduce the Hardy--Littlewood maximal function with $\El{q}$ averages, defined for all $f:X\to \clos{\R}$ and all $x\in X$ by
\begin{equation*}
    M_{q}f(x)=\sup_{r>0}\left(\frac{1}{\mu(\Delta(x,r))}\int_{\Delta(x,r)}\abs{f(y)}^{q}\dd \mu(y)\right)^{1/q}.
\end{equation*}
Without going into the details (which are treated in Section~\ref{subsection_riesz_bessel_potentials}), we shall also need to introduce some ``Bessel potential operators" denoted by $\mathcal{J}_{\alpha}$ for $0<\alpha < n$. These are modelled on the more classical Riesz potential operators $\mathcal{I}_{\alpha}$ given by
\begin{equation*}
    \mathcal{I}_{\alpha}f(x)=\int_{X}f(y)d(x,y)^{\alpha -n}\dd\mu(y),
\end{equation*}
but incorporate additional decay of the integral kernel at infinity to ensure their boundedness on $\El{p}(X)$. When $\alpha \in (0,1)$, we will see in Lemma~\ref{mapping properties of Riesz/Bessel potentials to Hajlasz sobolev spaces} that the operators $\mathcal{J}_{\alpha}$ map $\El{p}(X)$ boundedly to $\mathrm{M}^{\alpha ,p}(X)$. Although we lack a counterexample, we believe this might not be the case when $\alpha=1$ in a general $n$-Ahlfors--David regular space. Some examples suggest that this would require more assumptions on $(X,d,\mu)$ relating to rectifiablity. Indeed, Theorem~\ref{thm_uniform_rectifiable_implies_bessel_mapping_Lp_to_Sobolev} below shows that this mapping property does hold for $\alpha =1$ when $X$ is a uniformly rectifiable subset of Euclidean space. 
This is why in Theorem~\ref{intro_thm_main_strong_cap_estimate} below we must make the extra assumption that $\mathcal{J}_{1}$ maps $\El{p}(X)$ boundedly to $\mathrm{M}^{1,p}(X)$, and we abbreviate this by writing $\mathcal{J}_{1}:\El{p}(X)\to \mathrm{M}^{1,p}(X)$.
With these remarks out of the way, we can state our final main result, which is a strong-type capacitary estimate for Haj\l asz--Sobolev functions.
\begin{thm}\label{intro_thm_main_strong_cap_estimate}
Let $\alpha\in (0,1]$ and $1\leq q < p$ such that $\alpha q<n$. If $\alpha =1$, suppose in addition that $\mathcal{J}_{1}:\El{p}(X)\to \mathrm{M}^{1,p}(X)$. 
    Then for all $f\in \mathrm{M}^{\alpha ,p}(X)$ it holds that
\begin{equation}\label{intro_equation_capacitary_strong_type_ineq}
        \int_{0}^{\infty} C_{\alpha ,p}(\{x\in X : M_{q}f(x)>\lambda\})\dd \lambda^{p}\lesssim \norm{f}_{\mathrm{M}^{\alpha ,p}}^{p}.
    \end{equation}
\end{thm}
To the best of our knowledge, this is the first strong-type capacitary estimate for Haj\l asz--Sobolev functions on Ahlfors--David regular spaces. To be clear, we note that we use the notation $\dd\lambda^{p}=p\lambda^{p-1}\dd\lambda$ in~\eqref{intro_equation_capacitary_strong_type_ineq} and in the rest of the paper.
The qualifier ``strong-type" comes in opposition with ``weak-type" bounds of the form
\begin{equation}\label{intro_eq_weak_bound_consequence_strong_bound}
    C_{\alpha ,p}(\{x\in X : M_{q}f(x)>\lambda\})\lesssim \lambda^{-p}\norm{f}_{\mathrm{M}^{\alpha ,p}}^{p}\quad\textup{ for all }\lambda>0,
\end{equation}
which of course are implied by~\eqref{intro_equation_capacitary_strong_type_ineq} by monotonicity of the capacities $C_{\alpha ,p}$.
The name also stems from the analogy with the situation where the capacity $C_{\alpha ,p}$ would be replaced by the measure $\mu$. In this case, an estimate such as~\eqref{intro_equation_capacitary_strong_type_ineq} would directly translate into a strong $\El{p}$ bound by the layer cake formula. We note that weak-type bounds such as~\eqref{intro_eq_weak_bound_consequence_strong_bound} were obtained by Kinnunen--Latvala~\cite[Lemma~4.4]{Kinnunen_Latvala_lebesgue_sobolev_2002} for $q=1$ in doubling metric measure spaces (and thus without any assumptions on $\mathcal{J}_{1}$). For the application of Theorem~\ref{intro_thm_main_strong_cap_estimate} to the proof of Theorem~\ref{intro_main_thm_strong_Lp_bounds}, it is crucial to have these capacitary strong-type estimates for the maximal functions $M_{q}f$ with $\El{q}$ averages, for any $1\leq q<p$, instead of just for the classical Hardy--Littlewood maximal function $Mf$.

These strong-type capacitary estimates have a long history, which originates in the work of Maz'ya~\cite{Mazya1972} for Riesz potentials $I_{\alpha}$ for $\alpha =1,2$ in Euclidean space, later extended by Adams~\cite{Adams_Capacitary_strong_type_1976} and Dahlberg~\cite{Dahlberg_regularity_riesz_potentials_1979}. Hansson~\cite{Hansson_imbedding_theorems_potential_theory} then considerably generalised these results to $\El{p}$ potential spaces associated to integral kernels under fairly general assumptions. 
The interested reader can consult~\cite[Theorem~7.1.1]{Adams_Hedberg_Potential_Theory} for a simplified proof of the result of Hansson in Euclidean space, and~\cite[Section~7.7]{Adams_Hedberg_Potential_Theory} for some more historical remarks on capacitary strong-type estimates.

Our proof of Theorem~\ref{intro_thm_main_strong_cap_estimate} overcomes three main challenges. The first is that the Haj\l asz--Sobolev spaces $\mathrm{M}^{\alpha,p}(X)$ are (evidently) not potential spaces, so there is no hope for an analogue of the so-called ``boundedness principle" (see~\cite[Definition 2.1.5]{Hansson_imbedding_theorems_potential_theory} or~\cite[Theorem~2.6.2]{Adams_Hedberg_Potential_Theory}), which is instrumental in Hansson's proof.
The second obstacle is that $\alpha$-Haj\l asz upper gradients are \emph{non-local}, meaning that a function $f\in\mathrm{M}^{\alpha ,p}(X)$ can be constant on an open set $O$ and possess an upper gradient which is strictly positive on $O$. This is already highlighted in Euclidean space by~\eqref{hajlasz_gradient_characterisation_classical_sobolev}, which suggests that Haj\l asz upper gradients correspond to the maximal function of the (modulus of the) gradient, instead of the gradient itself. This non-local property considerably complicates the direct application of the so-called ``truncation method" of Maz'ya~\cite{Mazya1972}, which is ubiquitous when proving these strong-type estimates (see the remark following~\eqref{sum Lipschitz truncations in Lp norm estimate} in the proof of Lemma~\ref{lemma_ main strong capacitary estimate A_1 weight}). The work of Wu~\cite{W_strong_type_capacitary_Lipschitz_spaces} provides a method for obtaining capacitary strong-type estimates in Lipschitz spaces $\Lambda_{\alpha}^{p,q}(\Rn)$, which are somewhat ``non-local". The argument however exploits the fact that the norm of the ``gradient" of $f$ is in this context given directly in terms of difference quotients of $f$ itself, which of course is not the case in Haj\l asz--Sobolev spaces $\mathrm{M}^{\alpha ,p}(X)$. We circumvent this problem by adapting and abstracting an argument due to Dorronsoro, namely the proof of~\cite[Theorem~6]{Dorronsoro_1986}. The result of this abstraction is Lemma~\ref{lemma_ main strong capacitary estimate A_1 weight}, which applies to general doubling metric measure spaces $X$ and, roughly speaking, states that if a non-negative function $f\in\mathrm{M}^{\alpha ,p}(X)$ satisfies a local $A_{1}$ property, whereby 
\begin{equation}\label{intro_local_A_1_property_definition}
\dashint_{\Delta}f\dd \mu \leq A\essinf_{x\in \Delta} f(x) 
\end{equation}
for every ball $\Delta\subset X$ of radius no greater than $1$, then the capacitary strong-type inequality 
    \begin{equation}\label{intro_capacitary_strong_type_ineq_for_A1}
        \int_{0}^{\infty} C_{\alpha ,p}(\{x\in X : f(x)>\lambda\})\dd \lambda^{p}\lesssim A^{p}\norm{f}_{\mathrm{M}^{\alpha ,p}}^{p}
    \end{equation}
holds.
From there, Theorem~\ref{intro_thm_main_strong_cap_estimate} should in principle follow by replacing $f$ by the maximal function $M_{q}f$ in~\eqref{intro_capacitary_strong_type_ineq_for_A1}. 
When $q>1$, a well-known lemma of Coifman--Rochberg~\cite{Coifman_Rochberg_BMO} shows that $M_{q}f$ satisfies the $A_{1}$ property in~\eqref{intro_local_A_1_property_definition}. However, except in $\Rn$ where one can exploit translation invariance, the maximal operator $M_{q}$ does not necessarily map $\mathrm{M}^{\alpha ,p}(X)$ to itself on a general $n$-Ahlfors--David regular metric space $X$. Such a direct approach is therefore bound to fail. When $q=1$, one could use a discrete version of the maximal function with better mapping properties in Haj\l asz--Sobolev spaces (see, e.g.,~\cite[Theorem~3.6]{Kinnunen_Latvala_lebesgue_sobolev_2002}), but there is no $A_{1}$ property in this case. This is the third challenge that our proof overcomes, namely the lack of translation invariance. 
We address this problem by using Corollary~\ref{corollary_domination_sobolev_function_by_riesz_potential}, which allows us to dominate any Haj\l asz--Sobolev function by a Bessel potential function (a local Riesz potential function, in fact), without increasing the norm, at least in principle\footnote{This holds automatically when $\alpha\in (0,1)$, but when $\alpha=1$ we have to make the assumption that the Bessel potential $\mathcal{J}_{1}$ maps $\El{p}(X)$ boundedly to $\mathrm{M}^{1,p}(X)$. See Remark~\ref{remark_domination_hajlasz_sob_function_by_bessel_potential}}. This is akin to a well-known result of Calder\'on stating that for any function $f\in\mathrm{W}^{1,p}(\Rn)$, $1<p<\infty$, there exists $g\in \El{p}(\Rn)$ such that $f= G_{1}\ast g$, with $\norm{g}_{\El{p}}\eqsim \norm{f}_{\mathrm{W}^{1,p}}$ (see, e.g., \cite[Chapter~\RNum{5}, Theorem~3]{Stein_Singular_Integrals}). Here $G_{1}$ is the kernel of the classical Bessel potential of order $1$ in $\Rn$. In this case, due to translation invariance the maximal operator $M_{q}$ essentially commutes with convolution, so that $M_{q}f\leq G_{1}\ast M_{q}g$. The function $G_{1}\ast M_{q}g$ satisfies the local $A_{1}$ estimate~\eqref{intro_local_A_1_property_definition} (see, e.g., \cite[Lemma~3]{Dorronsoro_1986}), and so we can conclude by~\eqref{intro_capacitary_strong_type_ineq_for_A1}.
In a general Ahlfors--David regular metric space, due to lack of translation invariance, the maximal operator $M_{q}$ does not commute, and produces an additional term when applied to a (local) Riesz potential function (see Lemma~\ref{lemma_Lq_average_max_function_of_Riesz_potential}). This additional term consists of a fractional maximal function which, luckily, satisfies the local $A_{1}$ property~\eqref{intro_local_A_1_property_definition}, even when $q=1$. This property of fractional maximal functions was already observed by Heikkinen--Kinnunen--Nuutinen--Tuominen in~\cite[Theorem~8.1]{HKNT_dicrete_frac_max_2013}, but we state and prove a slight improvement on their result in Lemma~\ref{lemma_coifman_rochberg_for_fractional_max}. To conclude the proof of Theorem~\ref{intro_thm_main_strong_cap_estimate} using~\eqref{intro_capacitary_strong_type_ineq_for_A1}, we need to know that this fractional maximal operator maps to $\mathrm{M}^{\alpha ,p}(X)$. This does not hold in general, but we can compare the fractional maximal function with a discrete analogue with better regularity properties, i.e. one for which this holds (see Section~\ref{subsection_discrete_fractional_max_function_and_regularity}). We learned about this technique in~\cite{Kinnunen_Latvala_lebesgue_sobolev_2002, Aalto_Kinnunen_discrete_max_2010}. The discrete fractional maximal operators were also thoroughly studied in~\cite{HKNT_dicrete_frac_max_2013, HT_smoothing_discrete_max_function_2014}.
\subsection*{Structure of the paper}
The rest of the paper is organised as follows. We start by introducing relevant notation and preliminaries in the context of metric measure spaces in Section~\ref{section_notation}. Section~\ref{section_hajlasz_and_potentials} also serves as a preliminary section, and is structured as follows. We start by introducing Haj\l saz--Sobolev spaces and their properties on metric measure spaces in Sections~\ref{subsection_Hajlasz_Sobolev_spaces} and~\ref{subsection_equivalent_characterisation_Hajlsaz_sobolev}. Riesz and Bessel potentials on Ahlfors--David regular spaces are introduced and studied in Sections~\ref{subsection_riesz_bessel_potentials} and~\ref{subsection_bounded_riesz_potential_unif_rectifiable_set}. We then collect important (local) Sobolev embeddings for Haj\l asz--Sobolev spaces in Section~\ref{subsection_sobolev_embeddings_hajlasz_sob}, before introducing fractional maximal functions in Section~\ref{subsection_fractional_max_functions}. Section~\ref{section_hajlasz_sobolev_capacity} is short and is devoted to Haj\l asz--Sobolev capacities $C_{\alpha ,p}$ and Hausdorff content. We obtain important weak-type bounds for Riesz/Bessel potentials and fractional maximal functions in terms of Haj\l asz--Sobolev capacities and Hausdorff content. In Section~\ref{section_main_section_weak_type_bounds} we turn to the primary question of tangential convergence in the Dirichlet problem for $-\dvg(A\nabla u)=0$. We collect some preliminaries on elliptic PDEs in Section~\ref{subsection_prelmiinaries_elliptic_pdes}, as well as on the $\El{p}$ Dirichlet problem and elliptic measure in Section~\ref{susbection_preliminaries_Lp_dirichlet_elliptic_measure}, where we most notably establish the pointwise estimate~\eqref{intro_pointwise_estimate_solution_around_touching_point}. The latter is the starting point of the proofs of Theorems~\ref{intro_main_thm_weak_tangential_contact} and~\ref{intro_main_thm_weak_exp_contact} in Sections~\ref{subsection_proof_thm_weak_tangential_finite} and~\ref{subsection_proof_thm_weak_tangential_exp}, respectively. Before we can turn to these, we establish essential $\El{p}$ bounds for mitigated tangential maximal functions in Section~\ref{subsection_Lp_bounds_mitigated_tangential_max_ftcs}. Section~\ref{section_capacitary_strong_type_ineq} is concerned with capacitary strong-type estimates in metric measure spaces. We first establish the preliminary estimate~\eqref{intro_capacitary_strong_type_ineq_for_A1} for functions satisfying the local $A_{1}$ property~\eqref{intro_local_A_1_property_definition} in Section~\ref{subsection_capacitary_strong_A_1}, before highlighting this property in Riesz/Bessel potentials and fractional maximal functions in Sections~\ref{subsection_A_1_riesz} and~\ref{subsection_A_1_frac_max_function}, respectively. Section~\ref{subsection_discrete_fractional_max_function_and_regularity} is concerned with discrete fractional maximal functions and their mapping properties. Finally, we prove Theorem~\ref{intro_thm_main_strong_cap_estimate} in Section~\ref{subsection_with_proofs_of_strong_capacitary_estimates}, and conclude the paper with the proof of Theorem~\ref{intro_main_thm_strong_Lp_bounds} in Section~\ref{section_proof_strong_tangential_max_bounds}.

\subsection*{Acknowledgements} 
A significant part of the content of this paper was produced while the author was undertaking his PhD at the University of Birmingham, whose support is gratefully acknowledged. We also thank Andrew Morris for valuable discussions that have contributed to this paper.
\subsection*{Use of artificial intelligence}
AI tools were used exclusively to assist in identifying references for certain results, in producing the figures included in the paper, and in drafting this declaration. No AI tools were used in the development or formulation of the mathematical arguments, nor in the writing of the paper itself.

\section{Notation and preliminaries}\label{section_notation}
While the main geometric space of interest in this paper is the boundary $\partial\Omega$ of the domain $\Omega\subset \R^{1+n}$ introduced in Section~\ref{subsection_intro_domain_and_elliptic_pde}, we will often work in a much more general setting, aiming to highlight only the most relevant properties at play in each result. In this section we introduce the notation that we will use throughout the paper. We proceed by decreasing order of generality.
\renewcommand{\thethm}{\thesection.\arabic{thm}}
\subsection{Metric spaces}
Let $(X,d)$ be a metric space. For $x\in X$ and $r>0$, we let 
\begin{equation}\label{notation_ball_in_metric_space}
\Delta(x,r):=\set{y\in X : d(x,y)<r}
\end{equation}
denote the ball of radius $r$ centred at $x$. If $\Delta=\Delta(x,r)\subseteq X$, for any $a>0$ we denote $a\Delta:=\Delta(x,ar)$. For any subset $A\subseteq X$, its diameter is defined as $\diam{A}=\sup\{d(x,y) : x,y\in X\}\in [0,\infty]$. If $B\subseteq X$ is another subset, the distance between $A$ and $B$ is defined as $\dist(A,B)=\inf\{d(x,y) : x\in A \textup{ and }y\in B\}$. If $B=\set{x}\subseteq X$ is a singleton, we write $\dist(A,x)= \dist(A , \{x\})$. The indicator (or characteristic) function of $A\subseteq X$ is denoted by $\ind{A}:X\to\set{0,1}$. 

We let $\mathrm{C}(X)$ denote the space of continuous functions $f:X\to \R$. We let $\mathrm{C}_{b}(X)$ denote the space of bounded continuous functions, and for $f\in \mathrm{C}_{b}(X)$ we write 
\begin{equation*}
\norm{f}_{\infty}=\sup\set{\abs{f(x)} : x\in X}\in [0,\infty).
\end{equation*}
We let $\mathrm{C}_{0}(X)$ denote the space of bounded continuous functions vanishing at infinity, in the sense that for every $\eps>0$ there exists a ball $\Delta\subseteq X$ such that $\abs{f(x)}<\eps$ for all $x\in X\setminus \Delta$. We let $\mathrm{C}_{c}(X)$ denote the space of bounded continuous functions with support in a ball. Note that at this level of generality balls need not be relatively compact, hence a continuous function with support in a ball does not have to be bounded. In any case, it follows from our definitions that
\begin{equation*}
    \mathrm{C}_{c}(X)\subseteq \mathrm{C}_{0}(X)\subseteq \mathrm{C}_{b}(X)\subseteq \mathrm{C}(X).
\end{equation*}
Let $\alpha\in (0,1]$. We let $\dot{\mathrm{C}}^{0,\alpha}(X)$ denote the space of continuous functions $f\in \mathrm{C}(X)$ for which there exists $k>0$ such that $\abs{f(x) - f(y)}\leq k d(x,y)^{\alpha}$ for all $x,y\in X$. In this case we say that $f$ is $\alpha$-Hölder continuous with constant $k$, and we denote
\begin{equation*}
    [f]_{\dot{\mathrm{C}}^{0,\alpha}}=\sup_{x\neq y\in X}\frac{\abs{f(x)-f(y)}}{d(x,y)^{\alpha}}\in [0,\infty)
\end{equation*}
Of course, when $\alpha=1$ we speak of $k$-Lipschitz continuous functions. We also let $\mathrm{C}^{0,\alpha}(X)= \mathrm{C}_{b}(X)\cap \dot{\mathrm{C}}^{0,\alpha}(X)$, and for $f\in \mathrm{C}^{0,\alpha}(X)$ we write $\norm{f}_{\mathrm{C}^{0,\alpha}}= [ f]_{\dot{\mathrm{C}}^{0,\alpha}} + \norm{f}_{\infty}$.

\subsection{Metric measure spaces}\label{subsection_notation_metric_measure_space}
We say that $(X,d,\mu)$ is a metric measure space if $(X,d)$ is a metric space and $\mu$ is a (non-negative) Borel measure on $X$. We let $\clos{\R}:=\R\cup\set{\pm\infty}$, and use the common measure theoretic understanding that $0\cdot (\pm \infty) =0$.

For $p\geq 1$, we let $\El{p}(X,\mu)=\El{p}(X)$ denote the Banach space of (equivalence classes of) measurable functions $f: X\to\clos{\R}$ with finite $\El{p}$ norm 
\[
\norm{f}_{\El{p}(X)}=\left(\int_{X}\abs{f(x)}^{p}\dd\mu(x)\right)^{1/p}.
\]
We also let $\El{p}_{+}(X,\mu)=\El{p}_{+}(X)=\set{f\in\El{p}(X) : f(x)\geq 0\textup{ for }\mu\textup{-almost every }x\in X}$.

Let $f:X\to\clos{\R}$ be measurable. If $A\subseteq X$ is such that $\mu(A)\in (0,\infty)$ and $\int_{A}\abs{f(y)}\dd\mu(y)<\infty$, we let 
\begin{equation*}
(f)_{A}=\dashint_{A}f\dd\mu = \frac{1}{\mu(A)}\int_{A}f(y)\dd\mu(y)
\end{equation*}
denote the average of $f$ over the measurable set $A$. 

We say that a measurable function $f: X\to\clos{\R}$ is locally integrable, and we write $f\in\El{1}_{\loc}(X)$, if $\int_{\Delta}\abs{f(y)}\dd\mu(y)<\infty$ for every ball $\Delta\subseteq X$. Since at this level of generality balls need not be relatively compact, we point out that this is a slightly unconventional definition of local integrability. More generally, for any $q\geq 1$ we let $\El{q}_{\loc}(X)$ denote the space of measurable functions $f: X\to \clos{\R}$ for which $\abs{f}^{q}\in\El{1}_{\loc}(X)$.

\subsection{Doubling metric measure spaces}\label{subsection_notation_doubling_metric_measure_space}
A doubling metric measure space is a metric measure space $(X,d,\mu)$ equipped with a doubling measure $\mu$. This means that there exists $\kappa\geq 1$, called the doubling constant, such that 
\begin{equation}\label{doubling_measure_definition}
    \mu(\Delta(x,2r))\leq \kappa \mu(\Delta(x,r))<\infty\quad \textup{ for all }x\in X \textup{ and }r>0.
\end{equation}
Note that the fact that balls have finite measure is part of the definition. We shall also make the assumption that $\mu(X)>0$, so that the doubling property~\eqref{doubling_measure_definition} implies that balls have non-zero measure. 

The (centred) Hardy--Littlewood maximal function of $f\in\El{1}_{\loc}(X)$ is defined for all $x\in X$ by
\begin{equation}\label{definition of the HL maximal function}
    Mf(x)=\sup_{r>0}\dashint_{\Delta(x,r)}\abs{f(y)}\dd \mu(y).
\end{equation}
For $f\in\El{q}_{\loc}(X)$ and $x\in X$, it is also convenient to introduce the notation 
\begin{equation*}
    M_{q}f(x)=(M\abs{f}^{q})(x)^{1/q}=\sup_{r>0}\left(\dashint_{\Delta(x,r)}\abs{f(y)}^{q}\dd \mu(y)\right)^{1/q}.
\end{equation*}
In a doubling metric measure space $(X,d,\mu)$, the well-known Vitali covering argument (see, e.g., \cite[Theorem~2.2]{Heinonen_Lectures_Analysis_Metric_spaces}) yields the weak-type $(1,1)$ estimate 
\begin{equation}\label{equ_ weak (1,1) bound maximal function}
    \mu\left(\set{x\in X : Mf(x)>\lambda}\right)\leq c_{\kappa}\lambda^{-1}\norm{f}_{\El{1}(X)}
\end{equation}
for all $f\in\El{1}(X,\mu)$ and $\lambda>0$, where $c_{\kappa}>0$ depends only on the doubling constant $\kappa$ in~\eqref{doubling_measure_definition}. By interpolation, we also have the strong-type $\El{p}$ bound
\begin{equation}\label{equ_strong_Lp_bound_maximal_theorem}
    \norm{Mf}_{\El{p}(X)}\leq c_{\kappa , p} \norm{f}_{\El{p}(X)}
\end{equation}
for all $p>1$ and $f\in\El{p}(X,\mu)$, where $c_{\kappa , p}>0$ depends only on $\kappa$ and $p$.

While this is not strictly necessary (see, e.g., \cite[Theorem~1.8]{Heinonen_Lectures_Analysis_Metric_spaces}), for simplicity when working with a doubling metric measure space $(X,d,\mu)$ we shall make the assumption that the space $\mathrm{C}_{c}(X)$ is dense in $\El{1}(X,\mu)$. This holds, for example, if $(X,d)$ is a locally compact Hausdorff space and $\mu$ is regular (see, e.g., \cite[Proposition~7.4.3]{Cohn_measure_theory}). When combined with the weak-type bound \eqref{equ_ weak (1,1) bound maximal function}, this assumption yields the (strong version of the) Lebesgue differentiation theorem, stating that for all $f\in\El{1}_{\loc}(X)$ it holds that 
\begin{equation}\label{equ_ Lebesgue differentiation theorem strong form}
    \lim_{r\to 0}\dashint_{\Delta(x,r)}\abs{f(y)-f(x)}\dd \mu(y)=0\quad\textup{ for }\mu\textup{-almost every }x\in X.
\end{equation}
As usual, a point $x\in X$ for which~\eqref{equ_ Lebesgue differentiation theorem strong form} holds is called a Lebesgue point of $f$.
\subsection{Ahlfors--David regular metric measure spaces}\label{subsection_notation_ADR_metric_spaces}
Let $s>0$. A metric measure space $(X,d,\mu)$ is said to be $s$-Ahlfors--David regular (often shortened to $s$-ADr) if there exists $c\geq 1$ such that
\begin{equation}\label{notation_section_ADR_definition_equation}
    c^{-1}r^{s}\leq \mu(\Delta(x,r))\leq cr^{s}
\end{equation}
for all $x\in X$ and all $0<r <\diam{X}$. The constant $c\geq 1$ is then called the $s$-Ahlfors--David regularity constant. Of course, if $(X,d,\mu)$ is $s$-ADr then it is doubling, with doubling constant $\kappa= c^{2}2^{s}$ in~\eqref{doubling_measure_definition}. This strong regularity condition essentially ensures that the measure $\mu$ behaves on the space $X$ like the Lebesgue measure on the Euclidean space $\R^{s}$ (when $s$ is an integer).

The main advantage of working with Ahlfors--David regular spaces is the following elementary result, commonly known as Hedberg's inequality (see \cite{Hedberg_conv_inequalities_1972}), which is a very useful tool.
\begin{lem}\label{lemma_Hedbergs_inequality}
    Let $(X,d, \mu)$ be $s$-Ahlfors--David regular. Let $x\in X$, $q\in \R$ and $R>0$. For any measurable function $f:X\to [0,\infty]$ it holds that
    \begin{equation*}
        \int_{d(x,y)\leq R}d(x,y)^{-q}f(y)\dd \mu(y)\lesssim R^{s-q}Mf(x)\quad\textup{ if }q<s,
    \end{equation*}
    and 
    \begin{equation*}
        \int_{d(x,y)>R}d(x,y)^{-q}f(y)\dd \mu(y)\lesssim R^{s-q}Mf(x)\quad \textup{ if }q>s.
    \end{equation*}
\end{lem}
In Lemma~\ref{lemma_Hedbergs_inequality} and the rest of the paper, if $a,b\geq 0$ we write $a\lesssim b$ if there exists an implicit $C>0$, independent of both $a$ and $b$, such that $a\leq C b$. We define $a\gtrsim b$ in a similar way, and also use the notation $a\eqsim b $ to express that both $a\lesssim b$ and $a\gtrsim b$ hold.

\subsection{Euclidean space}
Let $m\geq 1$ be an integer. We let $\abs{x}=\sum_{i=1}^{m}x_{i}^{2}$ denote the Euclidean norm of an element $x=(x_{1},\ldots, x_{m})\in\R^{m}$. We let $B_{m}(x,r)=B(x,r)=\set{y\in\R^{m} : \abs{x-y}<r}$ denote the Euclidean ball with centre $x$ and radius $r$ in $\R^{m}$. Hence we do not use the notation~\eqref{notation_ball_in_metric_space} for classical balls in Euclidean space. We write $\langle x,y\rangle=\sum_{i=1}^{m}x_{i}y_{i}$ for the standard scalar product of two vectors $x,y\in\R^{m}$.

If $U\subset \R^{m}$ is any open set, for any $p\in[1,\infty]$ we let $\mathrm{W}^{1,p}(U)$ denote the classical Sobolev space of functions $f\in\El{p}(U)$ whose weak derivatives $\partial_{1}f,\ldots,\partial_{m}f$ exist in $U$ and also belong to $\El{p}(U)$. Similarly, $\mathrm{W}_{\loc}^{1,p}(U)$ denotes the local version of these spaces.
\section{Haj\l asz--Sobolev spaces and potentials on metric measure spaces}\label{section_hajlasz_and_potentials}
In this section, we collect preliminary material on Haj\l asz--Sobolev spaces, Riesz and Bessel potentials, and fractional maximal functions which will be used throughtout the paper. In Section~\ref{subsection_Hajlasz_Sobolev_spaces}, we introduce Haj\l asz--Sobolev spaces and state their most important properties. Section~\ref{subsection_equivalent_characterisation_Hajlsaz_sobolev} is concerned with an important equivalent characterisation of these spaces in terms of maximal functions measuring smoothness (in the spirit of the DeVore--Sharpley spaces~\cite{Devore-Sharpley_Maximal_functions_smoothness_1984}). Riesz and Bessel potentials on Ahlfors--David regular spaces are introduced in Section~\ref{subsection_riesz_bessel_potentials}, where we study their mapping properties in connection with Haj\l asz--Sobolev spaces. An important special case of such a mapping property is proved in Section~\ref{subsection_bounded_riesz_potential_unif_rectifiable_set} in the context of uniformly rectifiable subsets of Euclidean space.
\subsection{Haj\l asz--Sobolev spaces}\label{subsection_Hajlasz_Sobolev_spaces}
In this section, we let $(X,d,\mu)$ be a metric measure space (see Section~\ref{subsection_notation_metric_measure_space}), and we assume that balls have non-zero and finite measure.
Let $\alpha\in(0,1]$. We say that a measurable function $g:X\to [0,\infty]$ is a $\alpha$-Haj\l asz upper gradient of a measurable function $f:X\to\clos{\R}$ if there exists a set $E\subset X$ with $\mu(E)=0$ such that 
\begin{equation}\label{equ Hajlasz gradient condition}
    \abs{f(x)-f(y)}\leq d(x,y)^{\alpha}(g(x)+g(y))
\end{equation}
for all $x,y\in X\setminus E$. In this case, we write $g\in \mathrm{D}^{\alpha}(f)$. Note that it is part of the definition~\eqref{equ Hajlasz gradient condition} that $f(x)\in\R$ for all $x\in X\setminus E$, for otherwise the difference $f(x)-f(y)$ might not be well-defined. 

 Let $p\in[1,\infty]$. The Haj\l asz--Sobolev space $\mathrm{M}^{\alpha,p}(X)$ is defined as the space of functions $f\in\El{p}(X,\mu)$ for which there exists $g\in\El{p}(X,\mu)\cap \mathrm{D}^{\alpha}(f)$. It is a Banach space when equipped with the norm \[\norm{f}_{\mathrm{M}^{\alpha,p}}=(\norm{f}_{\El{p}}^{p} + \inf_{g\in\El{p}\cap \mathrm{D}^{\alpha}(f)} \norm{g}_{\El{p}}^{p})^{1/p}.\] See, e.g., \cite[Theorem~3]{Hajlasz_Sobolev_metric_space_1996}. It is easy to check that this norm is well-defined, i.e. that if $f\in\mathrm{M}^{\alpha ,p}(X)$ and $f_{1}, f_{2}$ are two representatives of $f$ in $\El{p}(X,\mu)$, then $\norm{f_{1}}_{\mathrm{M}^{\alpha ,p}} = \norm{f_{2}}_{\mathrm{M}^{\alpha, p}}$. 
It is also useful to introduce the homogeneous Haj\l asz--Sobolev space $\dot{\mathrm{M}}^{\alpha,p}(X)$ of measurable functions $f:X\to\clos{\R}$ for which there exists $g\in\El{p}(X,\mu)\cap\mathrm{D}^{\alpha}(f)$. It is equipped with the seminorm 
\[
\norm{f}_{\dot{\mathrm{M}}^{\alpha,p}}=\inf_{g\in\El{p}\cap \mathrm{D}^{\alpha}(f)} \norm{g}_{\El{p}}.
\]

The following lattice property of the Haj\l asz--Sobolev space $\mathrm{M}^{\alpha,p}(X)$ is often useful. The case $\alpha= 1$ is stated and proved in~\cite[Lemma~2.4]{Kinnunen_Martio_Sobolev_capacity_1996}, but the argument extends \textit{mutatis mutandis} to the general case $\alpha \in (0,1]$.
\begin{lem}\label{hajlasz_sobolev_stable_truncations}
    Let $\alpha \in (0,1]$ and $p\in [1,\infty]$. Let $f_1,f_2\in \mathrm{M}^{\alpha ,p}(X)$ be given, and suppose that $g_1\in\mathrm{D}^{\alpha}(f_1)\cap\El{p}(x)$ and $g_{2}\in\mathrm{D}^{\alpha}(f_2)\cap\El{p}(X)$. Then, 
    \begin{enumerate}[label=\emph{(\roman*)}]
        \item $f=\max\{f_1 ,f_2\}\in\mathrm{M}^{\alpha ,p}(X)$, and $\max\{g_1 , g_2\}\in\mathrm{D}^{\alpha,p}(f)\cap\El{p}(X)$;
        \item $h=\min\{f_1 ,f_2\}\in\mathrm{M}^{\alpha ,p}(X)$, and $\max\{g_1 , g_2\}\in\mathrm{D}^{\alpha,p}(h)\cap\El{p}(X)$
    \end{enumerate}
\end{lem}
The following Lusin-type approximation result is classical and was proved by Haj\l asz~\cite[Theorem~5]{Hajlasz_Sobolev_metric_space_1996} for $\alpha=1$ and $\mu(X)<\infty$, but the arguments extend directly to the current setting (see also~\cite[Theorem~5.3]{HK_Holder_quasicontinuity_1998}).
\begin{prop}\label{density of Holder continuous functions in Hajlasz Sobolev}
    Let $\alpha\in (0,1]$, $p\in (1,\infty)$ and $f\in\mathrm{M}^{\alpha ,p}(X)$. For every $\eps>0$, there exists $h\in \mathrm{C}^{0,\alpha}(X)\cap \mathrm{M}^{\alpha,p}(X)$ such that $\norm{f-h}_{\mathrm{M}^{\alpha ,p}}<\eps$ and $\mu(\{x\in X: f(x)\neq h(x)\})<\eps$.
\end{prop}
By removing the Lusin-type approximation part in Proposition~\ref{density of Holder continuous functions in Hajlasz Sobolev}, one can actually choose the function $f\in \mathrm{C}^{0,\alpha}(X)\cap\mathrm{M}^{\alpha ,p}(X)$ to have bounded support. Let us observe that a function which belongs to $\mathrm{C}^{0,\alpha}(X)$ and has bounded support automatically belongs to $\mathrm{M}^{\alpha ,p}(X)$, since balls have finite measure by assumption. 
\begin{cor}\label{corollary_density_M_alpha_p_compact_support}
    Let $\alpha\in (0,1]$, $p\in (1,\infty)$ and $f\in\mathrm{M}^{\alpha ,p}(X)$. For every $\eps>0$, there exists $h\in \mathrm{C}^{0,\alpha}(X)\cap \mathrm{C}_{c}(X)$, such that $\norm{f-h}_{\mathrm{M}^{\alpha ,p}}<\eps$.
\end{cor}
\begin{proof}
    If $\diam{X}<\infty$, then the result follows directly from Proposition~\ref{density of Holder continuous functions in Hajlasz Sobolev}. Let us assume that $\diam{X}=\infty$, and let $\eps>0$ be given. By Proposition~\ref{density of Holder continuous functions in Hajlasz Sobolev} we may find some function $h\in \mathrm{C}^{0,\alpha}(X)\cap \mathrm{M}^{\alpha,p}(X)$ such that $\norm{f-h}_{\mathrm{M}^{\alpha ,p}}<\eps/2$. We need to multiply $h$ by some appropriate cut-off, which we now construct.
    
    Let us fix a point $x_{0}\in X$. We note that for every $R>0$, the function $\varphi_{R}:X\to [0,\infty)$ defined by
    \begin{equation*}
        \varphi_{R}(x)=\min\set{ 1 ,\frac{ d(x , X\setminus \Delta(x_0 , 2R))}{d(\Delta(x_0,R) , \Delta(x_0, 2R))}},\quad x\in X,
    \end{equation*}
    is $\frac{1}{R}$-Lipschitz, and satisfies $\ind{\Delta(x_0,R)}\leq \varphi_{R}\leq \ind{\Delta(x_0 , 2R)}$ pointwise everywhere on $X$. Since $\alpha\in (0,1]$, for every $R>0$ the function $x\mapsto\varphi_{R}^{\alpha}(x):=(\varphi_{R}(x))^{\alpha}$ is $\alpha$-Hölder continuous with constant $1/R^{\alpha}$. Since both $h$ and $\varphi_{R}^{\alpha}$ are bounded and $\alpha$-Hölder continuous, so is the product $\varphi_{R}^{\alpha}h$, i.e. $\varphi_{R}^{\alpha}h\in \mathrm{C}^{0,\alpha}(X)\cap \mathrm{C}_{c}(X)$. Moreover, since $h\in\mathrm{M}^{\alpha ,p}(X)$, it follows from~\cite[Lemma~5.20]{HK_Holder_quasicontinuity_1998} (which treats the case $\alpha=1$ but extends trivially to arbitrary $\alpha\in (0,1]$) that $h-\varphi_{R}^{\alpha}h=h(1-\varphi_{R}^{\alpha})\in \mathrm{M}^{\alpha ,p}(X)$, and if $g\in \mathrm{D}^{\alpha}(h)\cap\El{p}_{+}(X)$, then
    \begin{equation*}
        (g + R^{-\alpha}h)\ind{X\setminus\Delta(x_0 , R)}\in\mathrm{D}^{\alpha}(h-\varphi_{R}^{\alpha}h)\cap\El{p}_{+}(X).
    \end{equation*}
    It follows from dominated convergence that 
    \[
    \norm{h-\varphi_{R}^{\alpha}h}_{\El{p}}\to 0 \textup{ and }\smallnorm{(g + R^{-\alpha}h)\ind{X\setminus\Delta(x_0 , R)}}_{\El{p}}\to 0 \textup{ as }R\to \infty,
    \]
    whence $\norm{h-\varphi_{R}^{\alpha}h}_{\mathrm{M}^{\alpha ,p}}<\eps/2$ for all sufficiently large $R>0$, and the conclusion follows.
\end{proof}

We shall need the following elementary chain rule for composition of Haj\l asz--Sobolev functions with Lipschitz functions.
\begin{lem}\label{lemma_ Lipschitz maps preserve Hajlasz Sobolev spaces}
    Let $\alpha\in(0,1]$ and $p\in[1,\infty]$. If $f\in\mathrm{M}^{\alpha ,p}(X)$ and $\varphi:\R\to \R$ is $k$-Lipschitz for some $k>0$ and such that $\varphi(0)=0$, then $\varphi\circ f \in\mathrm{M}^{\alpha ,p}(X)$ with $\norm{\varphi\circ f }_{\mathrm{M}^{\alpha ,p}}\leq k\norm{f}_{\mathrm{M}^{\alpha ,p}}$.
\end{lem}
\begin{proof}
    Since $\abs{\varphi(x)}=\abs{\varphi(x)-\varphi(0)}\leq k\abs{x}$ for all $x\in\R$, it is clear that $\varphi\circ f\in\El{p}(X,\mu)$ with $\norm{\varphi\circ f}_{\El{p}}\leq k\norm{f}_{\El{p}}$. Furthermore, if $g\in\mathrm{D}^{\alpha}(f)\cap\El{p}(X,\mu)$, then for $\mu$-almost every $x,y\in X$ it holds that
    \begin{align*}
        \abs{(\varphi\circ f)(x) - (\varphi\circ f)(y)}\leq k\abs{f(x) - f(y)}\leq kd(x,y)^{\alpha}(g(x) + g(y)),
    \end{align*}
    hence $kg\in\mathrm{D}^{\alpha}(\varphi\circ f)\cap \El{p}(X,\mu)$ and the conclusion follows.
\end{proof}

Functions belonging to $\mathrm{M}^{\alpha ,p}(X)$ automatically satisfy a Poincaré-type inequality, as the following elementary lemma shows.
\begin{lem}\label{lemma_Poincaré_ineq_Hajlasz_space}
    Let $\alpha\in(0,1]$, $p\in[1,\infty]$, $f\in\mathrm{M}^{\alpha ,p}(X)$ and $g\in\mathrm{D}^{\alpha}(f)$. Then for every $q\in [1,\infty)$ and every ball $\Delta\subset X$ of radius $r>0$ it holds that
    \begin{equation*}
        \left(\dashint_{\Delta}\abs{f(x) - (f)_{\Delta}}^{q}\dd\mu(x)\right)^{1/q}\lesssim r^{\alpha}\left(\dashint_{\Delta}g(x)^{q}\dd\mu(x)\right)^{1/q}.
    \end{equation*}
\end{lem}
\begin{proof}
Let $\Delta\subset X$ be a fixed ball of radius $r>0$. For any $x\in\Delta$ we have 
\begin{align*}
    \abs{f(x) - (f)_{\Delta}}&\leq \dashint_{\Delta}\abs{f(x) - f(y)}\dd\mu(y)\leq \dashint_{\Delta}d(x,y)^{\alpha}(g(x) + g(y))\dd\mu(y)\\
    &\leq (2r)^{\alpha} \Big(g(x) + \dashint_{\Delta}g(y)\dd\mu(y)\Big).
\end{align*}
It follows from Hölder's inequality that 
\begin{equation*}
    \abs{f(x) - (f)_{\Delta}}^{q}\lesssim r^{\alpha q} \Big(g(x)^{q} + \dashint_{\Delta}g(y)^{q}\dd\mu(y)\Big),
\end{equation*}
and the conclusion follows by averaging over all $x\in \Delta$ and raising to the power $1/q$.
\end{proof}

\subsection{Equivalent characterisations}\label{subsection_equivalent_characterisation_Hajlsaz_sobolev}
In this section, we let $(X,d,\mu)$ be a doubling metric measure space with doubling constant $\kappa>0$ (see Section~\ref{subsection_notation_doubling_metric_measure_space}).
We now consider some equivalent characterisations of the spaces $\mathrm{M}^{\alpha,p}(X)$. Given $q\geq 1$ and $f\in\El{q}_{\loc}(X)$, following \cite[p. 670]{Dorronsoro_1986} we introduce the functions 
\begin{equation*}
    E^{q}f(x,r)=\left(\dashint_{\Delta(x,r)} \smallabs{f(y)-(f)_{\Delta(x,r)}}^{q}\dd \mu(y)\right)^{1/q} \quad \textup{ for }x\in X \textup{ and }r>0,
\end{equation*}
and 
\begin{equation*}
    \widetilde{E}^{q}f(x,r)=\left(\dashint_{\Delta(x,r)} \smallabs{f(y)-f(x)}^{q}\dd \mu(y)\right)^{1/q} \quad \textup{ for }x\in X \textup{ and }r>0.
\end{equation*}
To be precise, the function $\widetilde{E}^{q}f(x,r)$ is only well-defined at those points $x\in X$ such that $\abs{f(x)}<\infty$, i.e. for $\mu$-almost every $x\in X$ if $f\in\El{q}_{\loc}(X)$.
For $\alpha\in (0,1]$, we introduce the corresponding maximal functions
\begin{equation*}
    G_{\alpha}^{q}f(x)=\sup_{r>0} r^{-\alpha}E^{q}f(x,r) \quad \textup{and}\quad \widetilde{G}_{\alpha}^{q}f(x)=\sup_{r>0} r^{-\alpha}\widetilde{E}^{q}f(x,r). 
\end{equation*}
When $q=1$, we simply omit $q$ in the notations and write $Ef(x,r):=E^{1}f(x,r)$ and  $G_{\alpha}f(x):=G_{\alpha}^{1}f(x)$, and similarly $\widetilde{E}f=\widetilde{E}^{1}f$ and $\widetilde{G}_{\alpha}f=\widetilde{G}_{\alpha}^{1}f$. We shall need the following elementary lemma, adapted from \cite[p. 25]{Devore-Sharpley_Maximal_functions_smoothness_1984}.
\begin{lem}\label{lemma_pointwise domination oscillation by G alpha max}
    Let $q\geq 1$, $f\in \El{q}_{\loc}(X)$, $\alpha\in(0,1]$. Then $\smallabs{f(x)-(f)_{\Delta(x,r)}}\lesssim r^{\alpha} G_{\alpha}^{q}f(x)$ for all $r>0$ and every Lebesgue point $x$ of $f$, i.e., for $\mu$-almost every $x\in X$.  
\end{lem}
\begin{proof}
    Let $x\in X$ be such that $\lim_{t\to 0^{+}} \dashint_{\Delta(x,t)}f(y)\dd \mu(y)=f(x)$. This holds for $\mu$-almost every $x\in X$ by the version of Lebesgue's differentiation theorem stated in \eqref{equ_ Lebesgue differentiation theorem strong form}. Observe that if $\Delta, \Delta'\subseteq X$ are two balls such that $\Delta'\subseteq \Delta$ and $\mu(\Delta)\leq \kappa \mu(\Delta')$, then
    \begin{align}
    \begin{split}\label{oscillation_on_comparable_balls}
        \abs{(f)_{\Delta} - (f)_{\Delta'}}&\leq \frac{1}{\mu(\Delta')}\int_{\Delta'}\abs{f(y) - (f)_{\Delta}}\dd \mu(y)\\
        &\leq \frac{\mu(\Delta)}{\mu(\Delta')}\dashint_{\Delta}\abs{f(y)-(f)_{\Delta}}\dd \mu(y)\leq \kappa \left(\dashint_{\Delta}\abs{f(y)-(f)_{\Delta}}^{q}\dd \mu(y)\right)^{1/q},
    \end{split}
    \end{align}
    where we have used Hölder's inequality to obtain the last inequality. Let $r>0$ be fixed, and let $\Delta_{k}=\Delta(x,2^{-k}r)$ for all $k\geq 0$. Then $\Delta_{k+1}\subseteq \Delta_{k}$ and $\mu(\Delta_{k})\leq \kappa \mu(\Delta_{k+1})$ by the doubling condition. Moreover, $(f)_{\Delta_{k}}\to f(x)$ as $k\to \infty.$ As a consequence, it follows from~\eqref{oscillation_on_comparable_balls} that
    \begin{align*}
        \smallabs{f(x)- (f)_{\Delta(x,r)}}&\leq \sum_{k=0}^{\infty}\smallabs{(f)_{\Delta_{k}}- (f)_{\Delta_{k+1}}}\leq \kappa \sum_{k=0}^{\infty}  \left(\dashint_{\Delta_{k}}\abs{f(y)-(f)_{\Delta_{k}}}^{q}\dd \mu(y)\right)^{1/q}\\
        &\leq \kappa \sum_{k=0}^{\infty}  E^{q}f(x, 2^{-k}r) =\kappa \sum_{k=0}^{\infty}  (2^{-k}r)^{\alpha} (2^{-k}r)^{-\alpha} E^{q}f(x, 2^{-k}r)\\
        &\lesssim r^{\alpha}G_{\alpha}^{q}f(x).\qedhere 
    \end{align*}
\end{proof}
The previous lemma allows us to connect the maximal functions $G_{\alpha}^{q}f$ and $\widetilde{G}_{\alpha}^{q}f$.
\begin{lem}\label{lemma_comparison G alpha max function tilde and no tilde}
    Let $q\geq 1$, $f\in \El{q}_{\loc}(X)$ and $\alpha\in(0,1]$. Then $G_{\alpha}^{q}f(x)\eqsim \widetilde{G}_{\alpha}^{q}f(x)$ for $\mu$-almost every $x\in X$.
\end{lem}
\begin{proof}
    For all $x\in X$ and $r>0$ by Minkowski's and Hölder's inequalities it holds that 
    \begin{align*}
        E^{q}f(x,r)&=\left(\dashint_{\Delta(x,r)} \smallabs{f(y)-(f)_{\Delta(x,r)}}^{q}\dd \mu(y)\right)^{1/q} \leq \widetilde{E}^{q}f(x,r) + \smallabs{f(x)-(f)_{\Delta(x,r)}}\\
        &\leq \widetilde{E}^{q}f(x,r) + \dashint_{\Delta(x,r)}\abs{f(x)-f(y)}\dd \mu(y)\\
        &\leq \widetilde{E}^{q}f(x,r) + \left(\dashint_{\Delta(x,r)}\abs{f(x)-f(y)}^{q}\dd \mu(y)\right)^{1/q}= 2 \widetilde{E}^{q}f(x,r),
    \end{align*}
    which shows that $G_{\alpha}^{q}f(x)\leq 2\widetilde{G}_{\alpha}^{q}f(x)$ for all $x\in X$. Conversely, observe that Lemma~\ref{lemma_pointwise domination oscillation by G alpha max} implies that for $\mu$-almost every $x\in X$ and every $r>0$ it holds that 
    \begin{align*}
        \widetilde{E}^{q}f(x,r)&=\left(\dashint_{\Delta(x,r)}\smallabs{f(y)-f(x)}^{q}\dd \mu(y)\right)^{1/q}\leq E^{q}f(x,r) + \smallabs{f(x)- (f)_{\Delta(x,r)}}\\
        &\lesssim E^{q}f(x,r) + r^{\alpha}G_{\alpha}^{q}f(x).
    \end{align*}
    Taking the supremum over $r>0$ shows that $\widetilde{G}^{q}_{\alpha}f(x)\lesssim G_{\alpha}^{q}f(x)$.
\end{proof}
The following lemma provides an equivalent characterisation of $\mathrm{M}^{\alpha ,p}(X)$ in terms of the maximal functions $G_{\alpha}^{q}f$, in the spirit of the DeVore--Sharpley spaces~\cite{Devore-Sharpley_Maximal_functions_smoothness_1984} in the Euclidean setting.
\begin{lem}\label{lemma_ equivalent norms on homogeneous Hajlasz Sobolev spaces}
    Let $1\leq q <p$, $f\in \El{q}_{\loc}(X)$, and $\alpha\in(0,1]$. Then $f\in\dot{\mathrm{M}}^{\alpha ,p}(X)$ if and only if $\widetilde{G}^{q}_{\alpha}f\in\El{p}(X,\mu)$. In this case, $\norm{f}_{\dot{\mathrm{M}}^{\alpha,p}}\eqsim \smallnorm{\widetilde{G}^{q}_{\alpha}f}_{\El{p}}\eqsim \norm{G^{q}_{\alpha}f}_{\El{p}}$. 
\end{lem}
\begin{proof}
    Let $x,y\in X$ be arbitrary and let $r=d(x,y)$. It follows from the triangle inequality and the doubling property that 
    \begin{align*}
        \abs{f(x)-f(y)}&\leq \left(\dashint_{\Delta(x,r)} \abs{f(x)-f(z)}^{q}\dd \mu (z)\right)^{1/q} + \left(\dashint_{\Delta(x,r)} \abs{f(z)-f(y)}^{q}\dd \mu (z)\right)^{1/q}\\
        &\leq \widetilde{E}^{q}f(x,r) + \left(\frac{\mu(\Delta(y,2r))}{\mu(\Delta(x,r))}\right)^{1/q}\left(\dashint_{\Delta(y,2r)} \abs{f(z)-f(y)}^{q}\dd \mu (z)\right)^{1/q}\\
        &\lesssim \widetilde{E}^{q}f(x,r) + \widetilde{E}^{q}f(y,2r)=d(x,y)^{\alpha}\left(r^{-\alpha}\widetilde{E}^{q}f(x,r) + r^{-\alpha}\widetilde{E}^{q}f(y,2r)\right)\\
        &\lesssim d(x,y)^{\alpha}(\widetilde{G}^{q}_{\alpha}f(x) + \widetilde{G}_{\alpha}^{q}f(y))
    \end{align*}
    This means that $\widetilde{G}^{q}_{\alpha}f\in\mathrm{D}^{\alpha}(f)$. Consequently, if $\widetilde{G}^{q}_{\alpha}f\in\El{p}(X,\mu)$ then $f\in\dot{\mathrm{M}}^{\alpha,p}(X)$ by definition, with $\norm{f}_{\dot{\mathrm{M}}^{\alpha,p}}\lesssim \smallnorm{\widetilde{G}^{q}_{\alpha}f}_{\El{p}}$. Conversely, if $g\in\mathrm{D}^{\alpha}(f)$, observe that for all $x\in X$ and $r>0$ it holds that 
    \begin{align*}
        r^{-\alpha}\widetilde{E}^{q}f(x,r) &= r^{-\alpha}\left(\dashint_{\Delta(x,r)} \smallabs{f(y)-f(x)}^{q}\dd \mu(y)\right)^{1/q}\\
        &\leq r^{-\alpha}\left(\dashint_{\Delta(x,r)} d(x,y)^{\alpha q}(g(x) + g(y))^{q}\dd \mu(y)\right)^{1/q}\\
        &\leq \left(\dashint_{\Delta(x,r)} (g(x) + g(y))^{q}\dd \mu(y)\right)^{1/q}\leq g(x) + M_{q}g(x).
    \end{align*}
    Therefore, $\widetilde{G}_{\alpha}^{q}f(x)\leq g(x) + M_{q}g(x)$ for all $x\in X$. If $g\in\El{p}(X,\mu)$, then it follows from the maximal theorem~\eqref{equ_strong_Lp_bound_maximal_theorem} (since $p>q\geq 1$) that 
    \begin{equation*}
        \smallnorm{\widetilde{G}_{\alpha}^{q}f}_{\El{p}}\leq \norm{g}_{\El{p}} + \smallnorm{M_{q}g}_{\El{p}}\lesssim \norm{g}_{\El{p}}.  
    \end{equation*}
    Since this holds for arbitrary $g\in \mathrm{D}^{\alpha}(f)\cap \El{p}(X,\mu)$, it follows that $\smallnorm{\widetilde{G}_{\alpha}^{q}f}_{\El{p}}\lesssim \norm{f}_{\dot{\mathrm{M}}^{\alpha ,p}}$. Since $\widetilde{G}^{q}_{\alpha}f\eqsim G_{\alpha}^{q}f$ pointwise $\mu$-almost everywhere by Lemma~\ref{lemma_comparison G alpha max function tilde and no tilde}, the proof is complete.
\end{proof}

\subsection{Riesz and Bessel potentials on Ahlfors--David regular metric spaces}\label{subsection_riesz_bessel_potentials}
In this section, we let $(X,d,\mu)$ be $n$-Ahlfors--David regular for some $n>0$ (see Section~\ref{subsection_notation_ADR_metric_spaces}).

If $\alpha\in(0,n)$, the Riesz potential $\mathcal{I}_{\alpha}f$ of order $\alpha$ of a function $f:X\to \clos{\R}$ is formally defined by
\begin{equation}\label{definition_ def of Riesz potential metric space}
    \mathcal{I}_{\alpha}f(x)=\int_{X}f(y) d(x,y)^{\alpha -n}\dd \mu(y)\quad \textup{ for }x\in X.
\end{equation}
The following result is well-known, and can be proved exactly as in the Euclidean case (see, e.g., \cite[Theorems 1 and 2]{Hedberg_conv_inequalities_1972}).
\begin{lem}\label{lemma_boundedness of Riesz potential in metric spaces}
    Let $p\in [1,\infty)$, $0<\alpha<\frac{n}{p}$ and $q=\frac{np}{n-\alpha p}$. If  $f\in\El{p}(X)$, then the integral \eqref{definition_ def of Riesz potential metric space} defining $\mathcal{I}_{\alpha}f$ exists and is finite for $\mu$-almost every $x\in X$. If $p>1$, then it holds that $\norm{\mathcal{I}_{\alpha}f}_{\El{q}}\lesssim \norm{f}_{\El{p}}$. 
    If $\alpha\in(0,n)$ and $p=\frac{n}{\alpha}>1$, then there are constants $C_{1}, C_{2}>0$ such that for any ball $\Delta\subset X$ and any non-trivial $f\in\El{p}(X)$ supported on $\Delta$, it holds that
    \begin{equation}\label{trudinger inequality for Riesz potentials}
        \dashint_{\Delta}\exp{\left(C_{1}\left(\frac{\mathcal{I}_{\alpha}f(x)}{\norm{f}_{\El{p}}}\right)^{\frac{p}{p-1}}\right)}\dd\mu(x)\leq C_{2}.
    \end{equation}
\end{lem}
It will sometimes be convenient to consider ``local" Riesz potentials given by
\begin{equation}\label{definition_local_riesz_potentials}
\mathcal{I}_{\alpha}^{\loc}g(x):=\mathcal{I}_{\alpha}(g\ind{\Delta(x,1)})(x)=\int_{\Delta(x,1)}f(y)d(x,y)^{n-\alpha}\dd\mu(y).
\end{equation}
We now consider Bessel potentials. For each $q>0$, we consider a function $\zeta_{q}:[0,\infty)\to (0,\infty)$ with the following properties:
\begin{enumerate}[label=(\roman*)]
    \item $\zeta_{q}(r)=1$ for all $r\in [0,1]$;
    \item $\zeta_{q}\in C^{\infty}((0,\infty))$ and $\zeta_{q}$ is non-increasing on $[0,\infty)$;
    \item $0<\zeta_{q}(r)\leq 1$ for all $r\geq 0$;
    \item $\smallabs{\zeta_{q}^{(m)}(r)}\eqsim r^{-q-m}$ for all $r\geq 1$ and integers $m\geq 0$, where the implicit constant only depends on $m$.
\end{enumerate}
Such a function $\zeta_{q}$ is easily constructed by mollifying the function $\eta_{q}(r)=\min\{ 1 , 2^{q}r^{-q}\}$, for example. The functions $\set{\zeta_{q}}_{q>0}$ are now fixed for the rest of the paper. We also define $\zeta_{0}$ to be the constant function $1$ on $[0,\infty)$. It follows from the properties listed above that
\begin{equation}\label{equ almost homogeneity of the q decay function}
    \zeta_{q}(\lambda s)\lesssim \lambda^{-q}\zeta_{q}(s) \quad \textup{for all }s\geq 0\textup{ and }\lambda\in(0,1]. 
\end{equation}
For $\alpha>0$ and $q> 0$, the Bessel potential $\mathcal{J}_{\alpha}^{q}f$ of order $\alpha$ of a measurable function $f:X\to \R$ is the function formally defined by
\begin{equation}\label{definition Bessel potentials metric space}
    \mathcal{J}_{\alpha}^{q}f(x)=\int_{X}f(y) d(x,y)^{\alpha -n}\zeta_{q}(d(x,y))\dd \mu(y).
\end{equation}
In particular, the case $q=0$ corresponds to $\mathcal{J}_{\alpha}^{0}f =\mathcal{I}_{\alpha}f$. The definition is modelled on the Euclidean case, where the Bessel kernel is equivalent to the Riesz kernel at the origin, but additionally exhibits exponential decay at infinity. However, it is worth pointing out that while we use the exact same terminology, even when $X=\Rn$ the Bessel potential $\mathcal{J}_{\alpha}^{q}f$ defined in~\eqref{definition Bessel potentials metric space} is completely different from the classical Bessel potential.

The extra decay granted by the function $\zeta_{q}$ yields the following elementary result.
\begin{lem}\label{lemma boundedness Bessel potentials on Lp}
    Let $0<\alpha<q$ and $p\in [1,\infty]$. If $f\in\El{p}(X)$, then the integral \eqref{definition Bessel potentials metric space} exists and is finite for $\mu$-almost every $x\in X$, and it holds that $\norm{\mathcal{J}_{\alpha}^{q}f}_{\El{p}}\lesssim \norm{f}_{\El{p}}$.
\end{lem}
\begin{proof}
    Let $K_{q}(x,y)=d(x,y)^{\alpha -n}\zeta_{q}(d(x,y))$ for $x,y\in X$. Note that $K_{q}(x,y)=K_{q}(y,x)$, and that Lemma~\ref{lemma_Hedbergs_inequality} shows that
    \begin{align*}
        \int_{X}K_{q}(x,y)\dd \mu(y) &= \int_{d(x,y)\leq 1} K_{q}(x,y)\dd\mu(y) + \int_{d(x,y)> 1} K_{q}(x,y)\dd\mu(y)\\
        &\lesssim \int_{d(x,y)\leq 1} d(x,y)^{\alpha -n}\dd \mu(y)  +\int_{ d(x,y) > 1} d(x,y)^{\alpha -n -q}\dd \mu(y)\lesssim 1,
    \end{align*}
    uniformly for all $x\in X$, so both conclusions follow from Young's inequality for integral operators. 
\end{proof}
We now show that the Bessel and Riesz potentials map into the Haj\l asz--Sobolev spaces, at least when $\alpha\in(0,1)$. For this we need the following elementary lemma. 
\begin{lem}\label{lemma_ inequality oscillation for zeta^q functions}
    Let $q>0$ and $a,b\geq 0$. If $\frac{b}{2}\leq a \leq 2b$, then $\abs{\zeta_{q}(a) - \zeta_{q}(b)}\lesssim \zeta_{q}(b)b^{-1}\abs{a-b}$.
\end{lem}
\begin{proof}
     Note that \eqref{equ almost homogeneity of the q decay function} shows that the claim of the lemma is symmetric in $a$ and $b$. Consequently, it suffices to treat the following three cases:
    \begin{enumerate}[label=(\roman*)]
    \item If $0\leq a,b\leq 1$, then there is nothing to show.
    \item If $a\leq 1<b$, then the mean value theorem shows that there exists $\xi\in (a,b)$ such that $\zeta_{q}(b) - \zeta_{q}(a) = \zeta_{q}'(\xi)(b-a)$. Since $\zeta_{q}'(r)=0$ for all $r\in (0,1]$, we can assume that $\xi\geq 1$ (or else there is nothing to prove). Since also $\xi>a\geq b/2$, it follows that 
    \begin{align*}
        \smallabs{\zeta_{q}'(\xi)}\lesssim \xi^{-q-1}\lesssim b^{-q-1}\lesssim \zeta_{q}(b)b^{-1}.
    \end{align*}
    \item If $1\leq a\leq b$, then since $1\leq \frac{b}{a}\leq 2$, it again follows from the mean value theorem that there exists $\xi\in (a,b)$ such that
    \begin{align*}
        \abs{\zeta_{q}(a) - \zeta_{q}(b)}\leq \smallabs{\zeta_{q}'(\xi)}\abs{a-b}\lesssim \xi^{-q-1}\abs{a-b}\lesssim \zeta_{q}(b)b^{-1}\abs{a-b}.
    \end{align*}
\end{enumerate}
This completes the proof.
\end{proof}
\begin{lem}\label{mapping properties of Riesz/Bessel potentials to Hajlasz sobolev spaces}
    Let $p\geq 1$, $q\geq 0$ and $\alpha\in(0,1)$. If $f\in\El{p}(X)$, then for $\mu$-almost every $y,z\in X$ it holds that
    \begin{equation*}
        \abs{\mathcal{J}_{\alpha}^{q}f(y) - \mathcal{J}_{\alpha}^{q}f(z)}\lesssim d(y,z)^{\alpha}(Mf(y) + Mf(z)).
    \end{equation*}
    In particular, if $p>1$ then $\norm{\mathcal{J}_{\alpha}^{q}f}_{\dot{\mathrm{M}}^{\alpha ,p}}\lesssim \norm{f}_{\El{p}}$.
\end{lem}
\begin{proof}
We first make the observation that for all $x\in [0,2]$ and $\beta>0$ it holds that 
    \begin{equation}\label{equ mean value for power functions close to 0}
    \smallabs{x^{\beta}-1}\leq \max\{1,\beta 2^{\beta-1}\}\abs{x-1}.
    \end{equation}
    In fact, the case $\beta\in(0,1]$ follows simply by distinguishing between the cases $x\in[0,1]$ and $x\in[1,2]$, and the case $\beta\geq 1$ is an application of the mean value theorem. 
    We can now turn to the proof. We only treat the case when $q>0$, but the argument below can be slightly simplified to also treat the case $q=0$. First observe that Lemma~\ref{lemma_boundedness of Riesz potential in metric spaces} shows that there is a set $N\subset X$ such that $\mu(N)=0$ and $\mathcal{J}^{q}_{\alpha}\abs{f}(x)<\infty$ for all $x\in X\setminus N$. If $y,z\in X\setminus N$, then we can write
    \begin{align*}
        \abs{\mathcal{J}^{q}_{\alpha}f(y) - \mathcal{J}^{q}_{\alpha}f(z)}&\leq \int_{X}\abs{f(x)}\abs{\frac{\zeta_{q}(d(x,y))}{d(x,y)^{n-\alpha}} - \frac{\zeta_{q}(d(x,z))}{d(x,z)^{n-\alpha}}}\dd \mu(x)\\
        &\leq \int_{d(x,z)\geq 2 d(y,z)}\abs{f(x)}\abs{\frac{\zeta_{q}(d(x,y))}{d(x,y)^{n-\alpha}} - \frac{\zeta_{q}(d(x,z))}{d(x,z)^{n-\alpha}}}\dd \mu(x)\\
        &+ \int_{d(x,y)<3d(y,z)}\abs{f(x)}d(x,y)^{\alpha -n}\dd \mu(x)\\
        &+ \int_{d(x,z)<2d(y,z)}\abs{f(x)}d(x,z)^{\alpha -n}\dd \mu(x) =:\RNum{1} + \RNum{2} + \RNum{3},
    \end{align*}
    using the fact that $\zeta_{q}$ is bounded above by $1$ and that $d(x,z)<2d(y,z)$ implies that $d(x,y)<3d(y,z)$. The terms $\RNum{2}$ and $\RNum{3}$ can readily be handled by Hedberg's inequality (Lemma~\ref{lemma_Hedbergs_inequality},  using that $\alpha>0$) to give
    \begin{equation*}
        \RNum{2} + \RNum{3} \lesssim d(y,z)^{\alpha}(Mf(y) + Mf(z)).
    \end{equation*}
    To treat $\RNum{1}$, first note that if $d(x,z)\geq 2 d(y,z)$, then the triangle inequality shows that $\frac{1}{2}d(x,z)\leq d(x,y)\leq \frac{3}{2}d(x,z) $. Consequently, it follows from \eqref{equ mean value for power functions close to 0} and Lemma~\ref{lemma_ inequality oscillation for zeta^q functions} that 
    \begin{align}
    \begin{split}\label{equ estimate of the oscillation of the kernel of the bessel potential locally}
        \abs{\frac{\zeta_{q}(d(x,y))}{d(x,y)^{n-\alpha}} - \frac{\zeta_{q}(d(x,z))}{d(x,z)^{n-\alpha}}}
        &\leq d(x,z)^{\alpha -n}\zeta_{q}(d(x,y))\abs{\frac{d(x,z)^{n-\alpha}}{d(x,y)^{n-\alpha}} -1 }\\
        &+  d(x,z)^{\alpha-n}\abs{\zeta_{q}(d(x,y)) - \zeta_{q}(d(x,z))}\\
        &\lesssim d(x,z)^{\alpha-n}\zeta_{q}(d(x,y))\abs{\frac{d(x,z)}{d(x,y)} -1}\\
        &+ d(x,z)^{\alpha -n-1}\zeta_{q}(d(x,z))\abs{d(x,y)-d(x,z)}\\
        &\lesssim d(y,z)d(x,z)^{\alpha -n-1}\zeta_{q}(d(x,z)),
        \end{split}
    \end{align}
    where we have used the fact that $\zeta_{q}$ is non-increasing and that it satisfies \eqref{equ almost homogeneity of the q decay function}. The factor $\zeta_{q}(d(x,z))$ in the last line of \eqref{equ estimate of the oscillation of the kernel of the bessel potential locally} is of no use to us, and we can simply bound it above by $1$. With this estimate at hand, we can again use Hedberg's inequality (this time using that $\alpha<1$) to obtain
    \begin{equation*}
        \RNum{1}\lesssim d(y,z)\int_{d(x,z)\geq 2d(y,z)}\abs{f(x)}d(x,z)^{\alpha -n-1}\dd \mu(x)\lesssim d(y,z)^{\alpha}Mf(z),
    \end{equation*}
    which concludes the proof.
\end{proof}

The argument of the proof of Lemma~\ref{mapping properties of Riesz/Bessel potentials to Hajlasz sobolev spaces} does not extend to the case $\alpha=1$, although the argument shows that for any $\beta\in (0,1)$ and $q>1-\beta$ it holds that 
    \begin{equation}\label{remark_about_continuity_bessel_potential_at_alpha=1}
        \abs{\mathcal{J}^{q}_{1}f(y) - \mathcal{J}^{q}_{1}f(z)}\lesssim d(y,z)^{\beta}(Mf(y) + Mf(z)).
    \end{equation}
    In fact, while we are unable to prove it, we have reasons to believe that the Riesz or Bessel potentials of order $\alpha=1<n$ might not map $\El{p}(X)$ to the homogeneous Haj\l asz--Sobolev space $\dot{\mathrm{M}}^{1,p}(X)$ in a general $n$-Ahlfors--David metric measure space $(X,d,\mu)$. This mapping property seems to be heavily dependent on the geometry of the space $X$. 
    In Euclidean space $X=\Rn$, if $I_{1}f$ denotes the classical Euclidean Riesz potential of order $1$ of a Schwartz function $f\in\mathcal{S}(\Rn)$, then $\partial_{j}(I_{1}f)=-R_{j}f$ for all $j\in\set{1,\ldots, n}$, where $R_{j}$ is the $j$th Riesz transform (see, e.g., \cite[p.~126]{Stein_Singular_Integrals}). Consequently, it follows from~\eqref{hajlasz_gradient_characterisation_classical_sobolev} that 
    \begin{equation*}
        \abs{I_{1}f(x) - I_{1}f(y)}\lesssim \abs{x-y}\Bigl(M(\abs{Rf})(x) + M(\abs{Rf})(y)\Bigr)
    \end{equation*}
    for almost every $x,y\in\Rn$, where $Rf=(R_{1}f , \ldots , R_{n}f)$ is the vector of Riesz transforms. It therefore follows from the maximal theorem and the $\El{p}$-boundedness of the Riesz transforms that $\norm{I_{1}f}_{\dot{\mathrm{M}}^{1,p}}\lesssim\norm{f}_{\El{p}}$ for any $p\in (1,\infty)$. This seems to indicate that whether $\mathcal{I}_{1}$ (and, more generally, $\mathcal{J}^{q}_{1}$) maps $\El{p}(X)$ to $\dot{\mathrm{M}}^{1,p}(X)$ or not depends on the behaviour of singular integral operators on $X$. It is well-known that this property is connected to the rectifiability of $X$, and we note that we will considerably generalise this observation in Theorem~\ref{thm_uniform_rectifiable_implies_bessel_mapping_Lp_to_Sobolev} below.

As one would imagine, the exponent $q$ in the definition of $\mathcal{J}^{q}_{1}$ is immaterial (as long as $q>0$) when studying the boundedness of these operators from $\El{p}(X)$ to $\dot{\mathrm{M}}^{1,p}(X)$. This is the content of the next lemma.
\begin{lem}\label{lemma_mapping =_bessel_to_hajlsaz_indep_decay_parameter}
    Let $p\in (1,\infty)$. Let $q_1,q_2>0$ be arbitrary. Then $\mathcal{J}^{q_1}_{1}$ maps $\El{p}(X)$ boundedly to $\dot{\mathrm{M}}^{1,p}(X)$ if and only if $\mathcal{J}^{q_2}_{1}$ does. If $\mu(X)<\infty$, then the latter holds if and only if $\mathcal{I}_{1}$ maps $\El{p}(X)$ boundedly to $\dot{\mathrm{M}}^{1,p}(X)$.
\end{lem}
We shall therefore say, for any given $p\in (1,\infty)$, that $\mathcal{J}_{1}$ maps $\El{p}(X)$ boundedly to $\dot{\mathrm{M}}^{1,p}(X)$, and write $\mathcal{J}_{1}:\El{p}(X)\to\dot{\mathrm{M}}^{1,p}(X)$, if there exists at least one $q>0$ such that $\mathcal{J}_{1}^{q}$ maps $\El{p}(X)$ boundedly to $\dot{\mathrm{M}}^{1,p}(X)$. Lemma~\ref{lemma_mapping =_bessel_to_hajlsaz_indep_decay_parameter} shows that this definition is justified.

\begin{proof}[Proof of Lemma~\ref{lemma_mapping =_bessel_to_hajlsaz_indep_decay_parameter}]
    Let us assume that $\mathcal{J}^{q_2}_{1}$ maps $\El{p}(X)$ boundedly to $\dot{\mathrm{M}}^{1,p}(X)$. Note that for $f\in\El{p}(X)$, it might not hold that $\mathcal{J}^{q_1}_{1}f, \mathcal{J}^{q_2}_{1}f\in\El{p}(X)$, since we are only assuming that $q_1,q_2>0$, so Lemma~\ref{lemma boundedness Bessel potentials on Lp} does not apply. However, the integrals defining $\mathcal{J}^{q_1}_{1}f(x)$ and $\mathcal{J}^{q_2}_{1}f(x)$ exist for $\mu$-almost every $x\in X$ by Lemma~\ref{lemma_boundedness of Riesz potential in metric spaces}. 
    For any $f\in\El{p}(X)$ and $\mu$-almost every $x,z\in X$ we can therefore write
    \begin{equation}\label{eq_going from one bessel potential to another}
        \abs{\mathcal{J}^{q_1}_{1}f(x) - \mathcal{J}^{q_1}_{1}f(z)}\leq \abs{Df(x) - Df(z)} + \abs{\mathcal{J}^{q_2}_{1}f(x) - \mathcal{J}_{1}^{q_2}f(z)},
    \end{equation}
    where we have introduced the linear operator $Df=\mathcal{J}^{q_1}_{1}f - \mathcal{J}^{q_2}_{1}f$. It therefore suffices to show that $D$ maps $\El{p}(X)$ boundedly to $\dot{\mathrm{M}}^{1,p}(X)$. 
    
    By definition, for all $x\in X$ we have
    \begin{equation*}
        Df(x)=\int_{X}f(y)d(x,y)^{1-n}[\zeta_{q_1}(d(x,y)) - \zeta_{q_2}(d(x,y))]\dd\mu(y)=\int_{X}f(y)\Phi(d(x,y))\dd\mu(y),
    \end{equation*}
    where we have introduced the function $\Phi(r)=r^{1-n}(\zeta_{q_1}(r)-\zeta_{q_2}(r))$ for all $r>0$. For any $q\geq 0$, we introduce the auxiliary function $\eta_{q}(r)=r^{1-n}\zeta_{q}(r)$, so that $\Phi(r)=\eta_{q_1}(r) - \eta_{q_2}(r)$. Clearly, $\smallabs{\eta_{q}'(r)}\lesssim r^{-n-q}$ for all $r>0$. 
It therefore follows from the mean value theorem that for any $r,s>0$ it holds $\abs{\eta_{q}(r) - \eta_{q}(s)}\lesssim \abs{r-s}(r^{-(q+1)} + s^{-(q+1)})$.
Consequently, for any $r,s>1$ we can estimate
\begin{align*}
    \smallabs{\Phi(r) - \Phi(s)}\lesssim \abs{r-s}(r^{-n-q_1} + s^{-n-q_1} + r^{-n-q_2} + s^{-n-q_2}).
\end{align*}
If $r\leq 1 <s$, then
\begin{equation*}
    \abs{\Phi(r) - \Phi(s)}=\abs{\Phi(s)}=\abs{\eta_{q_1}(s) - \eta_{q_2}(s)}=s^{1-n}\abs{\zeta_{q_1}(s) - \zeta_{q_2}(s)}.
\end{equation*}
If we assume in addition $s\leq 2$, then since $\zeta_{q_1}(1)=\zeta_{q_2}(1)=1$, the mean value theorem shows that there exist $\xi, \tau \in (1,s)\subset (1,2)$ such that
\begin{align*}
    \abs{\zeta_{q_1}(s) - \zeta_{q_2}(s)}&\leq \abs{\zeta_{q_1}(s)- \zeta_{q_1}(1)} + \abs{\zeta_{q_2}(s) - \zeta_{q_2}(1)}\\
    &\leq \abs{s-1}(\zeta_{q_1}(\xi) +\zeta_{q_2}(\tau))\\
    &\lesssim \abs{s-1}\lesssim \abs{s-1}(s^{-q_1-1} + s^{-q_2-1}).
\end{align*}
If on the other hand $s>2$, then we note that $\abs{s-1}\geq s/2$, hence $1\lesssim s^{-1}\abs{s-1}$ and therefore
\begin{align*}
    \abs{\zeta_{q_1}(s) - \zeta_{q_2}(s)}\leq \abs{\zeta_{q_1}(s)} + \abs{\zeta_{q_2}(s)}\lesssim s^{-q_1} + s^{-q_2}\lesssim \abs{s-1}(s^{-q_1-1} + s^{-q_2 -1}).
\end{align*}
Altogether, we obtain that when $r\leq 1 <s$ we have 
\begin{align*}
 \abs{\Phi(r) - \Phi(s)}=s^{1-n}\abs{\zeta_{q_1}(s) -\zeta_{q_2}(s)}\lesssim \abs{s-1}(s^{-n-q_1} + s^{-n-q_2})\leq \abs{s-r}(s^{-n-q_1} + s^{-n-q_2}).
\end{align*}

Similarly, when $s\leq 1 <r$ we have $\abs{\Phi(r) - \Phi(s)}\lesssim \abs{r-s}(r^{-n-q_1} + r^{-n-q_2})$. Finally, when $r,s\leq 1$ we of course have $\abs{\Phi(r)-\Phi(s)}=0$.

Now, for fixed $x,z\in X$ and $y\in X$ we let $r=d(x,y)$ and $s=d(z,y)$, so that $\abs{r-s}=\abs{d(x,y)-d(z,y)}\leq d(x,z)$ by the triangle inequality, and using the estimates above we can estimate
\begin{align}
\begin{split}\label{estimate of Df(x) - Df(z)}
\abs{Df(x)-Df(z)}&\leq \int_{X}\abs{f(y)}\abs{\Phi(d(x,y)) - \Phi(d(z,y))}\dd\mu(y)\\
&=\int_{d(x,y),d(z,y)>1}\mkern-18mu\ldots\dd\mu(y) + \int_{d(x,y)\leq 1 < d(z,y)}\mkern-18mu\ldots\dd\mu(y) + \int_{d(z,y)\leq 1 < d(x,y)}\mkern-18mu\ldots\dd\mu(y)\\
&\mkern-136mu\lesssim d(x,z)\left[\int_{d(x,y),d(z,y)>1}\!\!\abs{f(y)}(d(x,y)^{-n-q_1} + d(z,y)^{-n-q_1} + d(x,y)^{-n-q_2} + d(z,y)^{-n-q_2})\dd\mu(y)\right. \\
&+ \int_{d(x,y)\leq 1 < d(z,y)}\abs{f(y)}(d(z,y)^{-n-q_1} + d(z,y)^{-n-q_2})\dd\mu(y)\\
& \mkern30mu+ \left.\int_{d(z,y)\leq 1 < d(x,y)}\abs{f(y)}(d(x,y)^{-n-q_1} + d(x,y)^{-n-q_2})\dd\mu(y)\right]\\
&\lesssim d(x,z)(Mf(x) + Mf(z)),
\end{split}
\end{align}
using Hedberg's inequality (Lemma~\ref{lemma_Hedbergs_inequality}, since $q_1,q_2>0$) to obtain the last inequality. Consequently, going back to~\eqref{eq_going from one bessel potential to another}, picking any $g_{2}\in \mathrm{D}^{1}(\mathcal{J}^{q_2}_{1}f)\cap\El{p}(X)$, for $\mu$-almost every $x,z\in X$ we have
\begin{align*}
    \abs{\mathcal{J}^{q_1}_{1}f(x) - \mathcal{J}^{q_1}_{1}f(z)}\lesssim d(x,z)(Mf(x) + g_{2}(x) + Mf(z) + g_{2}(z)),
\end{align*}
i.e. $Mf +g_2\in \mathrm{D}^{1}(\mathcal{J}^{q_1}_{1}f)\cap\El{p}(X)$ (up to a multiplicative constant). Since $p>1$, it follows from the maximal theorem that $\norm{\mathcal{J}^{q_1}_{1}f}_{\dot{\mathrm{M}}^{1,p}}\lesssim \norm{f}_{\El{p}} + \norm{\mathcal{J}^{q_2}_{1}f}_{\dot{\mathrm{M}}^{1,p}}$, and the conclusion follows. 

Let us now assume that $\mu(X)<\infty$, and let $q>0$ be given. Evidently, since $(X,d,\mu)$ is $n$-Ahlfors--David regular, we have $\diam{X}<\infty$. If $\diam{X}\leq 1$, then $\mathcal{I}_{1}f=\mathcal{J}_{1}^{q}f$ for any $f\in\El{p}(X)$, and there is nothing to prove. Suppose then that $\diam{X}>1$. The proof follows exactly the same lines as in the first part, except that we now take $q_1$ or $q_2$ to be equal to $0$. It is elementary to see that the estimates obtained in the first part still hold in that regime. The only difficulty is that we cannot appeal to Hedberg's inequality to estimate integrals of the form $\int_{d(z,y)>1}\abs{f(y)}d(z,y)^{-n}\dd\mu(y)$ when estimating $\abs{Df(x) - Df(z)}$ as in~\eqref{estimate of Df(x) - Df(z)} above. However, the finiteness of $\diam{X}$ comes to the rescue. Indeed, if $k_0\geq 1$ is the smallest integer such that $2^{k_0}\geq \diam{X}$, then (since $2^{k_0-1}<\diam{X}$) we have 
\begin{align*}
    \int_{d(z,y)>1}\abs{f(y)}d(z,y)^{-n}\dd\mu(y)&=\sum_{k=0}^{k_0}\int_{2^{k}<d(z,y)\leq 2^{k+1}}\abs{f(y)}d(z,y)^{-n}\dd\mu(y)\\
    &\lesssim \sum_{k=0}^{k_0}\dashint_{\Delta(z,2^{k+2})}\abs{f(y)}\dd\mu(y)\lesssim k_{0}Mf(z)\\
    &\leq (1+\log_{2}(\diam{X}))Mf(z).
\end{align*}
The result now follows exactly as in the first part of the proof, except that the implicit constants now depend on $\diam{X}$.
\end{proof}

\subsection{Riesz and Bessel potentials on uniformly rectifiable subsets of $\R^{m}$}\label{subsection_bounded_riesz_potential_unif_rectifiable_set}
In this section, we provide important examples of $n$-Ahlfors--David regular metric measure spaces $(X , d,\mu)$ for which the Riesz and Bessel potentials of order $1$ do map $\El{p}(X)$ boundedly to the homogeneous Haj\l saz--Sobolev space $\dot{\mathrm{M}}^{1,p}(X)$ for all $p\in (1,\infty)$. 

Let $m\geq n\geq 1$ be fixed integers, and let $E\subset \R^{m}$. Let $\mu=\mathcal{H}^{n}|_{E}$ denote the restriction to $E$ of the $n$-dimensional Hausdorff measure in $\R^{m}$. Let $E$ be equipped with the induced metric $d|_{E}$ from $\R^{m}$, and suppose that the resulting metric measure space $(E, d|_{E} , \mu)$ is $n$-Ahlfors--David regular. 
We say that $E$ is $n$-uniformly rectifiable if it contains ``Big Pieces of Lipschitz Images" of $\Rn$. This means that there are constants $c>0$ and $M>0$ such that for each $x\in E$ and $r\in (0,\diam{E})$, there is a Lipschitz mapping $\rho_{x,r}:\Rn\to \R^{m}$, with Lipschitz constant no greater than $M$, such that
\begin{equation*}
    \mathcal{H}^{n}(E \cap B_{m}(x,r) \cap \rho_{x,r}(B_{n}(0,r)))\geq c r^{n}.
\end{equation*}

The following theorem and its proof (for the Riesz potential $\mathcal{I}_{1}$, i.e. when $q=0$) are outlined in an unpublished note of S. Semmes~\cite{Semmes_2002_Riesz_potentials}.
\begin{thm}\label{thm_uniform_rectifiable_implies_bessel_mapping_Lp_to_Sobolev}
    If $E$ is $n$-uniformly rectifiable, then the Riesz potential $\mathcal{I}_{1}$ and, for any $q>0$, the Bessel potentials $\mathcal{J}^{q}_{1}$ on $(E,d|_{E}, \mu)$, are bounded from $\El{p}(E)$ to $\dot{\mathrm{M}}^{1,p}(E)$ for any $p\in (1,\infty)$.
\end{thm}
\begin{proof}
Let $q\geq 0$, $p\in (1,\infty)$ and $f\in\El{p}(E,\mu)$ be given. We will show that $\mathcal{J}^{q}_{1}f\in\dot{\mathrm{M}}^{1,p}(E)$ by obtaining a pointwise upper bound on the maximal function 
\begin{equation*}
    \widetilde{G}_{1}(\mathcal{J}^{q}_{1}f)(x)=\sup_{r>0}r^{-1}\dashint_{\Delta(x,r)}\abs{\mathcal{J}^{q}_{1}f(y) - \mathcal{J}^{q}_{1}f(x)}\dd\mu(y),
\end{equation*}
which is defined at all $x\in E$ such that $\mathcal{J}_{1}^{q}f(x)<\infty$, i.e. for $\mu$-almost every $x\in E$. Following~\cite{Semmes_2002_Riesz_potentials}, for a fixed $r>0$, we decompose $\mathcal{J}_{1}^{q}f= L_{r}^{q}f + K_{r}^{q}f$, where 
\begin{equation*}
    L_{r}^{q}f(x)=\int_{\set{z\in E : \abs{x-z} < r}}f(z)\abs{x-z}^{1-n}\zeta_{q}(\abs{x-z})\dd\mu(z)
\end{equation*}
is the ``local" part, and 
\begin{equation*}
    K_{r}^{q}f(x)=\int_{\set{z\in E : \abs{x-z} \geq r}}f(z)\abs{x-z}^{1-n}\zeta_{q}(\abs{x-z})\dd\mu(z)
\end{equation*}
it the ``global" part. Consequently, for any $r>0$ and $x\in E$ we can estimate
\begin{align}
\begin{split}\label{oscillation of the bessel riesz potentials at scale r split}
    r^{-1}\dashint_{\Delta(x,r)}\abs{\mathcal{J}^{q}_{1}f(y) - \mathcal{J}^{q}_{1}f(x)}\dd\mu(y)&\leq r^{-1}\dashint_{\Delta(x,r)}\abs{L_{r}^{q}f(y) - L_{r}^{q}f(x)}\dd\mu(y)\\
    &\qquad +r^{-1}\dashint_{\Delta(x,r)}\abs{K_{r}^{q}f(y) - K_{r}^{q}f(x)}\dd\mu(y).
    \end{split}
\end{align}
The local part $L_{r}f$ can readily be estimated by Hedberg's inequality (Lemma~\ref{lemma_Hedbergs_inequality}) as follows:
\begin{align*}
    \abs{L_{r}^{q}f(x)}\leq \int_{\set{z\in E : \abs{x-z} < r}}\abs{f(z)}\abs{x-z}^{1-n}\dd\mu(z)\lesssim r Mf(x),
\end{align*}
which implies that 
\begin{align}
\begin{split}\label{oscillation of the local part of Riesz potentials at scale r}
    r^{-1}\dashint_{\Delta(x,r)}\abs{L_{r}^{q}f(y) - L_{r}^{q}f(x)}\dd\mu(y)&\leq r^{-1}\dashint_{\Delta(x,r)}\abs{L_{r}^{q}f(y)}\dd\mu(y) + r^{-1}\abs{L_{r}^{q}f(x)}\\
    &\lesssim M(Mf)(x) + Mf(x).
    \end{split}
\end{align}
Let us now turn to the estimate of the global part.

For $q\geq 0$, introduce the function $\eta_{q}\in C^{\infty}((0,\infty);\R)$ defined by $\eta_{q}(r)=r^{1-n}\zeta_{q}(r)$, and consider the function $\Phi_{q}\in C^{\infty}(\R^{m}\setminus \set{0} ; \R)$ given by $\Phi_{q}(x)=\eta_{q}(\abs{x})$. Hence we can simply write
    \begin{equation*}
        K_{r}^{q}f(x)=\int_{\set{z\in E : \abs{x-z} \geq r}}f(z)\Phi_{q}(x-z)\dd\mu(z).
    \end{equation*}
    We may compute, for all $r>0$,
    \begin{equation*}
    \begin{array}{l}
       \eta_{q}'(r)=(1-n)r^{-n}\zeta_{q}(r) + r^{1-n}\zeta_{q}'(r);\\
       \eta_{q}''(r)=n(n-1)r^{-n-1}\zeta_{q}(r) -2(n-1)r^{-n}\zeta_{q}'(r) +r^{1-n}\zeta_{q}''(r),
    \end{array}
    \end{equation*}
which shows that $\smallabs{\eta_{q}'(r)}\lesssim r^{-n-q}$ and $\smallabs{\eta_{q}''(r)}\lesssim r^{-n-q-1}$ for all $r\geq 1$ by property (iv) of the function $\zeta_{q}$. In particular, since $\eta_{q}(r)=r^{1-n}$ for $r\in (0,1]$, we see that 
    \begin{equation*}
        \smallabs{\eta_{q}'(r)}\lesssim r^{-n} \textup{ and }\smallabs{\eta_{q}''(r)}\lesssim r^{-n-1} \textup{ for all }r>0 \textup{ and }q\geq 0.
    \end{equation*}
It is easy to compute the gradient $\nabla\Phi_{q}(x)=x\abs{x}^{-1}\eta_{q}'(\abs{x})$ for all $x\in \R^{m}\setminus \set{0}$, and the second order derivatives are given, for all $1\leq i,j\leq m$, by
\begin{equation*}
    \partial_{ij}^{2}\Phi_{q}(x)=\delta_{ij}\abs{x}^{-1}\eta_{q}'(\abs{x}) -x_{i}x_{j}\abs{x}^{-3}\eta_{q}'(\abs{x}) +x_{i}x_{j}\abs{x}^{-2}\eta_{q}''(\abs{x}).
\end{equation*}
In particular, 
\begin{equation}\label{estimate on gradient and hessian of the function Phiq}
\abs{\nabla\Phi_{q}(x)}\lesssim \abs{x}^{-n} \textup{ and }\smallabs{\partial_{ij}^{2}\Phi_{q}(x)}\lesssim \abs{x}^{-n-1} \textup{ for all }x\in\R^{m}\setminus \set{0} \textup{ and }1\leq i,j\leq m. 
\end{equation}
Let us introduce the family $\set{T_{r}^{q}}_{r>0}$ of singular integral operators given by
\begin{equation*}
    T_{r}^{q}f(x)=\int_{\set{z\in E : \abs{x-z}\geq r}}\nabla\Phi_{q}(x-z)f(z)\dd\mu(z),\quad x\in E.
\end{equation*}
Note that, as long as $r>0$ and $f\in\El{p}(E,\mu)$ for some $p\in [1,\infty)$, the integral converges absolutely in $\R^{m}$ for all $x\in E$. Observe that when $q=0$, then $\nabla \Phi_{q}(x)=(1-n)x\abs{x}^{-n-1}$ hence
\begin{equation*}
    T_{r}^{0}f(x)=(1-n)\int_{\set{z\in E : \abs{x-z}\geq r}}f(z)\frac{x-z}{\abs{x-z}^{n+1}}\dd\mu(z)
\end{equation*}
is simply the (truncated) Riesz transform on $E$. For general $q\geq 0$, the kernel $\nabla\Phi_{q}$ is smooth on $\R^{m}\setminus \set{0}$, odd, and satisfies the estimates~\eqref{estimate on gradient and hessian of the function Phiq}. As is well-known (see, e.g., the monograph of David--Semmes~\cite{David_Semmes_Singular_integrals_rectifiable}), the $n$-uniform rectifiability of $E$ implies the boundedness of the maximal operator $f\mapsto \sup_{r>0}\abs{T_{r}^{q}f}$ on $\El{p}(E,\mu)$, for any $p\in (1,\infty)$.

We claim that for all $x,y\in\R^{m}$ such that $\abs{x-y}<r$ and $\abs{x},\abs{y}\geq r$ it holds 
\begin{equation}\label{Taylor estimate for kernel}
    \abs{\Phi_{q}(y) - \Phi_{q}(x) - (y-x)\cdot \nabla\Phi_{q}(x)}\lesssim \abs{x-y}^{2}\abs{[x,y]_{\xi}}^{-n-1}\lesssim r^{2}(r+\abs{x})^{-n-1}.
\end{equation}
To see this, first observe that \[[x,y]_{t}:=(1-t)x + ty \in \R^{m}\setminus B_{m}(0,r/2)\] for all $t\in [0,1]$. 
Indeed, if $t\in [0,\frac{1}{2}]$ then 
\begin{equation*}
    \abs{[x,y]_{t}}=\abs{x+t(y-x)}\geq \abs{x} - t\abs{x-y}\geq \abs{x}-t\abs{x}=(1-t)\abs{x}\geq \frac{\abs{x}}{2}\geq \frac{r}{2}.
\end{equation*}
If $t\in [\frac{1}{2},1]$, then we instead have $\abs{[x,y]_{t}}\geq \abs{y}/2\geq r/2$. By distinguishing between the case when $r\leq \abs{x} <2r$ and when $\abs{x}\geq 2r$, we also easily obtain the following for all $t\in[0,1]$:
\begin{equation}\label{lower bound on norm of the intermediate points}
    \abs{[x,y]_{t}}\geq \max\set{\frac{\abs{x}}{4} , \frac{r}{2}}\gtrsim (r+\abs{x}).
\end{equation}
Since $\Phi_{q}$ is smooth away from $0$, it follows from Taylor's theorem (with the remainder in Lagrange form) that there exists $\xi\in (0,1)$ such that
\begin{equation*}
    \Phi_{q}(y) - \Phi_{q}(x) - (y-x)\cdot \nabla\Phi_{q}(x)=\frac{1}{2}\sum_{i,j=1}^{m}(y_{i} - x_{i})(y_j - x_j)\partial_{ij}^{2}\Phi_{q}([x,y]_{\xi}).
\end{equation*}
Hence, it follows from~\eqref{estimate on gradient and hessian of the function Phiq} and \eqref{lower bound on norm of the intermediate points} that
\begin{equation}
    \abs{\Phi_{q}(y) - \Phi_{q}(x) - (y-x)\cdot \nabla\Phi_{q}(x)}\lesssim \abs{x-y}^{2}\abs{[x,y]_{\xi}}^{-n-1}\lesssim r^{2}(r+\abs{x})^{-n-1},
\end{equation}
which proves~the claim~\eqref{Taylor estimate for kernel}.

We now fix $x,y\in E$ such that $\abs{x-y}<r$ (different from those in~\eqref{Taylor estimate for kernel}) and we write
\begin{align*}
    &K_{r}^{q}f(y) - K_{r}^{q}f(x) -(y-x)\cdot T_{r}^{q}f(x)\\
    &= \int_{E}f(z) \left(\ind{E\setminus \Delta(y,r)}(z)\Phi^{q}(y-z)- \ind{E\setminus \Delta(x,r)}(z)\Phi^{q}(x-z)\right.\\
    &\hspace{7cm} - \left.(y-x)\cdot \nabla\Phi^{q}(x-z)\ind{E\setminus \Delta(x,r)}(z)\right)\dd\mu(z)\\
    &=\int_{\set{z\in E \;:\; \abs{y-z}\geq r \textup{ and }\abs{x-z}\geq r}}\mkern-60mu\ldots\dd\mu(z) + \int_{\set{z\in E \;:\; \abs{y-z}<r \textup{ and }\abs{x-z}\geq r}}\mkern-60mu\ldots\dd\mu(z) + \int_{\set{z\in E \;:\;  \abs{y-z}\geq r \textup{ and }\abs{x-z}< r} }\mkern-60mu\ldots\dd\mu(z)\\
    &=:\RNum{1} + \RNum{2} + \RNum{3}.
\end{align*}
We can trivially estimate, using $n$-Ahlfors--David regularity,
\begin{align*}
    \abs{\RNum{2}}&\leq \int_{\set{z\in E \;:\; \abs{y-z}<r \textup{ and }\abs{x-z}\geq r}}\abs{f(z)}\big(\abs{\Phi^{q}(x-z)} + \abs{y-x}\abs{\nabla\Phi^{q}(x-z)}\big)\dd\mu(z)\\
    &\leq \int_{\set{z\in E \;:\; r\leq \abs{x-z}\leq 2r}}\abs{f(z)}\big(\abs{\Phi^{q}(x-z)} + \abs{x-z}\abs{\nabla\Phi^{q}(x-z)}\big)\dd\mu(z)\\
    &\lesssim \int_{\set{z\in E \;:\; r\leq \abs{x-z}\leq 2r}}\abs{f(z)}\abs{x-z}^{1-n}\dd\mu(z)\lesssim r Mf(x),
\end{align*}
and similarly, 
\begin{align*}
    \abs{\RNum{3}}\lesssim \int_{\set{z\in E \;:\; r\leq \abs{y-z}\leq 2r}}\abs{f(z)}\abs{y-z}^{1-n}\dd\mu(z)\lesssim r Mf(y).
\end{align*}
More importantly, using~\eqref{Taylor estimate for kernel} and Hedberg's inequality we can bound
\begin{align*}
    \abs{I}&\leq \int_{\set{z\in E \;:\; \abs{y-z}\geq r \textup{ and }\abs{x-z}\geq r}}\abs{f(z)}\abs{\Phi_{q}(y-z) - \Phi(x-z)-(y-x)\cdot \nabla\Phi_{q}(x-z)}\dd\mu(z)\\
    &\lesssim \int_{\set{z\in E\;:\; \abs{x-z}\geq r}}\abs{f(z)}\frac{r^{2}}{(r+\abs{x-z})^{n+1}}\dd\mu(z)\\
    &\leq r^{2}\int_{\set{z\in E\;:\; \abs{x-z}\geq r}}\abs{f(z)}\abs{x-z}^{-n-1}\dd\mu(z)\lesssim rMf(x).
\end{align*}
Altogether, this shows that for all $x,y\in E$ such that $\abs{x-y}<r$ it holds that 
\begin{equation*}
    \abs{K_{r}^{q}f(y) - K_{r}^{q}f(x) -(y-x)\cdot T_{r}^{q}f(x)}\lesssim r (Mf(x) + Mf(y)). 
\end{equation*}
Consequently, we may estimate the global part
\begin{align*}
&r^{-1}\dashint_{\Delta(x,r)}\abs{K_{r}^{q}f(y) - K_{r}^{q}f(x)}\dd\mu(y)\\
&\qquad\qquad\leq r^{-1}\dashint_{\Delta(x,r)}\abs{K_{r}^{q}f(y) - K_{r}^{q}f(x)-(y-x)\cdot T_{r}^{q}f(x)}\dd\mu(y) + \abs{T_{r}^{q}f(x)}\\
&\qquad\qquad\lesssim Mf(x) + M(Mf)(x) + \abs{T_{r}^{q}f(x)}.
\end{align*}
Going back to~\eqref{oscillation of the bessel riesz potentials at scale r split} and using the estimate of the local part in~\eqref{oscillation of the local part of Riesz potentials at scale r}, we have shown that for $\mu$-almost every $x\in E$ it holds
\begin{align*}
    \widetilde{G}_{1}(\mathcal{J}^{q}_{1}f)(x)=\sup_{r>0}r^{-1}\dashint_{\Delta(x,r)}\abs{\mathcal{J}^{q}_{1}f(y) - \mathcal{J}^{q}_{1}f(x)}\dd\mu(y)\lesssim Mf(x) + M(Mf)(x) + \sup_{r>0}\abs{T_{r}^{q}f(x)}.
\end{align*}
As stated above, since $p\in (1,\infty)$ and $E$ is $n$-uniformly rectifiable, the maximal theorem~\eqref{equ_strong_Lp_bound_maximal_theorem} and this estimate show that $\widetilde{G}_{1}(\mathcal{J}^{q}_{1}f)\in\El{p}(E,\mu)$, with $\smallnorm{\widetilde{G}_{1}(\mathcal{J}^{q}_{1}f)}_{\El{p}}\lesssim \norm{f}_{\El{p}}$. It follows from Lemma~\ref{lemma_ equivalent norms on homogeneous Hajlasz Sobolev spaces} that 
\begin{equation*}
    \norm{\mathcal{J}_{1}^{q}f}_{\dot{\mathrm{M}}^{1,p}(E)}\eqsim \smallnorm{\widetilde{G}_{1}(\mathcal{J}^{q}_{1}f)}_{\El{p}}\lesssim \norm{f}_{\El{p}}.\qedhere
\end{equation*}
\end{proof}

\subsection{Sobolev embeddings for Haj\l asz--Sobolev spaces}\label{subsection_sobolev_embeddings_hajlasz_sob}
In this section, we let $(X,d,\mu)$ be a $n$-Ahlfors--David regular metric measure space for some $n>0$. We collect the Sobolev--Poincaré inequalities verified by Haj\l asz--Sobolev functions which will be instrumental in the proofs of Theorems~\ref{intro_main_thm_weak_tangential_contact} and~\ref{intro_main_thm_weak_exp_contact}.
We will derive these fundamental inequalities in Lemma~\ref{lemma_Sobolev--Poincaré_ineq_Hajlasz_space} by showing that functions in $\dot{\mathrm{M}}^{\alpha, p}(X)$ can be dominated pointwise by Riesz potentials, before applying Lemma~\ref{lemma_boundedness of Riesz potential in metric spaces}. 

The first step is the following lemma, which is proved in the Euclidean setting in \cite[p.~673]{Dorronsoro_1986}, and actually only requires the metric measure space $(X,d,\mu)$ to be doubling
\begin{lem}\label{lemma_domination oscillation of f by integral of Ef}
    For $f\in \El{1}_{\loc}(X)$, $r>0$ and $\mu$-almost every $x\in X$ it holds that 
    \begin{equation}\label{equ 1 domination oscillation of f by integral of Ef}
        \smallabs{f(x)-(f)_{\Delta(x,r)}}\lesssim \int_{0}^{2r}Ef(x,t)\frac{\dd t}{t}.
    \end{equation}
    Moreover, for any ball $\Delta\subset X$ of radius $r>0$ and $\mu$-almost every $y\in\Delta$, it holds that  
    \begin{equation}\label{equ 2 domination oscillation of f by integral of Ef}
        \abs{f(y)-(f)_{\Delta}}\lesssim \int_{0}^{4r}Ef(y,t)\frac{\dd t}{t}.
    \end{equation}
\end{lem}
\begin{proof}
We shall only prove \eqref{equ 2 domination oscillation of f by integral of Ef}, as the other inequality is proved in a similar way.
First observe that if $0<s\leq t \leq 2s$, then the doubling condition shows that for all $x\in X$ it holds that
    \begin{align}
    \begin{split}\label{step_local constancy of Ef}
        Ef(x,s)&\leq \dashint_{\Delta(x,s)}\smallabs{f(y)-(f)_{\Delta(x,t)}}\dd \mu(y) + \smallabs{(f)_{\Delta(x,t)}- (f)_{\Delta(x,s)}}\\
        &\leq 2\frac{\mu(\Delta(x,t))}{\mu(\Delta(x,s))}\dashint_{\Delta(x,t)}\smallabs{f(y) - (f)_{\Delta(x,t)}}\dd \mu (y)\\
        &\leq 2\kappa Ef(x,t).
        \end{split}
    \end{align}
    Let now $\Delta\subset X$ be a ball of radius $r>0$, and let $y\in \Delta$ be such that $\lim_{t\to 0^{+}} \dashint_{\Delta(y,t)}f\dd \mu=f(y)$. Let us denote $\Delta_{k}=\Delta(y,2^{-(k-1)}r)$ for all $k\geq 0$. Observe that $\Delta\subseteq \Delta_{0}\subseteq 3\Delta$, and therefore that $\mu(\Delta_{0})\lesssim \mu(\Delta)$ by the doubling condition. In addition, note that $\Delta_{k+1}\subseteq \Delta_{k}$ and $\mu(\Delta_{k})\lesssim \mu(\Delta_{k+1})$ for all $k\geq 0$, again by the doubling condition.
    Proceeding as in the proof of Lemma~\ref{lemma_pointwise domination oscillation by G alpha max}, we see that 
    \begin{align}
        \begin{split}\label{summation_oscillations_telescopic_integral}
        \smallabs{f(y)-(f)_{\Delta}}&\leq + \abs{(f)_{\Delta_{0}} - (f)_{\Delta}}+ \sum_{k=0}^{\infty}\smallabs{(f)_{\Delta_{k}} - (f)_{\Delta_{k+1}}}\\
        &\lesssim \sum_{k=0}^{\infty} Ef(y,2^{-(k-1)}r)\eqsim \sum_{k=0}^{\infty} \int_{2^{-(k-1)}r}^{2^{-(k-2)}r}Ef(y,2^{-(k-1)}r)\frac{\dd t}{t}\\
        &\lesssim \sum_{k=0}^{\infty} \int_{2^{-(k-1)}r}^{2^{-(k-2)}r}Ef(y,t)\frac{\dd t}{t}\leq \int_{0}^{4r}Ef(y,t)\frac{\dd t}{t},
        \end{split}
    \end{align}
    where we have used \eqref{step_local constancy of Ef} in the last line.
\end{proof}
The following lemma is a metric version of~\cite[Theorem~5]{Dorronsoro_1986}, whose proof we follow.
\begin{lem}\label{lemma_domination of oscillation by Riesz potential of the Galpha function}
    Let $\alpha\in (0,1]$, and suppose that $\alpha<n$. Then for all $f\in \El{1}_{\loc}(X)$, all $r>0$ and $\mu$-almost every $x\in X$ it holds that
    \begin{equation}\label{equ 1 domination of oscillation by Riesz potential of the Galpha function}
        \smallabs{f(x)-(f)_{\Delta(x,r)}}\lesssim \mathcal{I}_{\alpha}(\ind{\Delta(x,2r)}G_{\alpha}f)(x).
    \end{equation}
    Moreover, for any ball $\Delta\subset X$ and $\mu$-almost every $y\in\Delta$, it holds that
    \begin{equation}\label{equ 2 domination of oscillation by Riesz potential of the Galpha function}
        \abs{f(y)-(f)_{\Delta}}\lesssim \mathcal{I}_{\alpha}(\ind{5\Delta} G_{\alpha}f)(y).
    \end{equation}
\end{lem}
\begin{proof}
Again, we shall only prove \eqref{equ 2 domination of oscillation by Riesz potential of the Galpha function}, as the other inequality is proved in a similar (and slightly simpler) way.
    First observe that if $s>0$ and $x\in X$, then for all $z\in\Delta(x,s)$ it holds that 
    \begin{align*}
        Ef(x,s)&\leq \dashint_{\Delta(x,s)}\smallabs{f(y) - (f)_{\Delta(z,2s)}}\dd \mu(y) + \smallabs{(f)_{\Delta(z,2s)} - (f)_{\Delta(x,s)}}\\
        &\leq 2\dashint_{\Delta(x,s)}\smallabs{f(y) - (f)_{\Delta(z,2s)}}\dd \mu (y)\leq 2\frac{\mu(\Delta(z,2s))}{\mu(\Delta(x,s))}Ef(z,2s)\\
        &\leq 2\frac{\mu(\Delta(x,3s))}{\mu(\Delta(x,s))}Ef(z,2s)\lesssim Ef(z,2s).
    \end{align*}
    As a consequence, $Ef(x,s)\lesssim \dashint_{\Delta(x,s)}Ef(z,2s)\dd \mu(z)$ for all $x\in X$ and $s>0$. Let now $\Delta\subset X$ be any ball of radius $r>0$. By combining the observation above with \eqref{equ 2 domination oscillation of f by integral of Ef} in Lemma~\ref{lemma_domination oscillation of f by integral of Ef}, we obtain that for $\mu$-almost every $y\in \Delta$ it holds that 
    \begin{align}
    \begin{split}\label{domination of E by Riesz potential of Galpha}
     \smallabs{f(y)-(f)_{\Delta}}&\lesssim \int_{0}^{4r} Ef(y,s)\frac{\dd s}{s}\lesssim \int_{0}^{4r} \left(\dashint_{\Delta(y,s)}Ef(z,2s)\dd \mu(z)\right)\frac{\dd s}{s}\\
        &\lesssim \int_{0}^{4r} \left(\dashint_{\Delta(y,s)} s^{\alpha} G_{\alpha}f(z)\dd \mu(z)\right)\frac{\dd s}{s}\\
        &=\int_{0}^{4r} s^{\alpha}\mu(\Delta(y,s))^{-1}\left(\int_{X}  G_{\alpha}f(z)\ind{\Delta(y,s)}(z)\dd \mu(z)\right)\frac{\dd s}{s}\\
        &\lesssim \int_{X}\int_{0}^{4r} s^{\alpha-n} G_{\alpha}f(z) \ind{\Delta(y,4r)}(z)\ind{(d(y,z),\infty)}(s)\frac{\dd s}{s}\dd \mu(z)\\
        &\leq \int_{X} G_{\alpha}f(z)\ind{\Delta(y,4r)}(z)\left(\int_{d(y,z)}^{4r} s^{\alpha-n}\frac{\dd s}{s}\right)\dd \mu (z)\\
        &\lesssim \int_{X}G_{\alpha}f(z)\ind{5\Delta}d(y,z)^{\alpha-n}\dd \mu(z) = \mathcal{I}_{\alpha}(\ind{5\Delta}G_{\alpha}f)(y),
    \end{split}
    \end{align}
    where we have used Fubini's theorem, the fact that $(X,d,\mu)$ is $n$-Ahlfors--David regular in the fourth line, and the fact that $\Delta(y,4r)\subset 5\Delta$ in the last line.
\end{proof}

By taking $r=1/2$ in~\eqref{equ 1 domination of oscillation by Riesz potential of the Galpha function} and recalling the local Riesz potentials $\mathcal{I}_{\alpha}^{\loc}g$ from~\eqref{definition_local_riesz_potentials}, we directly obtain the following corollary.
\begin{cor}\label{corollary_domination_sobolev_function_by_riesz_potential}
    Let $\alpha\in (0,1]$, and suppose that $\alpha <n$. Then for all $f\in \El{1}_{\loc}(X)$ and $\mu$-almost every $x\in X$ it holds
    \begin{equation*}
        \abs{f(x)}\lesssim \mathcal{I}_{\alpha}^{\loc}(\abs{f} + G_{\alpha}f)(x).
    \end{equation*}
\end{cor}
\begin{rem}\label{remark_domination_hajlasz_sob_function_by_bessel_potential}
    It immediately follows from Corollary~\ref{corollary_domination_sobolev_function_by_riesz_potential} that for any $p\in (1,\infty)$, $f\in\mathrm{M}^{\alpha ,p}(X)$ and $q\geq 0$, we have the pointwise bound $\abs{f(x)}\lesssim \mathcal{J}_{\alpha}^{q}(g_{\alpha})(x)$ for $\mu$-almost every $x\in X$, where $g_{\alpha}:=\abs{f} + G_{\alpha}f$. If $\alpha\in (0,1)$ and $q>\alpha$, then it follows from Lemmata~\ref{lemma_ equivalent norms on homogeneous Hajlasz Sobolev spaces},~\ref{lemma boundedness Bessel potentials on Lp} and~\ref{mapping properties of Riesz/Bessel potentials to Hajlasz sobolev spaces} that $\norm{\mathcal{J}_{\alpha}^{q}(g_{\alpha})}_{\mathrm{M}^{\alpha ,p}(X)}\lesssim \norm{f}_{\mathrm{M}^{\alpha ,p}(X)}$.
\end{rem}
Lemma~\ref{lemma_domination of oscillation by Riesz potential of the Galpha function} also allows us to improve on the Poincaré-type inequality of Lemma~\ref{lemma_Poincaré_ineq_Hajlasz_space} and obtain a Sobolev--Poincaré-type inequality (and a Trudinger-type inequality) for Haj\l asz--Sobolev functions, at the cost of enlarging the ball on the right-hand side of the inequality.
\begin{lem}\label{lemma_Sobolev--Poincaré_ineq_Hajlasz_space}
Let $\alpha\in (0,1]$ and $p>1$. If $0<\alpha<\frac{n}{p}$ and $q=\frac{np}{n-\alpha p}$, then for all $f\in\El{1}_{\loc}(X)$ such that $G_{\alpha}f\in\El{p}_{\loc}(X)$, and every ball $\Delta\subset X$ of radius $r>0$ it holds that
    \begin{equation*}
        \left(\dashint_{\Delta}\abs{f(x)-(f)_{\Delta}}^{q}\dd\mu(x)\right)^{1/q}\lesssim r^{\alpha}\left(\dashint_{5\Delta}G_{\alpha}f(x)^{p}\dd\mu(x)\right)^{1/p}.
    \end{equation*}
    Moreover, if $\alpha =\frac{n}{p}$, then there exist $B_{1}, B_{2}>0$ such that for any non-constant $f\in\El{1}_{\loc}(X)$ such that $G_{\alpha}f\in\El{p}_{\loc}(X)$, and every ball $\Delta\subset X$
    it holds 
    \begin{equation}\label{trudinger_inequality_in_M_alpha_p}
        \dashint_{\Delta}\exp\left(B_{1}\left(\frac{\abs{f(x) - (f)_{\Delta}}}{\norm{G_{\alpha}f}_{\El{p}(5\Delta)}}\right)^{\frac{p}{p-1}}\right)\dd\mu(x)\leq B_{2}.
    \end{equation}
\end{lem}
\begin{proof}
    Let us fix $0<\alpha<\frac{n}{p}$, $q=\frac{np}{n-\alpha p}$, and $f\in\El{1}_{\loc}(X)$. Then Lemmata~\ref{lemma_domination of oscillation by Riesz potential of the Galpha function} and~\ref{lemma_boundedness of Riesz potential in metric spaces} show that for any ball $\Delta\subset X$ of radius $r>0$ it holds
    \begin{align*}
        \left(\dashint_{\Delta}\abs{f(x)-(f)_{\Delta}}^{q}\dd\mu(x)\right)^{1/q}&= \mu(\Delta)^{-1/q}\norm{f-(f)_{\Delta}}_{\El{q}(\Delta)}\lesssim \mu(\Delta)^{-1/q}\norm{\mathcal{I}_{\alpha}(\ind{5\Delta}G_{\alpha}f)}_{\El{q}(X)}\\
        &\lesssim \mu(\Delta)^{\alpha/n - 1/p}\norm{G_{\alpha}f}_{\El{p}(5\Delta)}\lesssim r^{\alpha}\left(\dashint_{5\Delta}G_{\alpha}f(x)^{p}\dd\mu(x)\right)^{1/p}.
    \end{align*}
Let now $\alpha=\frac{n}{p}$, and let $f\in \El{1}_{\loc}(X)$ be non-constant. Since $p>1$, we have $\alpha <n$ and Lemma~\ref{lemma_domination of oscillation by Riesz potential of the Galpha function} shows that there exists $c>0$ such that 
\begin{equation*}
    \abs{f(x)-(f)_{\Delta}}\leq c\mathcal{I}_{\alpha}(\ind{5\Delta} G_{\alpha}f)(x)
\end{equation*}
for every ball $\Delta\subset X$ and $\mu$-almost every $x\in \Delta$. Since $f$ is non-constant, $G_{\alpha}f(x)>0$ for all $x\in X$, so we are justified in applying the Trudinger-type inequality~\eqref{trudinger inequality for Riesz potentials} in Lemma~\ref{lemma_boundedness of Riesz potential in metric spaces} (providing us with constants $C_{1},C_{2}>0$) to obtain
\begin{align*}
        \dashint_{\Delta}\exp\left(B_{1}\left(\frac{\abs{f(x) - (f)_{\Delta}}}{\norm{G_{\alpha}f}_{\El{p}(5\Delta)}}\right)^{\frac{p}{p-1}}\right)\dd\mu(x)&\leq \dashint_{\Delta}\exp\left(c^{\frac{p}{p-1}}B_{1}\left(\frac{\mathcal{I}_{\alpha}(\ind{5\Delta}G_{\alpha}f)}{\norm{G_{\alpha}f}_{\El{p}(5\Delta)}}\right)^{\frac{p}{p-1}}\right)\dd\mu(x)\\
        &\leq \frac{\mu(5\Delta)}{\mu(\Delta)}\dashint_{5\Delta}\exp\left(C_{1}\left(\frac{\mathcal{I}_{\alpha}(\ind{5\Delta}G_{\alpha}f)}{\norm{G_{\alpha}f}_{\El{p}(5\Delta)}}\right)^{\frac{p}{p-1}}\right)\dd\mu(x)\\
        &\leq A_{n}\dashint_{5\Delta}\exp\left(C_{1}\left(\frac{\mathcal{I}_{\alpha}(\ind{5\Delta}G_{\alpha}f)}{\norm{G_{\alpha}f}_{\El{p}(5\Delta)}}\right)^{\frac{p}{p-1}}\right)\dd\mu(x)\leq B_{2},
\end{align*}
by choosing $B_{1}=C_{1}c^{-\frac{p}{p-1}}>0$ and $B_{2}=A_{n}C_{2}$, where $A_{n}>0$ is a constant which only depends on $n$ and $n$-Ahlfors--David regularity. 
\end{proof}

Although we shall omit the proof, for completeness we also include the following result, providing the usual Sobolev embedding $\mathrm{M}^{\alpha ,p}(X)\subseteq C^{0,\alpha -\frac{n}{p}}$ in the range $\alpha >\frac{n}{p}$. 
\begin{lem}\label{lemma_embedding_into_holder_continuous_functions_HS_alpha>n/p}
Let $\alpha\in (0,1]$, $p\geq 1$ and $f\in\El{1}_{\loc}(X)$. If $\alpha>\frac{n}{p}$ and $G_{\alpha}f\in\El{p}(X)$, then the limit
    \begin{equation*}
        \tilde{f}(x)=\lim_{t\to 0}\dashint_{\Delta(x,t)}f(y)\dd\mu(y)
    \end{equation*}
    exists for every $x\in X$, and the limit function $\tilde{f}:X\to \R$ belongs to $\dot{\mathrm{C}}^{0,\alpha -\frac{n}{p}}(X)$, with the Morrey-type inequality $[f]_{\dot{\mathrm{C}}^{0,\alpha -\frac{n}{p}}}\lesssim \norm{G_{\alpha}f}_{\El{p}}$. If in addition $f\in\El{p}(X)$, then also $\tilde{f}\in \mathrm{C}_{0}(X)$, and $\norm{f}_{\mathrm{C}^{0,\alpha -\frac{n}{p}}}\lesssim \norm{G_{\alpha}f}_{\El{p}} + \norm{f}_{\El{p}}$.
\end{lem}

\subsection{Fractional maximal functions}\label{subsection_fractional_max_functions}
In this section, $(X,d,\mu)$ still denotes a $n$-Ahlfors--David regular metric measure space for some $n>0$. We now introduce a collection of fractional maximal functions, which are rather standard objects in harmonic analysis. We will see in Lemma~\ref{lemma_Lq_average_max_function_of_Riesz_potential} below how these arise naturally in the present geometric context.

For $\beta>0$, $q\geq 1$ and $f\in\El{q}_{\loc}(X)$, we let the fractional maximal function $M^{\beta}_{q}f$ be defined for all $x\in X$ by
\begin{equation}\label{definition_fractional_max_function_inhomogeneous}
    M^{\beta}_{q}f(x)=\sup_{r>0}\min\{1 , r^{\beta}\}\left(\dashint_{\Delta(x,r)}\abs{f}^{q}\dd \mu\right)^{1/q}.
\end{equation}
We will occasionally need to refer to the more classical maximal functions $\widetilde{M}^{\beta}_{q}f$ given by
\begin{equation}\label{definition_fractional_function_homoegeneous}
\widetilde{M}^{\beta}_{q}f(x)=\sup_{r>0}r^{\beta}\left(\dashint_{\Delta(x,r)}\abs{f}^{q}\dd\mu\right)^{1/q}.
\end{equation}
Naturally, when $q=1$ we shall omit it and write $M^{\beta}f=M^{\beta}_{1}f$ and $\widetilde{M}^{\beta}f=\widetilde{M}^{\beta}_{1}f$. Also note that we can extend the notation to $\beta=0$ to recover the classical Hardy--Littlewood maximal function from~\eqref{definition of the HL maximal function}: $Mf=\widetilde{M}^{0}f=M^{0}f$, and similarly with $\El{q}$ averages.
It is clear from the definition that $M^{\beta}_{q}f(x)\leq M_{q}f(x)$ for all $\beta>0$ and $x\in X$. Consequently, it follows from the maximal theorem~\eqref{equ_strong_Lp_bound_maximal_theorem} that $\smallnorm{M_{q}^{\beta}f}_{\El{p}}\lesssim \norm{f}_{\El{p}}$ for all $p>q\geq 1$. 

The following lemma shows how the classical maximal function operates on Riesz potentials to produce fractional maximal functions such as those in~\eqref{definition_fractional_max_function_inhomogeneous}.
\begin{lem}\label{lemma_Lq_average_max_function_of_Riesz_potential}
    Let $\alpha\in (0,1]$, and suppose that $\alpha <n$. Let $g: X\to [0,\infty]$ be measurable, and let $q\geq 1$. Then for all $x\in X$ it holds that 
    \begin{equation*}
        M_{q}(\mathcal{I}_{\alpha}^{\loc}g)(x)\lesssim \mathcal{I}_{\alpha}(g\ind{\Delta(x,2)})(x) + M_{q}^{\alpha}(Mg)(x).
    \end{equation*}
\end{lem}
\begin{proof}
    Let $x_{0}\in X$ and $r>0$ be fixed. We split
    \begin{align*}
        \left(\dashint_{\Delta(x_0 , r)}\mathcal{I}_{\alpha}^{\loc}g(x)^{q}\dd\mu(x)\right)^{1/q}&=\left(\dashint_{\Delta(x_0 , r)}\left(\int_{\Delta(x,1)}g(y)d(x,y)^{\alpha-n}\dd\mu(y)\right)^{q}\dd\mu(x)\right)^{1/q}\\
        &\leq \left(\dashint_{\Delta(x_0 , r)}\left(\int_{\substack{\Delta(x,1) \\ d(y,x_0)\geq 2d(x,x_0)}}g(y)d(x,y)^{\alpha-n}\dd\mu(y)\right)^{q}\dd\mu(x)\right)^{1/q}\\
        &+\left(\dashint_{\Delta(x_0 , r)}\left(\int_{\substack{\Delta(x,1) \\ d(y,x_0)<2d(x,x_0)}}g(y)d(x,y)^{\alpha-n}\dd\mu(y)\right)^{q}\dd\mu(x)\right)^{1/q}\\
        &=\RNum{1} + \RNum{2}.
    \end{align*}
To treat $\RNum{1}$, observe that if $d(y,x_0)\geq 2 d(x,x_0)$, then $d(x,y)\geq d(y,x_0)-d(x,x_0)\geq \tfrac{1}{2}d(y,x_0)$, and if in addition $y\in \Delta(x,1)$, then $d(y,x_0)<2$, i.e. $y\in \Delta(x_0, 2)$. Since $\alpha-n\leq 0$, this implies that we can estimate
\begin{align*}
    \RNum{1}\lesssim \int_{\Delta(x_0 , 2)}g(y) d(x_0, y)^{\alpha -n}\dd\mu(y)=\mathcal{I}_{\alpha}(g\ind{\Delta(x_0,2)})(x_0).
\end{align*}
To estimate $\RNum{2}$, we treat two different cases. First, suppose that $0<r\leq 1$. Then, note that if $x\in \Delta(x_0, r)$ and $d(y,x_0)< 2 d(x,x_0)$, then $d(x,y)<3r$, hence we can use Hedberg's inequality (Lemma~\ref{lemma_Hedbergs_inequality}, using that $\alpha>0$) to estimate 
\begin{equation*}
    \int_{\substack{\Delta(x,1) \\ d(y,x_0)< 2d(x,x_0)}}g(y)d(x,y)^{\alpha-n}\dd\mu(y)\leq \int_{\Delta(x,3r)}g(y)d(x,y)^{\alpha -n}\dd\mu(y)
\lesssim r^{\alpha}Mg(x).
\end{equation*}
If $r>1$ then we simply estimate
\begin{equation*}
    \int_{\substack{\Delta(x,1) \\ d(y,x_0)< 2d(x,x_0)}}g(y)d(x,y)^{\alpha-n}\dd\mu(y)\leq \int_{\Delta(x,1)}g(y)d(x,y)^{\alpha -n}\dd\mu(y)
\lesssim Mg(x).
\end{equation*}
This completes the proof.
\end{proof}

\section{Haj\l asz--Sobolev capacities and Hausdorff content}\label{section_hajlasz_sobolev_capacity}
This short section is concerned with the capacities $C_{\alpha ,p}$ naturally associated to Haj\l asz--Sobolev spaces $\mathrm{M}^{\alpha ,p}$, as well as Hausdorff contents, and how both are related to Riesz and Bessel potentials, to fractional maximal functions, and to each other. 
\subsection{The Haj\l asz--Sobolev capacity}
In this section, we let $(X,d,\mu)$ be a doubling metric measure space (see Section~\ref{subsection_notation_doubling_metric_measure_space}).

Let $\alpha \in(0,1]$ and $p\in(1,\infty)$. Following \cite{Kinnunen_Martio_Sobolev_capacity_1996}, we define the Haj\l asz--Sobolev $(\alpha,p)$-capacity of an arbitrary subset $E\subseteq X$ by
\begin{equation*}
    C_{\alpha,p}(E)=\inf_{f\in \mathcal{A}(E)} \norm{f}_{\mathrm{M}^{\alpha ,p}}^{p},
\end{equation*}
where
\begin{equation*}
\mathcal{A}(E)=\set{f\in\mathrm{M}^{\alpha ,p}(X) : f\geq 1 \:\: \mu\textup{-a.e. in a neighbourhood of }E}. 
\end{equation*}
If $\mathcal{A}(E)=\emptyset$, then we set $C_{\alpha , p}(E)=\infty$. We recall here that functions $f\in \mathrm{M}^{\alpha, p}(X)$ are only defined up to $\mu$-almost everywhere equivalence, which is the reason for requiring that $f(x)\geq 1$ for $\mu$-almost every $x$ in\emph{some neighbourhood} of $E$ (i.e. an open subset of $X$ containing $E$) in the definition of $\mathcal{A}(E)$. As remarked in~\cite[Remark 3.1]{Kinnunen_Martio_Sobolev_capacity_1996} for $\alpha=1$, the stability of $\mathrm{M}^{\alpha ,p}(X)$ under truncations established in Lemma~\ref{hajlasz_sobolev_stable_truncations} implies that one can restrict, in the definition of the capacity $C_{\alpha ,p}$, to those test functions $f\in\mathcal{A}(E)$ such that $f\geq 0$ $\mu$-almost everywhere, or even $0\leq f \leq 1$ $\mu$-almost everywhere.

The capacity $C_{1 ,p}$ was introduced and extensively studied by Kinnunen and Martio~\cite{Kinnunen_Martio_Sobolev_capacity_1996}, who have established some fundamental properties which extend naturally to the capacities $C_{\alpha, p}$ for $\alpha\in (0,1)$. 
The following lemma collects the most relevant for our purposes.
\begin{lem}\label{lemma_properties of capacities alpha p}
    Let $\alpha\in (0,1]$ and $p\in (1,\infty)$. The capacity $C_{\alpha ,p}$ has the following properties:
    \begin{enumerate}[label=\emph{(\roman*)}]
        \item It is an outer measure;
        \item It is an outer capacity, in the sense that $C_{\alpha ,p}(E)=\inf\{C_{\alpha ,p}(O) : O\supseteq E, O\textup{ open}\}$;
        \item If $\set{O_{i}}_{i\geq 1}$ is an increasing sequence of open subsets of $X$, and $O=\cup_{i\geq 1}O_{i}$, then $C_{\alpha ,p}(O)=\lim_{i\to \infty} C_{\alpha ,p}(O_{i})$.
        \item There exists a constant $c>0$, depending only on $\alpha ,p$ and the doubling constant, such that $C_{\alpha ,p}(\Delta(x,r))\leq c \max\{ 1 ,r^{-\alpha p}\}\mu(\Delta(x,r))$ for all $x\in X$ and $r>0$.
    \end{enumerate}
\end{lem}
\subsection{Weak-type capacitary estimates} Throughout this section we let $(X,d,\mu)$ be a $n$-Ahlfors--David regular metric measure space for some $n>0$, although some of the results hold in a general metric measure space.

Note that if $f\in \mathrm{C}^{0}(X)\cap \mathrm{M}^{\alpha ,p}(X)$, then the weak-type capacitary estimate 
\begin{equation}\label{weak capacitary estimate for continuous representatives}
    C_{\alpha ,p}(\set{x\in X : \abs{f(x)}>\lambda})\leq \lambda^{-p}\norm{f}^{p}_{\mathrm{M}^{\alpha ,p}},\quad \lambda >0,
\end{equation}
follows immediately from the fact that $\lambda^{-1}\abs{f}>1$ on a neighbourhood of $\set{x\in X : \abs{f(x)}>\lambda}$, by continuity of $f$.
However, a similar statement cannot hold (it is in fact not well-defined) for a general $f\in \mathrm{M}^{\alpha ,p}(X)$.
To make this meaningful, one should consider an $(\alpha ,p)$-quasicontinuous representative of the function $f\in\mathrm{M}^{\alpha ,p}(X)$ (see, e.g., \cite[Theorem~3.4]{KKM_Sobolev_spaces_zero_boundary_value}), but we do not pursue this here.

The following lemma is a weak-type capacitary estimate for fractional maximal functions. We include the case $\alpha=\frac{n}{p}$ although the corresponding result is somewhat suboptimal in this case (see Lemma~\ref{lemma_weak_capacitary_estimate_log_hardy_max_function_alpha=n/p} below for the optimal estimate). It follows from Lemma~\ref{lemma_properties of capacities alpha p}.(iv) by the classical Vitali covering argument. We omit the details.
\begin{lem}\label{lemma hajlasz sobolev capacity estimate on fractional max function}
    Let $1\leq q \leq p <\infty$, $\alpha\in (0,\frac{n}{p}]$ such that $p>1$, and $f\in\El{p}(X)$. For all $\lambda>0$ it holds that 
    \begin{equation*}
        C_{\alpha ,p}(\{x\in X : M^{\alpha}_{q}f(x)>\lambda\})\lesssim \lambda^{-p}\norm{f}_{\El{p}}^{p}.
    \end{equation*}
\end{lem}
In the case when $\alpha=\frac{n}{p}$, the result of Lemma~\ref{lemma hajlasz sobolev capacity estimate on fractional max function} can be improved. For fixed $\ell\in (0,1)$, $p\in(1,\infty)$ and $f\in\El{1}_{\loc}(X)$, consider the following ``fractional'' maximal function:
\begin{equation}\label{definition_log_hardy_max_function}
    M_{\ell ,p}^{\log}f(x)=\sup_{0<r\leq \ell/5}\left(\log\frac{1}{r}\right)^{p-1}\int_{\Delta(x,r)}\abs{f(y)}\dd\mu(y).
\end{equation}
This maximal function is related to the Haj\l asz--Sobolev capacity $C_{n/p ,p}$, because of the following estimate, complementing Lemma~\ref{lemma_properties of capacities alpha p}.(iv).
\begin{lem}\label{lemma_upper_bound_capacity_balls_critical_point}
    Let $p\in (1,\infty)$ and $\alpha\in (0,1]$ such that $\alpha=\frac{n}{p}$. For every $\ell\in (0,1)$, there exists a constant $c_{\ell}>0$, which depends only on $n$-Ahlfors--David regularity and $\ell$, such that 
    \begin{equation*}
        C_{\alpha ,p}(\Delta(x ,r))\leq c_{\ell}\left(\log\frac{1}{r}\right)^{1-p}\quad \textup{ for every }x\in X\textup{ and } 0<r\leq \ell.
    \end{equation*}
\end{lem}
This lemma is proved in~\cite[Theorem~4.9]{Kinnunen_Martio_Sobolev_capacity_1996} in the case when $\alpha=1$ and $\ell=\frac{1}{2}$, but the exact same argument can be used to prove the more general result stated above. Lemma~\ref{lemma_upper_bound_capacity_balls_critical_point} implies the following weak capacitary estimate for the maximal functions $M_{\ell ,p}^{\log}f$.
\begin{lem}\label{lemma_weak_capacitary_estimate_log_hardy_max_function_alpha=n/p}
    Let $p\in(1,\infty)$, $\ell\in(0,1)$ and $\alpha\in (0,1]$ such that $\alpha=\frac{n}{p}$. Let $f\in\El{1}(X)$. For all $\lambda>0$ it holds that 
    \begin{equation*}
        C_{\alpha ,p}(\{x\in X : M_{\ell ,p}^{\log}f(x)>\lambda\})\lesssim \lambda^{-1}\norm{f}_{\El{1}(X)}.
    \end{equation*}
\end{lem}
\begin{proof}
    Let $\lambda>0$ and $E_{\lambda}=\{x\in X : M_{\ell ,p}^{\log}f(x)>\lambda\}$. By the Vitali covering lemma, we find a countable collection $\set{\Delta(x_i,r_i)}_{i\geq 1}$ of pairwise disjoint balls of radii $r_{i}\in (0,\ell/5]$, such that \[\left(\log\frac{1}{r_i}\right)^{p-1}\int_{\Delta(x_i,r_i)}\abs{f(y)}\dd\mu(y)>\lambda\] for every $i\geq 1$, and $E_{\lambda}\subseteq \bigcup_{i\geq 1} \Delta(x_i ,5r_i)$. Since $0<\ell<1$, there exists a constant $c>0$, which depends only on $\ell$, such that 
    \begin{equation*}
        \left(\log\frac{1}{5r}\right)^{1-p}\leq c^{p-1}\left(\log\frac{1}{r}\right)^{1-p}\quad \textup{ for every }0<r\leq \ell /5.
    \end{equation*}
    Consequently, it follows from Lemma~\ref{lemma_upper_bound_capacity_balls_critical_point} that
    \begin{align*}
        C_{\alpha ,p}(E_{\lambda})&\leq \sum_{i\geq 1}C_{\alpha ,p}(\Delta(x_i,5r_i))\lesssim \sum_{i\geq 1} \left(\log\frac{1}{5r_i}\right)^{1-p}\\
        &\lesssim \sum_{i\geq 1} \left(\log\frac{1}{r_i}\right)^{1-p}\leq \lambda^{-1}\sum_{i\geq 1}\int_{\Delta(x_i,r_i)}\abs{f(y)}\dd\mu(y)\leq \lambda^{-1}\norm{f}_{\El{1}}.\qedhere
    \end{align*}
\end{proof}
We shall also need the following weak-type capacitary estimate for Bessel potentials.
\begin{lem}\label{lemma hajlasz sobolev capacity estimates for bessel potentials}
    Let $p\in(1,\infty)$, $\alpha\in(0,1]$ and $q>\alpha$. If $\alpha =1$, suppose in addition that $\mathcal{J}_{1}: \El{p}(X)\to\dot{\mathrm{M}}^{1,p}(X)$. Let $g\in\El{p}_{+}(X)$. For all $\lambda>0$ it holds that 
    \begin{equation*}
        C_{\alpha ,p}\left(\set{x\in X  : \mathcal{J}_{\alpha}^{q}g(x)>\lambda}\right)\lesssim \lambda^{-p}\norm{g}_{\El{p}}^{p}.
    \end{equation*}
\end{lem}
\begin{proof}
    We must use an approximation argument to be able to apply the weak-type capacitary estimate~\eqref{weak capacitary estimate for continuous representatives}. For every $\delta>0$, let $g_{\delta}(x):=\min\{g(x) , \delta\}$, so that $g_{\delta}\in\El{\infty}_{+}(X)\cap \El{p}_{+}(X)$, and $g_{\delta}\to g$ in $\El{p}(X)$ as $\delta\to \infty$. Moreover, for $0<\delta_{1}<\delta_{2}$ we have $0\leq g_{\delta_{1}}(x)\leq g_{\delta_{2}}(x)$ for $\mu$-almost every $x\in X$. 
    Since $g_{\delta}\in \El{\infty}(X)\cap\El{p}(X)$, Lemma~\ref{mapping properties of Riesz/Bessel potentials to Hajlasz sobolev spaces} shows that $\mathcal{J}^{q}_{\alpha}g_{\delta}\in \mathrm{M}^{\alpha ,p}(X)\cap \mathrm{C}^{0,\alpha}(X)$ when $\alpha\in (0,1)$. In the case when $\alpha=1$, the assumption on $\mathcal{J}_{1}$ and~\eqref{remark_about_continuity_bessel_potential_at_alpha=1} show that $\mathcal{J}^{q}_{\alpha}g_{\delta}\in \mathrm{M}^{\alpha ,p}(X)\cap \mathrm{C}(X)$ . Hence, for fixed $\delta>0$, we can apply the weak-type capacitary estimate~\eqref{weak capacitary estimate for continuous representatives} followed by Lemmata~\ref{lemma boundedness Bessel potentials on Lp} and~\ref{mapping properties of Riesz/Bessel potentials to Hajlasz sobolev spaces} (or the assumption on $\mathcal{J}_{1}$ when $\alpha =1$) to obtain
    \begin{equation*}
        C_{\alpha ,p}\left(\set{x\in X  : \mathcal{J}_{\alpha}^{q}g_{\delta}(x)>\lambda}\right)\leq \lambda^{-p}\norm{\mathcal{J}_{\alpha}^{q}g_{\delta}}_{\mathrm{M}^{\alpha ,p}}^{p}\lesssim \lambda^{-p}\norm{g_{\delta}}_{\El{p}}^{p}\leq \lambda^{-p}\norm{g}_{\El{p}}^{p}
    \end{equation*}
    for any $\lambda>0$. For \emph{every} $x\in X$, the net $\{\mathcal{J}^{q}_{\alpha}g_{\delta}(x)\}_{\delta>0}$ is non-decreasing, and it follows from monotone convergence that $\mathcal{J}^{q}_{\alpha}g(x)=\lim_{\delta\to\infty}\mathcal{J}^{q}_{\alpha}g_{\delta}(x)$ (although the limit could be infinite, of course). This also shows that $\mathcal{J}^{q}_{\alpha}g$ is a lower semicontinuous function, as the pointwise limit of a non-decreasing sequence of continuous functions.
Moreover, note that for any fixed $\lambda \in (0,\infty)$, the open subsets $\set{O_{\delta}}_{\delta>0}$ defined as
\begin{equation*}
    O_{\delta}:=\{x\in X : \mathcal{J}^{q}_{\alpha}g_{\delta}(x)>\lambda\}
\end{equation*}
are increasing, i.e. $O_{\delta_{1}}\subseteq O_{\delta_{2}}$ for all $0<\delta_{1}<\delta_{2}$. As a consequence, it follows from Lemma~\ref{lemma_properties of capacities alpha p} that 
\begin{equation*}
    C_{\alpha ,p}(\set{\mathcal{J}^{q}_{\alpha}g>\lambda}) = C_{\alpha ,p}\Big(\bigcup_{\delta>0}\set{\mathcal{J}^{q}_{\alpha}g_{\delta}>\lambda}\Big)=\lim_{\delta\to\infty} C_{\alpha ,p}(\set{\mathcal{J}^{q}_{\alpha}g_{\delta}>\lambda}),
\end{equation*}
and the conclusion follows.
\end{proof}
By combining Lemmata~\ref{lemma hajlasz sobolev capacity estimate on fractional max function} and~\ref{lemma hajlasz sobolev capacity estimates for bessel potentials} we are able to obtain the following important weak-type capacitary estimate for Hardy--Littlewood maximal functions.
\begin{lem}\label{lemma weak capacitary bounds on maximal function for hajlasz sobolev functions}
    Let $1\leq q < p<\infty$ and $0<\gamma\leq \alpha\leq 1$ such that $\alpha p\leq n$. If $\gamma=1$, suppose in addition that $\mathcal{J}_{1}:\El{p}(X)\to\dot{\mathrm{M}}^{1,p}(X)$. For every $f\in\mathrm{M}^{\alpha ,p}(X)$ and $\lambda>0$ it holds that 
    \begin{equation*}
        C_{\gamma,p}(\{x\in X : M_{q}f(x)>\lambda\})\lesssim\lambda^{-p}\norm{f}_{\mathrm{M}^{\alpha ,p}}^{p}.
    \end{equation*}
\end{lem}
\begin{proof}
Let $f\in\mathrm{M}^{\alpha ,p}(X)$ be given. It follows from Corollary~\ref{corollary_domination_sobolev_function_by_riesz_potential} and the fact that $0<\gamma\leq \alpha$ that 
    \begin{equation*}
    \abs{f(y)}\lesssim\mathcal{I}_{\alpha}^{\loc}g(y)\leq \mathcal{I}_{\gamma}^{\loc}g(y)
    \end{equation*}
    for $\mu$-almost every $y\in X$, where $g:=\abs{f} + G_{\alpha}f$. Consequently, Lemma~\ref{lemma_Lq_average_max_function_of_Riesz_potential} implies that 
    \begin{align*}
        M_{q}f(x)\lesssim \mathcal{I}_{\gamma}(g\ind{\Delta(x,2)})(x) + M_{q}^{\gamma}(Mg)(x)\lesssim \mathcal{J}_{\gamma}^{r}g(x) + M_{q}^{\gamma}(Mg)(x)
    \end{align*}
    for every $x\in X$, where we have also chosen $r>1\geq \alpha$ arbitrarily. By Lemmata~\ref{lemma hajlasz sobolev capacity estimate on fractional max function} and~\ref{lemma hajlasz sobolev capacity estimates for bessel potentials}, for some constant $c>0$ and any $\lambda>0$, we may estimate
    \begin{align*}
        C_{\gamma,p}(\{M_{q}f>\lambda\})&\leq C_{\gamma ,p}(\{\mathcal{J}_{\gamma}^{r}g>c\lambda\}) + C_{\gamma ,p}(\{M_{q}^{\gamma}(Mg)>c\lambda\})\\
        &\lesssim \lambda^{-p}\norm{g}_{\El{p}}^{p} + \lambda^{-p}\norm{Mg}_{\El{p}}^{p}\lesssim \lambda^{-p}\norm{g}_{\El{p}}^{p} \lesssim\lambda^{-p}\norm{f}_{\mathrm{M}^{\alpha ,p}}^{p},
    \end{align*}
where we have also used the maximal theorem~\eqref{equ_strong_Lp_bound_maximal_theorem} and Lemma~\ref{lemma_ equivalent norms on homogeneous Hajlasz Sobolev spaces}.
\end{proof}
We note that if one is only interested in the result of Lemma~\ref{lemma weak capacitary bounds on maximal function for hajlasz sobolev functions} for $q=1$, a more direct argument relying on a comparison with a discrete maximal function can be applied to obtain the same conclusion for $\gamma=\alpha=1$, without any assumptions on $\mathcal{J}_{1}$ (see~\cite[Lemma~4.4]{Kinnunen_Latvala_lebesgue_sobolev_2002}).
\subsection{Hausdorff content}\label{subsection_relation_with_hausdorff_content}
In this section, we let $(X,d,\mu)$ denote a $n$-Ahlfors--David regular space for some $n>0$, although the following definition can be made in an arbitrary metric space. 

For $s\geq 0$, and $\delta\in (0,\infty]$, the $s$-dimensional Hausdorff $\delta$-content of an arbitrary subset $E\subseteq X$ is defined by
\begin{equation*}
    \mathcal{H}^{s}_{\delta}(E)=\inf\bigg\{\sum_{i\geq 1}\diam{E_i}^{s} : E\subseteq \bigcup_{i\geq 1}E_{i} \textup{ and }\diam{E_i}<\delta\bigg\},
\end{equation*}
where the infimum is taken over all countable covers $\set{E_{i}}_{i\geq 1}$ of $E$ by subsets of $X$ with diameter no greater than $\delta$. The $s$-dimensional unrestricted Hausdorff content $\mathcal{H}^{s}_{\infty}$ is obtained by removing any restriction on the diameter of the elements of the cover, i.e. by setting $\delta=\infty$. The $s$-dimensional Hausdorff measure of a set $E\subset X$ is defined as 
\begin{equation}\label{definition_hausdorff_measure}
    \mathcal{H}^{s}(E)=\lim_{\delta\to 0}\mathcal{H}^{s}_{\delta}(E)=\sup_{\delta>0}\mathcal{H}^{s}_{\delta}(E).
\end{equation}
In particular, for any $0<\delta<\delta'$ and $E\subseteq X$ we have $\mathcal{H}^{s}_{\infty}(E)\leq \mathcal{H}^{s}_{\delta'}(E)\leq \mathcal{H}^{s}_{\delta}(E)\leq \mathcal{H}^{s}(E)$.
Note that $\mathcal{H}^{s}(E)=0$ if and only if $\mathcal{H}^{s}_{\infty}(E)=0$ (see, e.g., \cite[Lemma~4.6]{Mattila_1995}). The Hausdorff dimension of $E\subseteq X$ is defined by $\dim_{H}(E)=\inf\set{s\geq 0 : \mathcal{H}^{s}(E)=0}=\sup\set{s\geq 0 : \mathcal{H}^{s}(E)=\infty}$.

We need some results about fractional maximal functions and their relation with Hausdorff content.
A classical Vitali covering argument analogous to that used in the proof of \cite[Lemma~1]{Dorronsoro_1986} yields the following result.
\begin{lem}\label{lemma hausdorff measure estimate on fractional max function}
    Let $1\leq q \leq p <\infty$, $\alpha\in [0,\frac{n}{p}]$ and $f\in\El{p}(X)$. For all $\lambda>0$ it holds that 
    \begin{equation*}
        \mathcal{H}^{n-\alpha p}_{\infty}(\{x\in X : \widetilde{M}^{\alpha}_{q}f(x)>\lambda\})\lesssim \lambda^{-p}\norm{f}_{\El{p}}^{p}.
    \end{equation*}
\end{lem}
A similar result also holds for Riesz potentials. We adapt the proof of~\cite[Lemma~2]{Dorronsoro_1986}.
\begin{lem}\label{lemma Hausdorff measure estimates for riesz potentials}
    Let $p\in[1,\infty)$, $\alpha\in(0,\frac{n}{p})$ and $f\in\El{p}_{+}(X)$. For all $\lambda>0$ and $n-\alpha p<s\leq n$ it holds that 
    \begin{equation*}
        \mathcal{H}^{s}_{\infty}\left(\set{x\in X  : \mathcal{I}_{\alpha}f(x)>\lambda}\right)\lesssim (\lambda^{-1}\norm{f}_{\El{p}})^{\frac{sp}{n-\alpha p}}.
    \end{equation*}
\end{lem}
\begin{proof}
    Let $n-\alpha p  < s\leq n$ be fixed, and let $\theta=\frac{n-s}{p}\in [0,\alpha)$. We claim that 
    \begin{equation*}\label{domination_riesz_by_power_of_frac_max}
        \mathcal{I}_{\alpha}f(x)\lesssim \norm{f}_{\El{p}}^{1-\frac{n-\alpha p}{s}}\left(\widetilde{M}^{\theta}f(x)\right)^{\frac{n-\alpha p}{s}},\quad \textup{ for all }x\in X.
    \end{equation*}
Indeed, for arbitrary $r>0$ and $x\in X$, we may split 
    \begin{equation*}
        \mathcal{I}_{\alpha}f(x)= \int_{X}f(y)d(x,y)^{\alpha -n}\dd\mu(y) = \int_{d(x,y)\leq r}\ldots\dd\mu(y) + \int_{d(x,y)>r}\ldots\dd\mu(y)=\RNum{1} + \RNum{2}.
    \end{equation*}
One may use Hölder's and Hedberg's inequalities (see Lemma~\ref{lemma_Hedbergs_inequality}) to bound $\RNum{2}\lesssim r^{\alpha -\frac{n}{p}}\norm{f}_{\El{p}}$, also relying on the assumption that $\alpha<\frac{n}{p}$. For $\RNum{1}$, Hedberg's trick can be exploited with $n$-Ahlfors--David regularity to obtain
\begin{align*}
    \RNum{1}&=\sum_{k\geq 0}\int_{2^{-(k+1)}r < d(x,y) \leq  2^{-k}r}f(y)d(x,y)^{\alpha -n}\dd\mu(y)\\
    &\lesssim \sum_{k\geq 0}(2^{-k}r)^{\alpha -\theta}(2^{-k}r)^{\theta}\dashint_{\Delta(x, 2^{-k}r)}f(y)\dd\mu(y)\lesssim r^{\alpha -\theta}\widetilde{M}^{\theta}f(x).
\end{align*}
This shows that $\mathcal{I}_{\alpha}f(x)\lesssim r^{\alpha -\theta}\widetilde{M}^{\theta}f(x) + r^{\alpha -\frac{n}{p}}\norm{f}_{\El{p}}$ for every $x\in X$ and any $r>0$. For fixed $x\in X$, we optimise by taking \[r=\left(\frac{\norm{f}_{\El{p}}}{\widetilde{M}^{\theta}f(x)}\right)^{p/s},\]
which yields~\eqref{domination_riesz_by_power_of_frac_max}. Since $s=n-\theta p$, the conclusion now follows from Lemma~\ref{lemma hausdorff measure estimate on fractional max function}.
\end{proof}
We obtain the following important weak-type bound for the Hardy--Littlewood maximal function. 
\begin{lem}\label{lemma_hausdorff_content_weak_bound_Sobolev_M_alpha_p}
    Let $1\leq q < p <\infty$ and $\alpha\in (0,1]$ such that $\alpha p\leq  n$. For every $n-\alpha p<s\leq n$, there exists $\gamma=\gamma(n,\alpha ,p, s)>0$ such that for every $f\in\mathrm{M}^{\alpha ,p}(X)$ it holds that  
    \begin{equation*}
        \mathcal{H}^{s}_{\infty}(\set{x\in X : M_{q}f(x)>\lambda})\lesssim \lambda^{-p}\norm{f}_{\mathrm{M}^{\alpha ,p}}^{p} + (\lambda^{-1}\norm{f}_{\mathrm{M}^{\alpha ,p}})^{\gamma}\quad\textup{ for all }\lambda>0.
    \end{equation*}
\end{lem}
\begin{proof}
    Let $f\in\mathrm{M}^{\alpha ,p}(X)$ and $n-\alpha p < s\leq n$ be given. Let us first treat the case when $\alpha<\frac{n}{p}$. We may find some $0\leq \delta<\alpha$ such that $s=n-\delta p$, and observe that for any measurable function $h:X\to\clos{\R}$ it holds that 
    \begin{equation*}
        M^{\alpha}_{q}h(x)=\sup_{r>0}\min\set{1,r^{\alpha}}\left(\dashint_{\Delta(x,r)}\abs{h}^{q}\dd\mu\right)^{1/q}\leq \sup_{r>0}r^{\delta}\left(\dashint_{\Delta(x,r)}\abs{h}^{q}\dd\mu\right)^{1/q}=\widetilde{M}^{\delta}_{q}h(x)
    \end{equation*}
    for every $x\in X$. Letting $g=\abs{f} + G_{\alpha}f$, it follows from Corollary~\ref{corollary_domination_sobolev_function_by_riesz_potential} and Lemma~\ref{lemma_Lq_average_max_function_of_Riesz_potential} that there exists a constant $c>0$, depending only on $\alpha$, $n$, $p$ and $n$-Ahlfors--David regularity, such that
    \begin{equation*}
        M_{q}f(x)\leq c\left(\mathcal{I}_{\alpha}(g\ind{\Delta(x,2)})(x) + M_{q}^{\alpha}(Mg)(x)\right)\leq c\left(\mathcal{I}_{\alpha}g(x) + \widetilde{M}_{q}^{\delta}(Mg)(x)\right)
    \end{equation*}
    for every $x\in X$. Consequently, for any $\lambda>0$ it follows from Lemmata~\ref{lemma hausdorff measure estimate on fractional max function} and~\ref{lemma Hausdorff measure estimates for riesz potentials} that 
    \begin{align*}
        \mathcal{H}^{s}_{\infty}(\set{x\in X : M_{q}f(x)>\lambda})&\leq \mathcal{H}^{s}_{\infty}(\{x\in X : \mathcal{I}_{\alpha}g(x)>c^{-1}\lambda/2\})\\
        &\qquad +\mathcal{H}^{n-\delta p}_{\infty}(\{x\in X : \widetilde{M}_{q}^{\delta}(Mg)(x)>c^{-1}\lambda/2\})\\
        &\lesssim   (\lambda^{-1}\norm{g}_{\El{p}})^{\frac{sp}{n-\alpha p}} + \lambda^{-p}\norm{Mg}_{\El{p}}^{p}.
    \end{align*}
    The conclusion then follows from the maximal theorem and the fact that $\norm{g}_{\El{p}}\eqsim \norm{f}_{\mathrm{M}^{\alpha ,p}}$ by Lemma~\ref{lemma_ equivalent norms on homogeneous Hajlasz Sobolev spaces}. Thus in this case we may take $\gamma= \frac{sp}{n-\alpha p}$.
    
    Let us now treat the case when $\alpha=\frac{n}{p}$, and $s\in (0,n]$. As before, we may write $s=n-\delta p$ for some $0\leq \delta<\alpha=\frac{n}{p}$, and then we may pick $\delta < \delta'<\alpha$ arbitrarily. As before, letting $g=\abs{f} + G_{\alpha}f$, Corollary~\ref{corollary_domination_sobolev_function_by_riesz_potential} provides us with the estimate
    \begin{equation*}
        \abs{f(x)}\lesssim \mathcal{I}_{\alpha}^{\loc}g(x)\leq \mathcal{I}_{\delta'}^{\loc}g(x)
    \end{equation*}
    for $\mu$-almost every $x\in X$. The second inequality follows from the fact that $0<\delta'<\alpha$. Hence, as before, we may use Lemma~\ref{lemma_Lq_average_max_function_of_Riesz_potential} and the fact that $\delta<\delta'$ to obtain
    \begin{align*}
        M_{q}f(x)\lesssim \mathcal{I}_{\delta'}(g\ind{\Delta(x,2)})(x) + M_{q}^{\delta'}(Mg)(x)\leq  \mathcal{I}_{\delta'}g(x) + \widetilde{M}_{q}^{\delta}(Mg)(x).
    \end{align*}
    Since $s=n-\delta p >n -\delta' p$, the conclusion follows as before from Lemmata~\ref{lemma hausdorff measure estimate on fractional max function} and~\ref{lemma Hausdorff measure estimates for riesz potentials}, this time with $\gamma=\frac{sp}{n-\delta' p}$.
\end{proof}

It is well-known that in the classical Euclidean setting Bessel capacities are related to Hausdorff measures (see, e.g., \cite[Theorem~2.6.16]{Ziemer_book_1989}).
Similarly, following~\cite[Section~4]{Kinnunen_Martio_Sobolev_capacity_1996}, we can compare the Haj\l asz--Sobolev capacities with the corresponding Hausdorff measures in the ADr metric measure space $X$. This result is proved in~\cite[Theorem~4.13]{Kinnunen_Martio_Sobolev_capacity_1996} when $\alpha =1$, but the argument extends \textit{mutatis mutandis} to the general case $\alpha\in (0,1]$.
\begin{lem}\label{lemma_comparability_capacity_and_hausdorff_measure}
If $p\in (1,\infty)$ and $\alpha\in (0,1]$ are such that $\alpha p<n$, then $C_{\alpha ,p}(E)\lesssim \mathcal{H}^{n-\alpha p}(E)$ for every subset $E\subseteq X$. 
\end{lem}
The following converse is stated and proved in~\cite[Theorem~4.15]{Kinnunen_Martio_Sobolev_capacity_1996} in the case when $\alpha=1$, but the same argument again applies to the general case $\alpha \in (0,1]$.
\begin{lem}\label{lemma_zero_capacity_implies_zero_hausdorff_measure_epsilon_larger}
Let $p\in (1,\infty)$ and $\alpha\in (0,1]$. If $E\subseteq X$ is such that $C_{\alpha ,p}(E)=0$, then $\mathcal{H}^{s}(E)=0$ for all $s>n-\alpha p$.
\end{lem}

\section{Tangential convergence in the Dirichlet problem -- Proofs of Theorems~\ref{intro_main_thm_weak_tangential_contact} and~\ref{intro_main_thm_weak_exp_contact}}\label{section_main_section_weak_type_bounds}
With the preliminary material of the previous sections at our disposal, we are now in a position to go back to the main topic of this paper and prove Theorems~\ref{intro_main_thm_weak_tangential_contact} and~\ref{intro_main_thm_weak_exp_contact}.
Throughout this section, we fix an integer $n\geq 1$ and a connected open subset $\Omega\subsetneq \R^{1+n}$ satisfying Assumptions 1, 2 and 3 stated at the start of~Section~\ref{subsection_intro_domain_and_elliptic_pde}. In Sections~\ref{subsection_prelmiinaries_elliptic_pdes} and~\ref{susbection_preliminaries_Lp_dirichlet_elliptic_measure}, we collect some preliminaries on elliptic PDEs and the $\El{p}$ Dirichlet problem, and we establish the pointwise estimate on solutions~\eqref{intro_pointwise_estimate_solution_around_touching_point} which will be the starting point of the proofs of Theorems~\ref{intro_main_thm_weak_tangential_contact} and~\ref{intro_main_thm_weak_exp_contact} in Sections~\ref{subsection_proof_thm_weak_tangential_finite} and~\ref{subsection_proof_thm_weak_tangential_exp}, respectively. Before we can turn to these we need some important $\El{p}$ bounds on mitigated tangential maximal functions, which we state and prove in Section~\ref{subsection_Lp_bounds_mitigated_tangential_max_ftcs}.
\subsection{Preliminaries on elliptic PDEs}\label{subsection_prelmiinaries_elliptic_pdes}
We let $A:\Omega\to \R^{(1+n)\times (1+n)}$ be a matrix of measurable, real-valued functions on $\Omega$ satisfying the boundedness and ellipticity conditions~\eqref{intro_boundedness aanndd ellipticity conditions}, and we consider the corresponding elliptic operator $L=-\dvg(A\nabla)$ as in~\eqref{intro formal elliptic equation in divergence form}.
It follows from the classical De Giorgi--Nash--Moser estimates that any solution $u\in\mathrm{W}^{1,2}_{\loc}(\Omega)$ to the equation $Lu=0$ (in the sense of~\eqref{intro_weak_solutions_defintion}) has a locally bounded and Hölder continuous representative, such that
\begin{equation*}\label{local boundedness solutions DGNM}
    \sup_{X\in B}\abs{u(X)}\lesssim \left(\dashint_{2B}\abs{u(Z)}^{2}\dd Z\right)^{1/2},
\end{equation*}
and there exists $\alpha\in (0,1]$ such that 
\begin{equation*}
    \abs{u(X)-u(Y)}\lesssim \left(\frac{\abs{X-Y}}{r}\right)^{\alpha}\left(\dashint_{2B}\abs{u(Z)}^{2}\dd Z\right)^{1/2}\quad \textup{ for every }X,Y\in B,
\end{equation*}
for all balls $B$ of radius $r>0$ such that $2B\subseteq \Omega$, where $\alpha$ and the implicit constants only depend on $n$ and ellipticity. These estimates follows from the following classical result, which holds for any open subset $\Omega\subseteq \R^{1+n}$ (see, e.g., \cite[Theorem~6.2]{HKM_Nonlinear_potential_theory_degenerate_elliptic_equations}).
\begin{lem}[Harnack's inequality]\label{Harnacks_inequality}
    Let $u$ be a non-negative weak solution to $Lu=0$ in $\Omega$ and let $\delta>1$. There exists a constant $C>0$, depending only on $n$, $\delta$ and ellipticity, such that for any ball (or cube) $B\subset \Omega$ such that $\delta B\subseteq\Omega$, it holds that 
    \[
    \sup_{X\in B}u(X)\leq C \inf_{X\in B}u(X).
    \]
\end{lem}
We also have the following boundary version of the Hölder continuity of solutions, which holds for any open subset $\Omega\subsetneq \R^{1+n}$ with $n$-ADr boundary (see, e.g., \cite[Chapter 6]{HKM_Nonlinear_potential_theory_degenerate_elliptic_equations}).
\begin{lem}\label{lemma_boundary_holder_regularity_n_ADR}
Let $x\in\partial\Omega$ and $0<r<\diam{\Omega}$. Let $u$ be a non-negative weak solution to $Lu=0$ in $B(x, 2r)\cap\Omega$, continuous on $B(x,2r)\cap\clos{\Omega}$, and which vanishes on the surface ball $\Delta(x,2r)=B(x,2r)\cap\partial\Omega$. There exist $\alpha_{L}\in (0,1]$ and $C>0$, which depend only on $n$, the $n$-ADr constant, and ellipticity, such that 
    \begin{equation*}
        u(X)\leq C\left(\frac{\dist(X,\partial\Omega)}{r}\right)^{\alpha_{L}}\frac{1}{\meas{B(x,2r)}}\int_{B(x,2r)\cap\Omega}u(Y)\dd Y, \quad\textup{ for all }X\in B(x,r)\cap\Omega.
    \end{equation*}
\end{lem}

The $n$-Ahlfors--David regularity of $\partial\Omega$ implies that $\Omega$ satisfies the so-called capacity density condition, hence every point $x\in\partial\Omega$ is Wiener regular (see, e.g., \cite[Section~3]{Zhao_BMO_solvability_unif_domains_2018}). Hence, as explained in the introduction, there is a family of probability measures $\{\omega^{X}_{L}\}_{X\in\Omega}$ on $\partial\Omega$, called the $L$-elliptic measures, such that for any $f\in \mathrm{C}_{c}(\partial\Omega)$, the function $u_{f}:\Omega\to\R$ defined by
\begin{equation}\label{harmonic measure construction of solution to dirichlet}
    u_{f}(X)=\int_{\partial\Omega}f(y)\dd\omega_{L}^{X}(y)\quad \textup{ for all }X\in\Omega,
\end{equation}
is the unique bounded solution (or vanishing at infinity, if $\diam{\Omega}=\infty$) to the classical Dirichlet problem for $L$ in $\Omega$, i.e., it satisfies $u_{f}\in\mathrm{W}^{1,2}_{\loc}(\Omega)\cap \mathrm{C}(\clos{\Omega})$, $Lu_{f}=0$ and $u_{f}|_{\partial\Omega}=f$. 

The following result is due to Bourgain, see~\cite[Lemma~1]{Bourgain_Hausdorff_dimension_harmonic_measure_87}. An alternative proof using capacitary estimates can be found, e.g., in~\cite[Lemma~11.21]{HKM_Nonlinear_potential_theory_degenerate_elliptic_equations} or~\cite[Lemma~12.4]{TolsaPratsHarmonic}. It holds for any open subset $\Omega\subseteq \R^{1+n}$ with $n$-ADr boundary.
\begin{lem}\label{lemma_bourgain_lower_bound}
There exists $c\in (0,1)$, depending only on $n$, Ahlfors--David regularity and ellipticity, such that for every $x\in\partial\Omega$ and every $r\in (0,\diam{\partial\Omega}]$ it holds $\omega_{L}^{Y}(\Delta(x,r))\geq c$ for every $Y\in \Omega\cap B(x,r/2)$.
\end{lem}
Of course, the result also holds if $\diam{\partial\Omega}<\infty$ and $r>\diam{\Omega}$, because then $\Delta(x,r)\supseteq \partial\Omega$ and $\omega^{Y}_{L}$ is a probability measure on $\partial\Omega$ for every $Y\in\Omega$.
This result has the following corollary which, as pointed out in ~\cite{Hofmann_harmonic_measure_survey_2019}, follows from a Harnack chain argument (i.e. using Lemma~\ref{Harnacks_inequality}).
\begin{cor}\label{cor_bourgain_lower_bound_touching_points_balls}
    Let $X\in\Omega$, and let $\hat{x}\in\partial\Omega$ be an arbitrary touching point for $X$. For any $\theta>0$ there exists $c_{\theta}\in (0,1)$, depending only on  $n$, $\theta$, Ahlfors--David regularity and ellipticity, such that $\omega_{L}^{X}(\Delta(\hat{x} , \theta\delta(X)))\geq c_{\theta}$. 
\end{cor}
\subsection{The $\El{p}$ Dirichlet problem and $L$-elliptic measure}\label{susbection_preliminaries_Lp_dirichlet_elliptic_measure}
Recall from~\eqref{intro_equation_solvablity_dirichlet_problem_definition} in the introduction that, given $p\in(1,\infty)$, the $\El{p}$ Dirichlet problem $(\mathcal{D})_{p}^{L}$ is said to be \emph{solvable} if there exists $C>0$ such that for all $f\in \mathrm{C}_{c}(\partial\Omega)$, the corresponding solution $u_{f}$ given by~\eqref{harmonic measure construction of solution to dirichlet} satisfies the non-tangential maximal function estimate 
\begin{equation}\label{equation_solvablity_dirichlet_problem_definition}
    \norm{N_{*,\theta}u_{f}}_{\El{p}(\partial\Omega)}\leq C\norm{f}_{\El{p}(\partial\Omega)},
\end{equation}
where we recall that the non-tangential maximal function $N_{*,\theta}u$ is defined in~\eqref{intro_definition_nontangential_maximal_functoin}.

We have the following simple observation. We follow and simplify the argument of the proof of~\cite[Proposition~2]{Hofmann_harmonic_measure_survey_2019}.
\begin{lem}\label{lemma_Lp_dirichlet_solvable_implies_poisson_kernel_globally_Lq}
    Let $p\in (1,\infty)$. If the $\El{p}$ Dirichlet problem $(\mathcal{D})^{L}_{p}$ is solvable, then the $L$-elliptic measure $\omega_{L}$ is absolutely continuous with respect to $\sigma$, and the Poisson kernel $k_{L}^{X}:=\dd \omega_{L}^{X}/\dd\sigma$ belongs to $\El{q}(\partial\Omega,\sigma)$ for every $X\in\Omega$, with $\smallnorm{k_{L}^{X}}_{\El{q}(\partial\Omega)}\lesssim \delta(X)^{-\frac{n}{p}}$, where $\frac{1}{p}+\frac{1}{q}=1$.
\end{lem}
\begin{proof}
Suppose that $(\mathcal{D})^{L}_{p}$ is solvable. Let us fix $X\in\Omega$ and $f\in \mathrm{C}_{c}(\partial\Omega)$. Pick arbitrarily some touching point $\hat{x}\in\partial\Omega$ such that $\abs{X-\hat{x}}=\delta(X)$. It follows from the triangle inequality that $X\in\Gamma_{\theta}(y)$ for every $y\in\Delta(\hat{x} , \theta\delta(X))$. Hence, for any such $y$ we have
    \begin{equation*}
        \abs{u_{f}(X)}\leq \sup_{Y\in \Gamma_{\theta}(y)}\abs{u_{f}(Y)}=N_{*,\theta}u_{f}(y).
    \end{equation*}
    Averaging over all $y\in\Delta(\hat{x} , \theta\delta(X))$, using Hölder's inequality, $n$-Ahlfors--David regularity and the assumption~\eqref{equation_solvablity_dirichlet_problem_definition}, we obtain
    \begin{align*}
        \abs{\int_{\partial\Omega}f(y)\dd\omega_{L}^{X}(y)}&=\abs{u_{f}(X)}\leq \dashint_{\Delta(\hat{x} , \theta\delta(X))}N_{*,\theta}u_{f}(y)\dd\sigma(y)\leq \left(\dashint_{\Delta(\hat{x} , \theta\delta(X))}N_{*,\theta}u_{f}(y)^{p}\dd\sigma(y)\right)^{1/p}\\
        &\leq \sigma(\Delta(\hat{x} ,\theta\delta(X)))^{-1/p}\norm{N_{*,\theta}u_{f}}_{\El{p}(\partial\Omega)}\\
        &\lesssim \delta(X)^{-\frac{n}{p}}\norm{N_{*,\theta}u_{f}}_{\El{p}(\partial\Omega)}\lesssim \delta(X)^{-\frac{n}{p}}\norm{f}_{\El{p}(\partial\Omega)}.
    \end{align*}
Since $f\in \mathrm{C}_{c}(\partial\Omega)$ was arbitrary, the conclusion follows from the density of $\mathrm{C}_{c}(\partial\Omega)$ in $\El{p}(\partial\Omega)$ (see, e.g., \cite[Proposition~7.4.3]{Cohn_measure_theory}) and elementary functional analysis (see, e.g., \cite[Theorem~4.5.1]{Cohn_measure_theory}).
\end{proof}
The following result is classical and shows how the assumption of solvability of the $\El{p}$ Dirichlet problem $(\mathcal{D})^{L}_{p}$ translates in terms of the concrete Dirichlet problem~\eqref{intro_classical_Lp_Dirichlet_problem_statement} for $\El{p}$ boundary data. We do not reproduce the proof which is a classical approximation argument (see, e.g., \cite[Theorem~1.7.7]{Kenig_cbms_1994}).
\begin{lem}\label{lemma_solvability_implies_unique_integral_representation_solution_Lp_bdry_data}
    Let $p\in (1,\infty)$ and suppose that the $\El{p}$ Dirichlet problem $(\mathcal{D})^{L}_{p}$ is solvable in the sense of~\eqref{equation_solvablity_dirichlet_problem_definition}. Then, for any $f\in\El{p}(\partial\Omega)$ there exists a solution $u_{f}\in\mathrm{W}^{1,2}_{\loc}(\Omega)\cap \mathrm{C}(\Omega)$ to the $\El{p}$ Dirichlet problem~\eqref{intro_classical_Lp_Dirichlet_problem_statement}. Moreover, the solution $u_{f}$ is given by
    \begin{equation}\label{definition_unique_solution_by_integral_against_Poisson_kernel}
        u_{f}(X)=\int_{\partial\Omega}f(y)\dd\omega_{L}^{X}(y)=\int_{\partial\Omega}f(y)k_{L}^{X}(y)\dd\sigma(y),\quad \textup{ for all }X\in\Omega.
    \end{equation}
\end{lem}

The following equivalence result is well-known. A proof of the implication (b)$\implies$ (c) can be found in~\cite[Proposition~2.20]{MPT_poisson_dirichlet_2025}, while the implication (c)$\implies$(b) is proved in~\cite[Proposition~4.1]{HL_BMO_absolute_continuity_harmonic_measure}. For the purpose of this paper we will however have to reprove the latter implication in Lemma~\ref{lemma_classical_estimate_touching_points} and Remark~\ref{remark_nontangential_maximal_function_bound_pointwise} below. The equivalence (a)$\iff$ (c) is a well-known result in the theory of weights (see, e.g., \cite[Theorem~3.1]{KKM_Weak_A_infty_characterisation_2022}).
\begin{thm}\label{thm_equivalence_Lp_solvability_dirichlet_harmonic_measure} 
The following properties are equivalent:
    \begin{enumerate}[label=\emph{(\alph*)}]
        \item  $L$-elliptic measure $\omega_{L}$ is locally in weak-$A_{\infty}$ on $\partial\Omega$, in the sense that there are $C>0$ and $s>0$ such that for every ball $B=B(x,r)$ of radius $0<r<2\diam{\partial\Omega}$ and centred at $x\in\partial\Omega$, if $\Delta=B\cap \partial\Omega$ is the associated surface ball, it holds that
    \begin{equation*}
        \omega_{L}^{X}(E)\leq C \left(\frac{\sigma(E)}{\sigma(\Delta)}\right)^{s}\omega_{L}^{X}(8\Delta)\quad\textup{ for all }X\in\Omega\setminus 2B\textup{ and every Borel subset }E\subset \Delta.
    \end{equation*}
        \item There exists $p\in(1,\infty)$ such that the $\El{p}$ Dirichlet problem $(\mathcal{D})^{L}_{p}$ is solvable.
        \item The $L$-elliptic measure $\omega_{L}$ is absolutely continuous with respect to $\sigma$, and there exists $q\in (1,\infty)$ such that for every ball $B\subset \R^{1+n}$ centred at $\partial\Omega$ such that $\diam{B}< 2\diam{\partial\Omega}$, and corresponding surface ball $\Delta=B\cap\partial\Omega$, it holds that 
        \begin{equation}\label{reverse_holder_estimate_poisson_kernel}
            \left(\dashint_{\Delta} k_{L}^{X}(y)^{q}\dd\sigma(y)\right)^{1/q}\lesssim \frac{\omega_{L}^{X}(8\Delta)}{\sigma(\Delta)},\quad \textup{ for all }X\in\Omega\setminus 2B.
        \end{equation}
    \end{enumerate}
Moreover, in the equivalence between \emph{(b)} and \emph{(c)} it holds that $\frac{1}{p}+\frac{1}{q}=1$. 
\end{thm}

Let us now prove the fundamental estimate~\eqref{intro_pointwise_estimate_solution_around_touching_point} which, as stated in the introduction, is the starting point for the proofs of Theorems~\ref{intro_main_thm_weak_tangential_contact} and~\ref{intro_main_thm_weak_exp_contact}. We state and prove this estimate in Lemma~\ref{lemma_classical_estimate_touching_points}. As we shall see in Remark~\ref{remark_nontangential_maximal_function_bound_pointwise}, in fact it establishes the implication (c)$\implies$(b) in Theorem~\ref{thm_equivalence_Lp_solvability_dirichlet_harmonic_measure}.
In order to streamline the proof of Lemma~\ref{lemma_classical_estimate_touching_points} below, we require the following elementary lemma, which is an application of Vitali's covering lemma (see, for example, \cite[Lemma~2.1]{KKM_Weak_A_infty_characterisation_2022} for some details).
\begin{lem}\label{lemma_covering_balls_adr}
    Let $(X,d,\mu)$ be a $n$-Ahlfors--David regular metric measure space. Let $A\subseteq X$ be a ball of radius $r>0$, or an annulus of the form $A=\Delta(x_{0},r)\setminus \Delta(x_{0},ar)$ for some $a\in (0,1)$ and $x_{0}\in X$. For any $\delta>0$, there exists a natural integer $N\geq 1$, depending only on $\delta$ and $n$-Ahlfors--David regularity, and points $\set{x_{i}}_{i=1}^{N}\subset A$, such that $A\subseteq \cup_{i=1}^{N}\Delta(x_i ,\delta r)$.  
\end{lem}

We can now turn to the main result of this section. The proof presented here follows that of~\cite[Proposition~4.1]{HL_BMO_absolute_continuity_harmonic_measure}.
\begin{lem}\label{lemma_classical_estimate_touching_points}
    Let $p>1$ be such that the $\El{p}$ Dirichlet problem $(\mathcal{D})^{L}_{p}$ is solvable. Then there exist $p_{0}\in (1,p)$ such that for every $f\in \El{p}(\partial\Omega)$, if $X\in\Omega$ and $\hat{x}\in\partial\Omega$ are such that $\abs{\hat{x}-X}=\delta(X)$ (i.e. $\hat{x}$ is a touching point for $X$), then
    \begin{equation}\label{estimate_solution_from_touching_points}
        \abs{u_{f}(X)}\lesssim \sum_{k\geq 0}2^{-k\alpha_{L}}\left(\dashint_{\Delta(\hat{x} , 2^{k+2}\delta(X))}\abs{f(y)}^{p_{0}}\dd\sigma(y)\right)^{1/p_{0}},
    \end{equation}
    where $\alpha_{L}>0$ is the constant from Lemma~\ref{lemma_boundary_holder_regularity_n_ADR} and $u_{f}$ is the solution from~\eqref{definition_unique_solution_by_integral_against_Poisson_kernel}.
\end{lem}
\begin{proof}
Let $q\in (1,\infty)$ such that $\frac{1}{p}+\frac{1}{q}=1$. Theorem~\ref{thm_equivalence_Lp_solvability_dirichlet_harmonic_measure} shows that $L$-elliptic measure $\omega_{L}$ is absolutely continuous with respect to $\sigma$, and the Poisson kernels $k_{L}^{X}=\dd \omega_{L}^{X}/\dd\sigma$ satisfy the weak reverse Hölder inequality in~\eqref{reverse_holder_estimate_poisson_kernel}. A classical argument based on the local version of Gehring's lemma (see, e.g., \cite[Theorem~3.22]{BjornBjorn_nonlinear_potential_theory_2011}) shows that this reverse Hölder inequality self-improves, so that in fact there exists some $q_{0}>q$, which only depends on $q$, $n$, ellipticity and $n$-ADr, such that for every ball $B\subset \R^{1+n}$ centred at $\partial\Omega$ such that $\diam{B}< 2\diam{\partial\Omega}$, and corresponding surface ball $\Delta=B\cap\partial\Omega$, it holds that 
        \begin{equation}\label{self_improvement_reverse_holder_poisson_kernel}
            \left(\dashint_{\Delta} k_{L}^{X}(y)^{q_0}\dd\sigma(y)\right)^{1/q_0}\lesssim \frac{\omega_{L}^{X}(8\Delta)}{\sigma(\Delta)},\quad \textup{ for all }X\in\Omega\setminus 2B.
        \end{equation}

Let $p_{0}<p$ be defined by $\frac{1}{p_{0}}+\frac{1}{q_{0}}=1$, and let us prove the estimate~\eqref{estimate_solution_from_touching_points}.
Clearly we can reduce to the case of some non-negative $f\in \mathrm{C}_{c}(\partial\Omega)\subset \El{p}(\partial\Omega)$. Let $X\in \Omega$ be fixed, and let $\hat{x}\in\partial\Omega$ be a touching point for $X$. Let us also write $s=\delta(X)=\dist(X,\partial\Omega)>0$. We can construct a continuous partition of unity $\set{\varphi_{k}}_{k\geq 0}$ on $\partial\Omega$ such that $\varphi_{k}\in \mathrm{C}(\partial\Omega)$ and $0\leq \varphi_{k}\leq 1$ for every $k\geq 0$, $\sum_{k\geq 0}\varphi_{k}=1$ pointwise everywhere on $\partial\Omega$, and
    \begin{equation*}
        \supp{\varphi_{0}}\subseteq \Delta(\hat{x} , 4s)\textup{ and }\supp{\varphi_{k}}\subseteq \Delta(\hat{x} , 2^{k+2}s)\setminus \Delta(\hat{x} , 2^{k}s)\textup{ for every }k\geq 1.
    \end{equation*}
    For every $k\geq 0$, we let $f_{k}=f\varphi_{k}$, so that $f=\sum_{k\geq 0}f_{k}$ and, by linearity, $u_{f}=\sum_{k\geq 0}u_{f_{k}}$. Note that the sum contains in fact only finitely many non-zero terms since $f$ has compact support. We start by estimating $u_{f_{0}}(X)$. By Lemma~\ref{lemma_covering_balls_adr} we may find some integer $N\geq 1$, depending only on dimension and $n$-Ahlfors--David regularity, and points $\set{x_{i}}_{i=1}^{N}\subset \Delta(\hat{x} , 4s)$ such that 
    \begin{equation*}
        \Delta(\hat{x} , 4s)\subseteq \bigcup_{i=1}^{N}\Delta\left(x_{i} , s/2\right),
    \end{equation*}
Observe that $X\in \Omega\setminus 2B\left(x_{i} , s/2\right)$ for every $i\in\set{1,\ldots, N}$, and it therefore follows from~\eqref{self_improvement_reverse_holder_poisson_kernel} and $n$-Ahlfors--David regularity that 
    \begin{align*}
        \left(\dashint_{\Delta(\hat{x} ,4s)} k_{L}^{X}(y)^{q_0}\dd\sigma(y)\right)^{1/q_0}&\lesssim \sum_{i=1}^{N} \left(\dashint_{\Delta\left(x_{i} , s/2\right)} k_{L}^{X}(y)^{q_0}\dd\sigma(y)\right)^{1/q_0}\\
        &\lesssim \sum_{i=1}^{N}\sigma\left(\Delta\left(x_{i} , s/2\right)\right)^{-1}\lesssim \sigma(\Delta(\hat{x} ,4s))^{-1}.
    \end{align*}
Then Hölder's inequality yields
\begin{align}
\begin{split}\label{estimate_u_f_0}
    u_{f_0}(X)&=\int_{\partial\Omega}f_{0}(y)\dd\omega_{L}^{X}(y) = \int_{\partial\Omega}f_{0}(y)k_{L}^{X}(y)\dd\sigma(y)\\
    &\leq \sigma(\Delta(\hat{x} ,4s))\left(\dashint_{\Delta(\hat{x} ,4s)}f(y)^{p_0}\dd\sigma(y)\right)^{1/p_{0}}\left(\dashint_{\Delta(\hat{x} ,4s)} k_{L}^{X}(y)^{q_0}\dd\sigma(y)\right)^{1/q_0}\\
    &\lesssim \left(\dashint_{\Delta(\hat{x} ,4s)}f(y)^{p_0}\dd\sigma(y)\right)^{1/p_{0}}.
\end{split}
\end{align}
In the exact same way, using that $\supp{f_{1}}\subseteq \Delta(\hat{x} , 8s)$ and $\supp{f_{2}}\subseteq \Delta(\hat{x} , 16s)$ we obtain that 
\begin{equation}\label{estimate_u_f_1_and_u_f_2}
u_{f_{1}}(X)\lesssim \left(\dashint_{\Delta(\hat{x} ,8s)}f(y)^{p_0}\dd\sigma(y)\right)^{1/p_{0}} \textup{ and }u_{f_{2}}(X)\lesssim \left(\dashint_{\Delta(\hat{x} ,16s)}f(y)^{p_0}\dd\sigma(y)\right)^{1/p_{0}}.
\end{equation}

We now fix $k\geq 3$ and treat $u_{f_{k}}(X)$. Since $\supp{f_{k}}\subseteq \Delta(\hat{x} , 2^{k+2}s)\setminus \Delta(\hat{x} , 2^{k}s)$ and $f_{k}\geq 0$, $u_{f_{k}}\in \mathrm{W}_{\loc}^{1,2}(\Omega)\cap \mathrm{C}(\clos{\Omega})$ is a non-negative solution to $Lu_{f_k}=0$ in $\Omega$, which vanishes continuously on the surface ball $\Delta(\hat{x} , 2^{k-1}s)$, and it follows from Lemma~\ref{lemma_boundary_holder_regularity_n_ADR} that 
\begin{equation}\label{first_estimate_boundary_holder_continuity}
    u_{f_{k}}(Y)\lesssim \left(\frac{\delta(Y)}{2^{k-2}s}\right)^{\alpha_{L}}\frac{1}{\meas{B(\hat{x} , 2^{k-1}s)}}\int_{B(\hat{x} , 2^{k-1}s)\cap\Omega}u_{f_{k}}(Z)\dd Z\quad \textup{ for all }Y\in B(\hat{x} , 2^{k-2}s)\cap\Omega.
\end{equation}
Note that $X\in B(\hat{x} , 2^{k-2}s)\cap \Omega$ since $k\geq 3$, hence the estimate~\eqref{first_estimate_boundary_holder_continuity} applies with $Y=X$, and we obtain
\begin{equation}\label{second_estimate_boundary_holder_continuity}
    u_{f_{k}}(X)\lesssim 2^{-k\alpha_{L}}\frac{1}{\meas{B(\hat{x} , 2^{k-1}s)}}\int_{B(\hat{x} , 2^{k-1}s)\cap\Omega}u_{f_{k}}(Z)\dd Z.
\end{equation}
In the absence of a suitable boundary Harnack inequality, we rely on a Whitney decomposition of $\Omega$. We can find a constant $c^{*}>1$ and a collection $\mathcal{W}:=\set{Q_{i}}_{i\geq 1}$ of closed cubes with pairwise disjoint interiors, such that $\Omega=\bigcup_{i\geq 1}Q_{i}$, $\diam{Q_{i}}\leq \dist(Q_{i},\partial\Omega)\leq 4\diam{Q_{i}}$ and $c^{*}Q_{i}\subseteq \Omega$ for all $i\geq 1$. Let us consider the collection
\begin{equation*}
    \mathcal{W}_{k}=\set{Q\in\mathcal{W} : Q\cap B(\hat{x} , 2^{k-1}s)\neq\emptyset},
\end{equation*}
and, for each cube $Q\in \mathcal{W}_{k}$, let us pick some point $X_{Q}\in Q\cap B(\hat{x} , 2^{k-1}s)$ arbitrarily.
Observe that $\cup_{Q\in\mathcal{W}_{k}}Q\subseteq B(\hat{x} , 2^{k}s)$. Indeed, if $Y\in Q$ for some $Q\in\mathcal{W}_{k}$, then since $\abs{Y-X_{Q}}\leq \diam{Q}\leq \dist(Q,\partial\Omega)\leq \abs{X_{Q}-\hat{x}}$ we get
\begin{align*}
    \abs{Y-\hat{x}}\leq \abs{Y-X_{Q}} + \abs{X_{Q}-\hat{x}}\leq 2\abs{X_{Q} - \hat{x}}<2^{k}s.
\end{align*}
Using Lemma~\ref{lemma_covering_balls_adr} again, we can find some integer $N\geq 1$, depending only on dimension and $n$-Ahlfors--David regularity, and some points $\set{x_{i}}_{i=1}^{N}\in R_{k}$ such that 
\begin{equation*}
    R_{k}:=\Delta(\hat{x} , 2^{k+2}s)\setminus \Delta(\hat{x} , 2^{k}s)\subseteq \bigcup_{i=1}^{N} \Delta\left(x_{i} , \frac{2^{k}s}{4}\right)=:\bigcup_{i=1}^{N} \Delta_{i}.
\end{equation*}
Since, by the triangle inequality, $\cup_{i=1}^{N}B(x_{i} , 2^{k-1}s)\subseteq \R^{1+n}\setminus B(\hat{x} , 2^{k-1}s)$, this means that for any cube $Q\in\mathcal{W}_{k}$ it holds that 
\[
X_{Q}\in B(\hat{x} , 2^{k-1}s)\subseteq \R^{1+n}\setminus 2B\left(x_{i} , \frac{2^{k}s}{4}\right) \textup{ for all }i\in\set{1,\ldots , N}.
\]
As a consequence, for any cube $Q\in\mathcal{W}_{k}$ we may use~\eqref{self_improvement_reverse_holder_poisson_kernel} and $n$-Ahlfors--David regularity to obtain
\begin{align*}
    \left(\int_{R_{k}} k_{L}^{X_{Q}}(y)^{q_0}\dd\sigma(y)\right)^{1/q_0}&\leq  \sum_{i=1}^{N}\left(\int_{\Delta_{i}} k_{L}^{X_{Q}}(y)^{q_0}\dd\sigma(y)\right)^{1/q_0}\\
    &\lesssim \sum_{i=1}^{N} \sigma(\Delta_{i})^{\frac{1}{q_0}-1}\lesssim \sigma(\Delta(\hat{x} , 2^{k+2}s))^{-\frac{1}{p_{0}}}.
\end{align*}
Consequently, since $\supp{f_{k}}\subseteq R_{k}$, this implies that
\begin{align}
\begin{split}\label{estimate_solution_on_whitney_points}
    u_{f_{k}}(X_{Q})&=\int_{\partial\Omega}f_{k}(y)k_{L}^{X_{Q}}(y)\dd\sigma(y)\leq \left(\int_{R_{k}}f_{k}(y)^{p_{0}}\dd\sigma(y)\right)^{1/p_{0}}\left(\int_{R_{k}} k_{L}^{X_{Q}}(y)^{q_0}\dd\sigma(y)\right)^{1/q_0}\\
    &\lesssim \left(\dashint_{\Delta(\hat{x} , 2^{k+2}s)}f(y)^{p_{0}}\dd\sigma(y)\right)^{1/p_{0}}.
    \end{split}
\end{align}
Going back to~\eqref{second_estimate_boundary_holder_continuity}, applying Harnack's inequality (Lemma~\ref{Harnacks_inequality}) in each cube $Q\in\mathcal{W}_{k}$ and the estimate~\eqref{estimate_solution_on_whitney_points}, this implies that
\begin{align*}
    u_{f_{k}}(X)&\lesssim 2^{-k\alpha_{L}}\frac{1}{\meas{B(\hat{x} , 2^{k-1}s)}}\int_{B(\hat{x} , 2^{k-1}s)\cap\Omega}u_{f_{k}}(Z)\dd Z\\
    &\leq 2^{-k\alpha_{L}}\frac{1}{\meas{B(\hat{x} , 2^{k-1}s)}}\sum_{Q\in\mathcal{W}_{k}}\int_{Q}u_{f_{k}}(Z)\dd Z\lesssim 2^{-k\alpha_{L}}\frac{1}{\meas{B(\hat{x} , 2^{k-1}s)}}\sum_{Q\in\mathcal{W}_{k}}\meas{Q}u_{f_{k}}(X_{Q})\\
    &\lesssim 2^{-k\alpha_{L}}\frac{1}{\meas{B(\hat{x} , 2^{k-1}s)}}\bigg|\bigcup_{Q\in\mathcal{W}_{k}}Q\bigg|\left(\dashint_{\Delta(\hat{x} , 2^{k+2}s)}f(y)^{p_{0}}\dd\sigma(y)\right)^{1/p_{0}}\\
    &\lesssim 2^{-k\alpha_{L}}\left(\dashint_{\Delta(\hat{x} , 2^{k+2}s)}f(y)^{p_{0}}\dd\sigma(y)\right)^{1/p_{0}},
\end{align*}
where we have also applied the observation made above that $\cup_{Q\in\mathcal{W}_{k}}Q\subseteq B(\hat{x} , 2^{k}s)$ to obtain the last inequality. Since this holds for arbitrary $k\geq 3$, we may combine with~\eqref{estimate_u_f_0} and~\eqref{estimate_u_f_1_and_u_f_2} to obtain
\begin{equation*}\label{conlusion_estimate_for_nonnegtaive_continuous_compact_function}
    u_{f}(X)=\sum_{k\geq 0}u_{f_{k}}(X)\lesssim \sum_{k\geq 0}2^{-k\alpha_{L}}\left(\dashint_{\Delta(\hat{x} , 2^{k+2}s)}f(y)^{p_{0}}\dd\sigma(y)\right)^{1/p_{0}}.\qedhere
\end{equation*}
\end{proof}

\begin{rem}\label{remark_nontangential_maximal_function_bound_pointwise} We note that Lemma~\ref{lemma_classical_estimate_touching_points} implies the non-tangential maximal function estimate~\eqref{equation_solvablity_dirichlet_problem_definition} and therefore establishes the implication (c)$\implies$(b) in Theorem~\ref{thm_equivalence_Lp_solvability_dirichlet_harmonic_measure}. Indeed, if $x_{0}\in\partial\Omega$ and $\theta>0$ are fixed, then for any $X\in\Gamma_{\theta}(x_0)$ and touching point $\hat{x}\in\partial\Omega$ for $X$ we have 
\begin{equation*}
\abs{\hat{x} - x_0}\leq \abs{\hat{x} - X} + \abs{X-x_0}<\delta(X) + (1+\theta)\delta(X)= (2+\theta)\delta(X),
\end{equation*}
hence $\Delta(\hat{x} , 2^{j+2}\delta(X))\subseteq \Delta(x_0, (3+\theta)2^{j+2}\delta(X))$ for every $j\geq 0$. For $f\in \mathrm{C}_{c}(\partial\Omega)$, it follows from Lemma~\ref{lemma_classical_estimate_touching_points} and $n$-Ahlfors--David regularity that
    \begin{align*}
        \abs{u_{f}(X)}&\lesssim \sum_{j\geq 0}2^{-j\alpha_{L}}\left(\dashint_{\Delta(\hat{x} , 2^{j+2}\delta(X))}\abs{f(y)}^{p_{0}}\dd\sigma(y)\right)^{1/p_{0}}\\
        &\lesssim \sum_{j\geq 0}2^{-j\alpha_{L}}\left(\dashint_{\Delta(x_0 , (3+\theta)2^{j+2}\delta(X))}\abs{f(y)}^{p_{0}}\dd\sigma(y)\right)^{1/p_{0}}\lesssim M_{p_0}f(x_0).
    \end{align*}
Hence $N_{*,\theta}u_{f}(x_0)\lesssim M_{p_0}f(x_0)$ for all $x_0\in\partial\Omega$. Since $p>p_0$ it follows from the maximal theorem~\eqref{equ_strong_Lp_bound_maximal_theorem} that $\norm{N_{*,\theta}u_{f}}_{\El{p}}\lesssim \norm{f}_{\El{p}}$.
\end{rem}

\subsection{Tent spaces and mitigated tangential maximal functions}\label{subsection_Lp_bounds_mitigated_tangential_max_ftcs}
This section is concerned with the last fundamental ingredient needed for the proofs of Theorems~\ref{intro_main_thm_weak_tangential_contact} and~\ref{intro_main_thm_weak_exp_contact}, namely Theorem~\ref{thm_domination_mitigated_tagential_max_by_nontangential_max} below. It provides $\El{p}$ bounds on mitigated tangential maximal functions which naturally appear when applying a Poincaré-type inequality to the terms on the right-hand side of~\eqref{estimate_solution_from_touching_points}.
In the interest of generality, in this section we let $(X,d,\mu)$ be a $n$-Ahlfors--David regular metric measure space for some $n>0$ (see Section~\ref{subsection_notation_ADR_metric_spaces}).

The generalised half-space associated with $X$ is the set $X^{+}=(0,\infty)\times X$, equipped with the product topology and the product measure $\frac{\dd t\dd\mu}{t}$. For every $x\in X$, we define the cone $\tilde{\Gamma}(x)$ of unit aperture with vertex at $x$ by 
\[\widetilde{\Gamma}(x)=\{(s,y)\in X^{+} : d(x,y)<s\}.\] 
For measurable and \emph{everywhere defined} functions $F: X^{+}\to\clos{\R}$, we define the corresponding non-tangential maximal function
\begin{equation}\label{defintiion_nontangential_max_function_generalised_half_space}
    \widetilde{N}_{*}F(x_0)=\sup_{(t,x)\in \widetilde{\Gamma}(x_0)}\abs{F(t,x)}\quad \textup{ for all }x_{0}\in X.
\end{equation}
The function $\widetilde{N}_{*}F:X\to[0,\infty]$ is lower semicontinuous (see, e.g., \cite[Lemma~1.1]{Amenta_interpolation_tent_spaces_2018}), hence measurable.
Following, for example~\cite[Definition 1.2]{Amenta_interpolation_tent_spaces_2018}, we introduce the following definition. 
\begin{definition}
   For $p>0$, the tent space $\mathrm{T}^{p,\infty}(X)$ is the space of everywhere defined measurable functions $F: X^{+}\to\R$ for which $\widetilde{N}_{*}F\in\El{p}(X)$, equipped with the (quasi-)norm $\norm{F}_{\mathrm{T}^{p,\infty}}:=\smallnorm{\widetilde{N}_{*}F}_{\El{p}}$. 
\end{definition}
For any ball $\Delta\subset X$, the tent with base $\Delta$ is the set 
\begin{equation*}
    T(\Delta)= X^{+}\setminus \left(\bigcup_{x\in X\setminus \Delta}\tilde{\Gamma}(x)\right).
\end{equation*}
Equivalently, $T(\Delta)=\set{(s,y)\in X^{+} : \Delta(y,s)\subseteq \Delta}$. We shall need the following elementary observation.
\begin{lem}\label{lemma_elementary_observations_on_tents}
    Let $\Delta=\Delta(x_0 ,r_0)$ for $x_{0}\in X$ and $r_{0}>0$. If $(t,x)\in T(\Delta)$ for some finite $t\leq \diam{X}$, then $d(x,x_0)<r_0$ and $t\leq C^{2/n}r_0$, where $C\geq 1$ is the Ahlfors--David regularity constant. Furthermore, if $\diam{X}<\infty$ and $(s,y)\in T(\Delta)$ for some $s>\diam{X}$, then $\Delta=X$.
\end{lem}
\begin{proof}
    If $(t,x)\in T(\Delta(x_0,r_0))$, then by definition $\Delta(x,t)\subseteq \Delta(x_0 ,r_0)$, so $x\in \Delta(x_0,r_0)$. Moreover, by $n$-Ahlfors--David regularity we have $C^{-1}t^{n}\leq \mu(\Delta(x,t))\leq \mu(\Delta(x_0,r_0))\leq Cr_{0}^{n}$, and the first assertion follows. The second is trivial. 
\end{proof}
\begin{definition}
    A measurable function $a: X^{+}\to \R$ is called a $\mathrm{T}^{1,\infty}$-atom associated with a ball $\Delta\subseteq X$ if $a$ is supported in the tent $T(\Delta)$ and $\sup_{(t,x)\in X^{+}}\abs{a(t,x)}\leq \mu(\Delta)^{-1}$.
\end{definition}
It is easy to see that any $\mathrm{T}^{1,\infty}$-atom $a$ belongs to the tent space $\mathrm{T}^{1,\infty}$, with $\norm{a}_{\mathrm{T}^{1,\infty}}\leq 1$.
The following atomic decomposition is proved in~\cite[Theorem~1.6]{Amenta_interpolation_tent_spaces_2018} in the more general setting of doubling metric measure spaces. This reference also deals more generally with equivalence classes of measurable functions, and accordingly essential suprema instead of genuine suprema in the definition of the tent spaces $\mathrm{T}^{1,\infty}$. The arguments used therein are, of course, still valid here. 
\begin{prop}\label{prop_atomic_decomposition_tent_space_T1infty}
    A function $F$ belongs to the tent space $\mathrm{T}^{1,\infty}(X)$ if and only if there exist a sequence $\set{a_{k}}_{k\geq 1}$ of $\mathrm{T}^{1,\infty}$-atoms and a sequence $(\lambda_{k})_{k\geq 1}\in\ell^{1}(\N)$ such that $F=\sum_{k\geq 1}\lambda_{k}a_{k}$ with convergence in the $\mathrm{T}^{1,\infty}$-norm. Furthermore, $\norm{F}_{\mathrm{T}^{1,\infty}}\eqsim \inf \sum_{k\geq 1}\abs{\lambda_{k}}$, where the infimum is taken over all decompositions of this form.
\end{prop}
\begin{rem}\label{remark_pointwise_domination_from_tent_norm_convergence}
    In the setting of Proposition~\ref{prop_atomic_decomposition_tent_space_T1infty}, if $F=\sum_{k\geq 1}\lambda_{k}a_{k}$ with convergence in the $\mathrm{T}^{1,\infty}$-norm, then $\abs{F(t,x)}\leq \sum_{k\geq 1}^{\infty}\abs{\lambda_{k}}\abs{a_{k}(t,x)}$ for \emph{every} $(t,x)\in X^{+}$. Indeed, since $\smallnorm{\widetilde{N}_{*}(F - \sum_{k=1}^{M}\lambda_{k}a_{k})}_{\El{1}}\to 0$ as $M\to\infty$, up to extraction of a subsequence we may assume that $\widetilde{N}_{*}(F - \sum_{k=1}^{M}\lambda_{k}a_{k})(x_0)\to 0$ as $M\to\infty$ for every $x_{0}\in X\setminus N$, where $\mu(N)=0$. Hence $\sum_{k=1}^{M}\lambda_{k}a_{k}$ converges uniformly to $F$ on $\widetilde{\Gamma}(x_0)$ as $M\to \infty$, for all $x_{0}\in X\setminus N$. If there existed a point $(t,x)\in X^{+}$ such that $(t,x)\notin \widetilde{\Gamma}(x_0)$ for all $x_{0}\in X\setminus N$, then necessarily $\Delta(x,t)\subseteq N$, which would contradict the fact that $\mu(N)=0$. The claim follows.
\end{rem}

Let us fix a non-decreasing function $\rho:(0,\infty)\to (0,\infty)$ such $t\mapsto \frac{t}{\rho(t)}$ is also non-decreasing on $(0,\infty)$. We define a family of associated approach regions in $X^{+}$ given by 
\begin{equation}\label{notation_approach_region_arbitrary_nondecreasing_function}
    \Gamma^{\rho}(x_0)=\set{(t,x)\in X^{+} : d(x,x_0)<\rho(t)},\quad \textup{ for any }x_{0}\in X.
\end{equation}
For any $p>0$ and measurable function $u: X^{+}\to \clos{\R}$, consider the following maximal function for any integer $j\geq 0$:
\begin{equation}\label{definition_mitigated_tangential_maximal_function_j}
    M_{p, j}^{\rho}u(x_0)=\sup_{\substack{(t,x)\in \Gamma^{\rho}(x_0)\\ 2^{j}t\leq \rho(t)}} \left(\frac{2^{j}t}{\rho(t)}\right)^{n/p}\smallabs{u(2^{j}t , x)},\qquad x_{0}\in X.
\end{equation}
We can now state the main theorem of this subsection.
\begin{thm}\label{thm_domination_mitigated_tagential_max_by_nontangential_max}
    There exists $c>0$, which only depends on $n,p$ and Ahlfors--David regularity, such that for every $u\in\mathrm{T}^{p,\infty}(X)$ and every integer $j\geq 0$ it holds that
    \begin{equation*}
        \smallnorm{M_{p, j}^{\rho}u}_{\El{p}(X)}\leq c\smallnorm{\widetilde{N}_{*}u}_{\El{p}(X)}.
    \end{equation*}
\end{thm}
\begin{proof}
    First observe that we may reduce to the case $p=1$. Indeed, if the claim holds for $\mathrm{T}^{1,\infty}(X)$, then observe that for any $p>0$ and $u\in\mathrm{T}^{p,\infty}(X)$ we have $\abs{u}^{p}\in\mathrm{T}^{1,\infty}(X)$ with 
    \begin{equation*}
        \smallnorm{M_{p, j}^{\rho}u}_{\El{p}(X)} = \smallnorm{M_{1, j}^{\rho}\abs{u}^{p}}_{\El{1}(X)}^{1/p}\leq c^{1/p}\smallnorm{\widetilde{N}_{*}\abs{u}^{p}}_{\El{1}(X)}^{1/p}=c^{1/p}\smallnorm{\widetilde{N}_{*}u}_{\El{p}(X)}
    \end{equation*}
    for every integer $j\geq 0$. For simplicity, let us denote $M_{j}^{\rho}u=M_{1,j}^{\rho}u$, and fix an integer $j\geq 0$. In view of the atomic decomposition of $\mathrm{T}^{1,\infty}(X)$ in Proposition~\ref{prop_atomic_decomposition_tent_space_T1infty}, it will suffice to obtain a uniform bound on $\mathrm{T}^{1,\infty}$-atoms. Let $a:X^{+}\to \R$ be a $\mathrm{T}^{1,\infty}$-atom associated with a ball $\Delta= \Delta(y,r)\subset X$. Let us moreover assume, at first, that $\Delta\neq X$ (in the case when $\diam{X}<\infty$). For any $j\geq 0$, we have the trivial bound 
    \begin{equation}\label{trivial_estimate_mitigated_tangential_maxj}
         M_{j}^{\rho}a(x_0)\leq \sup_{(t,x)\in X^{+}}\abs{a(t,x)}\leq \mu(\Delta)^{-1}\leq C r^{-n}
    \end{equation}
   for all $x_{0}\in X$, where we have used $n$-Ahlfors--David regularity to obtain the last inequality. Moreover, observe that if $M_{j}^{\rho}a(x_0)\neq 0$, then there exists $(t,x)\in \Gamma^{\rho}(x_0)$ such that $(2^{j}t , x)\in \supp{a}\subseteq T(\Delta)$. Since $\Delta\neq X$ by assumption, Lemma~\ref{lemma_elementary_observations_on_tents} shows that $d(x,y)<r$ and $2^{j}t\leq c_{n} r$, where $c_{n}=C^{2/n}$. In particular, $t\leq c_{n}2^{-j}r$ whence $\rho(t)\leq \rho(c_{n}2^{-j}r)$ by monotonicity. The triangle inequality then shows that
    \begin{equation*}
        d(x_0 ,y)\leq d(x_0 ,x) + d(x,y) < \rho(t) + r \leq \rho(c_{n}2^{-j}r) + r \leq 2\max\{r ,\; \rho(c_{n}2^{-j}r) \}.
    \end{equation*}
    In addition, since $s\mapsto \frac{s}{\rho(s)}$ is non-decreasing, by $n$-Ahlfors--David regularity we have 
    \begin{equation*}
        \left(\frac{2^{j}t}{\rho(t)}\right)^{n}\smallabs{a(2^{j}t , x)}\leq 2^{jn}\left(\frac{c_{n}2^{-j}r}{\rho(c_{n}2^{-j}r)}\right)^{n}\mu(\Delta)^{-1}=\frac{C^{2}r^{n}\mu(\Delta)^{-1}}{\rho(c_{n}2^{-j}r)^{n}}\leq C^{3}\rho(c_{n}2^{-j}r)^{-n}.
    \end{equation*}
Combining with~\eqref{trivial_estimate_mitigated_tangential_maxj}, this shows that
\begin{equation*}
    M_{j}^{\rho}a(x_0)\leq \min\set{ Cr^{-n} , C^{3}\rho(c_{n}2^{-j}r)^{-n} }
\end{equation*}
for every $x_{0}\in X$. As a consequence, using $n$-Ahlfors--David regularity we can bound
\begin{align}
\begin{split}\label{uniform_estimate_T1infty_atoms}
    \smallnorm{M_{j}^{\rho}a}_{\El{1}(X)}&\leq \mu(\Delta(y , \; 2\max\{r ,\; \rho(c_{n}2^{-j}r) \})\min\set{ Cr^{-n} , C^{3}\rho(c_{n}2^{-j}r)^{-n} }\\
    &\leq C2^{n}\max\{r^{n} ,\; \rho(c_{n}2^{-j}r)^{n} \}\min\set{ Cr^{-n} , C^{3}\rho(c_{n}2^{-j}r)^{-n} }\\
    &\leq 2^{n}C^{4}.
\end{split}
\end{align}
In the case when $\diam{X}<\infty$ and $a$ is associated with the ball $\Delta=X$, we instead rely on the trivial bound~\eqref{trivial_estimate_mitigated_tangential_maxj} to obtain $\smallnorm{M_{j}^{\rho}a}_{\El{1}(X)}\leq \mu(\Delta)^{-1}\mu(X)=1$.

We may now conclude the proof. Let $u\in\mathrm{T}^{1,\infty}(X)$ be given. Proposition~\ref{prop_atomic_decomposition_tent_space_T1infty} shows that there exist a sequence $\set{a_{k}}_{k\geq 1}$ of $\mathrm{T}^{1,\infty}$-atoms and a sequence $(\lambda_{k})_{k\geq 1}\in\ell^{1}(\N)$ such that $u=\sum_{k\geq 1}\lambda_{k}a_{k}$ with convergence in the $\mathrm{T}^{1,\infty}$-norm, and $\sum_{k\geq 1}\abs{\lambda_{k}}\lesssim \smallnorm{\widetilde{N}_{*}u}_{\El{1}(X)}$. Remark~\ref{remark_pointwise_domination_from_tent_norm_convergence} shows that $\abs{u(t,x)}\leq \sum_{k\geq 1}^{\infty}\abs{\lambda_{k}}\abs{a_{k}(t,x)}$ for every $(t,x)\in X^{+}$, hence $M_{j}^{\rho}u(x_0)\leq \sum_{k\geq 1}\abs{\lambda_{k}} M_{j}^{\rho}a_{k}(x_0)$ for every $x_{0}\in X$. The uniform estimate~\eqref{uniform_estimate_T1infty_atoms} therefore shows that
\begin{equation*}
    \smallnorm{M_{j}^{\rho}u}_{\El{1}(X)}\leq \sum_{k\geq 1}\abs{\lambda_{k}} \smallnorm{M_{j}^{\rho}a_{k}}_{\El{1}(X)}\leq 2^{n}C^{4}\sum_{k\geq 1}\abs{\lambda_{k}}\lesssim \smallnorm{\widetilde{N}_{*}u}_{\El{1}(X)},
\end{equation*}
and the proof is complete.
\end{proof}
\subsection{Tangential approach regions with finite order of contact}\label{subsection_proof_thm_weak_tangential_finite}
This section is concerned with the proof of Theorem~\ref{intro_main_thm_weak_tangential_contact}. Specifically, the $\sigma$-almost everywhere convergence~\eqref{intro_main_thm_ae_tangential_limit} follows directly from Lemma~\ref{weak_tangential_estimates_alpha<n/p} below from a standard approximation argument based on the density of $\mathrm{C}_{c}(\partial\Omega)\cap\mathrm{M}^{\alpha ,p}(\partial\Omega)$ in $\mathrm{M}^{\alpha ,p}(\partial\Omega)$ (see Corollary~\ref{corollary_density_M_alpha_p_compact_support}). Moreover, the capacitary estimate~\eqref{intro_main_thm_finite_capacity_zero_div_set} and its consequence~\eqref{intro_main_thm_finite_Hausdorff_dim_bound_div_set} on Hausdorff dimension are proved in Lemma~\ref{lemma_zero_capacity_divergence_set_alpha p<n}. 

Recall from Section~\ref{subsection_introduction_tangential_approach_regions} that for $\beta\in (0,1]$ we define the tangential approach region $\Gamma_{\theta}^{\beta}(x_{0})$ of aperture $\theta >0$ by 
\begin{equation*}
    \Gamma_{\theta}^{\beta}(x_{0})=\set{X\in\Omega : \abs{X-x_{0}}<(1+\theta)\max\{\delta(X)^{\beta} , \delta(X)\}},
\end{equation*}
and the corresponding tangential maximal function
\begin{equation*}
    N_{*,\theta}^{\beta}u(x_{0})=\sup_{X\in\Gamma_{\theta}^{\beta}(x_{0})}\abs{u(X)}\quad\textup{ for all }x_{0}\in\partial\Omega.
\end{equation*}

Before turning to the proof of Theorem~\ref{intro_main_thm_weak_tangential_contact}, we point out that the proofs of Lemmata~\ref{weak_tangential_estimates_alpha<n/p} and~\ref{lemma_zero_capacity_divergence_set_alpha p<n} below, as well as the proofs of Lemmata~\ref{weak_expo_tangential_estimates_alpha=n/p},~\ref{lemma_hausdorff_measure_divergence_set_on_subexpo_regions} and~\ref{lemma_capacity_and_hausdorf_divergence_set_on_alg_regions_for_alpha=n/p}, which together establish Theorem~\ref{intro_main_thm_weak_exp_contact} in the next section, all share the exact same structure. 
To avoid unnecessary repetitions, we will use the proof of Lemma~\ref{weak_tangential_estimates_alpha<n/p} to outline a general ``proof skeleton" which we will be referring to in subsequent proofs, in this section and the next. 

\begin{lem}\label{weak_tangential_estimates_alpha<n/p}
    Let $p>1$ be such that the $\El{p}$ Dirichlet problem $(\mathcal{D})^{L}_{p}$ is solvable. Let $\alpha\in (0,1]$ such that $\alpha <\frac{n}{p}$ and $\beta=1-\frac{\alpha p}{n}$. Let $f\in\mathrm{M}^{\alpha ,p}(\partial\Omega)$ and $u_{f}\in\mathrm{W}^{1,2}_{\loc}(\Omega)\cap \mathrm{C}(\Omega)$ be the solution to $(\mathcal{D})^{L}_{p}$ with boundary data $f$ given by~\eqref{definition_unique_solution_by_integral_against_Poisson_kernel}. Then, the following weak-type estimate holds:
    \begin{equation*}
        \sigma(\{ x_{0}\in\partial\Omega : N_{*,\theta}^{\beta}u_{f}(x_0)>\lambda\})\lesssim \lambda^{-p}\norm{f}^{p}_{\mathrm{M}^{\alpha ,p}}\quad \textup{ for every }\lambda>0.
    \end{equation*}
\end{lem}
\begin{proof}
Let $f\in\mathrm{M}^{\alpha ,p}(\partial\Omega)$, and let $g\in\mathrm{D}^{\alpha}(f)\cap \El{p}_{+}(\partial\Omega)$. Let $x_{0}\in\partial\Omega$ and $X\in \Gamma^{\beta}_{\theta}(x_0)$ be fixed. Let $\hat{x}\in\partial\Omega$ be an arbitrary touching point for $X$, i.e. such that $\abs{\hat{x} - X}=\delta(X)$. Let us write $s:=\delta(X)>0$.
It follows from Lemma~\ref{lemma_classical_estimate_touching_points} that there exists $p_0\in (1,p)$ and $\alpha_{L}>0$ such that 
\begin{equation}\label{estimate_solution_in_terms_integral_bdry_data_Lp}
        \abs{u_{f}(X)}\lesssim \sum_{j\geq 0}2^{-j\alpha_{L}}\left(\dashint_{\Delta(\hat{x} , 2^{j+2}s)}\abs{f(y)}^{p_{0}}\dd\sigma(y)\right)^{1/p_{0}}.
\end{equation}
Let us introduce the auxiliary function $\rho:(0,\infty)\to (0,\infty)$ given by 
\begin{equation}\label{definition_of_auxilliary_function_for_domination_mitigated}
\rho(\ell)=(2+\theta)\max\{ \ell , \ell^{\beta} \} \quad \textup{ for every }\ell>0, 
\end{equation}
and note that both $\rho$ and $\ell\mapsto \frac{\ell}{\rho(\ell)}$ are non-decreasing on $(0,\infty)$.
Since $X\in\Gamma_{\theta}^{\beta}(x_0)$, we have $\abs{X-x_{0}}< (1+\theta)\max\{s^{\beta} , s\}$, hence it follows from the triangle inequality that
\begin{equation*}
    \abs{\hat{x} - x_0}\leq \abs{\hat{x} - X} + \abs{X- x_{0}} < s + (1+\theta)\max\{s^{\beta} , s\}\leq (2+\theta)\max\{s^{\beta} , s\}=\rho(s).
\end{equation*}
With the notation of~\eqref{notation_approach_region_arbitrary_nondecreasing_function}, this precisely means that $(s,\hat{x})\in \Gamma^{\rho}(x_0)$.

Let us fix $j\geq 0$ and estimate the $j$th term in the sum in the right-hand side of~\eqref{estimate_solution_in_terms_integral_bdry_data_Lp}. We treat two cases. If $2^{j}s \geq \rho(s)$ or $s\geq 1$, then $\Delta(\hat{x} , 2^{j+2}s)\subseteq \Delta(x_{0} , (6+\theta)2^{j}s)$ and by $n$-Ahlfors--David regularity we have
\begin{equation*}
    \left(\dashint_{\Delta(\hat{x} , 2^{j+2}s)}\abs{f(y)}^{p_{0}}\dd\sigma(y)\right)^{1/p_{0}}\lesssim \left(\dashint_{\Delta(x_0 , (6+\theta)2^{j}s)}\abs{f(y)}^{p_{0}}\dd\sigma(y)\right)^{1/p_{0}}\leq M_{p_{0}}f(x_0).
\end{equation*}
If $2^{j}s < \rho(s)$ and $s < 1$, then we use the Poincaré type inequality from Lemma~\ref{lemma_Poincaré_ineq_Hajlasz_space} to obtain
\begin{align}
\begin{split}\label{second_step_in_proof_of_main_theroem_close_to_boundary}
    \left(\dashint_{\Delta(\hat{x} , 2^{j+2}s)}\abs{f(y)}^{p_{0}}\dd\sigma(y)\right)^{1/p_{0}}&\leq 
    (\abs{f})_{\Delta(\hat{x}, 2^{j+2}s)} +  \left(\dashint_{\Delta(\hat{x} , 2^{j+2}s)}\!\!\!\smallabs{f(y) - (f)_{\Delta(\hat{x}, 2^{j+2}s)}}^{p_{0}}\dd\sigma(y)\right)^{1/p_{0}}\\
    &\lesssim (\abs{f})_{\Delta(\hat{x}, 2^{j+2}s)} + (2^{j+2}s)^{\alpha}\left(\dashint_{\Delta(\hat{x} , 2^{j+2}s)}g(y)^{p_{0}}\dd\sigma(y)\right)^{1/p_{0}}\\
    &=:\RNum{1} + \RNum{2}.
\end{split}
\end{align}
Let us first examine $\RNum{1}$. Inspired by the argument used in~\cite[p. 677]{Dorronsoro_1986}, we estimate \RNum{1} by fixing $t:=\abs{\hat{x} - x_{0}}$ and further splitting 
\begin{align*}
    \RNum{1}=(\abs{f})_{\Delta(\hat{x}, 2^{j+2}s)}&=\frac{1}{\sigma(\Delta(\hat{x} , 2^{j+2}s))}\int_{\Delta(\hat{x} , 2^{j+2}s)}\abs{f(y)}\ind{\Delta(x_0 , 2t)}(y)\dd\sigma(y) \\
    & \qquad\qquad+ \frac{1}{\sigma(\Delta(\hat{x} , 2^{j+2}s))}\int_{\Delta(\hat{x} , 2^{j+2}s)}\abs{f(y)}\ind{\partial\Omega\setminus\Delta(x_0 , 2t)}(y)\dd\sigma(y)\\
    &=:\circled{A} + \circled{B}.
\end{align*}
To estimate the global part $\circled{B}$, we observe that if $y\in \Delta(\hat{x} , 2^{j+2}s)\setminus \Delta(x_0 , 2t) $, then 
\begin{equation*}
\abs{y-\hat{x}}\geq \abs{y-x_0}-\abs{x_0 - \hat{x}} = \abs{y-x_0}  -t \geq \frac{1}{2}\abs{y-x_0},
\end{equation*}
whence $\abs{y-x_0}\leq 2 \abs{y-\hat{x}}<2^{j+3}s$. Therefore, by $n$-Ahlfors--David regularity we can estimate
\begin{equation*}
    \circled{B}\leq \frac{1}{\sigma(\Delta(\hat{x} , 2^{j+2}s))}\int_{\Delta(x_0 , 2^{j+3}s)}\abs{f(y)}\dd\sigma(y)\lesssim Mf(x_0).
\end{equation*}
To estimate the local part $\circled{A}$, we write
\begin{align*}
    \circled{A} &\leq \frac{1}{\sigma(\Delta(\hat{x} , 2^{j+2}s))}\int_{\Delta(\hat{x} , 2^{j+2}s)}\smallabs{f(y) - (f)_{\Delta(x_0,2t)}}\ind{\Delta(x_0 , 2t)}(y)\dd\sigma(y)\\
    &\qquad\qquad+ \frac{1}{\sigma(\Delta(\hat{x} , 2^{j+2}s))}\int_{\Delta(\hat{x} , 2^{j+2}s)}(\abs{f})_{\Delta(x_0 , 2t)}\ind{\Delta(x_0 , 2t)}(y)\dd\sigma(y)\\
    &=:\circled{C} +\circled{D},
\end{align*}
and note the trivial bound $\circled{D}\leq (\abs{f})_{\Delta(x_0 ,2t)}\leq Mf(x_0)$. Hence, the only ``non-trivial" terms remaining to be estimated are $\circled{C}$ and $\RNum{2}$. These terms will always be treated by a Sobolev--Poincaré inequality (Lemma~\ref{lemma_Sobolev--Poincaré_ineq_Hajlasz_space}) and the mitigated tangential maximal function theorem (Theorem~\ref{thm_domination_mitigated_tagential_max_by_nontangential_max}), respectively.

We start with $\RNum{2}$, and introduce the function $v_{g}: (0,\infty)\times \partial\Omega\to [0,\infty]$ defined by
\begin{equation}\label{equa_definition_v_g_for_proof}
    v_{g}(\ell, x)=\left(\dashint_{\Delta(x, 4\ell)}g(y)^{p_0}\dd\sigma(y)\right)^{1/p_0}\quad \textup{ for all }(\ell,x)\in (0,\infty)\times \partial\Omega. 
\end{equation}
Since by assumption $s<1$ and $\frac{\beta n}{p}=\frac{n}{p}-\alpha$, by going back to the definition of $\rho$ in~\eqref{definition_of_auxilliary_function_for_domination_mitigated} we can estimate
\begin{align*}
    \RNum{2}=(2^{j+2}s)^{\alpha}v_{g}(2^{j}s , \hat{x})&= 4^{\alpha}\rho(s)^{\frac{n}{p}}(2^{j}s)^{\alpha -\frac{n}{p}}\left(\frac{2^{j}s}{\rho(s)}\right)^{\frac{n}{p}}v_{g}(2^{j}s , \hat{x})\\
    &=4^{\alpha}(2+\theta)^{\frac{n}{p}}\max\{s^{\frac{n}{p}} , s^{\frac{n}{p} -\alpha}\}(2^{j}s)^{\alpha -\frac{n}{p}}\left(\frac{2^{j}s}{\rho(s)}\right)^{\frac{n}{p}}v_{g}(2^{j}s , \hat{x})\\
    &\eqsim 2^{-j(\frac{n}{p}-\alpha)}\max\{s^{\alpha} , 1\}\left(\frac{2^{j}s}{\rho(s)}\right)^{\frac{n}{p}}v_{g}(2^{j}s , \hat{x})\\
    &\leq 2^{-j(\frac{n}{p}-\alpha)}M_{p,j}^{\rho}v_{g}(x_0)\leq M_{p,j}^{\rho}v_{g}(x_0),
\end{align*}
where $M_{p,j}^{\rho}$ is the maximal function introduced in~\eqref{definition_mitigated_tangential_maximal_function_j}, and where we have used the fact that $2^{j}s\leq \rho(s)$ and $(s,\hat{x})\in\Gamma^{\rho}(x_0)$. 
Also, if $\widetilde{N}_{*}$ is the non-tangential maximal function introduced in~\eqref{defintiion_nontangential_max_function_generalised_half_space}, where here $X=\partial\Omega$, then note that by $n$-Ahlfors--David regularity we have, for every $y\in\partial\Omega$, 
\begin{align*}
    \widetilde{N}_{*}v_{g}(y)&= \sup_{\abs{z-y}<r} v_{g}(r,z) = \sup_{\abs{z-y}<r} \left(\dashint_{\Delta(z, 4r)}g(y)^{p_0}\dd\sigma(y)\right)^{1/p_0}\\
    &\lesssim \sup_{r>0} \left(\dashint_{\Delta(y, 5r)}g(y)^{p_0}\dd\sigma(y)\right)^{1/p_0} = M_{p_0}g(y).
\end{align*}
Since both functions $\rho$ and $\ell\mapsto \frac{\ell}{\rho(\ell)}$ are non-decreasing on $(0,\infty)$, and since $p_{0}<p$, it follows from Theorem~\ref{thm_domination_mitigated_tagential_max_by_nontangential_max} and the maximal theorem that
\begin{equation}\label{equ_uniform_Lp_bound_dyadic_mitigated_truncated_tang_max_functions}
\smallnorm{M_{p,j}^{\rho}v_{g}}_{\El{p}} \lesssim \smallnorm{\widetilde{N}_{*}v_{g}}_{\El{p}}\lesssim \norm{M_{p_{0}}g}_{\El{p}}\lesssim \norm{g}_{\El{p}},
\end{equation}
where the implicit constant does not depend on $j$.

To estimate $\circled{C}$, we use Hölder's inequality followed by the Sobolev--Poincaré inequality of Lemma~\ref{lemma_Sobolev--Poincaré_ineq_Hajlasz_space} with $q=\frac{np}{n-\alpha p}$ to obtain
\begin{align*}
    \circled{C}&\leq \sigma(\Delta(\hat{x} , 2^{j+2}s))^{-1/q}\left(\int_{\Delta(x_0 ,2t)}\smallabs{f(y) - (f)_{\Delta(x_0, 2t)}}^{q}\dd\sigma(y)\right)^{1/q}\\
    &\lesssim \sigma(\Delta(\hat{x} , 2^{j+2}s))^{-1/q}\sigma(\Delta(x_0,2t))^{1/q} \;t^{\alpha}\left(\dashint_{\Delta(x_0 ,10t)}G_{\alpha}f(y)^{p}\dd\sigma(y)\right)^{1/p}\\
    &\lesssim (2^{j}s)^{-n/q}t^{n/p}\left(\dashint_{\Delta(x_0 ,10t)}G_{\alpha}f(y)^{p}\dd\sigma(y)\right)^{1/p},
\end{align*}
where we have used $n$-Ahlfors--David regularity to obtain the last inequality.
Since by assumption $s<1$, we have $t=\abs{\hat{x}-x_0}<(2+\theta)\max\{s^{\beta}, s\}=(2+\theta)s^{\beta}$. As a consequence, since $\beta=1-\frac{\alpha p}{n}=\frac{p}{q}$, we have $\frac{n}{q}=\frac{n\beta}{p}$, thus
\begin{equation*}
    (2^{j}s)^{-n/q}t^{n/p}=2^{-j(\frac{n}{p}-\alpha)}s^{-\frac{n\beta}{p}}t^{n/p}=2^{-j(\frac{n}{p}-\alpha)}(ts^{-\beta})^{n/p}\lesssim 2^{-j(\frac{n}{p}-\alpha)},
\end{equation*}
where the implicit constant only depends on $\theta$, $n$ and $p$. This implies that \[\circled{C}\lesssim 2^{-j(\frac{n}{p}-\alpha)}M_{p}(G_{\alpha}f)(x_0)\leq M_{p}(G_{\alpha}f)(x_0).\] 
Putting everything together, and accounting for the two different cases, we obtain the following bound for any $j\geq 0$:
\begin{align*}
    \left(\dashint_{\Delta(\hat{x} , 2^{j+2}s)}\abs{f(y)}^{p_{0}}\dd\sigma(y)\right)^{1/p_{0}}&\lesssim M_{p_{0}}f(x_0) + \circled{B}+\circled{C}+\circled{D} + \RNum{2}\\
    &\lesssim M_{p_{0}}f(x_0) + Mf(x_0) + M_{p}(G_{\alpha}f)(x_0) + M_{p,j}^{\rho}v_{g}(x_0)\\
    &\lesssim M_{p_{0}}f(x_0) + M_{p}(G_{\alpha}f)(x_0) + M_{p,j}^{\rho}v_{g}(x_0),
\end{align*}
where we have also used the trivial bound $Mf(x_0)\leq M_{p_0}f(x_0)$ which follows from Hölder's inequality.
As a consequence, since $X\in\Gamma_{\theta}^{\beta}(x_0)$ was arbitrary, it follows from~\eqref{estimate_solution_in_terms_integral_bdry_data_Lp} that
\begin{equation*}
    N_{*,\theta}^{\beta}u_{f}(x_0)=\sup_{Y\in\Gamma_{\theta}^{\beta}(x_0)}\abs{u_{f}(Y)}\lesssim M_{p_{0}}f(x_0) + M_{p}(G_{\alpha}f)(x_0) + \sum_{j\geq 0}2^{-j\alpha_{L}}M_{p,j}^{\rho}v_{g}(x_0).
\end{equation*}
Since $p>p_0$, the maximal theorem and~\eqref{equ_uniform_Lp_bound_dyadic_mitigated_truncated_tang_max_functions} provide use with the strong $\El{p}$ bounds 
\[
\norm{M_{p_0}f}_{\El{p}}\lesssim \norm{f}_{\El{p}}\quad \textup{ and }\quad\Big\lVert\sum_{j\geq 0}2^{-j\alpha_{L}}M_{p,j}^{\rho}v_{g}\Big\rVert_{\El{p}}\leq \sum_{j\geq 0}2^{-j\alpha_{L}}\smallnorm{M_{p,j}^{\rho}v_{g}}_{\El{p}}\lesssim \smallnorm{g}_{\El{p}}.
\]
Hence, it follows from Markov's inequality and the weak-type $(p,p)$ boundedness of the maximal operator $M_{p}$ that for any $\lambda>0$ it holds
\begin{align*}
    \sigma(\{  x_{0}\in\partial\Omega : N_{*,\theta}^{\beta}u_{f}(x_0)>\lambda\})&\lesssim \lambda^{-p}(\norm{f}_{\El{p}}^{p} + \norm{g}_{\El{p}}^{p}) + \lambda^{-p}\norm{G_{\alpha}f}_{\El{p}}^{p}\\
    &\lesssim \lambda^{-p}(\norm{f}_{\El{p}}^{p} + \norm{g}_{\El{p}}^{p} + \norm{f}_{\dot{\mathrm{M}}^{\alpha ,p}}^{p}),
\end{align*}
where we have used Lemma~\ref{lemma_ equivalent norms on homogeneous Hajlasz Sobolev spaces} to obtain the last inequality. Since $g\in\mathrm{D}^{\alpha}(f)\cap\El{p}(\partial\Omega)$ was arbitrary, the conclusion follows.
\end{proof}

\begin{lem}\label{lemma_zero_capacity_divergence_set_alpha p<n}
    Let $p>1$ be such that the $\El{p}$ Dirichlet problem $(\mathcal{D})^{L}_{p}$ is solvable. Let $\alpha\in (0,1]$ such that $\alpha p<n$, and let $\beta=1-\frac{\alpha p}{n}$. Let $\beta'\in(\beta,1]$, and $\alpha'\in [0,\alpha)$ such that $\beta'=1-\frac{\alpha' p}{n}$. Let $f\in\mathrm{M}^{\alpha ,p}(\partial\Omega)$, and let $u_{f}$ be the solution to $(\mathcal{D})^{L}_{p}$ with boundary data $f$ given by~\eqref{definition_unique_solution_by_integral_against_Poisson_kernel}. Then,
\begin{equation}\label{divergence_set_upper_bound_hausdorff_dimension}
        \dim_{H}\Bigl(\Bigl\{x_0\in\partial\Omega : \lim_{\Gamma_{\theta}^{\beta'}(x_0)\ni X\to x_0} u_{f}(X)\neq \tilde{f}(x_0)\Bigl\}\Bigl)\leq n-(\alpha-\alpha')p=n-n(\beta'-\beta),
    \end{equation}
where $\tilde{f}$ is the representative from~\eqref{intro_pointwise_representative_of_sobolev_function}. If $\alpha=\beta'=1$, suppose in addition that $\partial\Omega$ is $n$-uniformly rectifiable. Then, 
    \begin{equation}\label{divergence_set_zero_capacity_identity}
        C_{\alpha-\alpha',p}\Bigl(\Bigl\{x_0\in\partial\Omega : \lim_{\Gamma_{\theta}^{\beta'}(x_0)\ni X\to x_0} u_{f}(X)\neq \tilde{f}(x_0)\Bigl\}\Bigl)=0.
    \end{equation}
\end{lem}
\begin{proof}
Let $f\in\mathrm{M}^{\alpha ,p}(\partial\Omega)$, and let $g\in\mathrm{D}^{\alpha}(f)\cap \El{p}_{+}(\partial\Omega)$. Let $x_{0}\in\partial\Omega$ and $X\in \Gamma^{\beta'}_{\theta}(x_0)$ be fixed. Let $\hat{x}\in\partial\Omega$ be some touching point for $X$, i.e. such that $\abs{\hat{x} - X}=\delta(X)$. Let us write $s:=\delta(X)$ and $t:=\abs{\hat{x} - x_{0}}$. 
We introduce the auxiliary function $\rho:(0,\infty)\to (0,\infty)$ given by 
\begin{equation*}
\rho(\ell)=(2+\theta)\max\{ \ell , \ell^{\beta'} \} \quad\textup{ for every }\quad\ell>0. 
\end{equation*}
Note that both $\rho$ and $\ell\mapsto \frac{\ell}{\rho(\ell)}$ are non-decreasing on $(0,\infty)$.
Since $X\in\Gamma_{\theta}^{\beta'}(x_0)$, we have $\abs{X-x_{0}}< (1+\theta)\max\{s^{\beta'} , s\}$, hence it follows from the triangle inequality that
\begin{equation*}
    \abs{\hat{x} - x_0}\leq \abs{\hat{x} - X} + \abs{X- x_{0}} < s + (1+\theta)\max\{s^{\beta'} , s\}\leq (2+\theta)\max\{s^{\beta'} , s\}=\rho(s).
\end{equation*}
With the notation of~\eqref{notation_approach_region_arbitrary_nondecreasing_function}, this precisely means that $(s,\hat{x})\in \Gamma^{\rho}(x_0)$.

Let $j\geq 0$ be fixed. We proceed as in the proof of Lemma~\ref{weak_tangential_estimates_alpha<n/p} above and estimate the $j$th term in the sum in the right-hand side of~\eqref{estimate_solution_in_terms_integral_bdry_data_Lp}. Again, we treat two cases. If $2^{j}s \geq \rho(s)$ or $s\geq 1$, then $\Delta(\hat{x} , 2^{j+2}s)\subseteq \Delta(x_{0} , (6+\theta)2^{j}s)$ and by $n$-Ahlfors--David regularity we have
\begin{equation*}
    \left(\dashint_{\Delta(\hat{x} , 2^{j+2}s)}\abs{f(y)}^{p_{0}}\dd\sigma(y)\right)^{1/p_{0}}\lesssim \left(\dashint_{\Delta(x_0 , (6+\theta)2^{j}s)}\abs{f(y)}^{p_{0}}\dd\sigma(y)\right)^{1/p_{0}}\leq M_{p_{0}}f(x_0).
\end{equation*}
If $2^{j}s < \rho(s)$ and $s < 1$, then we proceed as in~\eqref{second_step_in_proof_of_main_theroem_close_to_boundary} in the proof of Lemma~\ref{weak_tangential_estimates_alpha<n/p}, and the only non-trivial terms to be dealt with are $\RNum{2}$ and $\circled{C}$.
We start with $\RNum{2}$. Recall the function $v_g$ defined in~\eqref{equa_definition_v_g_for_proof} and note that since $s<1$ and $\frac{\beta' n}{p}=\frac{n}{p}-\alpha'$ we can estimate
\begin{align*}
    \RNum{2}&\eqsim (2^{j}s)^{\alpha}v_{g}(2^{j}s , \hat{x})=(2^{j}s)^{\alpha-\frac{n}{p}}\rho(s)^{\frac{n}{p}}\left(\frac{2^{j}s}{\rho(s)}\right)^{\frac{n}{p}}v_{g}(2^{j}s , \hat{x})\\
    &\eqsim (2^{j}s)^{\alpha -\alpha'}2^{-j(\frac{n}{p}-\alpha')}s^{{\alpha'-\frac{n}{p}}}\max\{s^{\frac{n}{p}}, s^{\frac{\beta' n}{p}}\}\left(\frac{2^{j}s}{\rho(s)}\right)^{\frac{n}{p}}v_{g}(2^{j}s , \hat{x})\\
    &=(2^{j}s)^{\alpha -\alpha'}2^{-j(\frac{n}{p}-\alpha')}\max\{s^{\alpha'}, 1\}\left(\frac{2^{j}s}{\rho(s)}\right)^{\frac{n}{p}}v_{g}(2^{j}s , \hat{x})\\
    &\leq(2^{j}s)^{\alpha -\alpha'}2^{-j(\frac{n}{p}-\alpha')}\left(\frac{2^{j}s}{\rho(s)}\right)^{\frac{n}{p}}v_{g}(2^{j}s , \hat{x}).
\end{align*}
Observe that if $r:=2^{j}s$ and $y\in \Delta(x_0 , r)$, then since $2^{j}s<\rho(s)$ we have 
\[
\abs{\hat{x} -y}\leq \abs{\hat{x} - x_0}+\abs{x_0 - y}< \rho(s) + r = \rho(s) + 2^{j}s< 2\rho(s).
\]
Thus $(s,\hat{x})\in \Gamma^{2\rho}(y)$ and $2^{j}s< \rho(s)< 2\rho(s)$ for every $y\in\Delta(x_0 ,r)$. 
Moreover, since $s<1$ we have $r=2^{j}s<\rho(s)<(2+\theta)$.
As a consequence, if $M_{p,j}^{2\rho}$ is the maximal function introduced in~\eqref{definition_mitigated_tangential_maximal_function_j} (but with $\rho$ replaced by $2\rho$), then we may write 
\begin{align}
\begin{split}\label{align_domination_algebraic_by_frac_max_function}
    (2+\theta)^{\alpha-\alpha'}M^{\alpha - \alpha'}(M_{p,j}^{2\rho}v_g)(x_0)&\geq (2+\theta)^{\alpha -\alpha'}\min\{1, r^{\alpha -\alpha'}\}\dashint_{\Delta(x_0,r)}M_{p,j}^{2\rho}v_g(y)\dd\sigma(y)\\
    &\geq  r^{\alpha -\alpha'}\dashint_{\Delta(x_0,r)}M_{p,j}^{2\rho}v_g(y)\dd\sigma(y)\\
    &\geq r^{\alpha -\alpha'}\dashint_{\Delta(x_0,r)} \left(\frac{2^{j}s}{2\rho(s)}\right)^{\frac{n}{p}}v_{g}(2^{j}s , \hat{x}) \dd\sigma(y)\\
    &=(2^{j}s)^{\alpha -\alpha'}\left(\frac{2^{j}s}{2\rho(s)}\right)^{\frac{n}{p}}v_{g}(2^{j}s , \hat{x}),
\end{split}
\end{align}
where we recall that the fractional maximal function $M^{\alpha -\alpha'}$ is defined in~\eqref{definition_fractional_max_function_inhomogeneous}. 
Altogether, this shows that $\RNum{2}\lesssim 2^{-j(\frac{n}{p}-\alpha')}M^{\alpha - \alpha'}(M_{p,j}^{2\rho}v_g)(x_0)$. 

To estimate $\circled{C}$, we use Hölder's inequality followed by the Sobolev--Poincaré inequality of Lemma~\ref{lemma_Sobolev--Poincaré_ineq_Hajlasz_space} with $q=\frac{np}{n-\alpha p}$ to obtain, as in the proof of Lemma~\ref{weak_tangential_estimates_alpha<n/p},
\begin{align*}
    \circled{C}\lesssim (2^{j}s)^{-n/q}t^{n/p}\left(\dashint_{\Delta(x_0 ,10t)}G_{\alpha}f(y)^{p}\dd\sigma(y)\right)^{1/p}.
\end{align*}
Since by assumption $s<1$, we have $t=\abs{\hat{x}-x_0}\lesssim s^{\beta'}=s^{1-\frac{\alpha ' p}{n}}$. Also observe that 
\begin{equation*}
    \left(1-\frac{\alpha' p}{n}\right)\left(\alpha' - \alpha +\frac{n}{p}\right)=(\alpha' - \alpha) + (\alpha - \alpha')\frac{\alpha' p}{n} + \left(\frac{n}{p}-\alpha'\right)= (\alpha - \alpha')\frac{\alpha' p}{n} + \frac{n}{p}-\alpha.
\end{equation*}
As a consequence, since $\frac{n}{q}=\frac{n}{p}-\alpha$ and $\alpha' - \alpha +\frac{n}{p}>0$, we may bound
\begin{align*}
    (2^{j}s)^{-n/q}t^{n/p}&= t^{\alpha - \alpha'}t^{\alpha' - \alpha +\frac{n}{p}}(2^{j}s)^{\alpha - \frac{n}{p}}\\
    &\lesssim t^{\alpha -\alpha'}s^{(1-\frac{\alpha' p}{n})\left(\alpha' - \alpha +\frac{n}{p}\right)} (2^{j}s)^{\alpha -\frac{n}{p}}\\
    &=2^{-j\left(\frac{n}{p}-\alpha\right)}t^{\alpha - \alpha'}s^{(\alpha - \alpha')\frac{\alpha' p}{n}} \leq 2^{-j\left(\frac{n}{p}-\alpha\right)}t^{\alpha - \alpha'},
\end{align*}
where we have again used the fact that $s\leq 1$ to obtain the last inequality.
As before, since $t< \rho(s)< (2+\theta)$, this implies that 
\[
\circled{C}\lesssim 2^{-j(\frac{n}{p}-\alpha)} t^{\alpha - \alpha'}\left(\dashint_{\Delta(x_0 ,10t)}G_{\alpha}f(y)^{p}\dd\sigma(y)\right)^{1/p} \lesssim M_{p}^{\alpha - \alpha'}(G_{\alpha}f)(x_0),
\] 
where we recall that the fractional maximal function $M_{p}^{\alpha-\alpha'}$ is defined in~\eqref{definition_fractional_max_function_inhomogeneous}.
Putting everything together, we obtain the following bound, for every $j\geq 0$:
\begin{align*}
    \left(\dashint_{\Delta(\hat{x} , 2^{j+2}s)}\abs{f(y)}^{p_{0}}\dd\sigma(y)\right)^{1/p_{0}}&\!\!\!\!\lesssim M_{p_{0}}f(x_0) + \circled{B}+\circled{C}+\circled{D} + \RNum{2}\\
    &\!\!\!\!\lesssim M_{p_{0}}f(x_0) + Mf(x_0) + M_{p}^{\alpha - \alpha'}(G_{\alpha}f)(x_0) + M^{\alpha - \alpha'}(M_{p,j}^{2\rho}v_g)(x_0)\\
    &\!\!\!\!\lesssim M_{p_{0}}f(x_0) + M_{p}^{\alpha - \alpha'}(G_{\alpha}f)(x_0) + M^{\alpha - \alpha'}(M_{p,j}^{2\rho}v_g)(x_0).
\end{align*}
As a consequence, since $X\in\Gamma_{\theta}^{\beta'}(x_0) $ was arbitrary, 
\begin{equation*}
    N_{*,\theta}^{\beta'}u_{f}(x_0)=\sup_{X\in\Gamma_{\theta}^{\beta'}(x_0)}\abs{u_{f}(X)}\lesssim M_{p_{0}}f(x_0) + M_{p}^{\alpha - \alpha'}(G_{\alpha}f)(x_0) + \sum_{j\geq 0}2^{-j\alpha_{L}}M^{\alpha - \alpha'}(M_{p,j}^{2\rho}v_g)(x_0).
\end{equation*}
With this pointwise estimate at hand we can now proceed with the proof of~\eqref{divergence_set_zero_capacity_identity}. 
First, since $0<\alpha-\alpha'<\frac{n}{p}$, it follows from Lemma~\ref{lemma hajlasz sobolev capacity estimate on fractional max function} that for every $\lambda>0$ it holds that
\begin{equation}\label{equation_intermediate_capacitary_est_fractional_max_special_case_proof}
    C_{\alpha -\alpha' ,p}(\{x_0\in\partial\Omega : M_{p}^{\alpha - \alpha'}(G_{\alpha}f)(x_0)>\lambda\})\lesssim \lambda^{-p}\norm{G_{\alpha}f}_{\El{p}}^{p}.
\end{equation}
Moreover, since $0<\alpha-\alpha'\leq \alpha$, Lemma~\ref{lemma weak capacitary bounds on maximal function for hajlasz sobolev functions} implies that for every $\lambda>0$ it holds that
\begin{equation}\label{equation_intermediate_estimate_capacity_maximal_function_hajlasz_sob}
    C_{\alpha -\alpha',p}(\{x_0\in \partial\Omega : M_{p_0}f(x_0)>\lambda\})\lesssim\lambda^{-p}\norm{f}_{\mathrm{M}^{\alpha ,p}}^{p}.
\end{equation}
Note that $\alpha-\alpha'=1$ only when $\alpha'=0$ and $\alpha=1$ (since $\alpha\leq 1$). If this holds then the boundary $\partial\Omega$ is $n$-uniformly rectifiable by assumption, so Theorem~\ref{thm_uniform_rectifiable_implies_bessel_mapping_Lp_to_Sobolev} shows that $\mathcal{J}_{1}:\El{p}(\partial\Omega)\to \dot{\mathrm{M}}^{1,p}(\partial\Omega)$. This justifies the application of Lemma~\ref{lemma weak capacitary bounds on maximal function for hajlasz sobolev functions} to obtain~\eqref{equation_intermediate_estimate_capacity_maximal_function_hajlasz_sob}.
Finally, observe that for any $\lambda>0$ it holds that 
\begin{equation}\label{observation_upper_level_sets_of_infinite_sum_inclusion}
    \bigg\{\sum_{j\geq 0}2^{-j\alpha_{L}}M^{\alpha - \alpha'}(M_{p,j}^{2\rho}v_g)>\lambda\bigg\}\subseteq \bigcup_{j\geq 0}\set{ M^{\alpha - \alpha'}(M_{p,j}^{2\rho}v_g)>c^{-1}2^{\frac{j\alpha_{L}}{2}}\lambda },
\end{equation}
where $c=\sum_{j\geq 0}2^{-\frac{j\alpha_{L}}{2}}>0$. By subadditivity of the capacity $C_{\alpha-\alpha',p}$ and Lemma~\ref{lemma hajlasz sobolev capacity estimate on fractional max function}, this implies that
\begin{align*}
    C_{\alpha-\alpha',p}\Big(\Big\{\sum_{j\geq 0}2^{-j\alpha_{L}}M^{\alpha - \alpha'}(M_{p,j}^{2\rho}v_g) >\lambda\Big\}\Big)&\leq \sum_{j\geq 0} C_{\alpha-\alpha' ,p}\Big(\Big\{M^{\alpha - \alpha'}(M_{p,j}^{2\rho}v_g)>c^{-1}2^{\frac{j\alpha_{L}}{2}}\lambda\Big\}\Big)\\
    &\lesssim \sum_{j\geq 0} (2^{\frac{j\alpha_{L}}{2}}\lambda)^{-p}\smallnorm{M_{p,j}^{2\rho}v_g}_{\El{p}}^{p}\\
    &\lesssim \lambda^{-p}\norm{g}_{\El{p}}^{p},
\end{align*}
where we have used the observation already made in~\eqref{equ_uniform_Lp_bound_dyadic_mitigated_truncated_tang_max_functions} that $\smallnorm{M_{p,j}^{\rho}v_{g}}_{\El{p}}\lesssim \norm{g}_{\El{p}}$ uniformly for all $j\geq 0$. Altogether, since $g\in\mathrm{D}^{\alpha}(f)\cap\El{p}(\partial\Omega)$ was arbitrary, and $\norm{G_{\alpha}f}_{\El{p}}\lesssim\norm{f}_{\dot{\mathrm{M}}^{\alpha ,p}}$ by Lemma~\ref{lemma_ equivalent norms on homogeneous Hajlasz Sobolev spaces}, this shows that for any $\lambda>0$ it holds that 
\begin{equation}\label{weak_type_capacitary_inequality_tangential_max_solution}
    C_{\alpha-\alpha' ,p}\Bigl(\Bigl\{x_{0}\in\partial\Omega : N_{*,\theta}^{\beta'}u_{f}(x_0)>\lambda\Bigl\}\Bigl)\lesssim \lambda^{-p}\norm{f}_{\mathrm{M}^{\alpha ,p}}^{p}.
\end{equation}

This estimate holds for arbitrary $f\in\mathrm{M}^{\alpha ,p}(\partial\Omega)$. We now use a standard approximation argument to complete the proof of~\eqref{divergence_set_zero_capacity_identity}. Let $f\in\mathrm{M}^{\alpha ,p}(\partial\Omega)$, and let 
\[
\tilde{f}(x)=\limsup_{r\to 0}\dashint_{\Delta(x,r)}f(y)\dd\sigma(y),\quad x\in \partial\Omega,
\]
be the pointwise representative of $f$ given by~\eqref{intro_pointwise_representative_of_sobolev_function}. Let $\eps>0$ be fixed, and use Corollary~\ref{corollary_density_M_alpha_p_compact_support} to find $h\in \mathrm{C}_{c}(\partial\Omega)\cap\mathrm{M}^{\alpha ,p}(\partial\Omega)$ such that $\norm{f-h}_{\mathrm{M}^{\alpha ,p}(\partial\Omega)}<\eps$. By continuity of $h$, for every $x_0\in\partial\Omega$ it holds that $\lim_{r\to 0}\dashint_{\Delta(x_0 ,r)}h(y)\dd\sigma(y)=h(x_0)$, hence
\begin{align*}
    \limsup_{r\to 0}\dashint_{\Delta(x_0 ,r)}(f(y)-h(y))\dd\sigma(y)&=\limsup_{r\to 0}\left(\dashint_{\Delta(x_0 ,r)}f(y)\dd\sigma(y)-\dashint_{\Delta(x_0 ,r)}h(y)\dd\sigma(y)\right)\\
    &=\tilde{f}(x_0) - h(x_0).
\end{align*}
In particular, $\smallabs{\tilde{f}(x_0) - h(x_0)}\leq M(f-h)(x_0)$ for every $x_{0}\in\partial\Omega$. Moreover, for every $X\in\Omega$ and $x_0\in\partial\Omega$, the linearity of the solution operator $g\mapsto u_{g}$ shows that 
\begin{equation*}
    u_{f}(X)-\tilde{f}(x_0)=u_{f-h}(X) + u_{h}(X)-h(x_0) + h(x_0)-\tilde{f}(x_0),
\end{equation*}
hence $\smallabs{u_{f}(X)-\tilde{f}(x_0)}\leq \abs{u_{f-h}(X)} + \abs{u_{h}(X)-h(x_0)} + M(f-h)(x_0)$. Since $u_{h}\in \mathrm{C}(\clos{\Omega})$ with $u_{h}|_{\partial\Omega}=h$, this implies that for every $x_{0}\in\partial\Omega$ it holds that
\begin{align*}
    \limsup_{\Gamma_{\theta}^{\beta'}(x_0)\ni X\to x_0}\smallabs{u_{f}(X)-\tilde{f}(x_0)}&\leq \sup_{X\in\Gamma_{\theta}^{\beta'}(x_0)}\abs{u_{f-h}(X)} + M(f-h)(x_0)\\
    &= N_{*,\theta}^{\beta'}(u_{f-h})(x_0) + M(f-h)(x_0).
\end{align*}
Consequently, Lemma~\ref{lemma weak capacitary bounds on maximal function for hajlasz sobolev functions} and~\eqref{weak_type_capacitary_inequality_tangential_max_solution} show that for any $\lambda>0$ it holds that
\begin{align*}
    &C_{\alpha-\alpha' ,p}\Bigl(\Bigl\{x_{0}\in\partial\Omega : \limsup_{\Gamma_{\theta}^{\beta'}(x_0)\ni X\to x_0}\smallabs{u_{f}(X)-\tilde{f}(x_0)}>\lambda\Bigl\}\Bigl)\\
    &\leq C_{\alpha-\alpha' ,p}\Bigl(\Bigl\{x_{0}\in\partial\Omega : N_{*,\theta}^{\beta'}(u_{f-h})(x_0)>\lambda/2\Bigl\}\Bigl) +C_{\alpha-\alpha' ,p}\Bigl(\Bigl\{x_{0}\in\partial\Omega : M(f-h)(x_0)>\lambda/2\Bigl\}\Bigl)\\
    &\lesssim \lambda^{-p}\norm{f-h}_{\mathrm{M}^{\alpha ,p}}^{p}\leq \lambda^{-p}\eps^{p}.
\end{align*}
Since $\eps>0$ and $\lambda>0$ are arbitrary, \eqref{divergence_set_zero_capacity_identity} follows from the countable subadditivity of $C_{\alpha-\alpha',p}$. 

To obtain~\eqref{divergence_set_upper_bound_hausdorff_dimension}, we could proceed as follows. Let 
\begin{equation*}
E:=\Bigl\{x_{0}\in\partial\Omega : \lim_{\Gamma_{\theta}^{\beta'}(x_0)\ni X\to x_0}u_{f}(X)\neq \tilde{f}(x_0)\Bigl\}
\end{equation*}
denote the divergence set. Since we have just proved that $C_{\alpha-\alpha'}(E)=0$, it follows from Lemma~\ref{lemma_zero_capacity_implies_zero_hausdorff_measure_epsilon_larger} that $\mathcal{H}^{s}(E)=0$ for every $s> n-(\alpha -\alpha')n$, which means that $\dim_{H}(E)\leq n-(\alpha -\alpha')n = n-n(\beta'-\beta)$. However, we must establish~\eqref{divergence_set_upper_bound_hausdorff_dimension} without using the $n$-uniform rectifiability of $\partial\Omega$. It is not difficult to see that this can be done using the very same argument that we have just used, starting from~\eqref{equation_intermediate_capacitary_est_fractional_max_special_case_proof}, but using Lemmata~\ref{lemma hausdorff measure estimate on fractional max function}, \ref{lemma Hausdorff measure estimates for riesz potentials} and \ref{lemma_hausdorff_content_weak_bound_Sobolev_M_alpha_p} instead of Lemmata~\ref{lemma hajlasz sobolev capacity estimate on fractional max function}, \ref{lemma hajlasz sobolev capacity estimates for bessel potentials} and \ref{lemma weak capacitary bounds on maximal function for hajlasz sobolev functions}, respectively. 
\end{proof}

\subsection{Tangential approach regions with exponential order of contact}\label{subsection_proof_thm_weak_tangential_exp}
This section is concerned with the proof of Theorem~\ref{intro_main_thm_weak_exp_contact}. Specifically, the $\sigma$-almost everywhere limit~\eqref{intro_main_thm_ae_exponential_limit} follows from Lemma~\ref{weak_expo_tangential_estimates_alpha=n/p} below, the Hausdorff measure estimate~\eqref{intro_main_exp_hausdorff_meas_estimate_subexp_region} is proved in Lemma~\ref{lemma_hausdorff_measure_divergence_set_on_subexpo_regions}, and the capacity estimate~\eqref{intro_main_thm_exp_capacitary_vanish} and its consequence~\eqref{intro_main_thm_exp_hausdorff_dim_zero} are proved in Lemma~\ref{lemma_capacity_and_hausdorf_divergence_set_on_alg_regions_for_alpha=n/p}.

We recall the approach regions making exponential order of contact with the boundary which were defined in Section~\ref{subsection_introduction_tangential_approach_regions}. For any $\gamma>0$, we introduced $\Theta_{\gamma}:(0,\infty)\to (0,\infty)$ defined for all $s>0$ by
\begin{equation*}
    \Theta_{\gamma}(s)=\left\{
    \begin{array}{ll}
        \left(\log \frac{1}{s}\right)^{-\gamma}, & \textup{ if }0<s<e^{-\gamma}; \\
         e^{\gamma}\gamma^{-\gamma} s,& \textup{ if }s\geq e^{-\gamma}. 
    \end{array}
    \right.
\end{equation*}
We remark that both $\Theta_{\gamma}$ and $s\mapsto \frac{s}{\Theta_{\gamma}(s)}$ are non-decreasing on $(0,\infty)$, and also that 
\begin{equation}\label{linear_lower_bound_exponential_approach_theta_function}
    \Theta_{\gamma}(s)\geq e^{\gamma}\gamma^{-\gamma}s \quad \textup{ for every }s\in (0,\infty).
\end{equation}
For $x_{0}\in\partial\Omega$, $\theta>0$, and $\gamma>0$, the tangential approach regions with exponential contact are
\begin{equation*}
    \Gamma_{\theta}^{\exp , \gamma}(x_{0})=\set{X\in\Omega : \abs{X-x_{0}}<\theta\cdot\Theta_{\gamma}(\delta(X))},
\end{equation*}
and the corresponding maximal function
\begin{equation*}
    N_{*,\theta}^{\exp ,\gamma}u(x_{0})=\sup_{X\in\Gamma_{\theta}^{\exp,\gamma}(x_{0})}\abs{u(X)}\quad\textup{ for all }x_{0}\in\partial\Omega.
\end{equation*}

To obtain weak-type estimates for these maximal functions in Lemma~\ref{weak_expo_tangential_estimates_alpha=n/p}, we shall need an Orlicz space version of the Hölder inequality used in the proof of Lemma~\ref{weak_tangential_estimates_alpha<n/p} to estimate term $\circled{C}$, with the aim of exploiting the Sobolev--Poincaré inequality from Lemma~\ref{lemma_Sobolev--Poincaré_ineq_Hajlasz_space} (more specifically, in this case, the Trudinger inequality~\eqref{trudinger_inequality_in_M_alpha_p}). This insight comes from the argument of Dorronsoro in the Euclidean case~\cite[p. 678]{Dorronsoro_1986}.
We start by introducing some terminology. In the following we let $(X,\mu)$ denote an arbitrary measure space.
\begin{definition}\label{definition_orlicz_norm_space}
    A Young function is a continuous, strictly increasing, and convex function $\Phi : [0,\infty) \to [0,\infty)$ which satisfies $\Phi(0)=0$ and $\lim_{t\to\infty}\Phi(t)=\infty$. The $\Phi$-Orlicz norm of a measurable function $f: X\to\R$ is defined as 
    \begin{equation*}
        \norm{f}_{\Phi(\mathrm{L})(X,\mu)}=\inf\set{\lambda>0 : \int_{X}\Phi\left(\frac{\abs{f(x)}}{\lambda}\right)\dd\mu(x)\leq 1},
    \end{equation*}
    and $\norm{f}_{\Phi(\mathrm{L})(X,\mu)}=\infty$ if there exist no such $\lambda>0$. If $\norm{f}_{\Phi(\mathrm{L})(X,\mu)}<\infty$, we say that $f$ belongs to the $\Phi$-Orlicz space $\Phi(\mathrm{L})(X,\mu)$.
\end{definition}
The following lemma provides the Hölder-type inequality that we shall need in the proof of Lemma~\ref{weak_expo_tangential_estimates_alpha=n/p}. We defer the proof to Appendix~\ref{appendix_proof_holder_orlicz}.
\begin{lem}\label{lemma_specific_orlicz_holder}
    Let $q\in (1,\infty)$ and let $\Phi:[0,\infty)\to [0,\infty)$ be given by $\Phi(s)=s\log(1+s)^{1/q}$ for all $s\geq 0$. Then $\Phi$ is a Young function, and for any measurable functions $f,g : X\to\R$ it holds that
    \begin{equation*}
    \int_{X}\abs{f(x)g(x)}\dd\mu(x)\leq 2\norm{f}_{\Phi(\mathrm{L})(X,\mu)}\max\set{ 1 ,\; \frac{1}{q} \int_{X}\exp(2\abs{g(x)}^{q})\dd\mu(x)}.
    \end{equation*}
\end{lem}
We now have all the preliminaries needed to obtain the weak-type estimate for tangential approach with exponential order of contact.
\begin{lem}\label{weak_expo_tangential_estimates_alpha=n/p}
    Let $p>1$ be such that the $\El{p}$ Dirichlet problem $(\mathcal{D})^{L}_{p}$ is solvable. Let $\alpha\in (0,1]$ such that $\alpha =\frac{n}{p}$ and $\gamma=\frac{p-1}{n}$. Let $f\in\mathrm{M}^{\alpha ,p}(\partial\Omega)$ and $u_{f}\in\mathrm{W}^{1,2}_{\loc}(\Omega)\cap \mathrm{C}(\Omega)$ be the solution to $(\mathcal{D})^{L}_{p}$ with boundary data $f$ given by~\eqref{definition_unique_solution_by_integral_against_Poisson_kernel}. Then, the following weak-type estimate holds:
    \begin{equation*}
        \sigma(\{ x_{0}\in\partial\Omega : N_{*,\theta}^{\exp, \gamma}u_{f}(x_0)>\lambda\})\lesssim \lambda^{-p}\norm{f}^{p}_{\mathrm{M}^{\alpha ,p}}\quad \textup{ for every }\lambda>0.
    \end{equation*}
\end{lem}
\begin{proof}
Let $f\in\mathrm{M}^{\alpha ,p}(\partial\Omega)$, and let $g\in\mathrm{D}^{\alpha}(f)\cap \El{p}_{+}(\partial\Omega)$. Let $x_{0}\in\partial\Omega$ and $X\in \Gamma^{\exp,\gamma}_{\theta}(x_0)$ be fixed. Let $\hat{x}\in\partial\Omega$ be some touching point for $X$, i.e. such that $\abs{\hat{x} - X}=\delta(X)$. Let us write $s:=\delta(X)$, and $t:=\abs{\hat{x} - x_{0}}$. We introduce the auxiliary function $\rho:(0,\infty)\to (0,\infty)$ given by 
\begin{equation*}
\rho(\ell)= (\gamma^{\gamma}e^{-\gamma}+\theta)\Theta_{\gamma}(\ell)\quad\textup{ for every }\ell>0. 
\end{equation*}
Note that both $\rho$ and $\ell\mapsto \frac{\ell}{\rho(\ell)}$ are non-decreasing on $(0,\infty)$, because $\Theta_{\gamma}$ has the same property.
Since $X\in\Gamma_{\theta}^{\exp,\gamma}(x_0)$, we have $\abs{X-x_{0}}< \theta\Theta_{\gamma}(s)$, hence it follows from the triangle inequality and~\eqref{linear_lower_bound_exponential_approach_theta_function} that
\begin{equation*}
    \abs{\hat{x} - x_0}\leq \abs{\hat{x} - X} + \abs{X- x_{0}} < s + \theta\Theta_{\gamma}(s)\leq (\gamma^{\gamma}e^{-\gamma}+\theta)\Theta_{\gamma}(s)=\rho(s).
\end{equation*}
With the notation of~\eqref{notation_approach_region_arbitrary_nondecreasing_function}, this precisely means that $(s,\hat{x})\in \Gamma^{\rho}(x_0)$.

Let $j\geq 0$ be fixed. We proceed as in the proof of Lemma~\ref{weak_tangential_estimates_alpha<n/p} above and estimate the $j$th term in the sum in the right-hand side of~\eqref{estimate_solution_in_terms_integral_bdry_data_Lp}. Again, we treat two cases. If $2^{j}s \geq \rho(s)$ or $s\geq e^{-\gamma}$, then $\Delta(\hat{x} , 2^{j+2}s)\subseteq \Delta(x_{0} , c_{\gamma,\theta}2^{j+2}s)$, where $c_{\gamma, \theta}>0$ depends only on $\gamma$ and $\theta$. Therefore, by $n$-Ahlfors--David regularity we have
\begin{equation*}
    \left(\dashint_{\Delta(\hat{x} , 2^{j+2}s)}\abs{f(y)}^{p_{0}}\dd\sigma(y)\right)^{1/p_{0}}\lesssim \left(\dashint_{\Delta(x_0 , (6+\theta)2^{j}s)}\abs{f(y)}^{p_{0}}\dd\sigma(y)\right)^{1/p_{0}}\leq M_{p_{0}}f(x_0).
\end{equation*}
If $2^{j}s < \rho(s)$ and $s < e^{-\gamma}$, then we proceed as in~\eqref{second_step_in_proof_of_main_theroem_close_to_boundary} in the proof of Lemma~\ref{weak_tangential_estimates_alpha<n/p}, and the only non-trivial terms left to be dealt with are $\RNum{2}$ and $\circled{C}$. 

Starting with $\RNum{2}$, recall the function $v_g$ introduced in~\eqref{equa_definition_v_g_for_proof}, and note that since $\alpha=\frac{n}{p}$, $s<e^{-\gamma}$, and $\rho$ is non-decreasing, we can estimate
\begin{equation*}
    \RNum{2}=(2^{j+2}s)^{\frac{n}{p}}v_{g}(2^{j}s , \hat{x})= 4^{\frac{n}{p}}\rho(s)^{\frac{n}{p}}\left(\frac{2^{j}s}{\rho(s)}\right)^{\frac{n}{p}}v_{g}(2^{j}s , \hat{x})\lesssim M_{p,j}^{\rho}v_{g}(x_0)
\end{equation*}
where $M_{p,j}^{\rho}$ is the maximal function introduced in~\eqref{definition_mitigated_tangential_maximal_function_j}, and the implicit constant depends only on $n$, $p$, $\theta$ and $\gamma$. Also note, as in~\eqref{equ_uniform_Lp_bound_dyadic_mitigated_truncated_tang_max_functions}, that Theorem~\ref{thm_domination_mitigated_tagential_max_by_nontangential_max} implies that $\smallnorm{M_{p,j}^{\rho}v_{g}}_{\El{p}}\lesssim \norm{g}_{\El{p}}$, where the implicit constant does not depend on $j$.

We now turn to estimating $\circled{C}$. Let us write 
\begin{align*}
    \circled{C}=\int_{\Delta(x_0 , 2t)}\smallabs{f(y) - (f)_{\Delta(x_0,2t)}}\frac{\ind{\Delta(\hat{x} , 2^{j+2}s)}(y)}{\sigma(\Delta(\hat{x} , 2^{j+2}s))}\dd\sigma(y)=\int_{\Delta}\smallabs{f(y) - (f)_{\Delta}}\chi_{j}(y)\dd\sigma(y),
\end{align*}
where we have introduced the shorthand notation $\Delta=\Delta(x_0 , 2t)$ and $\chi_{j}(y)=\frac{\ind{\Delta(\hat{x} , 2^{j+2}s)}(y)}{\sigma(\Delta(\hat{x} , 2^{j+2}s))}$ for all $y\in\partial\Omega$. Let $q\in(1,\infty)$ be defined by $\frac{1}{p}+\frac{1}{q}=1$ and let $\Phi:[0,\infty)\to [0,\infty)$ be the Young function given by $\Phi(s)=s\log(1+s)^{1/q}$ for all $s\geq 0$. We introduce a parameter $\eps>0$ so small that $2\eps^{q}\leq B_1$, where $B_{1}>0$ is the constant appearing in the Trudinger inequality~\eqref{trudinger_inequality_in_M_alpha_p} from Lemma~\ref{lemma_Sobolev--Poincaré_ineq_Hajlasz_space}. Using Lemma~\ref{lemma_specific_orlicz_holder} we may write
\begin{align*}
    \circled{C}&= \int_{\Delta}\smallabs{f(y) - (f)_{\Delta}}\chi_{j}(y)\dd\sigma(y)\\
    &= \eps^{-1}\sigma(\Delta)\norm{G_{\alpha}f}_{\El{p}(5\Delta)}\dashint_{\Delta}\eps\frac{\abs{f(y)-(f)_{\Delta}}}{\norm{G_{\alpha}f}_{\El{p}(5\Delta)}}\chi_{j}(y)\dd\sigma(y)\\
    &\leq 2\eps^{-1}\sigma(\Delta)\norm{G_{\alpha}f}_{\El{p}(5\Delta)}\norm{\chi_{j}}_{\Phi(\mathrm{L})(\Delta ,\frac{\sigma}{\sigma(\Delta)})}\max\set{1 , \frac{1}{q}\dashint_{\Delta}\exp\left(\!2\eps^{q}\left(\frac{\abs{f(y) - (f)_{\Delta}}}{\norm{G_{\alpha}f}_{\El{p}(5\Delta)}}\right)^{q}\right)\dd\sigma(y)}\\
    &\leq 2\eps^{-1}\sigma(\Delta)\norm{G_{\alpha}f}_{\El{p}(5\Delta)}\norm{\chi_{j}}_{\Phi(\mathrm{L})(\Delta ,\frac{\sigma}{\sigma(\Delta)})}\max\set{ 1, \frac{B_2}{q}},
\end{align*}
where $B_{2}>0$ is the other constant appearing in the Trudinger inequality~\eqref{trudinger_inequality_in_M_alpha_p}. 

We need to estimate $\norm{\chi_{j}}_{\Phi(\mathrm{L})(\Delta ,\frac{\sigma}{\sigma(\Delta)})}$. We claim that there exists a constant $c>0$, depending only on $n$, $p$, $\theta$ and $n$-Ahlfors--David regularity, such that
\begin{equation}\label{orlicz_norm_chi_j_bound}
\norm{\chi_{j}}_{\Phi(\mathrm{L})(\Delta ,\frac{\sigma}{\sigma(\Delta)})}\leq c \left(\log\frac{1}{s}\right)^{1/q}\sigma(\Delta)^{-1},
\end{equation}
uniformly for all $j\geq 0$. Let us take this for granted for now. Since by assumption $s<e^{-\gamma}$, we have $t=\abs{\hat{x} - x_0}<\rho(s)= c_{\theta,\gamma}\left(\log\frac{1}{s}\right)^{-\gamma}$, where $c_{\theta,\gamma}=(\gamma^{\gamma}e^{-\gamma}+\theta)$ and $\gamma=\frac{p-1}{n}$. Since also $\Delta=\Delta(x_0 , 2t)$, we may use~\eqref{orlicz_norm_chi_j_bound} and $n$-Ahlfors--David regularity to write
\begin{align}
\begin{split}\label{estimate_term_C_proof_exp_weak}
    \circled{C}&\lesssim \left(\log\frac{1}{s}\right)^{1/q}\norm{G_{\alpha}f}_{\El{p}(5\Delta)}=\left(\log\frac{1}{s}\right)^{1/q}\sigma(5\Delta)^{1/p}\left(\dashint_{5\Delta}G_{\alpha}f(y)^{p}\dd\sigma(y)\right)^{1/p}\\
    &\lesssim \left(\log\frac{1}{s}\right)^{1/q}t^{n/p}M_{p}(G_{\alpha}f)(x_0)\lesssim M_{p}(G_{\alpha}f)(x_0),
\end{split}
\end{align}
where the implicit constant depends only on $n$, $p$, $\theta$ and $n$-Ahlfors--David regularity.

Let us now turn to the proof of the claim~\eqref{orlicz_norm_chi_j_bound}. We introduce $\lambda=a \left(\log\frac{1}{s}\right)^{1/q}\sigma(\Delta)^{-1}$ for some $a>0$ which will be determined later on. We may use $n$-Ahlfors--David regularity to write
\begin{align*}
    \lambda&= a c_{\theta,\gamma}^{-n}\left(\log\frac{1}{s}\right)^{\frac{1}{q} + \gamma n} c_{\theta,\gamma}^{n}\left(\log\frac{1}{s}\right)^{-\gamma n}\sigma(\Delta)^{-1}\\
    &\geq a c_{\theta,\gamma}^{-n}\left(\log\frac{1}{s}\right)^{p-\frac{1}{p}} t^{n}\sigma(\Delta)^{-1}\\
    &\geq a c_{\theta,\gamma}^{-n}\gamma^{p-\frac{1}{p}} t^{n} C^{-1}2^{-n}t^{-n}=a c_{\theta,\gamma}^{-n}\gamma^{p-\frac{1}{p}}C^{-1}2^{-n},
\end{align*}
where $C\geq 1$ is the $n$-Ahlfors--David regularity constant. Hence $\lambda\geq C_{1}a $, where $C_{1}>0$ is a constant depending only on $n$,$p$, $\theta$ and $n$-Ahlfors--David regularity. We now claim that for any $b>0$ the following inequality holds (using that $0<s<e^{-\gamma}$):
\begin{equation}\label{logarithm_inequality}
    \log(1+b s^{-n})\leq \gamma^{-1}\max\set{1,\; \frac{\log(1+b)}{\log(2)}}\log(1+e^{n\gamma})\log\left(\frac{1}{s}\right).
\end{equation}
This follows from a combination of two inequalities. The first is 
\[
\log(1+ bx)\leq \max\set{1 ,\frac{\log(1+b)}{\log(2)}}\log(1+x) \textup{ for every }x\geq 1.
\]
If $b\leq 1$, this is clear. If $b>1$, then this follows from the fact that the function $x\mapsto \frac{\log(1+bx)}{\log(1+x)}$ is non-increasing on $(0,\infty)$, since then $\frac{\log(1+bx)}{\log(1+x)}\leq \frac{\log(1+b)}{\log(2)}$ for all $x\geq 1$.
The second inequality is 
\[
\log(1+x^{n})\leq \gamma^{-1}\log(1+e^{n\gamma})\log(x)\textup{ for every }x\geq e^{\gamma}.
\]
This follows from the fact that the function $x\mapsto \frac{\log(1+x^{n})}{\log(x)}$ is non-increasing on $[1,\infty)$, since then $\frac{\log(1+x^{n})}{\log(x)}\leq \frac{\log(1+e^{n\gamma})}{\log(e^{\gamma})}=\gamma^{-1}\log(1+e^{n\gamma})$ for every $x\geq e^{\gamma}$.

Observe that by $n$-Ahlfors--David regularity it holds 
\[
\chi_{j}(y)\leq \sigma(\Delta(\hat{x} , 2^{j+2}s))^{-1}\leq C (2^{j+2}s)^{-n}\leq Cs^{-n}
\]
for every $y\in\partial\Omega$. Using~\eqref{logarithm_inequality}, we may now estimate
\begin{align}
\begin{split}\label{main_estimate_orlicz_norm_chi_j}
    \dashint_{\Delta}\Phi\left(\frac{\chi_{j}(y)}{\lambda}\right)\dd\sigma(y)&=\lambda^{-1}\sigma(\Delta)^{-1}\int_{\Delta}\chi_{j}(y)\log(1+\lambda^{-1}\chi_{j}(y))^{1/q}\dd\sigma(y)\\
    &\leq \lambda^{-1}\sigma(\Delta)^{-1}\int_{\Delta}\chi_{j}(y)\log(1+CC_{1}^{-1}a^{-1}s^{-n})^{1/q}\dd\sigma(y)\\
    &\leq a^{-1}\left(\log\frac{1}{s}\right)^{-1/q}\log(1+CC_{1}^{-1}a^{-1}s^{-n})^{1/q}\\
    &\leq a^{-1}\gamma^{-1/q}\max\set{1,\; \frac{\log(1+CC_{1}^{-1}a^{-1})}{\log(2)}}^{1/q}\log(1+e^{n\gamma})^{1/q}.
\end{split}
\end{align}
We may now choose $a>0$ large enough, depending only on $n$, $p$, $\theta$ and $n$-Ahlfors--David regularity, such that the right-hand side of~\eqref{main_estimate_orlicz_norm_chi_j} is smaller than $1$. It follows that $\norm{\chi_{j}}_{\Phi(\mathrm{L})(\Delta ,\frac{\sigma}{\sigma(\Delta)})}\leq \lambda$ and the claim~\eqref{orlicz_norm_chi_j_bound} follows.

Putting everything together, we obtain the following bound, for every $j\geq 0$:
\begin{align*}
    \left(\dashint_{\Delta(\hat{x} , 2^{j+2}s)}\abs{f(y)}^{p_{0}}\dd\sigma(y)\right)^{1/p_{0}}&\lesssim M_{p_{0}}f(x_0) + \circled{B}+\circled{C}+\circled{D} + \RNum{2}\\
    &\lesssim M_{p_{0}}f(x_0) + Mf(x_0) + M_{p}(G_{\alpha}f)(x_0) + M_{p,j}^{\rho}v_{g}(x_0)\\
    &\lesssim M_{p_{0}}f(x_0) + M_{p}(G_{\alpha}f)(x_0) + M_{p,j}^{\rho}v_{g}(x_0).
\end{align*}
As a consequence, since $X\in\Gamma_{\theta}^{\exp,\gamma}(x_0)$ was arbitrary, we obtain
\begin{equation*}
    N_{*,\theta}^{\exp,\gamma}u_{f}(x_0)=\sup_{X\in\Gamma_{\theta}^{\exp,\gamma}(x_0)}\abs{u_{f}(X)}\lesssim M_{p_{0}}f(x_0) + M_{p}(G_{\alpha}f)(x_0) + \sum_{j\geq 0}2^{-j\alpha_{L}}M_{p,j}^{\rho}v_{g}(x_0).
\end{equation*}
We may now conclude exactly as in the proof of Lemma~\ref{weak_tangential_estimates_alpha<n/p}.
\end{proof}
\begin{lem}\label{lemma_hausdorff_measure_divergence_set_on_subexpo_regions}
    Let $p>1$ be such that the $\El{p}$ Dirichlet problem $(\mathcal{D})^{L}_{p}$ is solvable. Let $\alpha\in (0,1]$ and suppose that $\alpha p=n$. Let $f\in\mathrm{M}^{\alpha ,p}(\partial\Omega)$, and let $u_{f}$ be the solution to $(\mathcal{D})^{L}_{p}$ with boundary data $f$ given by~\eqref{definition_unique_solution_by_integral_against_Poisson_kernel}. Then, for any $\delta>\frac{p-1}{n}$ it holds that
    \begin{equation*}
        \mathcal{H}^{\frac{p-1}{\delta}}\Bigl(\Bigl\{x_0\in\partial\Omega : \lim_{\Gamma_{\theta}^{\exp,\delta}(x_0)\ni X\to x_0} u_{f}(X)\neq \tilde{f}(x_0)\Bigl\}\Bigl)=0,
    \end{equation*}
     where $\tilde{f}$ is the representative of $f$ from~\eqref{intro_pointwise_representative_of_sobolev_function}. 
\end{lem}
\begin{proof}
Let $f\in\mathrm{M}^{\alpha ,p}(\partial\Omega)$, and let $g\in\mathrm{D}^{\alpha}(f)\cap \El{p}_{+}(\partial\Omega)$. Let $\delta>\gamma:=\frac{p-1}{n}$ be fixed, and let $x_{0}\in\partial\Omega$ and $X\in \Gamma^{\exp,\delta}_{\theta}(x_0)$. Let $\hat{x}\in\partial\Omega$ be some touching point for $X$, i.e. such that $\abs{\hat{x} - X}=\delta(X)$. Let us write $s=\delta(X)$, and $t=\abs{\hat{x} - x_{0}}$.
Let us introduce the auxiliary function $\rho:(0,\infty)\to (0,\infty)$ given by 
\begin{equation*}
\rho(\ell)= (\delta^{\delta}e^{-\delta}+\theta)\Theta_{\delta}(\ell)\quad\textup{ for every }\ell>0. 
\end{equation*}
Note that both $\rho$ and $\ell\mapsto \frac{\ell}{\rho(\ell)}$ are non-decreasing on $(0,\infty)$, because $\Theta_{\delta}$ has the same property.
Since $X\in\Gamma_{\theta}^{\exp,\delta}(x_0)$, we have $\abs{X-x_{0}}< \theta\Theta_{\delta}(s)$, hence it follows from the triangle inequality and~\eqref{linear_lower_bound_exponential_approach_theta_function} that
\begin{equation*}
    \abs{\hat{x} - x_0}\leq \abs{\hat{x} - X} + \abs{X- x_{0}} < s + \theta\Theta_{\delta}(s)\leq (\delta^{\delta}e^{-\delta}+\theta)\Theta_{\delta}(s)=\rho(s).
\end{equation*}
With the notation of~\eqref{notation_approach_region_arbitrary_nondecreasing_function}, this precisely means that $(s,\hat{x})\in \Gamma^{\rho}(x_0)$.

Let $j\geq 0$ be fixed. We proceed as in the proof of Lemma~\ref{weak_tangential_estimates_alpha<n/p} above and estimate the $j$th term in the sum in the right-hand side of~\eqref{estimate_solution_in_terms_integral_bdry_data_Lp}. Again, we treat two cases. If $2^{j}s \geq \rho(s)$ or $s\geq e^{-\delta}$, then $\Delta(\hat{x} , 2^{j+2}s)\subseteq \Delta(x_{0} , c_{\delta,\theta}2^{j+2}s)$, where $c_{\delta, \theta}>0$ depends only on $\delta$ and $\theta$. Therefore, by $n$-Ahlfors--David regularity we have
\begin{equation*}
    \left(\dashint_{\Delta(\hat{x} , 2^{j+2}s)}\abs{f(y)}^{p_{0}}\dd\sigma(y)\right)^{1/p_{0}}\lesssim \left(\dashint_{\Delta(x_0 , (6+\theta)2^{j}s)}\abs{f(y)}^{p_{0}}\dd\sigma(y)\right)^{1/p_{0}}\leq M_{p_{0}}f(x_0).
\end{equation*}
If $2^{j}s < \rho(s)$ and $s < e^{-\delta}$, then we proceed as in~\eqref{second_step_in_proof_of_main_theroem_close_to_boundary} in the proof of Lemma~\ref{weak_tangential_estimates_alpha<n/p}, and the only non-trivial terms left to be dealt with are $\RNum{2}$ and $\circled{C}$. 

We start with $\RNum{2}$. Since $\alpha=\frac{n}{p}$, recalling the function $v_g$ introduced in~\eqref{equa_definition_v_g_for_proof}, we can estimate
\begin{equation*}
    \RNum{2}=(2^{j+2}s)^{\frac{n}{p}}v_{g}(2^{j}s , \hat{x})\eqsim \rho(s)^{\frac{n}{p}}\left(\frac{2^{j}s}{\rho(s)}\right)^{\frac{n}{p}}v_{g}(2^{j}s , \hat{x}).
\end{equation*}
Letting $r=\rho(s)$, we see that $(s,\hat{x})\in\Gamma^{2\rho}(y)$ for every $y\in\Delta(x_0 ,r)$, where we are using the notation introduced in~\eqref{notation_approach_region_arbitrary_nondecreasing_function}. Moreover, since $s<e^{-\delta}$ and $\rho$ is monotone increasing, we have $r=\rho(s)\leq \rho(e^{-\delta})\lesssim 1$. Consequently, the argument used in~\eqref{align_domination_algebraic_by_frac_max_function} in the proof of Lemma~\ref{lemma_zero_capacity_divergence_set_alpha p<n} shows that 
\begin{equation*}
\RNum{2}\eqsim \rho(s)^{\frac{n}{p}}\left(\frac{2^{j}s}{\rho(s)}\right)^{\frac{n}{p}}v_{g}(2^{j}s , \hat{x})\lesssim M^{n/p}(M_{p,j}^{2\rho}v_{g})(x_0),
\end{equation*}
where $M_{p,j}^{\rho}$ is the maximal function operator introduced in~\eqref{definition_mitigated_tangential_maximal_function_j}, and the implicit constant depends only on $n$, $p$, $\theta$ and $\delta$. We also recall that the fractional maximal function $M^{n/p}$ was defined in~\eqref{definition_fractional_max_function_inhomogeneous}.

To estimate $\circled{C}$, we note that since $\delta>\gamma$, it holds that $s<e^{-\delta}<e^{-\gamma}$, and since $\log\frac{1}{s}>\delta$, it follows that $\left(\log\frac{1}{s}\right)^{-\delta}<\delta^{-\delta}\delta^{\gamma}\left(\log\frac{1}{s}\right)^{-\gamma}$. Hence,
\begin{equation*}
    t=\abs{\hat{x}-x_0}<(\delta^{\delta}e^{-\delta}+\theta)\left(\log\frac{1}{s}\right)^{-\delta}\leq c_{\gamma,\delta,\theta}\left(\log\frac{1}{s}\right)^{-\gamma}.
\end{equation*}
Thus, modulo unimportant multiplicative constants, we are in the same regime as in the estimate of term $\circled{C}$ in the proof of Lemma~\ref{weak_expo_tangential_estimates_alpha=n/p}. Hence, if $q\in(1,\infty)$ is defined by $\frac{1}{p}+\frac{1}{q}=1$, then~\eqref{estimate_term_C_proof_exp_weak} shows that
\begin{equation*}
    \circled{C}\lesssim \left(\log\frac{1}{s}\right)^{1/q}\norm{G_{\alpha}f}_{\El{p}(\Delta(x_0,10t))}\eqsim\left(\log\frac{1}{s}\right)^{1/q}t^{n/p}\left(\dashint_{\Delta(x_0 , 10t)}G_{\alpha}f(y)^{p}\dd\sigma(y)\right)^{1/p} .
\end{equation*}
Since $t\lesssim \left(\log\frac{1}{s}\right)^{-\delta}$, we have $\log\frac{1}{s}\lesssim t^{-1/\delta}$, whence $\left(\log\frac{1}{s}\right)^{1/q}t^{n/p}\lesssim t^{\frac{n}{p}-\frac{1}{\delta q}}=t^{\frac{1}{p}\left(n-\frac{p-1}{\delta}\right)}$. This implies that 
\begin{equation*}
    \circled{C}\lesssim t^{\frac{1}{p}\left(n-\frac{p-1}{\delta}\right)}\left(\dashint_{\Delta(x_0 , 10t)}G_{\alpha}f(y)^{p}\dd\sigma(y)\right)^{1/p}\lesssim \widetilde{M}^{\frac{1}{p}\left(n-\frac{p-1}{\delta}\right)}_{p}(G_{\alpha}f)(x_0),
\end{equation*}
where we recall that the fractional maximal functions $\widetilde{M}_{p}^{\beta}$ were defined in~\eqref{definition_fractional_function_homoegeneous}. Putting everything together, we obtain the following bound:
\begin{align*}
    \left(\dashint_{\Delta(\hat{x} , 2^{j+2}s)}\abs{f(y)}^{p_{0}}\dd\sigma(y)\right)^{1/p_{0}}&\lesssim M_{p_{0}}f(x_0) + \circled{B}+\circled{C}+\circled{D} + \RNum{2}\\
    &\mkern-36mu\lesssim M_{p_{0}}f(x_0) + Mf(x_0) +\widetilde{M}^{\frac{1}{p}\left(n-\frac{p-1}{\delta}\right)}_{p}(G_{\alpha}f)(x_0) + M^{n/p}(M_{p,j}^{2\rho}v_{g})(x_0)\\
    &\mkern-36mu\lesssim M_{p_{0}}f(x_0) + \widetilde{M}^{\frac{1}{p}\left(n-\frac{p-1}{\delta}\right)}_{p}(G_{\alpha}f)(x_0) + \widetilde{M}^{\frac{1}{p}\left(n-\frac{p-1}{\delta}\right)}(M_{p,j}^{2\rho}v_{g})(x_0),
\end{align*}
where we have used the fact that $\frac{1}{p}\left(n-\frac{p-1}{\delta}\right)\leq \frac{n}{p}$ to dominate $M^{n/p}$ by $\widetilde{M}^{\frac{1}{p}\left(n-\frac{p-1}{\delta}\right)}$.
As a consequence, since $X\in \Gamma^{\exp,\delta}_{\theta}(x_0)$ was arbitrary, as before it follows from Lemma~\ref{lemma_classical_estimate_touching_points} that
\begin{align*}
    N_{*,\theta}^{\exp,\delta}u_{f}(x_0)&=\sup_{X\in\Gamma_{\theta}^{\exp,\delta}(x_0)}\abs{u_{f}(X)}\\
    &\lesssim M_{p_{0}}f(x_0) + \widetilde{M}^{\frac{1}{p}\left(n-\frac{p-1}{\delta}\right)}_{p}(G_{\alpha}f)(x_0) + \sum_{j\geq 0}2^{-j\alpha_{L}}\widetilde{M}^{\frac{1}{p}\left(n-\frac{p-1}{\delta}\right)}(M_{p,j}^{2\rho}v_{g})(x_0).
\end{align*}
We now obtain weak-type bounds for the maximal functions on the right-hand side of this estimate.
First, since $f\in\mathrm{M}^{\alpha ,p}(\partial\Omega)$ with $\alpha=\frac{n}{p}$ and $\frac{p-1}{\delta}>0$, Lemma~\ref{lemma_hausdorff_content_weak_bound_Sobolev_M_alpha_p} shows that there exists $\kappa=\kappa(n,p,\delta)>0$ such that for any $\lambda>0$ it holds that 
\begin{equation*}
    \mathcal{H}^{\frac{p-1}{\delta}}_{\infty}(\{ x_{0}\in\partial\Omega : M_{p_0}f(x_0)>\lambda\})\lesssim \lambda^{-p}\norm{f}_{\mathrm{M}^{\alpha ,p}}^{p} + (\lambda^{-1}\norm{f}_{\mathrm{M}^{\alpha ,p}})^{\kappa}.
\end{equation*}
Moreover, since $\frac{1}{p}(n-\frac{p-1}{\delta})\in (0,\frac{n}{p})$ and $n-\frac{1}{p}(n-\frac{p-1}{\delta})p=\frac{p-1}{\delta}$, Lemma~\ref{lemma hausdorff measure estimate on fractional max function} shows that for any $\lambda>0$ it holds that 
\begin{equation*}
    \mathcal{H}^{\frac{p-1}{\delta}}_{\infty}(\{ x_{0}\in\partial\Omega : \widetilde{M}^{\frac{1}{p}\left(n-\frac{p-1}{\delta}\right)}_{p}(G_{\alpha}f)(x_0)>\lambda\})\lesssim \lambda^{-p}\norm{G_{\alpha}f}_{\El{p}}^{p}.
\end{equation*}
Finally, using the same observation that was made in~\eqref{observation_upper_level_sets_of_infinite_sum_inclusion} in the proof of Lemma~\ref{lemma_zero_capacity_divergence_set_alpha p<n}, we see that if $c=\sum_{j\geq 0}2^{-\frac{j\alpha_{L}}{2}}$ then for any $\lambda>0$ it holds that 
\begin{align*}
    \mathcal{H}^{\frac{p-1}{\delta}}_{\infty}\Big(\Big\{\sum_{j\geq 0}2^{-j\alpha_{L}}\widetilde{M}^{\frac{1}{p}\left(n-\frac{p-1}{\delta}\right)}(M_{p,j}^{2\rho}v_g) >\lambda\Big\}\Big)&\leq \sum_{j\geq 0} \mathcal{H}^{\frac{p-1}{\delta}}_{\infty}\Big(\Big\{\widetilde{M}^{\frac{1}{p}\left(n-\frac{p-1}{\delta}\right)}(M_{p,j}^{2\rho}v_g)>c^{-1}2^{\frac{j\alpha_{L}}{2}}\lambda\Big\}\Big)\\
    &\lesssim \sum_{j\geq 0} (2^{\frac{j\alpha_{L}}{2}}\lambda)^{-p}\smallnorm{M_{p,j}^{2\rho}v_g}_{\El{p}}^{p}\\
    &\lesssim \lambda^{-p}\norm{g}_{\El{p}}^{p},
\end{align*}
where we have again used Lemma~\ref{lemma hausdorff measure estimate on fractional max function} to obtain the second inequality, and the uniform bound $\smallnorm{M_{p,j}^{2\rho}v_g}_{\El{p}}\lesssim  \norm{g}_{\El{p}}$ for all $j\geq 0$, which follows from Theorem~\ref{thm_domination_mitigated_tagential_max_by_nontangential_max} as in~\eqref{equ_uniform_Lp_bound_dyadic_mitigated_truncated_tang_max_functions}, to obtain the third. Altogether, since $g\in\mathrm{D}^{\alpha}(f)\cap\El{p}_{+}(\partial\Omega)$ was arbitrary, and $\norm{G_{\alpha}f}_{\El{p}}\lesssim\norm{f}_{\dot{\mathrm{M}}^{\alpha ,p}}$ by Lemma~\ref{lemma_ equivalent norms on homogeneous Hajlasz Sobolev spaces}, this shows that for any $\lambda>0$ and $f\in\mathrm{M}^{\alpha ,p}(\partial\Omega)$ it holds that
\begin{equation*}
    \mathcal{H}^{\frac{p-1}{\delta}}_{\infty}(\{ x_{0}\in\partial\Omega : N_{*,\theta}^{\exp,\delta}u_{f}(x_0)>\lambda\})\lesssim \lambda^{-p}\norm{f}_{\mathrm{M}^{\alpha ,p}}^{p} + (\lambda^{-1}\norm{f}_{\mathrm{M}^{\alpha ,p}})^{\kappa}.
\end{equation*}
We may now conclude by using a standard approximation argument of the type that was used at the end of the proof of Lemma~\ref{lemma_zero_capacity_divergence_set_alpha p<n}.
\end{proof}
Finally, we conclude this section by the proof of~\eqref{intro_main_thm_exp_capacitary_vanish} and~\eqref{intro_main_thm_exp_hausdorff_dim_zero} in Theorem~\ref{intro_main_thm_weak_exp_contact}.
\begin{lem}\label{lemma_capacity_and_hausdorf_divergence_set_on_alg_regions_for_alpha=n/p}
    Let $p>1$ be such that the $\El{p}$ Dirichlet problem $(\mathcal{D})^{L}_{p}$ is solvable. Let $\alpha\in (0,1]$ and suppose that $\alpha p=n$. If $\alpha=1$, suppose in addition that $\partial\Omega$ is $n$-uniformly rectifiable. Let $f\in\mathrm{M}^{\alpha ,p}(\partial\Omega)$, and let $u_{f}$ be the solution to $(\mathcal{D})^{L}_{p}$ with boundary data $f$ given by~\eqref{definition_unique_solution_by_integral_against_Poisson_kernel}. Then, for any $\beta'\in (0,1]$ it holds that
    \begin{equation}\label{equ_zero_capacity_identity_divergence_set_in_algebraic_regions_a=n/p}
        C_{\alpha ,p}\Bigl(\Bigl\{x_0\in\partial\Omega : \lim_{\Gamma_{\theta}^{\beta'}(x_0)\ni X\to x_0} u_{f}(X)\neq \tilde{f}(x_0)\Bigl\}\Bigl)=0,
    \end{equation}
     where $\tilde{f}$ is the representative of $f$ given by~\eqref{intro_pointwise_representative_of_sobolev_function}. In particular, for any $\beta'\in (0,1]$ it holds that 
\begin{equation}\label{equ_zero_hausdorff_dimension_identity_divergence_set_in_algebraic_regions_a=n/p}
     \dim_{H}\Bigl(\Bigl\{x_0\in\partial\Omega : \lim_{\Gamma_{\theta}^{\beta'}(x_0)\ni X\to x_0} u_{f}(X)\neq \tilde{f}(x_0)\Bigl\}\Bigl)=0.
     \end{equation}
\end{lem}
\begin{proof}
Let $f\in\mathrm{M}^{\alpha ,p}(\partial\Omega)$, and let $g\in\mathrm{D}^{\alpha}(f)\cap \El{p}_{+}(\partial\Omega)$. Let $\beta'\in (0,1]$, and let $x_{0}\in\partial\Omega$ and $X\in \Gamma^{\beta'}_{\theta}(x_0)$ be fixed. Let $\hat{x}\in\partial\Omega$ be some touching point for $X$, i.e. such that $\abs{\hat{x} - X}=\delta(X)$. We introduce the auxiliary function $\rho:(0,\infty)\to (0,\infty)$ given by 
\begin{equation*}
\rho(\ell)=(2+\theta)\max\{ \ell , \ell^{\beta'} \}\quad\textup{ for every }\ell>0.
\end{equation*}
Note that both $\rho$ and $\ell\mapsto \frac{\ell}{\rho(\ell)}$ are non-decreasing on $(0,\infty)$.
 Let us write $s:=\delta(X)$, and $t:=\abs{\hat{x} - x_{0}}$. Since $X\in\Gamma_{\theta}^{\beta'}(x_0)$, we have $\abs{X-x_{0}}< (1+\theta)\max\{s^{\beta'} , s\}$, hence it follows from the triangle inequality that
\begin{equation*}
    \abs{\hat{x} - x_0}\leq \abs{\hat{x} - X} + \abs{X- x_{0}} < s + (1+\theta)\max\{s^{\beta'} , s\}\leq (2+\theta)\max\{s^{\beta'} , s\}=\rho(s).
\end{equation*}
With the notation of~\eqref{notation_approach_region_arbitrary_nondecreasing_function}, this precisely means that $(s,\hat{x})\in \Gamma^{\rho}(x_0)$.
Let us write $\gamma=\frac{p-1}{n}$, as in Lemma~\ref{weak_expo_tangential_estimates_alpha=n/p}. 

Let $j\geq 0$ be fixed. We proceed as in the proof of Lemma~\ref{weak_tangential_estimates_alpha<n/p} above and estimate the $j$th term in the sum in the right-hand side of~\eqref{estimate_solution_in_terms_integral_bdry_data_Lp}. Again, we treat two cases. 

First, if $2^{j}s \geq \rho(s)$, or $s\geq e^{-\gamma}$, or $\rho(s)\geq \frac{1}{100}$, then $\Delta(\hat{x} , 2^{j+2}s)\subseteq \Delta(x_{0} , c2^{j}s)$, where $c>0$ depends only on $\theta$, $\beta'$ and $\gamma$. Therefore, by $n$-Ahlfors--David regularity we obtain
\begin{equation*}
    \left(\dashint_{\Delta(\hat{x} , 2^{j+2}s)}\abs{f(y)}^{p_{0}}\dd\sigma(y)\right)^{1/p_{0}}\lesssim \left(\dashint_{\Delta(x_0 , c2^{j}s)}\abs{f(y)}^{p_{0}}\dd\sigma(y)\right)^{1/p_{0}}\leq M_{p_{0}}f(x_0).
\end{equation*}
If, on the other hand, $2^{j}s < \rho(s)$, $s < e^{-\gamma}$ and $\rho(s)<\frac{1}{100}$, then we proceed as in~\eqref{second_step_in_proof_of_main_theroem_close_to_boundary} in the proof of Lemma~\ref{weak_tangential_estimates_alpha<n/p}, and the only non-trivial terms left to be dealt with are $\RNum{2}$ and $\circled{C}$. 

As in the proof of Lemma~\ref{lemma_hausdorff_measure_divergence_set_on_subexpo_regions}, since $\alpha=\frac{n}{p}$ we may estimate $\RNum{2}$ by
\begin{equation*}
\RNum{2}=(2^{j+2}s)^{\frac{n}{p}}v_{g}(2^{j}s , \hat{x})\eqsim \rho(s)^{\frac{n}{p}}\left(\frac{2^{j}s}{\rho(s)}\right)^{\frac{n}{p}}v_{g}(2^{j}s , \hat{x})\lesssim M^{n/p}(M_{p,j}^{2\rho}v_{g})(x_0),
\end{equation*}
where we recall that the function $v_{g}: (0,\infty)\times \partial\Omega\to [0,\infty]$ was defined in~\eqref{equa_definition_v_g_for_proof}, and where $M_{p,j}^{2\rho}$ is the maximal function introduced in~\eqref{definition_mitigated_tangential_maximal_function_j}.

To estimate $\circled{C}$, we first note that
\begin{equation*}
    a^{\beta'}\leq \left(\frac{\gamma}{e\beta'}\right)^{\gamma}\left(\log\frac{1}{a}\right)^{-\gamma}\quad\textup{ for every }a>0,
\end{equation*}
although the precise constant is unimportant here. Hence, since $s<e^{-\gamma}<1$, we have
\begin{equation*}
    t=\abs{\hat{x}-x_0}<\rho(s)=(2+\theta)s^{\beta'}\leq (2+\theta)\left(\frac{\gamma}{e\beta'}\right)^{\gamma}\left(\log\frac{1}{s}\right)^{-\gamma}.
\end{equation*}
Thus, modulo unimportant multiplicative constants, we are in the same regime as in the estimate of term $\circled{C}$ in the proof of Lemma~\ref{weak_expo_tangential_estimates_alpha=n/p}. Hence, if $q\in(1,\infty)$ is defined by $\frac{1}{p}+\frac{1}{q}=1$, then~\eqref{estimate_term_C_proof_exp_weak} shows that
\begin{equation*}
    \circled{C}\lesssim \left(\log\frac{1}{s}\right)^{1/q}\left(\int_{\Delta(x_0 , 10t)}G_{\alpha}f(y)^{p}\dd\sigma(y)\right)^{1/p} .
\end{equation*}
Moreover, since $t<\rho(s)=(2+\theta)s^{\beta'}$, some algebra shows that $\frac{1}{s}< (2+\theta)^{1/\beta'}t^{-1/\beta'}$. Since also $t<\rho(s)<\frac{1}{100}$, we have $\log\frac{1}{t}\leq 3 \log\frac{1}{10t}$, thus
\begin{align*}
    \log\frac{1}{s} \leq \frac{1}{\beta'}\log(2+\theta) + \frac{1}{\beta'}\log\frac{1}{t}\leq \frac{1}{\beta'}\log(2+\theta) + \frac{3}{\beta'}\log\frac{1}{10t}.
\end{align*}
Since $0<\frac{1}{q}\leq 1$, this inequality and $n$-Ahlfors--David regularity imply that 
\begin{align*}
    \circled{C}&\lesssim \left(\int_{\Delta(x_0 , 10t)}G_{\alpha}f(y)^{p}\dd\sigma(y)\right)^{1/p} + \left(\log\frac{1}{10t}\right)^{1/q}\left(\int_{\Delta(x_0 , 10t)}G_{\alpha}f(y)^{p}\dd\sigma(y)\right)^{1/p}\\
    &\eqsim t^{n/p}\left(\dashint_{\Delta(x_0 , 10t)}G_{\alpha}f(y)^{p}\dd\sigma(y)\right)^{1/p} + \left(\left(\log\frac{1}{10t}\right)^{p-1}\int_{\Delta(x_0 , 10t)}G_{\alpha}f(y)^{p}\dd\sigma(y)\right)^{1/p}\\
    &\lesssim M^{n/p}_{p}(G_{\alpha}f)(x_0) + M_{\frac{1}{2},p}^{\log}((G_{\alpha}f)^{p})(x_0)^{1/p},
\end{align*}
where $M_{\frac{1}{2},p}^{\log}$ is the ``fractional" maximal operator introduced in~\eqref{definition_log_hardy_max_function}, and where we have used the fact that $10t<10\rho(s)< \frac{1}{10}=\frac{1}{5}\cdot\frac{1}{2}$.
Putting everything together, we obtain the following bound:
\begin{align*}
    \left(\dashint_{\Delta(\hat{x} , 2^{j+2}s)}\abs{f(y)}^{p_{0}}\dd\sigma(y)\right)^{1/p_{0}}&\lesssim M_{p_{0}}f(x_0) + \circled{B}+\circled{C}+\circled{D} + \RNum{2}\\
    &\lesssim M_{p_{0}}f(x_0) +M^{n/p}_{p}(G_{\alpha}f)(x_0)\\
    &\qquad\qquad\qquad\qquad + M_{\frac{1}{2},p}^{\log}((G_{\alpha}f)^{p})(x_0)^{1/p} + M^{n/p}(M_{p,j}^{2\rho}v_{g})(x_0).
\end{align*}
As a consequence, since $X\in \Gamma^{\beta'}_{\theta}(x_0)$ was arbitrary, it follows from Lemma~\ref{lemma_classical_estimate_touching_points} that
\begin{align*}
    N_{*,\theta}^{\beta'}u_{f}(x_0)&=\sup_{X\in\Gamma_{\theta}^{\beta'}(x_0)}\abs{u_{f}(X)}\\
    &\mkern-18mu\lesssim M_{p_{0}}f(x_0) +M^{n/p}_{p}(G_{\alpha}f)(x_0) + M_{\frac{1}{2},p}^{\log}((G_{\alpha}f)^{p})(x_0)^{1/p} + \sum_{j\geq 0}2^{-j\alpha_{L}}M^{n/p}(M_{p,j}^{2\rho}v_{g})(x_0).
\end{align*}
We now collect capacitary weak-type estimates for the maximal functions appearing on the right-hand side of this estimate.
First, since $\alpha=\frac{n}{p}$, it follows from Lemma~\ref{lemma hajlasz sobolev capacity estimate on fractional max function} that for every $\lambda>0$ we have
\begin{equation*}
    C_{\alpha ,p}(\{x\in\partial\Omega : M_{p}^{n/p}(G_{\alpha}f)(x)>\lambda\})\lesssim \lambda^{-p}\norm{G_{\alpha}f}_{\El{p}}^{p}.
\end{equation*}
Moreover, Lemma~\ref{lemma weak capacitary bounds on maximal function for hajlasz sobolev functions} implies that for every $\lambda>0$ it holds that
\begin{equation}
    C_{\alpha,p}(\{x\in \partial\Omega : M_{p_0}f(x)>\lambda\})\lesssim\lambda^{-p}\norm{f}_{\mathrm{M}^{\alpha ,p}}^{p}.
\end{equation}
Note that when $\alpha=1$ the boundary $\partial\Omega$ is assumed to be $n$-uniformly rectifiable, so Theorem~\ref{thm_uniform_rectifiable_implies_bessel_mapping_Lp_to_Sobolev} shows that $\mathcal{J}_{1}:\El{p}(\partial\Omega)\to \dot{\mathrm{M}}^{1,p}(\partial\Omega)$, and the application of Lemma~\ref{lemma weak capacitary bounds on maximal function for hajlasz sobolev functions} is justifed.
Furthermore, similarly to what was noted in~\eqref{observation_upper_level_sets_of_infinite_sum_inclusion}, for any $\lambda>0$ it holds that 
\[
\bigg\{x\in\partial\Omega : \sum_{j\geq 0}2^{-j\alpha_{L}}M^{n/p}(M_{p,j}^{2\rho}v_g)(x)>\lambda\bigg\}\subseteq \bigcup_{j\geq 0}\set{x\in\partial\Omega : M^{n/p}(M_{p,j}^{2\rho}v_g)(x)>c^{-1}2^{\frac{j\alpha_{L}}{2}}\lambda },
\]
where $c=\sum_{j\geq 0}2^{-\frac{j\alpha_{L}}{2}}>0$. By subadditivity of the capacity $C_{\alpha,p}$ and Lemma~\ref{lemma hajlasz sobolev capacity estimate on fractional max function}, this implies that
\begin{align*}
    C_{\alpha,p}\Big(\Big\{\sum_{j\geq 0}2^{-j\alpha_{L}}M^{n/p}(M_{p,j}^{2\rho}v_g) >\lambda\Big\}\Big)&\leq \sum_{j\geq 0} C_{\alpha ,p}\Big(\Big\{M^{n/p}(M_{p,j}^{2\rho}v_g)>c^{-1}2^{\frac{j\alpha_{L}}{2}}\lambda\Big\}\Big)\\
    &\lesssim \sum_{j\geq 0} (2^{\frac{j\alpha_{L}}{2}}\lambda)^{-p}\smallnorm{M_{p,j}^{2\rho}v_g}_{\El{p}}^{p}\lesssim \lambda^{-p}\norm{g}_{\El{p}}^{p},
\end{align*}
where we have used, as before, the fact that $\smallnorm{M_{p,j}^{\rho}v_{g}}_{\El{p}}\lesssim \norm{g}_{\El{p}}$ uniformly for all $j\geq 0$. Finally, by Lemma~\ref{lemma_weak_capacitary_estimate_log_hardy_max_function_alpha=n/p}, for any $\lambda>0$ we have
\begin{equation*}
    C_{\alpha ,p}\Bigl(\Bigl\{x\in\partial\Omega : M_{\frac{1}{2},p}^{\log}((G_{\alpha}f)^{p})(x)^{1/p}>\lambda\Bigl\}\Bigl)\lesssim \lambda^{-p}\norm{G_{\alpha}f}_{\El{p}}^{p}.
\end{equation*}
Altogether, since $g\in\mathrm{D}^{\alpha}(f)\cap\El{p}_{+}(\partial\Omega)$ was arbitrary, and $\norm{G_{\alpha}f}_{\El{p}}\lesssim\norm{f}_{\dot{\mathrm{M}}^{\alpha ,p}}$ by Lemma~\ref{lemma_ equivalent norms on homogeneous Hajlasz Sobolev spaces}, this shows that for any $\lambda>0$ and $f\in\mathrm{M}^{\alpha ,p}(\partial\Omega)$ it holds that
\begin{equation*}
    C_{\alpha ,p}(\{ x_{0}\in\partial\Omega : N_{*,\theta}^{\beta'}u_{f}(x_0)>\lambda\})\lesssim \lambda^{-p}\norm{f}_{\mathrm{M}^{\alpha ,p}}^{p}.
\end{equation*}
The identity~\eqref{equ_zero_capacity_identity_divergence_set_in_algebraic_regions_a=n/p} now follows by the usual approximation argument that was used at the end of the proof of Lemma~\ref{lemma_zero_capacity_divergence_set_alpha p<n}. The identity~\eqref{equ_zero_hausdorff_dimension_identity_divergence_set_in_algebraic_regions_a=n/p} then follows directly from Lemma~\ref{lemma_zero_capacity_implies_zero_hausdorff_measure_epsilon_larger}.
\end{proof}

\section{Capacitary strong-type inequalities in metric measure spaces}\label{section_capacitary_strong_type_ineq}
This section is concerned with the proof of the capacitary strong-type estimate of Theorem~\ref{intro_thm_main_strong_cap_estimate}, which will be used to prove Theorem~\ref{intro_main_thm_strong_Lp_bounds} in the next section. As mentioned in Section~\ref{subsection_intro_capacitary_strong_estimates} in the introduction, the core of Theorem~\ref{intro_thm_main_strong_cap_estimate} lies in establishing~\eqref{intro_capacitary_strong_type_ineq_for_A1}, which has to do with functions satisfying a so-called ``local $A_{1}$ property". We define (local) $A_1$ weights and prove the capacitary strong-type estimate~\eqref{intro_capacitary_strong_type_ineq_for_A1} in Section~\ref{subsection_capacitary_strong_A_1}. Then, in Sections~\ref{subsection_A_1_riesz} and~\ref{subsection_A_1_frac_max_function} we give examples of (local) $A_{1}$ weights that will be important to prove Theorem~\ref{intro_thm_main_strong_cap_estimate} in Section~\ref{subsection_with_proofs_of_strong_capacitary_estimates}. Before we do, in Section~\ref{subsection_discrete_fractional_max_function_and_regularity} we introduce a ``discrete" version of the fractional maximal functions $M_{q}^{\beta}f$ from Section~\ref{subsection_fractional_max_functions} with better regularity properties. In this section we let $(X,d,\mu)$ denote a metric measure space, with additional assumptions which will be stated when needed at the start of each subsection.

\subsection{$A_{1}$ weights and capacitary strong-type inequalities}\label{subsection_capacitary_strong_A_1}
A function $w:X\to[0,\infty]$ is called an $A_{1}(\mu)$ weight, and we write $w\in A_{1}(\mu)$, if there exists $A\geq 1$ such that
\begin{equation}\label{equ local A_1 weight condition}
    \dashint_{\Delta}w\dd \mu \leq A \essinf_{x\in \Delta} w(x)
\end{equation}
for all balls $\Delta\subset X$. The infimum of such constants $A$ in \eqref{equ local A_1 weight condition} is denoted by $A_{1}(w)$. Similarly, the function $w$ is called a \emph{local} $A_{1}(\mu)$ weight, $w\in A_{1}^{\loc}(\mu)$, if \eqref{equ local A_1 weight condition} holds for all balls $\Delta\subseteq X$ with radius no greater than $1$. In this case the infimum of the constants $A$ in \eqref{equ local A_1 weight condition} is denoted by $A_{1}^{\loc}(w)$. Despite our use of the word ``local", note that it is still assumed that the constant $A$ is uniform for all balls. 

We now obtain the capacitary strong-type inequality~\eqref{intro_capacitary_strong_type_ineq_for_A1} for the restricted class of Haj\l saz--Sobolev functions satisfying a local $A_{1}$ condition. In what follows, we let $(X,d,\mu)$ be a metric measure space satisfying a doubling condition. Note that any function belonging to the class $A_{1}^{\loc}(\mu)$ is non-negative ($\mu$-almost everywhere), by definition. As stated in the introduction, the following lemma is an abstraction of a result of Dorronsoro~\cite[Theorem~6]{Dorronsoro_1986}, and our proof follows closely Dorronsoro's argument.
\begin{lem}\label{lemma_ main strong capacitary estimate A_1 weight}
    Let $\alpha\in(0,1]$ and $p\in(1,\infty)$. If $f\in\mathrm{M}^{\alpha ,p}(X)\cap A_{1}^{\loc}(\mu)\cap \mathrm{C}(X)$, then
    \begin{equation*}
        \int_{0}^{\infty} C_{\alpha ,p}(\{x\in X : f(x)>\lambda\})\dd \lambda^{p}\lesssim A_{1}^{\loc}(f)^{p}\norm{f}_{\mathrm{M}^{\alpha ,p}}^{p}.
    \end{equation*}
\end{lem}
\begin{rem}
    The assumption that $f\in \mathrm{C}(X)$ in the statement of Lemma~\ref{lemma_ main strong capacitary estimate A_1 weight} is not really necessary, but simplifies the exposition. In fact, the result still holds for $f\in \mathrm{M}^{\alpha ,p}(X)\cap A_{1}^{\loc}(\mu)$, as long as $f$ is understood as one of its $(\alpha ,p)$-quasicontinuous representatives in the capacitary estimate. We do not need these considerations here, and do not pursue this further.
\end{rem}
The proof of Lemma~\ref{lemma_ main strong capacitary estimate A_1 weight} is based on the truncation method introduced by Maz'ya~\cite{Mazya1972} and popularised by Adams~\cite{Adams_Capacitary_strong_type_1976} and Haj\l asz~\cite{Hajlasz_truncation_exposition_2001}.
     Let $\varphi : \R\to [0,1]$ be the non-negative $2$-Lipschitz function defined for all $s\in\R$ by 
    \begin{equation*}
        \varphi(s)=\left\{ 
    \begin{array}{ll}
        0 & \textup{if } s<\frac{1}{2};  \\
         2s-1 & \textup{if } \frac{1}{2}\leq s < 1;  \\
         1 & \textup{if } s\geq 1.
    \end{array}\right. 
    \end{equation*}
    For $j\in\Z$, consider the $2$-Lipschitz function $\Phi_{j}:\R\to [0,\infty)$ defined by $\Phi_{j}(s)=2^{j}\varphi(2^{-j}s)$ for all $s\in\R$. We claim that 
    \begin{equation}\label{equ sum of truncations}
    \sum_{j\in\Z} \Phi_{j}(a)^{p}\leq 2^{p}a^{p} \textup{ for all }a\geq 0 \textup{ and }p\geq 1.
    \end{equation}
    This is trivial if $a=0$. Let us treat the case when $a>0$.
    Observe that $\Phi_{j}(0)=0$ and that the classical derivative $\Phi_{j}'$ exists on $\R\setminus\set{2^{j-1}, 2^{j}}$, with $\Phi_{j}'(s)= 2$ for $s\in (2^{j-1} , 2^{j})$ and $\Phi_{j}'(s)=0$ if $s\in\R\setminus [2^{j-1} , 2^{j}]$. In particular, 
    \begin{equation*}
        0\leq \sum_{j\in\Z}\Phi_{j}'(s)\leq 2 \quad \textup{ for almost every }s\in\R.
    \end{equation*}
    The fundamental theorem of calculus (for absolutely continuous functions) shows that
    \begin{equation*}
        \sum_{j\in\Z}\Phi_{j}(a)^{p} = \sum_{j\in\Z} \left(\int_{0}^{a} \Phi_{j}'(s)\dd s\right)^{p}\leq (2a)^{p-1} \int_{0}^{a}\sum_{j\in\Z}\Phi_{j}'(s)\dd s\leq (2a)^{p-1}\int_{0}^{a} 2\dd s = 2^{p}a^{p}.
    \end{equation*}
    If $f:X\to \clos{\R}$ is any measurable function, we let $\Phi_{j}f:X\to [0,\infty)$ denote the composition $\Phi_{j}f=\Phi_{j}\circ f$. We can now turn to the proof of Lemma~\ref{lemma_ main strong capacitary estimate A_1 weight}. As stated above, the argument presented here is heavily inspired by the proof of a similar result by Dorronsoro~\cite[Theorem~6]{Dorronsoro_1986}.
\begin{proof}[Proof of Lemma~\ref{lemma_ main strong capacitary estimate A_1 weight}]
Let $f\in\mathrm{M}^{\alpha,p}(X)\cap A_{1}^{\loc}(\mu)\cap \mathrm{C}(X)$ be given, and note that $f(x)\geq 0$ for all $x\in X$. Note that Lemma~\ref{lemma_ Lipschitz maps preserve Hajlasz Sobolev spaces} shows that $\Phi_{j}f\in\mathrm{M}^{\alpha ,p}(X)$ for all $j\in\Z$. Moreover, since $f$ is continuous, so is $\Phi_{j}f$ by composition. Observe that by monotonicity of $C_{\alpha,p}$ and the elementary weak-type capacitary estimate~\eqref{weak capacitary estimate for continuous representatives} it holds that
    \begin{align}
    \begin{split}\label{dyadic_decomp_split_strong_capacitary_estimate}
        \int_{0}^{\infty} C_{\alpha ,p}\left(\set{x\in X : f(x)>\lambda}\right)\dd \lambda^{p} &= \sum_{j\in\Z} \int_{2^{j}}^{2^{j+1}} C_{\alpha ,p}(\set{f>\lambda})\dd \lambda^{p}\\
        &\lesssim \sum_{j\in\Z} 2^{jp}C_{\alpha ,p}(\{f>2^{j}\})\leq \sum_{j\in\Z} 2^{jp}C_{\alpha ,p}(\{2^{-j}\Phi_{j}f = 1\})\\
        &\leq \sum_{j\in\Z} 2^{jp} \smallnorm{2^{-j}\Phi_{j}f}_{\mathrm{M}^{\alpha ,p}}^{p}=\sum_{j\in\Z} \norm{\Phi_{j}f}^{p}_{\mathrm{M}^{\alpha ,p}}\\
        &=\sum_{j\in\Z}\norm{\Phi_{j}f}_{\El{p}}^{p} + \sum_{j\in\Z}\norm{\Phi_{j}f}_{\dot{\mathrm{M}}^{\alpha ,p}}^{p}.
    \end{split}
    \end{align}
It immediately follows from \eqref{equ sum of truncations} that
    \begin{equation}\label{sum Lipschitz truncations in Lp norm estimate}
        \sum_{j\in\Z}\norm{\Phi_{j}f}_{\El{p}}^{p}\leq 2^{p}\norm{f}_{\El{p}}^{p},
    \end{equation}
so it remains to estimate $\sum_{j\in\Z}\norm{\Phi_{j}f}_{\dot{\mathrm{M}}^{\alpha ,p}}^{p}$. Let us pause for a moment and observe that if the space $\mathrm{M}^{\alpha,p}(X)$ had a notion of gradient that was local (just like the classical gradient $\nabla$ on Euclidean space, for example), then we would be able to conclude immediately from~\eqref{dyadic_decomp_split_strong_capacitary_estimate} by the corresponding chain rule and the fact, observed above, that the derivatives $\Phi_{j}'$ have disjoint support and are bounded. However, this is not the case, so we must argue differently. This is where the assumption $f\in A_{1}^{\loc}(\mu)$ comes into play. 

Let us return to the proof. We use Lemma~\ref{lemma_ equivalent norms on homogeneous Hajlasz Sobolev spaces}, which implies that $\norm{\Phi_{j}f}^{p}_{\dot{\mathrm{M}}^{\alpha ,p}}\lesssim \norm{G_{\alpha}(\Phi_{j}f)}_{\El{p}}^{p}$ for all $j\in\Z$. As a consequence, we must bound the quantity
\[
\sum_{j\in\Z} \norm{G_{\alpha}(\Phi_{j}f)}_{\El{p}}^{p} = \Big\rVert\sum_{j\in\Z} G_{\alpha}(\Phi_{j}f)^{p}\Big\rVert_{\El{1}}.
\]
To this aim, we will obtain pointwise estimates on the sum $\sum_{j\in\Z} G_{\alpha}(\Phi_{j}f)(z)^{p}$ for $z\in X$. 

    Let us start with some elementary reductions. First, note that we can assume that $f$ is not identically $0$, otherwise there is nothing to prove. Then, observe that if $G_{\alpha}f(x)=0$ for some $x\in X$, then there exists $c\geq 0$ such that $f(z)=c$ for $\mu$-almost every $z\in X$, and therefore everywhere by continuity. Of course, $c=0$ if $\mu(X)=\infty$, and there is nothing to prove. If $\mu(X)<\infty$, then the result follows directly because
 \begin{equation*}
        \int_{0}^{\infty} C_{\alpha ,p}(\{x\in X : f>\lambda\})\dd \lambda^{p}=\int_{0}^{c}C_{\alpha,p}(X)\dd \lambda^{p}\leq \mu(X)c^{p} = \norm{f}_{\mathrm{M}^{\alpha ,p}}^{p}.
    \end{equation*}
We can therefore assume that $G_{\alpha}f(x)>0$ for all $x\in X$.

    By Lemma~\ref{lemma_ equivalent norms on homogeneous Hajlasz Sobolev spaces}, since $f\in\dot{\mathrm{M}}^{\alpha ,p}(X)$ we have $G_{\alpha}f\in\El{p}(X)$, hence $G_{\alpha}f(z)<\infty$ for $\mu$-almost every $z\in X$.
    Hence, combining with Lemma~\ref{lemma_pointwise domination oscillation by G alpha max} we can find $E\subseteq X$ with $\mu(E)=0$, and $C>0$ such that 
    \begin{equation*}
    \smallabs{f(z)-(f)_{\Delta(z,r)}}\leq Cr^{\alpha} G_{\alpha}f(z)<\infty \textup{ for all }z\in X\setminus E \textup{ and all }r>0.
    \end{equation*}
    Let $x\in X\setminus E$ be fixed, and let us first assume that $f(x)>0$. The case when $f(x)=0$ is simple and will be treated below. Since $f\in A_{1}^{\loc}(\mu)$, there exists $A\geq 1$ such that for all $r\in (0,1]$ and $\mu$-almost every $y\in\Delta(x,r)$ it holds that 
    \begin{equation}\label{local upper estimate on oscillation for sobolev functions}
        f(x)\leq \smallabs{f(x)- (f)_{\Delta(x,r)}} + (f)_{\Delta(x,r)}\leq Cr^{\alpha}G_{\alpha}f(x) +Af(y)\leq L(r^{\alpha}G_{\alpha}f(x) + f(y)),
    \end{equation}
    where we have introduced $L:=\max\set{A, C}\geq 1$.
    Let $T=T(x)= \left(\frac{f(x)}{2L G_{\alpha}f(x)}\right)^{1/\alpha}\in (0,\infty)$. The inequalities~\eqref{local upper estimate on oscillation for sobolev functions} show that if $r\leq \min\set{1,T}$, then 
    \begin{equation}\label{lower bound on f(y) on small balls using A1 prop}
    f(y)\geq \frac{f(x)}{2L} \textup{ for }\mu\textup{-almost every } y\in\Delta(x,r).
    \end{equation}
    Let $K\geq 0$ be the unique integer such that $2^{K}\leq L<2^{K+1}$. We estimate $\sum_{j\in\Z} G_{\alpha}(\Phi_{j}f)(x)^{p}$ by decomposing 
    \begin{equation*}
        \sum_{j\in\Z} G_{\alpha}(\Phi_{j}f)(x)^{p}=\sum_{j\in J_{1}}\ldots + \sum_{j\in J_{2}}\ldots +\sum_{j\in J_{3}}\ldots,
    \end{equation*}
    where we have decomposed $\Z=J_{1}\cup J_{2} \cup J_{3}$ into three non-empty and disjoint subsets given by
    \begin{align*}
        J_{1}=\{j\in \Z : f(x)>2^{j+K+2}\},\quad J_2=\{j\in \Z : f(x)<2^{j-1}\}, \\
        \textup{ and } J_3=\{j\in \Z : 2^{j-1}\leq f(x) \leq 2^{j+K +2}\}.
    \end{align*}

    If $j\in J_{1}$ and $r\leq \min\set{1,T}$, then~\eqref{lower bound on f(y) on small balls using A1 prop} shows that $f(y)>2^{j}$, and therefore $\Phi_{j}f(y)=2^{j}$, for $\mu$-almost every $y\in\Delta(x,r)$. This implies that $E(\Phi_{j}f)(x,r)=0$. If $r>\min\set{1,T}$, then
    \begin{align*}
        E(\Phi_{j}f)(x,r)=\dashint_{\Delta(x,r)}\smallabs{\Phi_{j}f(y) - (\Phi_{j}f)_{\Delta(x,r)}}\dd \mu(y)\lesssim (\Phi_{j}f)_{\Delta(x,r)}\leq 2^{j} = \Phi_{j}f(x).
    \end{align*}
    Hence, for $j\in J_{1}$ we have 
    \begin{align*}
        G_{\alpha}(\Phi_{j}f)(x)&=\sup_{r>0}r^{-\alpha}E(\Phi_{j}f)(x,r)=\sup_{r>\min\set{1,T}}r^{-\alpha}E(\Phi_{j}f)(x,r)\\
        &\lesssim \min\set{1,T}^{-\alpha}\Phi_{j}f(x)\leq \Phi_{j}f(x) + T^{-\alpha}\Phi_{j}f(x).
    \end{align*}
    Hence, using \eqref{equ sum of truncations} we obtain
    \begin{align}
    \begin{split}\label{estimate sum J1}
        \sum_{j\in J_{1}}G_{\alpha}(\Phi_{j}f)(x)^{p}&\lesssim  \sum_{j\in\Z} \Big(\Phi_{j}f(x)^{p} + T^{-\alpha p}\Phi_{j}f(x)^{p}\Big)\\
        &\lesssim f(x)^{p} + T^{-\alpha p}f(x)^{p}= f(x)^{p} + 2^{p}L^{p}G_{\alpha}f(x)^{p}.
    \end{split}
    \end{align}
    
    Before treating the sum over indices $j\in J_2\subset\Z$ we make an elementary observation.
    Since $f\in A_{1}^{\loc}(\mu)$ with corresponding constant $A\geq 1$, for all $z\in X$ and all $0<t\leq s\leq 1$ it holds that $\dashint_{\Delta(z,s)}f\dd \mu\leq A \dashint_{\Delta(z,t)}f\dd \mu.$
    Letting $t\to 0$, it follows from Lebesgue's differentiation theorem~\eqref{equ_ Lebesgue differentiation theorem strong form} that 
    \begin{equation}\label{ae pointwise inequ for A_1 weights}
        \dashint_{\Delta(z,s)}f\dd \mu\leq A f(z) \textup{ for }\mu\textup{-almost every }z\in X \textup{ and all }s\in (0,1].
    \end{equation}
    By enlarging the exceptional $\mu$-null set $E$ (which we observe does not depend on $s$ in ~\eqref{ae pointwise inequ for A_1 weights}), we can assume that this holds for $z=x$.
    
    Let now $j\in J_{2}$, so that $\Phi_{j}f(x)=0$. Let $r\in (0,1]$ be given, and let us introduce the set $S=\set{y\in\Delta(x,r) : f(y)\geq 2^{j-1}}$.
    It follows from Markov's inequality and~\eqref{ae pointwise inequ for A_1 weights} that \[\mu(S)\lesssim 2^{-j}\int_{\Delta(x,r)}f\dd \mu\leq A\mu(\Delta(x,r))2^{-j}f(x).\] 
    Also note that since $\Phi_{j}f(y)=0$ if $y\not\in S$, we have 
    \begin{align*}
        \widetilde{E}(\Phi_{j}f)(x,r)&=\dashint_{\Delta(x,r)}\abs{\Phi_{j}f(y) - \Phi_{j}f(x)}\dd \mu(y)\\
        &= \frac{1}{\mu(\Delta(x,r))}\int_{\Delta(x,r)}\abs{\Phi_{j}f(y) - \Phi_{j}f(x)}\ind{S}(y)\dd \mu(y)\\
        &\lesssim \frac{1}{\mu(\Delta(x,r))}\int_{\Delta(x,r)}\abs{f(y) - f(x)}\ind{S}(y)\dd \mu(y),
    \end{align*}
    using the Lipschitz continuity of $\Phi_{j}$ in the last line. As a consequence, if $q\in(1,p)$ is chosen arbitrarily, then Hölder's inequality shows that
    \begin{align*}
        r^{-\alpha}\widetilde{E}(\Phi_{j}f)(x,r)&\leq r^{-\alpha}\left(\dashint_{\Delta(x,r)}\abs{f(y) - f(x)}^{q}\dd \mu(y)\right)^{1/q}\mu(\Delta(x,r))^{1/q-1}\mu(S)^{1-1/q}\\
        &\lesssim r^{-\alpha}\widetilde{E}^{q}f(x,r)A^{1-1/q}(2^{-j}f(x))^{1-1/q}.
    \end{align*}
    For $r>1$, since $\Phi_{j}f(x)=0$ we instead use the trivial estimate 
    \begin{equation*}
        r^{-\alpha}\widetilde{E}(\Phi_{j}f)(x,r)\leq \widetilde{E}(\Phi_{j}f)(x,r)\leq M(\Phi_{j}f)(x).
    \end{equation*}
    Combining these estimates shows that for all $j\in J_{2}$ it holds
    \begin{equation}\label{estimate sum pointwise oscillation on J2}
        \widetilde{G}_{\alpha}(\Phi_{j}f)(x)\lesssim \widetilde{G}^{q}_{\alpha}f(x)A^{1-1/q}(2^{-j}f(x))^{1-1/q} + M(\Phi_{j}f)(x).
    \end{equation}
    Observe that $\sum_{j\in J_{2}}(2^{-j}f(x))^{p(1-1/q)}\lesssim 1$.
    As a consequence, it follows from (the proof of) Lemma~\ref{lemma_comparison G alpha max function tilde and no tilde} that
    \begin{equation}\label{estimate sum J2}
        \sum_{j\in J_{2}}G_{\alpha}(\Phi_{j}f)(x)^{p}\lesssim \sum_{j\in J_{2}}\widetilde{G}_{\alpha}(\Phi_{j}f)(x)^{p}\lesssim \widetilde{G}^{q}_{\alpha}f(x)^{p}A^{p(1-1/q)}+ \sum_{j\in\Z}M(\Phi_{j}f)(x)^{p}.
    \end{equation}
    
    Finally, we treat $j\in J_{3}$. Observe that $\widetilde{G}_{\alpha}(\Phi_{j}f)(x)\leq 2\widetilde{G}_{\alpha}f(x)$ by Lipschitz continuity of $\Phi_{j}$. Also, $\# J_{3}\leq K+3$. Hence, using again Lemma~\ref{lemma_comparison G alpha max function tilde and no tilde} we can write 
    \begin{equation}\label{estimate sum J3}
        \sum_{j\in J_{3}}G_{\alpha}(\Phi_{j}f)(x)^{p}\lesssim \sum_{j\in J_{3}}\widetilde{G}_{\alpha}(\Phi_{j}f)(x)^{p}\leq 2(K+3)\widetilde{G}_{\alpha}f(x)^{p}.
    \end{equation}
    Altogether, combining~\eqref{estimate sum J1}, \eqref{estimate sum J2} and \eqref{estimate sum J3}, since $L=\max\set{A,C}\lesssim A$ (remember that $A\geq 1)$, and $K\leq\log_{2}(L)\lesssim A\leq A^{p}$, we obtain 
    \begin{align}
    \begin{split}\label{complete pointwise inequality final for oscillation of truncations}
        \sum_{j\in\Z} G_{\alpha}(\Phi_{j}f)(x)^{p}&\lesssim f(x)^{p}+ A^{p}G_{\alpha}f(x)^{p} + \sum_{j\in\Z}M(\Phi_{j}f)(x)^{p} \\
        &\qquad\qquad\qquad\qquad+ \widetilde{G}^{q}_{\alpha}f(x)^{p}A^{p(1-1/q)} +A^{p}\widetilde{G}_{\alpha}f(x)^{p}.
    \end{split}
    \end{align}
    
    In the case when $f(x)=0$, then $J_1=J_3=\emptyset$ and $J_2=\Z$. Since $\Phi_{j}f(x)=0$ for all $j\in\Z$, we may proceed as in~\eqref{estimate sum pointwise oscillation on J2} to obtain $\widetilde{G}_{\alpha}(\Phi_{j}f)(x)\leq M(\Phi_{j}f)(x)$ for all $j\in \Z$. Thus~\eqref{complete pointwise inequality final for oscillation of truncations} also holds in this case. Since the inequality~\eqref{complete pointwise inequality final for oscillation of truncations} holds for all $x\in X$ away from the $\mu$-null set $E$, we may integrate over $X$ to obtain
    \begin{align*}
        \sum_{j\in\Z} \norm{G_{\alpha}(\Phi_{j}f)}_{\El{p}}^{p}&\lesssim \norm{f}_{\El{p}}^{p} + A^{p}\smallnorm{G_{\alpha}f}_{\El{p}}^{p} + \sum_{j\in\Z}\norm{M(\Phi_{j}f)}_{\El{p}}^{p} + A^{p(1-1/q)}\smallnorm{\widetilde{G}_{\alpha}^{q}f}_{\El{p}}^{p} + A^{p}\smallnorm{\widetilde{G}_{\alpha}f}_{\El{p}}^{p}\\
        &\lesssim \norm{f}_{\El{p}}^{p} + A^{p}\norm{f}_{\dot{\mathrm{M}}^{\alpha,p}}^{p} + \sum_{j\in\Z}\norm{\Phi_{j}f}_{\El{p}}^{p}\\
        &\lesssim \norm{f}^{p}_{\El{p}} + A^{p}\norm{f}_{\dot{\mathrm{M}}^{\alpha,p}}^{p},
    \end{align*}
    where we have used the maximal theorem and Lemmata~\ref{lemma_comparison G alpha max function tilde and no tilde} and \ref{lemma_ equivalent norms on homogeneous Hajlasz Sobolev spaces} to obtain the second inequality, and~\eqref{sum Lipschitz truncations in Lp norm estimate} to obtain the last inequality. With this, the proof is complete.
\end{proof}

\subsection{The $A_{1}$ property of Riesz and Bessel potentials}\label{subsection_A_1_riesz}
In this section, we let $(X,d,\mu)$ denote a $n$-Ahlfors--David regular metric measure space for some $n>0$.
Recall the definitions of the Riesz potentials $\mathcal{I}_{\alpha}$ and the Bessel potentials $\mathcal{J}^{q}_{\alpha}$ in~\eqref{definition_ def of Riesz potential metric space} and~\eqref{definition Bessel potentials metric space}. We have the following result. 
\begin{lem}\label{lemma local A1 property of Riesz and Bessel}
Let $q>0$ and $\alpha\in(0,n)$. If $f:X\to [0,\infty]$ is measurable, then $\mathcal{I}_{\alpha}f\in A_{1}(\mu)$, with $A_{1}(\mathcal{I}_{\alpha}f)\lesssim 1$, and $\mathcal{J}^{q}_{\alpha}f\in A_{1}^{\loc}(\mu)$, with $A_{1}^{\loc}(\mathcal{J}_{\alpha}^{q}f)\lesssim 1$.
\end{lem}
\begin{proof}
    We shall only prove that $\mathcal{J}^{q}_{\alpha}f$ is a local $A_{1}(\mu)$-weight. The result for $\mathcal{I}_{\alpha}$ follows from a similar argument by setting $q=0$. 
    
    Let $x_{0}\in X$, $r\in(0,1]$ and $z\in\Delta(x_0,r)$. Fubini's theorem shows that
    \begin{align*}
\dashint_{\Delta(x_0,r)}\mathcal{J}^{q}_{\alpha}f(x)\dd \mu(x) &=\int_{X}f(y) \left(\dashint_{\Delta(x_0,r)} d(x,y)^{\alpha-n}\zeta_{q}(d(x,y))\dd\mu(x)\right)\dd\mu(y).
    \end{align*}
    For a fixed $y\in X$, we split 
    \begin{align*}
        \dashint_{\Delta(x_0,r)} d(x,y)^{\alpha-n}\zeta_{q}(d(x,y))\dd\mu(x) &= \frac{1}{\mu(\Delta(x_0,r))}\int_{\substack{\Delta(x_0,r)\\ d(z,y)\geq 2d(x,z)}} d(x,y)^{\alpha-n}\zeta_{q}(d(x,y))\dd\mu(x)\\
        &+\frac{1}{\mu(\Delta(x_0,r))}\int_{\substack{\Delta(x_0,r)\\ d(z,y) <2d(x,z)}} d(x,y)^{\alpha-n}\zeta_{q}(d(x,y))\dd\mu(x)\\
        &=:\RNum{1} + \RNum{2}.
    \end{align*}
    Note that if $d(z,y)\geq 2 d(x,z)$, then the triangle inequality shows that $d(x,y)\geq d(y,z)-d(z,x)\geq \frac{1}{2}d(z,y)$, hence the non-increasing nature of $\zeta_{q}$ and \eqref{equ almost homogeneity of the q decay function} show that 
\begin{equation*}
    d(x,y)^{\alpha-n}\zeta_{q}(d(x,y))\leq d(x,y)^{\alpha -n}\zeta_{q}\left(\frac{1}{2}d(z,y)\right)\lesssim  d(z,y)^{\alpha -n}\zeta_{q}(d(z,y)).
\end{equation*}
This shows that $\RNum{1}\lesssim d(z,y)^{\alpha -n}\zeta_{q}(d(z,y))$. To estimate the remaining term $\RNum{2}$, observe that if $d(z,y)<2d(x,z)$ and $x\in\Delta(x_0,r)$, then 
\[d(x,y)\leq d(x,z)+d(z,y)< 3d(x,z) < 3(d(x,x_0) + d(x_0,z))<6r,\]
and $d(z,y)<2d(x,z)<2(d(x,x_0) + d(x_0,z))<4r$. This means that $\RNum{2}=0$, unless $y\in\Delta(z,4r)$. Since $\zeta_{q}\leq 1$ and $r\leq 1$, we always have the estimate 
\begin{align*}
    \RNum{2}\lesssim\int_{d(x,y)<6r}d(x,y)^{\alpha-n}\dd \mu(x)\lesssim r^{\alpha -n}=r^{\alpha-n}\zeta_{q}(r),
\end{align*}
where we have also used Lemma~\ref{lemma_Hedbergs_inequality} to bound the integral. Since $\zeta_{q}$ is non-increasing, we obtain that
\begin{align*}
    \RNum{2}\lesssim r^{\alpha-n}\zeta_{q}(r)\ind{\Delta(z,4r)}(y)\lesssim d(z,y)^{\alpha -n}\zeta_{q}\left(\frac{1}{4}d(z,y)\right)\lesssim d(z,y)^{\alpha -n}\zeta_{q}\left(d(z,y)\right),
\end{align*}
where we have used \eqref{equ almost homogeneity of the q decay function} to obtain the last inequality. This estimate concludes the proof.
\end{proof}

\subsection{The $A_{1}$ property of fractional maximal functions}\label{subsection_A_1_frac_max_function}
In this section, we still let $(X,d,\mu)$ denote a $n$-Ahlfors--David regular metric measure space for some $n>0$.

Analogously to Lemma~\ref{lemma local A1 property of Riesz and Bessel}, we shall need a (local) $A_{1}$ property for the fractional maximal functions $M_{q}^{\beta}f$ and $\widetilde{M}_{q}^{\beta}f$ introduced in Section~\ref{subsection_fractional_max_functions}. This is in the spirit of a well-known lemma of Coifman--Rochberg~\cite[Proposition~2]{Coifman_Rochberg_BMO} which states that if $f\in\El{1}_{\loc}(X)$, then 
\begin{equation*}
    (Mf)^{\delta}\in A_{1}(\mu) \textup{ with }A_{1}\Bigl((Mf)^{\delta}\Bigr)\lesssim 1 \textup{ for any }\delta\in (0,1).
\end{equation*}
A version of this result for the fractional maximal functions $\widetilde{M}^{\alpha}f$ was established by Heikkinen--Kinnunen--Nuutinen--Tuominen~\cite[Theorem~8.1]{HKNT_dicrete_frac_max_2013}, who observed that this $A_{1}$ property holds with $\delta=1$ when the Hardy--Littlewood maximal function $Mf$ is replaced by the fractional maximal function $\widetilde{M}^{\beta}f$ for any $\beta>0$. Since the proof is short, we present the details for the interested reader. Moreover, we take this opportunity to obtain a slight improvement on their result.
As for the Coifman--Rochberg lemma, the proof relies on a version of Kolmogorov's theorem for the maximal function.
\begin{lem}\label{general Kolmogorov theorem for maximal functions}
Let $\alpha\in [0,n)$. Let $f\in\El{1}(X)$ and $E\subseteq X$ be any measurable set such that $\mu(E)<\infty$. Then, for any $\theta\in (0,\frac{n}{n-\alpha})$ it holds that
\begin{equation*}
    \int_{E}(\widetilde{M}^{\alpha}f(x))^{\theta}\dd\mu(x)\lesssim \norm{f}_{\El{1}(X)}^{\theta}\mu(E)^{1-\theta(\frac{n-\alpha}{n})}.
\end{equation*}
\end{lem}
\begin{proof}
    Since $X$ is $n$-Ahlfors--David regular, the usual Vitali covering argument yields the weak bound
    \begin{equation*}
        \mu(\{x\in X : \widetilde{M}^{\alpha}f(x)>\lambda\})\lesssim \left(\frac{\norm{f}_{\El{1}}}{\lambda}\right)^{\frac{n}{n-\alpha}}
    \end{equation*}
    for all $\lambda>0$. Let $E\subset X$ have finite measure, and let $R>0$ to be fixed later. It follows from the layer cake formula that for any $\theta\in (0,\frac{n}{n-\alpha})$ we have
    \begin{align*}
        \int_{E}(\widetilde{M}^{\alpha}f)^{\theta}\dd\mu&=\int_{0}^{\infty}\mu(\{x\in E : \widetilde{M}^{\alpha}f(x)>\lambda\})\dd\lambda^{\theta}\\
        &\lesssim \mu(E)\int_{0}^{R}\dd\lambda^{\theta} + \int_{R}^{\infty}\left(\frac{\norm{f}_{\El{1}}}{\lambda}\right)^{\frac{n}{n-\alpha}}\dd \lambda^{\theta}\\
        &\lesssim R^{\theta}\mu(E) + \norm{f}_{\El{1}}^{\frac{n}{n-\alpha}}R^{\theta -\frac{n}{n-\alpha}}, 
    \end{align*}
    where we have used the fact that $0<\theta<\frac{n}{n-\alpha}$ to make the integrals converge. We optimise the right-hand side by taking $R=\norm{f}_{\El{1}}\mu(E)^{-\frac{n-\alpha}{n}}$, which concludes the proof.
\end{proof}
We can now turn to the Coifman--Rochberg lemma for fractional maximal functions. We slightly improve on the conclusions of \cite[Theorem~8.1]{HKNT_dicrete_frac_max_2013} by showing that even some exponents greater than $1$ are admissible.
\begin{lem}\label{lemma_coifman_rochberg_for_fractional_max}
    Let $\alpha\in [0,n)$ and $f\in\El{1}_{\loc}(X)$. Then, for all $\theta\in (0,\frac{n}{n-\alpha})$, it holds that $(\widetilde{M}^{\alpha}f)^{\theta}\in A_{1}(\mu)$, with $A_{1}(\mu)$ constant independent of $f$. Similarly, $(M^{\alpha}f)^{\theta}\in A_{1}^{\loc}(\mu)$, with $A_{1}^{\loc}(\mu)$ constant independent of $f$.
\end{lem}
\begin{proof}
    We only prove the result for $M^{\alpha}f$, since the result for $\widetilde{M}^{\alpha}f$ is proved in a similar way, and is even slightly simpler. We follow the argument of the proof of~\cite[Proposition~2]{Coifman_Rochberg_BMO}. Let $\theta\in (0,\frac{n}{n-\alpha})$ be fixed, and let $\Delta=\Delta(x_0,r_0)\subset X$ be a fixed ball of radius $r_0\leq 1$. We decompose $f=f\ind{2\Delta} + f\ind{X\setminus 2\Delta}=:f_1 +f_2$, which, by subadditivity of the maximal function, implies that 
    \begin{equation*}
        M^{\alpha}f(x)^{\theta}\lesssim M^{\alpha}f_{1}(x)^{\theta} + M^{\alpha}f_{2}(x)^{\theta}
    \end{equation*}
    for all $x\in X$. Let $z\in\Delta$ be fixed, and note that $2\Delta\subseteq \Delta(z,3r_0)$. By Kolmogorov's theorem for the fractional maximal function (Lemma~\ref{general Kolmogorov theorem for maximal functions}, using the trivial fact that $M^{\alpha}f_1\leq \widetilde{M}^{\alpha}f_{1}$ pointwise everywhere) and $n$-ADr, we have
    \begin{align*}
        \dashint_{\Delta}M^{\alpha}f_{1}(x)^{\theta}\dd\mu(x)&\lesssim \mu(\Delta)^{-1}\norm{f_{1}}_{\El{1}(X)}^{\theta}\mu(\Delta)^{1-\theta(\frac{n-\alpha}{n})}\\
        &=\left(\mu(\Delta)^{\frac{\alpha}{n}}\frac{1}{\mu(\Delta)}\int_{2\Delta}\abs{f}\dd\mu\right)^{\theta}\lesssim \left(r_{0}^{\alpha}\dashint_{2\Delta}\abs{f}\dd\mu\right)^{\theta}\\
        &\lesssim \left(\min\{1,r_{0}^{\alpha}\}\dashint_{\Delta(z,3r_0)}\abs{f}\dd\mu\right)^{\theta}\lesssim M^{\alpha}f(z)^{\theta}.
    \end{align*}
    Next, note that for any fixed $x\in \Delta$, because of the support of $f_{2}$, it holds that \[M^{\alpha}f_{2}(x)=\sup_{r>r_0}\min\{1,r^{\alpha}\}\dashint_{\Delta(x,r)}\abs{f_{2}}\dd\mu.\]
    Since for all $r>r_0$ it holds that $\Delta(x,r)\subseteq \Delta(z,3r)$, we have by $n$-ADr that
    \begin{align*}
        M^{\alpha}f_{2}(x)&\lesssim \sup_{r>r_0}\min\{1,r^{\alpha}\}\dashint_{\Delta(z,3r)}\abs{f_{2}}\dd\mu\\
        &\lesssim \sup_{r>0}\min\{1,(3r)^{\alpha}\}\dashint_{\Delta(z,3r)}\abs{f_{2}}\dd\mu=M^{\alpha}f_{2}(z).
    \end{align*}
    Since this holds for any $x\in\Delta$ we deduce that $\dashint_{\Delta}M^{\alpha}f_{2}(x)^{\theta}\dd\mu(x)\lesssim M^{\alpha}f_{2}(z)^{\theta}\leq M^{\alpha}f(z)^{\theta}$. Combining all the estimates above yields the desired conclusion:
    \begin{equation*}
        \dashint_{\Delta}M^{\alpha}f(x)^{\theta}\dd\mu(x)\lesssim M^{\alpha}f(z)^{\theta}
    \end{equation*}
    for arbitrary $z\in \Delta$.
\end{proof}
Since $M_{q}^{\alpha}f=(M^{\alpha q}\abs{f}^{q})^{1/q}$ and $\widetilde{M}_{q}^{\alpha}f=(\widetilde{M}^{\alpha q}\abs{f}^{q})^{1/q}$ (recall~\eqref{definition_fractional_max_function_inhomogeneous} and~\eqref{definition_fractional_function_homoegeneous}), we immediately obtain the following corollary. We shall only use this result with $\delta=1$, which we observe is always admissible.
\begin{cor}\label{cor_A1_loc_prop_frac_max_function}
    Let $q\geq 1$ and $\alpha\in [0,n)$ such that $\alpha q<n$. Let $f\in\El{q}_{\loc}(X)$. Then, for all $\delta\in (0,\frac{nq}{n-\alpha q})$ it holds that $(\widetilde{M}^{\alpha}_{q}f)^{\delta}\in A_{1}(\mu)$, with constant independent of $f$. Similarly, $(M^{\alpha}_{q}f)^{\delta}\in A_{1}^{\loc}(\mu)$, with constant independent of $f$.
\end{cor}
\subsection{Discrete fractional maximal function}\label{subsection_discrete_fractional_max_function_and_regularity}
The results of the previous section show that the fractional maximal functions $M_{q}^{\alpha}f$ belong to $A_{1}^{\loc}(\mu)$. However, without further geometric  assumptions on the underlying Ahlfors--David regular metric measure space $X$ (e.g. annular decay conditions, see~\cite{Buckley_Lipschitz_1999, MacManus_2002, HLNT_frac_max_metric_2013}), in general $M_{q}^{\alpha}f$ does not belong to $\mathrm{M}^{\alpha ,p}(X)$.
We now introduce a discrete analogue of the fractional maximal function $M_{q}^{\alpha}f$ which has better regularity properties, while being pointwise comparable. In what follows we let $(X,d,\mu)$ be a doubling metric measure space, and we follow the construction in~\cite{Kinnunen_Latvala_lebesgue_sobolev_2002, Aalto_Kinnunen_discrete_max_2010, HKNT_dicrete_frac_max_2013, HT_smoothing_discrete_max_function_2014}.

For any $r>0$, we can use Vitali's covering lemma and the doubling property of $(X,d,\mu)$ to construct a countable collection of points $\{x_{i}^{r}\}_{i\geq 1}\subset X$ such that 
\begin{equation}\label{uniform covering of X by balls of radius r}
    X=\bigcup_{i\geq 1} \Delta(x_{i}^{r} , r)\quad \textup{ and }\quad \sum_{i\geq 1}\ind{\Delta(x_{i}^{r}, 2r)}\leq C,
\end{equation}
where $C>0$ only depends on the doubling constant. In other words, for any $r>0$, the collection $\set{\Delta(x_{i}^{r} , r)}_{i\geq 1}$ is a covering of $X$ by balls of radius $r$ with uniform bounded overlap. From there we can construct, for each $r>0$, a Lipschitz partition of unity $\set{\varphi_{i}^{r}}_{i\geq 1}$ subordinate to the covering~\eqref{uniform covering of X by balls of radius r}, with the following properties:
\begin{enumerate}[label=(\roman*)]
    \item $0\leq \varphi^{r}_{i}\leq \ind{\Delta(x_{i}^{r} , 2r)}$ for all $i\geq 1$ and $r>0$;
    \item $\varphi_{i}^{r}$ is $\tfrac{2C+1}{r}$-Lipschitz for all $i\geq 1$ and $r>0$;
    \item $\sum_{i\geq 1} \varphi_{i}^{r}(x)=1$ for all $x\in X$ and $r>0$;
    \item $\varphi_{i}^{r}\geq 1/C$ on $\Delta(x_{i}^{r},r)$ for all $i\geq 1$ and $r>0$,
\end{enumerate}
where $C$ is the constant appearing in \eqref{uniform covering of X by balls of radius r}. 

Using the terminology from~\cite{Aalto_Kinnunen_discrete_max_2010}, the discrete convolution of a function $f\in \El{1}_{\loc}(X)$ at the scale $r>0$ is given by
\begin{equation*}
    f_{r}(x)=\sum_{i\geq 1}(f)_{\Delta(x_{i}^{r} , 2r )}\varphi_{i}^{r}(x)\qquad\textup{ for all } x\in X.
\end{equation*}
We also introduce an analogue with $\El{q}$ averages defined for $f\in\El{q}_{\loc}(X)$ as follows:
\begin{equation*}
    \abs{f}^{(q)}_{r}(x)=\sum_{i\geq 1}\left(\dashint_{\Delta(x_{i}^{r} , 2r)}\abs{f}^{q}\dd\mu\right)^{1/q}\varphi_{i}^{r}(x)\quad \textup{ for all }x\in X.
\end{equation*}
Let $\{r_{j}\}_{j\geq 1}$ be an arbitrary enumeration of the positive rational numbers. For any $\alpha>0$, the discrete $\El{q}$-based fractional maximal function of $f$ of order $\alpha>0$ is the function $M_{q}^{*,\alpha}f$ defined as 
\begin{equation}\label{definition discrete alpha q fractional maximal function}
    M_{q}^{*,\alpha}f(x)=\sup_{j\geq 1}\left(\min\{1,r_{j}^{\alpha}\} \abs{f}_{r_{j}}^{(q)}(x)\right)\quad \textup{ for all }x\in X.
\end{equation}
Observe that the definition of $M_{q}^{*,\alpha}f$ depends on the choice of coverings in~\eqref{uniform covering of X by balls of radius r}, and on the corresponding partitions of unity. However, all the estimates that we will obtain for $M_{q}^{*,\alpha}f$ will be independent of this choice.

We first note that the discrete analogue $M^{*,\alpha}_{q}f$ is comparable to the classical fractional maximal function $M^{\alpha}_{q}f$ from~\eqref{definition_fractional_max_function_inhomogeneous} in the pointwise sense. The following lemma is the analogue of \cite[Lemma~5.1]{HKNT_dicrete_frac_max_2013} for the $\El{q}$-based fractional maximal functions that we consider here, and we do not provide the proof, which follows from straightforward modifications of the argument given therein.
\begin{lem}\label{lemma_comparability discrete frac max with regular frac max function}
    Let $q\geq 1$, $\alpha>0$ and $f\in\El{q}_{\loc}(X)$. There exists a constant $c\geq 1$, depending only on $q$, $\alpha$ and the doubling constant, such that 
    \begin{equation*}
        c^{-1}M_{q}^{\alpha}f(x)\leq M_{q}^{*,\alpha}f(x)\leq c M_{q}^{\alpha}f(x)
    \end{equation*}
    for all $x\in X$.
\end{lem}
The main reason for introducing the discrete fractional maximal functions $M^{*,\alpha}_{q}$ is the following result, which does not hold for the fractional maximal function $M_{q}^{\alpha}$ without further assumptions on the geometry of the underlying space $X$. It is a relatively straightforward extension of the results of~\cite{HT_smoothing_discrete_max_function_2014} to the case of fractional maximal functions with $\El{q}$ averages, but we give the details for completeness.
\begin{lem}\label{lemma_sobolev_mapping_prop_of_discrete_frac_max_function}
    Let $1\leq q \leq  p$, $\alpha\in (0,1]$ and $f\in\El{p}(X)$. Then $M_{q}f\in \mathrm{D}^{\alpha}(M_{q}^{*,\alpha}f)$ and consequently $\smallnorm{M_{q}^{*,\alpha}f}_{\mathrm{M}^{\alpha ,p}}\lesssim \norm{f}_{\El{p}}$ if $p>q$.
\end{lem}
\begin{proof}
    Let $r>0$ be fixed, and consider the function $A_{r}(x):=\min\{1,r^{\alpha}\}\abs{f}^{(q)}_{r}(x)$ for $x\in X$. Since $\varphi_{i}^{r}$ is (up to a constant) $\tfrac{1}{r}$-Lipschitz and supported in $\Delta(x_{i}^{r} , 2r)$ it holds that 
    \begin{equation*}
        \abs{\varphi_{i}^{r}(x) - \varphi_{i}^{r}(y)}\lesssim \frac{d(x,y)}{r}\left(\ind{\Delta(x_{i}^{r} , 2r)}(x) + \ind{\Delta(x_{i}^{r} , 2r)}(y)\right)
    \end{equation*}
    for all $x,y\in X.$ Consequently,
    \begin{align}
    \begin{split}\label{main estimate alpha fractional derivative before sup}
        \abs{A_{r}(x) - A_{r}(y)}&\lesssim \min\{1, r^{\alpha}\}\sum_{i\geq 1} \left(\dashint_{\Delta(x_{i}^{r} , 2r)}\abs{f}^{q}\right)^{1/q}\abs{\varphi_{i}^{r}(x)-\varphi_{i}^{r}(y)}\\
        &\lesssim \frac{d(x,y)}{r}\min\{1, r^{\alpha}\}\sum_{i\geq 1} \left(\dashint_{\Delta(x_{i}^{r} , 2r)}\abs{f}^{q}\right)^{1/q}\left(\ind{\Delta(x_{i}^{r} , 2r)}(x) + \ind{\Delta(x_{i}^{r} , 2r)}(y)\right).
        \end{split}
    \end{align}
We now fix $x,y\in X$ and treat the following three cases.
\begin{enumerate}[wide, labelwidth=0pt, labelindent=0pt, label={\textit{{Case} \arabic*.}}]
    \item Suppose $d(x,y)\leq r$ and $r\leq 1$. Then, since $\alpha\leq 1$ we note that 
    \[\frac{d(x,y)}{r}\min\{1, r^{\alpha}\}=d(x,y)r^{\alpha-1}\leq d(x,y)^{\alpha}.\]
    Also, note that if $x\in \Delta(x_{i}^{r},2r)$ then $\Delta(x_{i}^{r},2r)\subseteq \Delta(x , 4r)$, which by means of the doubling property implies that 
    \begin{equation*}
        \left(\dashint_{\Delta(x_{i}^{r} , 2r)}\abs{f}^{q}\right)^{1/q}\ind{\Delta(x_{i}^{r} , 2r)}(x) \lesssim \left(\dashint_{\Delta(x , 4r)}\abs{f}^{q}\right)^{1/q}\ind{\Delta(x_{i}^{r} , 2r)}(x).
    \end{equation*}
Altogether, using the bounded overlap in~\eqref{uniform covering of X by balls of radius r}, the estimate~\eqref{main estimate alpha fractional derivative before sup} becomes
\begin{align}
\begin{split}\label{alpha fractional derivative estimate on A_r}
    \abs{A_{r}(x) - A_{r}(y)}&\lesssim d(x,y)^{\alpha}\left(\left(\dashint_{\Delta(x , 4r)}\abs{f}^{q}\right)^{1/q} + \left[\dashint_{\Delta(y , 4r)}\abs{f}^{q}\right]^{1/q}\right)\\
    &\leq d(x,y)^{\alpha}(M_{q}f(x) + M_{q}f(y)).
\end{split}
\end{align}
\item Suppose $d(x,y)\leq r$ and $r>1$. Then we observe that
\begin{equation*}
    \frac{d(x,y)}{r}\min\{1, r^{\alpha}\}=\frac{d(x,y)}{r}\leq \left\{
    \begin{array}{ll}
        d(x,y)\leq d(x,y)^{\alpha}; & \textup{ if }d(x,y)\leq 1; \\
        1< d(x,y)^{\alpha}, & \textup{ if }d(x,y)>1,
    \end{array}
    \right.
\end{equation*}
so that we recover~\eqref{alpha fractional derivative estimate on A_r} in this case as well.
\item Suppose $d(x,y)>r$. In this case we simply use the triangle inequality to write
\begin{align*}
    \abs{A_{r}(x) - A_{r}(y)}&\leq A_{r}(x) + A_{r}(y)\leq \min\{1 ,r^{\alpha}\}\sum_{i\geq 1}\left(\dashint_{\Delta(x_{i}^{r} , 2r)}\abs{f}^{q}\right)^{1/q} (\varphi_{i}^{r}(x) + \varphi_{i}^{r}(y))\\
    &\leq d(x,y)^{\alpha}\sum_{i\geq 1}\left(\dashint_{\Delta(x_{i}^{r} , 2r)}\abs{f}^{q}\right)^{1/q}(\ind{\Delta(x_{i}^{r} , 2r)}(x) + \ind{\Delta(x_{i}^{r} , 2r)}(y))\\
    &\lesssim d(x,y)^{\alpha}(M_{q}f(x) + M_{q}f(y)),
\end{align*}
by proceeding as in the first case to obtain the last inequality. Thus~\eqref{alpha fractional derivative estimate on A_r} holds in all cases.
\end{enumerate} 
Since $M_{q}^{*,\alpha}f(x)=\sup_{j\geq 1}A_{r_{j}}(x)$ by the definition in~\eqref{definition discrete alpha q fractional maximal function}, it follows that
\begin{align*}
    \smallabs{M_{q}^{*,\alpha}f(x) - M_{q}^{*,\alpha}f(y)}\leq \sup_{j\geq 1}\smallabs{A_{r_{j}}(x) - A_{r_{j}}(y)}\lesssim d(x,y)^{\alpha}(M_{q}f(x) + M_{q}f(y))
\end{align*}
for all $x,y\in X$ such that $M_{q}^{*,\alpha}f(x)$ and $M_{q}^{*,\alpha}f(y)$ are finite, i.e. for $\mu$-almost every $x,y\in X$ since $f\in\El{p}(X)$, $p\geq q$, and $M_{q}^{*,\alpha}f\lesssim M_{q}^{\alpha}f\leq M_{q}f$ pointwise everywhere. This shows that $M_{q}f\in \mathrm{D}^{\alpha}(M_{q}^{*,\alpha}f)$. It follows from the maximal theorem that, if $p>q$,
\begin{equation*}
    \smallnorm{M_{q}^{*,\alpha}f}_{\mathrm{M}^{\alpha ,p}}\lesssim \norm{M_{q}f}_{\El{p}}\lesssim \norm{f}_{\El{p}}.\qedhere
\end{equation*}
\end{proof}

\subsection{Capacitary strong-type inequalities in metric measure spaces}\label{subsection_with_proofs_of_strong_capacitary_estimates}
We shall now combine Lemma~\ref{lemma_ main strong capacitary estimate A_1 weight} with the results of Sections~\ref{subsection_A_1_riesz}, \ref{subsection_A_1_frac_max_function} and \ref{subsection_discrete_fractional_max_function_and_regularity} to obtain capacitary strong-type estimates for Bessel potentials (Lemma~\ref{lemma_strong_capacity_estimate_bessel}) and fractional maximal functions (Lemma~\ref{lemma_strong_capacity_fractional_maximal_q_average}). From there, Theorem~\ref{intro_thm_main_strong_cap_estimate} will follow by Corollary~\ref{corollary_domination_sobolev_function_by_riesz_potential} and Lemma~\ref{lemma_Lq_average_max_function_of_Riesz_potential}. In this section, we let $(X,d,\mu)$ denote a $n$-Ahlfors--David regular metric measure space for some $n>0$.

\begin{lem}\label{lemma_strong_capacity_estimate_bessel}
    Let $\alpha\in (0,1)$, $q>\alpha$ and $p\in (1,\infty)$. If $g\in\El{p}_{+}(X)$, then
    \begin{equation*}
        \int_{0}^{\infty} C_{\alpha ,p}(\set{x\in X : \mathcal{J}_{\alpha}^{q}g(x)>\lambda})\dd \lambda^{p}\lesssim \norm{g}_{\El{p}}^{p}.
    \end{equation*}
    This also holds for $\alpha= 1$ and $q>1$ if $\mathcal{J}_{1}:\El{p}(X)\to \dot{\mathrm{M}}^{1,p}(X)$.
\end{lem}
\begin{proof}
    We combine Lemma~\ref{lemma local A1 property of Riesz and Bessel} and Lemma~\ref{mapping properties of Riesz/Bessel potentials to Hajlasz sobolev spaces} with Lemma~\ref{lemma_ main strong capacitary estimate A_1 weight}. The only small obstacle is that $\mathcal{J}_{\alpha}^{q}g$ is not necessarily continuous for a  general $g\in\El{p}_{+}(X)$, so we must use an approximation argument as in the proof of Lemma~\ref{lemma hajlasz sobolev capacity estimates for bessel potentials}. For every $\delta>0$, let $g_{\delta}(x):=\min\{g(x) , \delta\}$, so that $g_{\delta}\in\El{\infty}_{+}(X)\cap \El{p}_{+}(X)$, and $g_{\delta}\to g$ in $\El{p}(X)$ as $\delta\to \infty$. Moreover, for $0<\delta_{1}<\delta_{2}$ we have $0\leq g_{\delta_{1}}(x)\leq g_{\delta_{2}}(x)$ for $\mu$-almost every $x\in X$. 
    By Lemma~\ref{lemma local A1 property of Riesz and Bessel} and Lemma~\ref{mapping properties of Riesz/Bessel potentials to Hajlasz sobolev spaces}, we know that $\mathcal{J}^{q}_{\alpha}g_{\delta}\in \mathrm{M}^{\alpha ,p}(X)\cap A_{1}^{\loc}(\mu)$. Moreover, since $g_{\delta}\in \El{\infty}(X)$, we also know that $\mathcal{J}^{q}_{\alpha}g_{\delta}\in \mathrm{C}(X)$ by Lemma~\ref{mapping properties of Riesz/Bessel potentials to Hajlasz sobolev spaces} and~\eqref{remark_about_continuity_bessel_potential_at_alpha=1} (the former even shows that it is $\alpha$-Hölder continuous when $0<\alpha <1$). Hence, for fixed $\delta>0$, we can apply Lemma~\ref{lemma_ main strong capacitary estimate A_1 weight} to obtain
    \begin{align*}
        \int_{0}^{\infty} C_{\alpha ,p}(\set{x\in X : \mathcal{J}_{\alpha}^{q}g_{\delta}(x)>\lambda})\dd \lambda^{p}\lesssim (A_{1}^{\loc}(\mathcal{J}_{\alpha}^{q}g_{\delta}))^{p}\norm{\mathcal{J}^{q}_{\alpha}g_{\delta}}^{p}_{\mathrm{M}^{\alpha ,p}}\lesssim \norm{g_{\delta}}_{\El{p}}^{p}\leq\norm{g}_{\El{p}}^{p}, 
    \end{align*}
where the implicit constant does not depend on $\delta$ nor on $g$. As in the proof of Lemma~\ref{lemma hajlasz sobolev capacity estimates for bessel potentials}, the net $\{\mathcal{J}^{q}_{\alpha}g_{\delta}(x)\}_{\delta>0}$ is non-decreasing for every $x\in X$, and it follows from monotone convergence that $\mathcal{J}^{q}_{\alpha}g(x)=\lim_{\delta\to\infty}\mathcal{J}^{q}_{\alpha}g_{\delta}(x)$. Moreover, it follows from Lemma~\ref{lemma_properties of capacities alpha p}.(iii) that 
\begin{equation*}
    C_{\alpha ,p}(\set{\mathcal{J}^{q}_{\alpha}g>\lambda}) = C_{\alpha ,p}(\bigcup_{\delta>0}\set{\mathcal{J}^{q}_{\alpha}g_{\delta}>\lambda})=\lim_{\delta\to\infty} C_{\alpha ,p}(\set{\mathcal{J}^{q}_{\alpha}g_{\delta}>\lambda}).
\end{equation*}
Finally, by monotone convergence we obtain
\begin{equation*}
    \int_{0}^{\infty} C_{\alpha ,p}(\set{\mathcal{J}_{\alpha}^{q}g>\lambda})\dd \lambda^{p} = \lim_{\delta\to\infty}\int_{0}^{\infty} C_{\alpha ,p}(\set{\mathcal{J}_{\alpha}^{q}g_{\delta}>\lambda})\dd \lambda^{p} \lesssim \norm{g}_{\El{p}}^{p}.\qedhere
\end{equation*}
\end{proof}
We now state a similar result for fractional maximal functions.
\begin{lem}\label{lemma_strong_capacity_fractional_maximal_q_average}
    Let $\alpha\in (0,1]$ and $1\leq q < p$ such that $\alpha q<n$. Then for all $g\in\El{p}(X)$ it holds that
    \begin{equation*}
        \int_{0}^{\infty} C_{\alpha ,p}(\{x\in X : M_{q}^{\alpha}g(x)>\lambda\})\dd \lambda^{p}\lesssim \norm{g}_{\El{p}}^{p}.
    \end{equation*}
\end{lem}
\begin{proof}
    Without loss of generality we may assume that $g\in\El{p}_{+}(X)$. Lemma~\ref{lemma_comparability discrete frac max with regular frac max function} and a change of variable show that
    \begin{align*}
        \int_{0}^{\infty} C_{\alpha ,p}(\{x\in X : M_{q}^{\alpha}g(x)>\lambda\})\dd \lambda^{p}\lesssim \int_{0}^{\infty} C_{\alpha ,p}(\{x\in X : M_{q}^{*,\alpha}g(x)>\lambda\})\dd \lambda^{p}.
    \end{align*}
As in the proof of Lemma~\ref{lemma_strong_capacity_estimate_bessel}, we introduce the truncations $g_{\delta}:=\min\{g, \delta\}\in\El{p}_{+}(X)\cap \El{\infty}_{+}(X)$ for all $\delta>0$. It follows from Corollary~\ref{cor_A1_loc_prop_frac_max_function}, Lemma~\ref{lemma_comparability discrete frac max with regular frac max function} and Lemma~\ref{lemma_sobolev_mapping_prop_of_discrete_frac_max_function} that $M_{q}^{*,\alpha}g_{\delta}\in \mathrm{C}^{0,\alpha}(X)\cap \mathrm{M}^{\alpha ,p}(X)\cap A_{1}^{\loc}(\mu)$ for any fixed $\delta>0$. As a consequence, Lemma~\ref{lemma_ main strong capacitary estimate A_1 weight} yields
\begin{align*}
        \int_{0}^{\infty} C_{\alpha ,p}(\{ M_{q}^{\alpha}g_{\delta}>\lambda\})\dd \lambda^{p}&\lesssim \int_{0}^{\infty} C_{\alpha ,p}(\{M_{q}^{*,\alpha}g_{\delta}>\lambda\})\dd \lambda^{p}\\
        &\lesssim (A_{1}^{\loc}(M_{q}^{*,\alpha}g_{\delta}))^{p}\smallnorm{M_{q}^{*,\alpha}g_{\delta}}_{\mathrm{M}^{\alpha ,p}}^{p}\\
        &\lesssim \norm{g_{\delta}}_{\El{p}}^{p}\leq \norm{g}_{\El{p}}^{p}.
\end{align*}
The conclusion follows by letting $\delta\to\infty$ as in the proof of Lemma~\ref{lemma_strong_capacity_estimate_bessel}. One can easily check that $\lim_{\delta\to \infty} M_{q}^{\alpha}g_{\delta}(x)=M_{q}^{\alpha}g(x)$ for all $x\in X$, and so the proof is complete. 
\end{proof}
We can now turn to the proof of the capacitary strong-type estimates for Haj\l asz--Sobolev functions.
\begin{proof}[Proof of Theorem~\ref{intro_thm_main_strong_cap_estimate}]
    Let $f\in\mathrm{M}^{\alpha ,p}(X)$. Since $\alpha\leq \alpha q <n$, it follows from Corollary~\ref{corollary_domination_sobolev_function_by_riesz_potential} that \[\abs{f(x)}\lesssim \mathcal{I}_{\alpha}^{\loc}(\abs{f} + G_{\alpha}f)(x)=\mathcal{I}_{\alpha}^{\loc}(g_{\alpha})(x)\] for $\mu$-almost every $x\in X$, where we have introduced the function $g_{\alpha}:=\abs{f} + G_{\alpha}f$. Lemma~\ref{lemma_ equivalent norms on homogeneous Hajlasz Sobolev spaces} shows that $g_{\alpha}\in\El{p}(X)$, with $\norm{g_{\alpha}}_{\El{p}}\eqsim \norm{f}_{\mathrm{M}^{\alpha ,p}}$.
    Consequently, Lemma~\ref{lemma_Lq_average_max_function_of_Riesz_potential} implies that
    \begin{align*}
        M_{q}f(x)&\lesssim M_{q}(\mathcal{I}_{\alpha}^{\loc}g_{\alpha})(x)\lesssim \mathcal{I}_{\alpha}(g_{\alpha}\ind{\Delta(x,2)})(x) + M_{q}^{\alpha}(Mg_{\alpha})(x)
    \end{align*}
    for every $x\in X$. Note that for any $\kappa>0$, it holds that $\ind{\Delta(x,2)}(y)\lesssim \zeta_{\kappa}(d(x,y))$ for all $x,y\in X$. As a consequence, $\mathcal{I}_{\alpha}(g_{\alpha}\ind{\Delta(x,2)})(x)\lesssim \mathcal{J}_{\alpha}^{\kappa}g_{\alpha}(x)$ for all $x\in X$. Altogether, this shows that
    \begin{equation*}
        M_{q}f(x)\lesssim \mathcal{J}_{\alpha}^{\kappa}g_{\alpha}(x) + M_{q}^{\alpha}(Mg_{\alpha})(x)
    \end{equation*}
    for every $x\in X$ and $\kappa>0$. Let us fix some arbitrary $\kappa>1$.
    By subadditivity of $C_{\alpha,p}$ and a change of variable, we obtain
    \begin{align*}
        \int_{0}^{\infty} C_{\alpha ,p}(\{M_{q}f>\lambda\})\dd \lambda^{p}&\lesssim \int_{0}^{\infty} C_{\alpha ,p}(\{ \mathcal{J}_{\alpha}^{\kappa}g_{\alpha}>\lambda\})\dd \lambda^{p}\\
        &\hspace{3cm} +\int_{0}^{\infty} C_{\alpha ,p}(\{ M_{q}^{\alpha}(Mg_{\alpha})>\lambda\})\dd \lambda^{p}\\
        &\lesssim \norm{g_{\alpha}}_{\El{p}}^{p} + \norm{Mg_{\alpha}}_{\El{p}}^{p}\lesssim \norm{g_{\alpha}}_{\El{p}}^{p}\eqsim \norm{f}^{p}_{\mathrm{M}^{\alpha ,p}},
    \end{align*}
    where we have used Lemma~\ref{lemma_strong_capacity_estimate_bessel}, Lemma~\ref{lemma_strong_capacity_fractional_maximal_q_average} and the maximal theorem~\eqref{equ_strong_Lp_bound_maximal_theorem}.
\end{proof}

\section{Strong-type tangential maximal estimates -- Proof of Theorem~\ref{intro_main_thm_strong_Lp_bounds}}\label{section_proof_strong_tangential_max_bounds}
This final section is concerned with the proof of Theorem~\ref{intro_main_thm_strong_Lp_bounds}, which upgrades the weak-type bounds from Lemmata~\ref{weak_tangential_estimates_alpha<n/p} and~\ref{weak_expo_tangential_estimates_alpha=n/p} to strong-type estimates using the capacitary strong-type estimates of Theorem~\ref{intro_thm_main_strong_cap_estimate}. Throughout this section, we fix an integer $n\geq 1$ and a connected open subset $\Omega\subsetneq \R^{1+n}$ satisfying Assumptions 1, 2 and 3 stated at the start of~Section~\ref{subsection_intro_domain_and_elliptic_pde}, and a divergence-form elliptic operator $L=-\dvg(A\nabla)$ with coefficients $A$ verifying~\eqref{intro_boundedness aanndd ellipticity conditions}. In other words, we are in the exact same setting as in Section~\ref{section_main_section_weak_type_bounds}.
\subsection{Strong-type maximal inequalities}
To improve the weak-type bounds obtained in Lemmata~\ref{weak_tangential_estimates_alpha<n/p} and~\ref{weak_expo_tangential_estimates_alpha=n/p} to strong-type, we adapt the techniques introduced by Nagel--Rudin--Shapiro~\cite[Section~\RNum{3}]{Nagel_Rudin_Shapiro_1982} for Poisson integrals of functions on $\Rn$ to the general geometric setting considered here. 

For an arbitrary subset $E\subset\partial\Omega$, we let the tent $T_{\theta}(E)\subseteq \Omega$ over $E$ be the set
\begin{equation}\label{definition_tent_over_E_aperture_theta}
    T_{\theta}(E)=\Omega\setminus \left(\bigcup_{ x\in \partial\Omega \setminus E} \Gamma_{\theta}(x)\right),
\end{equation}
where we recall that the non-tangential approach regions $\Gamma_{\theta}(x)$ are defined in~\eqref{intro_definition_nontangential_approach_region}.
The following is an analogue of~\cite[Lemma~3.4]{Nagel_Rudin_Shapiro_1982}.
\begin{lem}\label{lemma_lower_bound_solution_on_tents}
Let $p>1$ be such that the $\El{p}$ Dirichlet problem $(\mathcal{D})^{L}_{p}$ is solvable. There exists a constant $b>0$, depending only on $n$, $\theta$, $n$-Ahlfors--David regularity and ellipticity, such that for any subset $E\subseteq \partial\Omega$ and $f\in\El{p}_{+}(\partial\Omega)$ such that $f\geq 1$ $\sigma$-almost everywhere on $E$ it holds that $u_{f}(X)\geq b$ for all $X\in T_{\theta}(E)$.
\end{lem}
\begin{proof}
    Let $E\subseteq \partial\Omega$, and let $f\in\El{p}_{+}(\partial\Omega)$ such that $f\geq 1$ $\sigma$-almost everywhere on $E$. Let $X\in T_{\theta}(E)$, and let $\hat{x}\in\partial\Omega$ be a touching point for $X$. Observe that $\Delta(\hat{x} , \theta\delta(X))\subseteq E$. Indeed, if $z\in \Delta(\hat{x} , \theta\delta(X))$, then $\abs{X-z}\leq \abs{X- \hat{x}}+\abs{\hat{x} - z}< (1+\theta)\delta(X)$, so $X\in\Gamma_{\theta}(z)$. If $z\in\partial\Omega\setminus E$, this would imply that $X\not\in T_{\theta}(E)$ by~\eqref{definition_tent_over_E_aperture_theta}. Hence $z\in E$, and $\Delta(\hat{x} , \theta\delta(X))\subseteq E$ as claimed. Since the $\El{p}$ Dirichlet problem $(\mathcal{D})^{L}_{p}$ is solvable, Lemma~\ref{lemma_Lp_dirichlet_solvable_implies_poisson_kernel_globally_Lq} shows that the $L$-elliptic measure $\omega_{L}^{X}$ is absolutely continuous with respect to $\sigma$, hence $f\geq 1$ $\omega_{L}^{X}$-almost everywhere on $E$ (and $f\geq 0$ $\omega_{L}^{X}$-a.e. on $\partial\Omega$). As a consequence, it follows from Corollary~\ref{cor_bourgain_lower_bound_touching_points_balls} that
    \begin{equation*}
        u_{f}(X)=\int_{\partial\Omega}f(y)\dd\omega_{L}^{X}(y)\geq \omega_{L}^{X}(E)\geq \omega_{L}^{X}(\Delta(\hat{x} , \theta\delta(X)))\geq b,
    \end{equation*}
where $b$ depends only on  $n$, $\theta$, $n$-Ahlfors--David regularity and ellipticity.
\end{proof}
\begin{rem}
    The assumption that the $\El{p}$ Dirichlet problem $(\mathcal{D})^{L}_{p}$ is solvable in Lemma~\ref{lemma_lower_bound_solution_on_tents} is not really crucial, since we only use it to make sense of $u_{f}$ for $f\in\El{p}(\partial\Omega)$ via Lemma~\ref{lemma_solvability_implies_unique_integral_representation_solution_Lp_bdry_data}.
\end{rem}
We now introduce some notation. Recall the tangential approach regions in~\eqref{intro_equ_definition_tangential_approach_finite} and~\eqref{intro_equ_definition_tangential_approach_exp}. Let $W\subseteq \Omega$ be an arbitrary subset. For $\beta\in (0,1)$, we let $J^{\beta}_{\theta}(W)\subseteq \partial\Omega$ be the set of all points $x\in\partial\Omega$ such that $W\cap \Gamma^{\beta}_{\theta}(x)\neq \emptyset$. Similarly, for $\gamma>0$, we let $J_{\theta}^{\exp,\gamma}(W)\subseteq \partial\Omega$ be the set of all points $x\in\partial\Omega$ such that $W\cap \Gamma_{\theta}^{\exp, \gamma}(x)\neq \emptyset$. Observe that $J^{\beta}_{\theta}(W)$ and $J_{\theta}^{\exp,\gamma}(W)$ are always open subsets of $\partial\Omega$, whence measurable.
The relevance of these sets is apparent in the next result, which is an analogue of \cite[Proposition~3.6]{Nagel_Rudin_Shapiro_1982}.
\begin{lem}\label{lemma_relation_between_J_sets_and_hajlasz_capacity}
    Let $p>1$ be such that the $\El{p}$ Dirichlet problem $(\mathcal{D})^{L}_{p}$ is solvable. Let $\alpha\in (0,1]$ such that $\alpha\leq \frac{n}{p}$. For every subset $E\subseteq \partial\Omega$ it holds that 
    \begin{equation}\label{eq_relation_between_J_sets_and_hajlasz_capacity_alpha<n/p}
        \sigma(J^{\beta}_{\theta}(T_{\theta}(E)))\lesssim C_{\alpha ,p}(E)\quad \textup{ if }0<\alpha <\frac{n}{p}\textup{ and }\beta=1-\frac{\alpha p}{n},
    \end{equation}
    and 
    \begin{equation}\label{eq_relation_between_J_sets_and_hajlasz_capacity_alpha=n/p}
    \sigma(J^{\exp,\gamma}_{\theta}(T_{\theta}(E)))\lesssim C_{\alpha ,p}(E)\quad \textup{ if }\alpha =\frac{n}{p}\textup{ and }\gamma=\frac{p-1}{n}.  
    \end{equation}
\end{lem}
\begin{proof}
    Let $E\subseteq\partial\Omega$ be an arbitrary subset. Let $f\in\mathrm{M}^{\alpha ,p}(\partial\Omega)$ such that $f\geq 0$ $\sigma$-almost everywhere on $\partial\Omega$ and $f\geq 1$ $\sigma$-almost everywhere in a neighbourhood of $E$. It follows from Lemma~\ref{lemma_lower_bound_solution_on_tents} that $u_{f}(X)\geq b$ for all $X\in T_{\theta}(E)$. If $x\in J^{\beta}_{\theta}(T_{\theta}(E))$, then $T_{\theta}(E)\cap \Gamma^{\beta}_{\theta}(x)\neq \emptyset$, hence $N_{*,\theta}^{\beta}u_{f}(x)=\sup_{X\in \Gamma_{\theta}^{\beta}(x)}\abs{u_{f}(X)}\geq b$. In other words, $J^{\beta}_{\theta}(T_{\theta}(E))\subseteq \{x\in\partial\Omega : N_{*,\theta}^{\beta}u_{f}(x)\geq b \}$, and it follows from Lemma~\ref{weak_tangential_estimates_alpha<n/p} that 
    \begin{equation*}
        \sigma(J^{\beta}_{\theta}(T_{\theta}(E)))\leq \sigma(\{x\in\partial\Omega : N_{*,\theta}^{\beta}u_{f}(x)\geq b \})\lesssim b^{-p}\norm{f}_{\mathrm{M}^{\alpha ,p}}^{p}.
    \end{equation*}
    Taking the infimum over all such $f$ yields~\eqref{eq_relation_between_J_sets_and_hajlasz_capacity_alpha<n/p}. The estimate~\eqref{eq_relation_between_J_sets_and_hajlasz_capacity_alpha=n/p} is proved in the exact same way, using Lemma~\ref{weak_expo_tangential_estimates_alpha=n/p} instead.
\end{proof}
We can now turn to the final proof of this paper.
\begin{proof}[Proof of Theorem~\ref{intro_main_thm_strong_Lp_bounds}]
    Let $\lambda>0$ be fixed, and let $E_{\lambda}=\{x\in\partial\Omega : N_{*,\theta}u_{f}(x)>\lambda\}$. Let us first assume that $0<\alpha<\frac{n}{p}$, and let $\beta=1-\frac{\alpha p}{n}$.
    We first observe that 
    \begin{equation}\label{equ_going_from_tangential_to_nontangential}
    \{x\in\partial\Omega  : N_{*,\theta}^{\beta}u_{f}(x)>\lambda\}\subseteq J_{\theta}^{\beta}(T_{\theta}(E_{\lambda})).
    \end{equation}
    Indeed, if $x\in\partial\Omega$ and $N_{*,\theta}^{\beta}u_{f}(x)>\lambda$, then there exists $X_{0}\in\Gamma_{\theta}^{\beta}(x)$ such that $\abs{u_{f}(X_{0})}>\lambda$. If $Q\in\partial\Omega\setminus E_{\lambda}$, then $N_{*,\theta}u_{f}(Q)\leq \lambda$, hence $\abs{u_{f}(X)}\leq \lambda$ for every $X\in \Gamma_{\theta}(Q)$. We deduce that $X_{0}\not\in \Gamma_{\theta}(Q)$. Since this holds for arbitrary $Q\in\partial\Omega\setminus E_{\lambda}$, by~\eqref{definition_tent_over_E_aperture_theta} this means that $X_{0}\in T_{\theta}(E_{\lambda})$. Since also $X_{0}\in\Gamma_{\theta}^{\beta}(x)$, we find that $T_{\theta}(E_{\lambda})\cap \Gamma_{\theta}^{\beta}(x)\neq \emptyset$ and therefore $x\in J_{\theta}^{\beta}(T_{\theta}(E_{\lambda}))$ by definition. This establishes the inclusion~\eqref{equ_going_from_tangential_to_nontangential}. 
    Moreover, note that Remark~\ref{remark_nontangential_maximal_function_bound_pointwise} shows that there exist $1<p_{0}<p$ and $c>0$ such that $E_{\lambda}\subseteq \{x\in\partial\Omega : M_{p_{0}}f(x)>c\lambda\}$. Consequently, it follows from~\eqref{equ_going_from_tangential_to_nontangential},~\eqref{eq_relation_between_J_sets_and_hajlasz_capacity_alpha<n/p} and monotonicity of $C_{\alpha ,p}$ that 
    \begin{equation*}
        \sigma(\{x\in\partial\Omega  : N_{*,\theta}^{\beta}u_{f}(x)>\lambda\})\leq \sigma(J_{\theta}^{\beta}(T_{\theta}(E_{\lambda})))\lesssim C_{\alpha ,p}(E_{\lambda})\leq C_{\alpha ,p}(\{ x\in\partial\Omega : M_{p_{0}}f(x)>c\lambda \}).
    \end{equation*}
    If $\alpha =1$, we additionally assume that the boundary $\partial\Omega$ is $n$-uniformly rectifiable, hence Theorem~\ref{thm_uniform_rectifiable_implies_bessel_mapping_Lp_to_Sobolev} shows that the Bessel potential $\mathcal{J}_{1}$ maps $\El{p}(\partial\Omega)$ boundedly to $\dot{\mathrm{M}}^{1,p}(\partial\Omega)$ (using the terminology introduced after the statement of Lemma~\ref{lemma_mapping =_bessel_to_hajlsaz_indep_decay_parameter}). 
    Since $\lambda>0$ was arbitrary, it follows from the layer cake formula and Theorem~\ref{intro_thm_main_strong_cap_estimate} that 
    \begin{align*}
        \smallnorm{N_{*,\theta}^{\beta}u_{f}}_{\El{p}}^{p}&=\int_{0}^{\infty} \sigma(\{x\in\partial\Omega  : N_{*,\theta}^{\beta}u_{f}(x)>\lambda\})\dd\lambda^{p}\\
        &\lesssim \int_{0}^{\infty}  C_{\alpha ,p}(\{ x\in\partial\Omega : M_{p_{0}}f(x)>\lambda \})\dd\lambda^{p}\lesssim \norm{f}_{\mathrm{M}^{\alpha ,p}}^{p},
    \end{align*}
    where we have also used the fact that $\alpha p_{0} < \alpha p <n$. The proof in the case when $\alpha=\frac{n}{p}$ is exactly the same, first substituting~\eqref{equ_going_from_tangential_to_nontangential} with
\begin{equation}\label{equ_going_from_expo_tangential_to_nontangential}
    \{x\in\partial\Omega  : N_{*,\theta}^{\exp,\gamma}u_{f}(x)>\lambda\}\subseteq J_{\theta}^{\exp,\gamma}(T_{\theta}(E_{\lambda})),
    \end{equation}
then using~\eqref{eq_relation_between_J_sets_and_hajlasz_capacity_alpha=n/p} in Lemma~\ref{lemma_relation_between_J_sets_and_hajlasz_capacity} instead of~\eqref{eq_relation_between_J_sets_and_hajlasz_capacity_alpha<n/p}, and finally using Theorem~\ref{intro_thm_main_strong_cap_estimate} with the fact that $\alpha p_0 < \alpha p=n$.
\end{proof}
\appendix
\section{Logarithmic Orlicz--Hölder inequalities}\label{appendix_proof_holder_orlicz}
This section is concerned with the particular Orlicz space version of Hölder's inequality stated in Lemma~\ref{lemma_specific_orlicz_holder}. It will follow from Lemmata~\ref{Holder_ineq_Orlicz}, ~\ref{lemma_simple_domination_Orlicz_norm} and~\ref{lemma_upper_bound_conjugate_Orlicz_function} below. 

We let $(X,\mu)$ denote an arbitrary measure. space. We are interested in a special class of Young functions (see Definition~\ref{definition_orlicz_norm_space}), which we now introduce. Let us fix $\varphi:[0,\infty)\to[0,\infty)$ continuous, strictly increasing, and such that $\varphi(0)=0$. Let $\psi=\varphi^{-1}:[0,\infty)\to[0,\infty)$. Then, the functions $\Phi : [0,\infty) \to [0,\infty)$ and $\Psi : [0,\infty) \to [0,\infty)$ defined by $\Phi(x)=\int_{0}^{x}\varphi(t)\dd t$ and $\Psi(x)=\int_{0}^{x}\psi(t)\dd t$ for all $x\geq  0$ are Young functions (and $\Psi$ is called the Young conjugate of $\Phi$). Moreover, we have Young's inequality for products (which is geometrically obvious):
\begin{equation}\label{equ_young_inequ_for_products}
    st\leq \Phi(s) + \Psi(t)\quad\textup{ for all }s,t\geq 0.
\end{equation}
The first lemma is an analogue of Hölder's inequality for Orlicz spaces.
\begin{lem}\label{Holder_ineq_Orlicz}
If $f\in \Phi(\mathrm{L})(X,\mu)$ and $g\in\Psi(\mathrm{L})(X,\mu)$, then
\begin{equation*}
\int_{X}\abs{f(x)g(x)}\dd\mu(x)\leq 2\norm{f}_{\Phi(\mathrm{L})(X,\mu)}\norm{g}_{\Psi(\mathrm{L})(X,\mu)}.
\end{equation*}
\end{lem}
\begin{proof}
Let $f\in \Phi(\mathrm{L})(X,\mu)$ and $g\in\Psi(\mathrm{L})(X,\mu)$. For any fixed $\eps>0$, by Definition~\ref{definition_orlicz_norm_space} there exist $a,b>0$ such that $\int_{X}\Phi\left(\frac{\abs{f(x)}}{a}\right)\dd\mu(x)\leq 1$, $\int_{X}\Psi\left(\frac{\abs{g(x)}}{b}\right)\dd\mu(x)\leq 1$, $a\leq  \norm{f}_{\Phi(\mathrm{L})(X,\mu)}+\eps$ and $b\leq\norm{g}_{\Psi(\mathrm{L})(X,\mu)}+\eps$. Consequently, it follows from~\eqref{equ_young_inequ_for_products} that
\begin{align*}
\begin{split}
    \int_{X}\abs{f(x)g(x)}\dd\mu(x)&= ab \int_{X}\frac{\abs{f(x)}}{a}\frac{\abs{g(x)}}{b}\dd\mu(x)\\
    &\leq ab\left(\int_{X}\Phi\left(\frac{\abs{f(x)}}{a}\right)\dd\mu(x) + \int_{X}\Psi\left(\frac{\abs{g(x)}}{b}\right)\dd\mu(x)\right)\\
    &\leq 2ab < 2(\norm{f}_{\Phi(\mathrm{L})(X,\mu)}+\eps)(\norm{g}_{\Psi(\mathrm{L})(X,\mu)}+\eps).
\end{split}
\end{align*}
Since $\eps>0$ was arbitrary, the conclusion follows.
\end{proof}
The second lemma provides a simple upper bound for the $\Psi$-Orlicz norm of a function.
\begin{lem}\label{lemma_simple_domination_Orlicz_norm}
For any measurable function $g:X\to\R$ it holds that
\begin{equation*}
\norm{g}_{\Psi(\mathrm{L})(X,\mu)}\leq \max\set{1 , \int_{X}\Psi(\abs{g(x)})\dd\mu(x)}.
\end{equation*}
\end{lem}
\begin{proof}
Let $g:X\to\R$ be fixed.
If $\int_{X}\Psi(\abs{g(x)})\dd\mu(x)\leq 1$, then taking $\lambda=1$ in the definition of $\norm{g}_{\Psi(\mathrm{L})(X,\mu)}$ in Definition~\ref{definition_orlicz_norm_space}, we see that $\norm{g}_{\Psi(\mathrm{L})(X,\mu)}\leq 1$. If, on the other hand, $c:=\int_{X}\Psi(\abs{g(x)})\dd\mu(x)\in (1,\infty)$, then since $\Psi$ is convex and $\Psi(0)=0$ it holds that $\Psi(t/c)\leq \Psi(t)/c$ for every $t\geq 0$. Consequently,
\begin{equation*}
    \int_{X}\Psi\left(\frac{\abs{g(x)}}{c}\right)\dd\mu(x)\leq \frac{1}{c}\int_{X}\Psi(\abs{g(x)})\dd\mu(x)=1,
\end{equation*}
whence $\norm{g}_{\Psi(\mathrm{L})(X,\mu)}\leq c$, and the proof is complete.
\end{proof}

We now specialise to a specific Young function $\Phi$.
Let $p\in(1,\infty)$ and $q\in (1,\infty)$ be fixed such that $\frac{1}{p}+\frac{1}{q}=1$. Consider the function $\Phi:[0,\infty)\to [0,\infty)$ given by $\Phi(s)=s\log(1+s)^{1/q}$ for all $s\geq 0$, and let $\varphi=\Phi'$, i.e., 
\[\varphi(s)=\log(1+s)^{1/q}\left(1+ \frac{s}{q(1+s)\log(1+s)}\right)\quad\textup{ for all }s\geq0.\] 
It is not difficult to see that $\varphi$ is continuous and strictly increasing on $[0,\infty)$, and of course $\varphi(0)=0$. Hence $\Phi$ is a Young function, and its Young conjugate is the function $\Psi(x)=\int_{0}^{x}\psi(t)\dd t$, where $\psi=\varphi^{-1}$. The third and final lemma provides a pointwise upper bound on the Young conjugate $\Psi$.
\begin{lem}\label{lemma_upper_bound_conjugate_Orlicz_function}
    For all $s\in [0,\infty)$ it holds that $\psi(s)\leq 2s^{q-1}\exp(2s^{q})$ and, as a consequence, that $\Psi(x)\leq \frac{1}{q}\exp(2x^{q})$ for all $x\geq 0$.
\end{lem}
\begin{proof}
    We first claim that $\log(1+2t^{1/p}e^{2t})\geq t$ for every $t\geq 0$. Taking exponentials on both side, this is equivalent to showing that $1+2t^{1/p}e^{2t}\geq e^{t}$ for every $t\geq 0$ or, after some rearranging, that $t^{-1/p}(e^{-t}-e^{-2t})\leq 2$ for every $t\geq 0$. If $t>1$, this trivially holds. To treat the case when $t\in (0,1]$, note that $1-x\leq e^{-x}\leq 1-\frac{x}{4}$ for all $x\in (0,2]$ hence
    \begin{align*}
        t^{-1/p}(e^{-t}-e^{-2t})\leq t^{-1/p}((1-t/4) -(1-2t))\leq 2t^{1-\frac{1}{p}}=2t^{\frac{1}{q}}\leq 2.
    \end{align*}
    The claim is proved. Let us now show that $\psi(s)\leq 2s^{q-1}\exp(2s^{q})$ for every $s\geq 0$. First observe that $\varphi(t)\geq \log(1+t)^{1/q}$ for every $t\geq 0$. Suppose, by contradiction, that there exists $s\geq 0$ such that $\psi(s)> 2s^{q-1}\exp(2s^{q})$, and let $t=s^{q}$. Since $\varphi$ is strictly increasing on $[0,\infty)$ and $\psi=\varphi^{-1}$, the claim implies that 
    \begin{align*}
        s=\varphi(\psi(s))>\varphi(2s^{q-1}\exp(2s^{q}))&\geq \log(1+2s^{q-1}\exp(2s^{q}))^{1/q}\\
        &=\log(1+2t^{1/p}\exp(2t))^{1/q}\geq t^{1/q}=s,
    \end{align*}
    which is a contradiction. Finally, for every $x\geq 0$, the fundamental theorem of calculus gives 
    \begin{equation*}
    \Psi(x)=\int_{0}^{x}\psi(s)\dd s\leq \int_{0}^{x}2s^{q-1}\exp(2s^{q})\dd s = \frac{1}{q}\int_{0}^{x} \frac{\dd}{\dd s}\exp(2s^{q})\dd s = \frac{1}{q}(\exp(2x^{q}) -1).\qedhere
    \end{equation*}
\end{proof}
Combining Lemmata~\ref{Holder_ineq_Orlicz}, ~\ref{lemma_simple_domination_Orlicz_norm} and~\ref{lemma_upper_bound_conjugate_Orlicz_function}, we obtain Lemma~\ref{lemma_specific_orlicz_holder}.
\bibliographystyle{abbrv}
\bibliography{refs}
\end{document}